\documentclass[11pt,a4paper,twoside]{amsart}
\usepackage[T1]{fontenc}
\usepackage[utf8]{inputenc}
\usepackage{mathtools}
\usepackage{lmodern,amssymb,mathrsfs}
\usepackage[inner=29mm,outer=29mm,top=26mm,bottom=28mm,headheight=14pt,headsep=7.5mm,footskip=22pt]{geometry}
\usepackage{microtype,booktabs,longtable,array,enumitem,needspace,multicol}
\usepackage[labelfont=bf,font=small,labelsep=period,margin=8pt]{caption}
\usepackage{titlesec}
\usepackage{fancyhdr}
\usepackage{placeins}
\usepackage{xcolor}
\usepackage{tikz}
\usetikzlibrary{arrows.meta,calc,positioning,decorations.pathreplacing,backgrounds,fit,shapes.geometric}

\definecolor{linkblue}{HTML}{1A4B7C}
\definecolor{citegreen}{HTML}{1C5D3F}
\definecolor{urlslate}{HTML}{1B5B6E}

\definecolor{figNavy}{HTML}{1C3D63}
\definecolor{figTeal}{HTML}{0E6B6B}
\definecolor{figAmber}{HTML}{B45309}
\definecolor{figCoral}{HTML}{B83B2A}
\definecolor{figPlum}{HTML}{6B3A7C}
\definecolor{figSlate}{HTML}{4A5968}
\definecolor{figIce}{HTML}{EBF2F8}
\definecolor{figMint}{HTML}{E7F4F2}
\definecolor{figSand}{HTML}{FCF3E3}
\definecolor{figRose}{HTML}{FBECE9}
\definecolor{figLavender}{HTML}{F2ECF6}
\definecolor{figRule}{HTML}{CBD5DF}

\usepackage[bookmarksnumbered=true,pdfdisplaydoctitle=true]{hyperref}
\usepackage{bookmark}
\usepackage[ocgcolorlinks]{ocgx2}
\hypersetup{
  linkcolor=linkblue,
  citecolor=citegreen,
  urlcolor=urlslate,
  pdftitle={The based rings of affine Weyl groups},
  pdfauthor={Xun Xie},
  pdfsubject={Central extensions, Springer fibers and affine cells},
  pdfkeywords={affine Weyl groups, based rings, two-sided cells, Springer fibers, central extensions, noncrossing matchings}
}
\usepackage[nameinlink,noabbrev,capitalise]{cleveref}
\setlist{itemsep=2pt,topsep=5pt,leftmargin=*}
\newcommand{\runningpart}{Introduction}
\fancypagestyle{plain}{%
  \fancyhf{}%
  \fancyfoot[C]{\small\thepage}%
}

\titleformat{\section}{\large\bfseries}{\thesection.}{0.55em}{}
\titlespacing*{\section}{0pt}{2.2ex plus 0.6ex minus 0.2ex}{1.1ex plus 0.2ex}
\titleformat{\subsection}{\normalsize\bfseries}{\thesubsection.}{0.5em}{}
\titlespacing*{\subsection}{0pt}{1.7ex plus 0.4ex minus 0.2ex}{0.7ex plus 0.15ex}
\titleformat{\subsubsection}{\normalsize\itshape}{\thesubsubsection.}{0.5em}{}
\titlespacing*{\subsubsection}{0pt}{1.3ex plus 0.3ex minus 0.1ex}{0.5ex plus 0.1ex}

\newcommand{\paperpart}[3]{%
  \clearpage
  \refstepcounter{part}%
  \label{#1}%
  \renewcommand{\runningpart}{Part~\thepart.\ #3}%
  \phantomsection
  \addcontentsline{toc}{part}{\texorpdfstring{Part~\thepart.\quad}{Part~\thepart. }#2}%
  \thispagestyle{plain}%
  \vspace*{6pt}%
  \noindent\rule{\linewidth}{0.8pt}\par\nobreak
  \vspace{8pt}%
  \noindent{\small\textsc{Part~\thepart}}\par\nobreak
  \vspace{4pt}%
  \noindent{\LARGE\bfseries #2\par}\nobreak
  \vspace{7pt}%
  \noindent\rule{\linewidth}{0.4pt}\par\nobreak
  \vspace{10pt}%
}

\newcommand{\paperappendices}{%
  \clearpage
  \appendix
  \renewcommand{\runningpart}{Appendices}%
  \phantomsection
  \addcontentsline{toc}{part}{Appendices}%
  \thispagestyle{plain}%
  \vspace*{6pt}%
  \noindent\rule{\linewidth}{0.8pt}\par\nobreak
  \vspace{8pt}%
  \noindent{\small\textsc{Appendices}}\par\nobreak
  \vspace{4pt}%
  \noindent{\LARGE\bfseries Further methods, algorithms, and root data\par}\nobreak
  \vspace{7pt}%
  \noindent\rule{\linewidth}{0.4pt}\par\nobreak
  \vspace{10pt}%
}

\numberwithin{equation}{section}
\newtheorem{theorem}{Theorem}[section]
\newtheorem{lemma}[theorem]{Lemma}
\newtheorem{proposition}[theorem]{Proposition}
\newtheorem{corollary}[theorem]{Corollary}
\newtheorem*{botheorem}{Theorem}
\newtheorem{maintheorem}{Theorem}

\theoremstyle{definition}
\newtheorem{definition}[theorem]{Definition}
\newtheorem{example}[theorem]{Example}
\theoremstyle{remark}
\newtheorem{remark}[theorem]{Remark}
\crefname{part}{Part}{Parts}
\Crefname{part}{Part}{Parts}
\crefname{maintheorem}{Theorem}{Theorems}
\crefname{theorem}{Theorem}{Theorems}
\crefname{lemma}{Lemma}{Lemmas}
\crefname{proposition}{Proposition}{Propositions}
\crefname{corollary}{Corollary}{Corollaries}

\newcommand{\F}{\mathbb F}
\newcommand{\Z}{\mathbb Z}
\newcommand{\Q}{\mathbb Q}
\newcommand{\C}{\mathbb C}
\newcommand{\R}{\mathbb R}
\newcommand{\cB}{\mathcal B}

\newcommand{\cZ}{\mathcal Z}

\newcommand{\ann}{\operatorname{ann}}
\newcommand{\rad}{\operatorname{rad}}
\newcommand{\rk}{\operatorname{rk}}
\newcommand{\Irr}{\operatorname{Irr}}
\newcommand{\Rep}{\operatorname{Rep}}
\newcommand{\Vect}{\operatorname{Vec}}
\newcommand{\End}{\operatorname{End}}
\newcommand{\Hom}{\operatorname{Hom}}
\newcommand{\Bimod}{\operatorname{Bimod}}
\newcommand{\Sh}{\operatorname{Sh}}
\newcommand{\Ind}{\operatorname{Ind}}
\newcommand{\Res}{\operatorname{Res}}
\newcommand{\Sp}{\operatorname{Sp}}
\newcommand{\SO}{\operatorname{SO}}
\newcommand{\Spin}{\operatorname{Spin}}
\newcommand{\SL}{\operatorname{SL}}
\newcommand{\GL}{\operatorname{GL}}
\newcommand{\PGL}{\operatorname{PGL}}
\newcommand{\Mat}{\operatorname{Mat}}
\newcommand{\pr}{\operatorname{pr}}

\newcommand{\one}{\mathbf 1}

\newcommand{\Tr}{\operatorname{Tr}}

\newcommand{\sgn}{\operatorname{sgn}}
\newcommand{\br}{\operatorname{Br}}
\newcommand{\Cat}{\operatorname{Cat}}
\newcommand{\Wext}{W_{\rm ext}}
\newcommand{\Waff}{W_{\rm aff}}
\newcommand{\lieg}{\mathfrak g}
\newcommand{\Gm}{\mathbb G_m}
\newcommand{\bF}{\overline F}

\newcommand{\TL}{Temperley--Lieb}
\newcommand{\Malg}{M_{\rm alg}}
\newcommand{\eul}{\chi_{\rm top}}
\title[The based rings of affine Weyl groups]{The based rings of affine Weyl groups}
\author{Xun Xie}
\dedicatory{To 2026, the year we witnessed a profound transformation\\of mathematics and of human civilization itself.}
\address{Beijing Institute of Technology, Beijing, China}
\email{xieg7@163.com}

\begin{document}
\begin{abstract}
We determine the structure of Lusztig's based ring for every two-sided
cell of an affine Weyl group. Starting from the corresponding nilpotent
orbit, we explicitly determine the finite set, the action of the
reductive centralizer, and the central extensions of the point
stabilizers in the convolution model of Bezrukavnikov and Ostrik.
A central grading gives compatible descriptions for all translation
lattices between the root and weight lattices.

In affine types $B$, $C$, and $D$, we obtain a combinatorial
classification in terms of pairs of noncrossing perfect matchings,
with multiplicities given by a Temperley--Lieb recurrence. For the
exceptional groups, we recover the corresponding data for all $157$
nilpotent orbits using Fourier inversion and integral methods on
Springer fibers.

We also characterize the cells whose based rings are full matrix
rings over representation rings and those for which ordinary
equivariant vector bundles suffice.
\end{abstract}
\maketitle
\begingroup
\small
\setlength{\parskip}{1.15pt}
\makeatletter
\def\@dotsep{5}
\renewcommand{\@pnumwidth}{2.4em}
\renewcommand{\@tocrmarg}{3em}
\renewcommand{\l@section}{\@dottedtocline{1}{1em}{2.5em}}
\renewcommand{\l@part}[2]{%
  \par\Needspace{11\baselineskip}%
  \@tocline{-1}{7pt}{0pt}{0pt}{\bfseries}{#1}{#2}}
\makeatother
\tableofcontents
\endgroup
\section{Introduction}\label{sec:introduction}

\subsection{What will we determine?}

Lusztig's based ring records the leading coefficients of
Kazhdan--Lusztig products. Starting from the nilpotent orbit of a
two-sided cell, we determine its based ring for every translation
lattice. The problem is to recover a finite set, the action of a
reductive centralizer on it and the central extensions of the point
stabilizers. In affine types $B,C,D$ we encode these data by pairs
of noncrossing matchings. In exceptional types we recover them from
fixed points on Springer fibers.

If the geometric construction produces a nontrivial extension,
must every presentation use one? Sometimes a change of finite
set removes all the twists. We determine exactly when
this is possible and when the ring is a full matrix ring over a
representation ring.

Let $G$ be a simply connected simple complex algebraic group with
root lattice $Q_G$, weight lattice $P_G$ and Weyl group $W_0$. For
$Q_G\subseteq L\subseteq P_G$ put $W_L=W_0\ltimes L$. The two
extremes are the pure affine group $W_{Q_G}$ and the full extended
group $W_{P_G}$. We use the affine type of the dual root system
(\cref{tab:groups}) and equal parameters throughout.

For a two-sided cell $\mathbf c$ in $W_L$, Lusztig's based ring
$J_{\mathbf c}$ has $\Z$-basis $\{t_w:w\in\mathbf c\}$.
Write $C_xC_y=\sum_z h_{x,y,z}C_z$ in the Kazhdan--Lusztig
basis. For $x,y\in\mathbf c$ we have
\[
 t_xt_y=\sum_{z\in\mathbf c}[v^{a(z)}]h_{x,y,z}\,t_z,
 \qquad t_w^*=t_{w^{-1}}.
\]
Here $a(z)=\max_{u,w\in W_L}\deg_v h_{u,w,z}$. We seek a description up to a unital
isomorphism preserving the basis and the involution.

Lusztig's correspondence attaches to $\mathbf c$ a nilpotent orbit
in $\operatorname{Lie}G$ \cite{LusIV}. For a representative $e$,
choose an $\mathfrak{sl}_2$-triple $(e,h,f)$ and put
$F=C_G(e,h,f)$. Write $J_e(L)$ for the corresponding cell ring.
For the lowest and second lowest cells, $J_e(P_G)$ is a full
matrix ring over the representation ring $R(F)$
\cite{XiLowest,XieZhou}. In other cells, the coefficients can
depend on the matrix position.

\begin{figure}[!htbp]
\centering
\begin{tikzpicture}[font=\footnotesize, >=Stealth]
  \def\a{3.35}
  \def\b{2.15}
  \fill[figIce] (0,\b) rectangle (\a,\a+\b);
  \fill[figIce] (\a,0) rectangle (\a+\b,\b);
  \fill[figRose] (\a,\b) rectangle (\a+\b,\a+\b);
  \fill[figRose] (0,0) rectangle (\a,\b);

  \draw[figNavy,thick] (0,0) rectangle (\a+\b,\a+\b);
  \draw[figNavy,dashed,thick] (\a,0)--(\a,\a+\b);
  \draw[figNavy,dashed,thick] (0,\b)--(\a+\b,\b);

  \node[align=center,text=figNavy] at (\a/2,\b+\a/2)
    {$\alpha_y-\alpha_x=0$\\[3pt]$\mathbf{R^+(\SL_2)}=R(\SO_3)$\\[2pt]{\scriptsize $\one,\ \mathrm{Sym}^2 U,\ \dots$}};
  \node[align=center,text=figCoral] at (\a+\b/2,\b+\a/2)
    {$\alpha_y-\alpha_x=1$\\[3pt]$\mathbf{R^-(\SL_2)}$\\[2pt]{\scriptsize $U,\ \mathrm{Sym}^3 U$}};
  \node[align=center,text=figCoral] at (\a/2,\b/2)
    {$\alpha_y-\alpha_x=1$\\[2pt]$\mathbf{R^-(\SL_2)}$\\{\scriptsize (no rank-one term)}};
  \node[align=center,text=figNavy] at (\a+\b/2,\b/2)
    {$\alpha_y-\alpha_x=0$\\[2pt]$R^+(\SL_2)$};

  \draw[decorate,decoration={brace,amplitude=4pt},figNavy] (0,\a+\b+0.12) -- (\a,\a+\b+0.12)
    node[midway,above=5pt] {\scriptsize $9$ points ($\alpha=0$)};
  \draw[decorate,decoration={brace,amplitude=4pt},figCoral] (\a,\a+\b+0.12) -- (\a+\b,\a+\b+0.12)
    node[midway,above=5pt] {\scriptsize $3$ points ($\alpha=1$)};
  \draw[decorate,decoration={brace,amplitude=4pt,mirror},figNavy] (-0.12,\a+\b) -- (-0.12,\b)
    node[midway,left=5pt] {\scriptsize $9$};
  \draw[decorate,decoration={brace,amplitude=4pt,mirror},figCoral] (-0.12,\b) -- (-0.12,0)
    node[midway,left=5pt] {\scriptsize $3$};

  \begin{scope}[xshift=7.38cm,yshift=3.4cm]
    \node[circle,draw=figNavy,fill=figIce,thick,minimum size=30pt,align=center] (i) at (0,0) {$i$\\[-1pt]{\scriptsize $\alpha_i=0$}};
    \node[circle,draw=figCoral,fill=figRose,thick,minimum size=30pt,align=center] (j) at (4.1,0) {$j$\\[-1pt]{\scriptsize $\alpha_j=1$}};
    \draw[->,figCoral,very thick] (i) to[bend left=26] node[above=2pt,align=center] {$E_{ij}\otimes[U]$\\[-1pt]{\scriptsize $-1\mapsto -1$}} (j);
    \draw[->,figCoral,very thick] (j) to[bend left=26] node[below=2pt,align=center] {$E_{ji}\otimes[U]$\\[-1pt]{\scriptsize $-1\mapsto -1$}} (i);
    \node[rounded corners=3pt,draw=figNavy,fill=figIce,align=center,inner sep=5.5pt] at (2.05,-2.35)
      {$(E_{ij}\otimes[U])(E_{ji}\otimes[U])$\\[3pt]$=E_{ii}\otimes\bigl([\one]+[\mathrm{Sym}^2 U]\bigr)$};
  \end{scope}
\end{tikzpicture}
\caption{The pure affine cell ring for the orbit $(2^3)$ in $\Sp_6$. Here
$F/Z(G)=\SO_3$ and $\Malg(\SO_3)\cong\Z/2\Z$. In the $12\times12$
matrix, the $9\times9$ and $3\times3$ diagonal blocks have coefficients
in $R^+(\SL_2)=R(\SO_3)$. The off-diagonal blocks have coefficients in
$R^-(\SL_2)$ and contain no one-dimensional representation.}
\label{fig:sp6-222}
\end{figure}
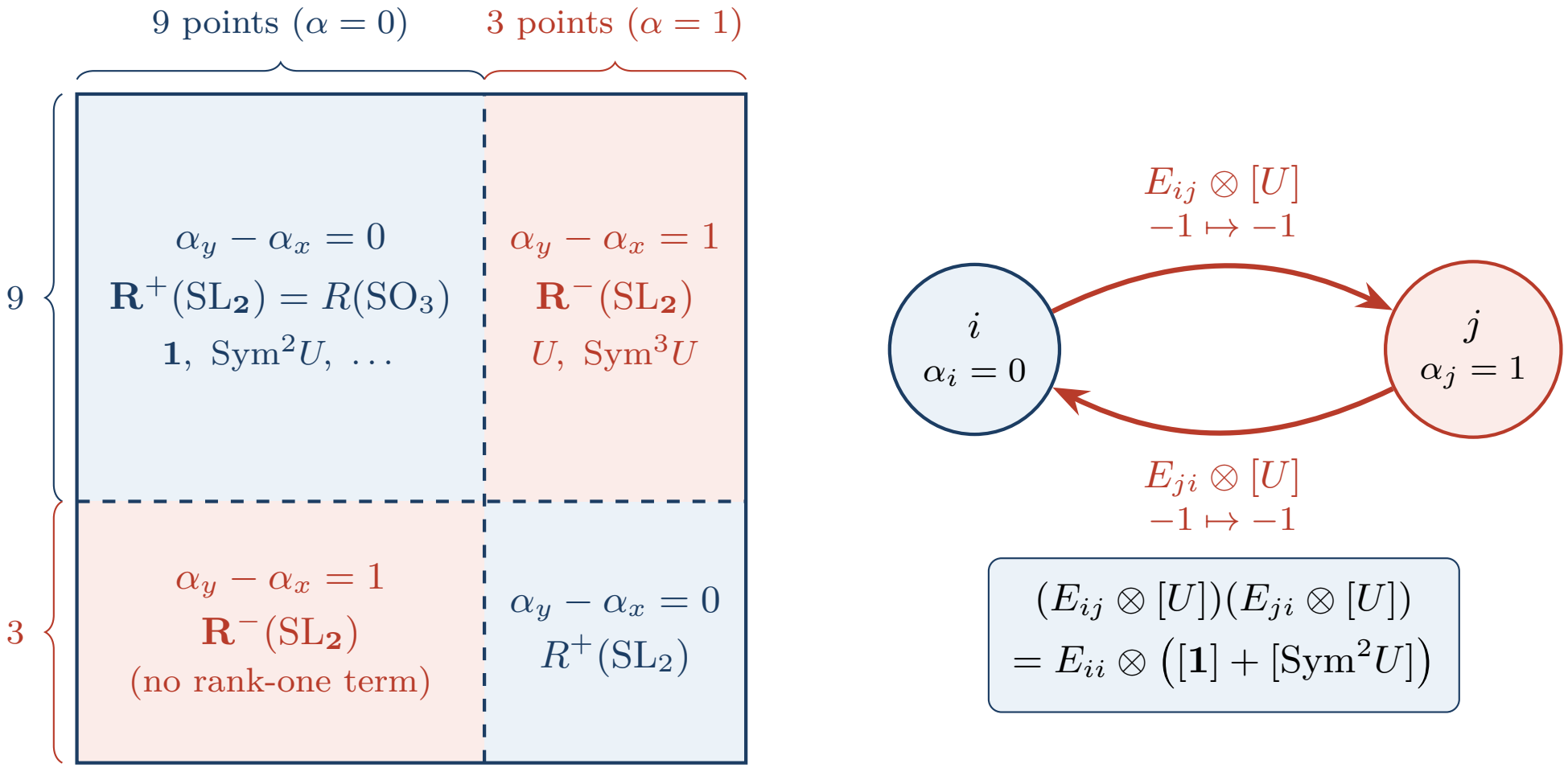

Consider the orbit $(2^3)$ in $\Sp_6$, of affine type $\widetilde B_3$.
Here $F=\mathrm O_3=\SO_3\times\mu_2$, with $\mu_2=Z(G)$.
In the pure affine case $\SO_3$ fixes all twelve points of the
model. Yet the points fall into two classes of sizes nine and
three (\cref{fig:sp6-222,ex:222}).

Within a class the coefficients are representations of $\SO_3$.
Between classes they are representations of $\SL_2$ on which $-I$
acts by $-1$. For indices $i,j$ in different classes and the
standard two-dimensional module $U$,
\[
 (E_{ij}\otimes[U])(E_{ji}\otimes[U])
       =E_{ii}\otimes\big([\one]+[\mathrm{Sym}^2U]\big).
\]
No mixed entry contains a one-dimensional representation. Thus
there are no mutually inverse matrix units between the two blocks.

Lusztig proposed a convolution model on the square of a finite set
\cite[\S10.5]{LusIV}. Bezrukavnikov and Ostrik allowed central
extensions of its point stabilizers. To state their result for
$W_L$, let $Z_L$ be the annihilator of $L/Q_G$ in $Z(G)$. Then
$G'=G/Z_L$ has a maximal torus with character lattice $L$, and
$F'=C_{G'}(e,h,f)=F/Z_L$.

\begin{botheorem}[Bezrukavnikov and Ostrik {\cite[\S\S2.1, 5.1--5.2, Theorem~4]{BO}}]
For every such $L$ there is a finite $F'$-set $Y_L$ with centrally
extended point stabilizers such that $J_e(L)$ is isomorphic as a
based ring to the convolution ring of $F'$-equivariant vector
bundles on $Y_L\times Y_L$ with these twists.
\end{botheorem}

We use one finite set $Y=Y_e$ for all $L$. Let $S_e$ be the
semisimple quotient of the fiber algebra of the noncommutative
Springer resolution at $e$ (\cref{sec:geometry}). The points of
$Y$ are the isomorphism classes of simple $S_e$-modules.
The action on $S_e$ factors through $\bF=F/Z(G)$. The stabilizer
of each matrix block acts on its simple module up to scalars.
This gives the central extension at that point.

For each lattice we determine three pieces of data.
\begin{enumerate}
\item The stabilizer $H\subseteq F'$ determines the orbit $F'/H$.
\item The class $\alpha\in\Malg(H)$ specifies its central extension by $\Gm$.
\item The multiplicity $m$ counts copies of the \emph{decorated orbit} $(F'/H,\alpha)$ in $Y$.
\end{enumerate}
Here $\Malg(H)$ is the group of algebraic central extension classes
by $\Gm$. We take $H$ and $\alpha$ up to simultaneous conjugacy.
In \cref{fig:sp6-222} the stabilizer is always $\SO_3$, but both
classes in $\Malg(\SO_3)\simeq\Z/2\Z$ occur.

\Needspace{7\baselineskip}
Write $\alpha_x$ for the class at $x$ and $F'_{xy}=F'_x\cap F'_y$.
Taking one representative per orbit of ordered pairs, we index
the basis of $J_e(L)$ by
\begin{equation}\label{eq:intro-exceptional-basis}
 \coprod_{[x,y]\in F'\backslash(Y\times Y)}
          \Irr^{\,\alpha_y-\alpha_x}(F'_{xy}).
\end{equation}
We restrict both classes to $F'_{xy}$ before taking their difference.
Here $\Irr^\beta$ denotes irreducible representations of an
extension representing $\beta$ on which the central $\Gm$ acts
with weight one. Interchanging the two factors accounts for the
opposite product in \cite[Theorem~4]{BO}.

Only relative classes enter \eqref{eq:intro-exceptional-basis}.
Adding the restrictions of a single class in $\Malg(F')$ to
all the point classes leaves every difference unchanged.
On the diagonal the multiplier always vanishes. Thus all twelve
diagonal rings in \cref{fig:sp6-222} are copies of $R(\SO_3)$.
The mixed entries reveal the division into two blocks. In the product
of entries at $(x,y)$ and $(y,z)$ the two contributions of
$\alpha_y$ cancel on the common stabilizer, leaving the restriction
of $\alpha_z-\alpha_x$ (\cref{cor:mackey-convolution}).

Each orbit copy gives a summand of the unit and a left cell.
In particular, the number of left cells is independent of $L$
(\cref{cor:cells,cor:count-left}). Our description determines the
ring up to based isomorphism. Assigning a label in
\eqref{eq:intro-exceptional-basis} to $t_w$ directly from a
reduced word for $w$ is a separate problem.

To treat all lattices at once, we retain the extensions on the
stabilizers in $\bF$ before pulling them back to $F'$. Distinct
classes can have the same pullback. The central grading in
\eqref{eq:intro-lattice} records the information needed to pass
from the full extended group to every $W_L$.

Several earlier descriptions of cell rings help explain the role of
these data. Kazhdan and Lusztig introduced cells and their representations
\cite{KL}, and Lusztig developed the affine theory
\cite{LusII,LusIV,Lusztig}. Xi described the lowest cell
\cite{XiLowest} and all the cells in extended affine type $A$
\cite{XiA}. For the second lowest cell, Xie and Zhou
\cite[Theorems~1.1--1.3]{XieZhou} proved Shi's prediction for the
number of left cells and obtained $\Mat_{|W_0|/2}R(F)$ for the full
extended group. In extended type $\widetilde B_n$, Parkinson
\cite{Parkinson} gave a cell factorization and an explicit formula
for the image of each $t_w$.

Qiu and Xi \cite{QiuXiI,QiuXiII} and Bezrukavnikov, Dawydiak
and Dobrovolska \cite[\S3]{BDD} studied the cell in
\cref{fig:sp6-222}. The latter showed that central extensions can be necessary
even when the ambient geometric group is simply connected. Qiu
continued the analysis of type $\widetilde B_3$ in \cite{QiuIII,QiuIV}.
For connections with the spectral description of the asymptotic
algebra for $p$-adic groups and with cocenters, see \cite{BK,BDD,Daw}.

Our geometric model uses the noncommutative Springer resolution of
Bezrukavnikov and Mirkovi\'c \cite{BM} and the description by
semisimple bimodules in \cite[(3)]{BDD} and \cite[(2.5.1)]{BKK}.
For the distinguished case with abelian component group, see
also Bezrukavnikov and Losev \cite[Proposition~8.25]{BL}.
The finite set $Y$ is related to Lusztig's discretization of
Springer fibers \cite{LusDisc}. Our calculations use the ordinary Springer fiber $\cB_e$ of Borel
subalgebras containing $e$. The action on its irreducible components
studied in \cite{HoangComponents} concerns top homology, whereas
the permutation module of $Y$ records total cohomology. For a
related construction in affine Springer fibers using Slodowy
slices, see \cite{BoixedaHoang}.

Hoang \cite{Hoang} studied the fixed flags of the Dynkin torus,
derived numerical tests from equivariant $K$-groups and reduced the
classical problem to partitions whose parts have the same parity.
Two of his questions concern which decorated orbits occur and
whether the corresponding cell modules are independent. We
answer these questions in \cref{cor:hoang97,cor:hoang94}.

\subsection{Two noncrossing matchings for each orbit type}
\label{subsec:intro-matchings}

For the natural linear group $G_{\rm lin}$, a pair of matchings
determines $H$ and $\alpha$, and a Temperley--Lieb recurrence
gives $m$. Here $G_{\rm lin}$ is $\Sp_{2n}$, $\SO_{2n+1}$ or
$\SO_{2n}$ in affine type $\widetilde B_n$, $\widetilde C_n$ or
$\widetilde D_n$, respectively. Put $F_{\rm lin}=C_{G_{\rm lin}}(e,h,f)$.
For a very even partition in type $D$ we retain the choice of
nilpotent orbit (\cref{prop:very-even-sign}).

\Needspace{6\baselineskip}
In the Jordan partition of $e$ retain the even rows in type $B$
and the odd rows in types $C,D$. The retained lengths
$\lambda_1\ge\cdots\ge\lambda_r$, counted with repetitions, form
the \emph{core}. The omitted rows contribute a common factor to
all multiplicities. Their centralizer factors remain in the
coefficient groups (\cref{prop:background}).

Take two ordered copies of $1,\ldots,r$ and add the endpoints
shown below. We draw a matching $A$ on the first set and a
matching $B$ on the second.

\[
\begin{array}{c|cc}
 &\text{extra positions for }A&\text{extra positions for }B\\ \hline
 \widetilde B,\ r\text{ even}&0^*,\,r+1&\varnothing\\
 \widetilde B,\ r\text{ odd}&0^*&r+1\\
 \widetilde C,\ r\text{ odd}&0^*&(r+1)^*\\
 \widetilde D,\ r\text{ even}&\varnothing&\varnothing
\end{array}
\]
A star fixes the binary label of a position to zero. It imposes
no restriction on its partner. A matching is noncrossing if it
contains no two arcs $(i,j),(k,l)$ with $i<k<j<l$.

\begin{maintheorem}[Two noncrossing matchings]\label{main:classical}
For every two-sided cell in affine types $B,C,D$, the isomorphism
types of decorated $F_{\rm lin}$-orbits in the Springer fiber model
are in bijection with pairs $(A,B)$ of noncrossing perfect matchings
on the two ordered sets satisfying
\begin{equation}\label{eq:intro-rule}
 \lambda_i=\lambda_{i+1}\quad\Longrightarrow\quad
      (i,i+1)\in A\ \text{or}\ (i,i+1)\in B .
\end{equation}
Every such pair occurs. The pair determines the stabilizer and its
multiplier by \eqref{eq:words}, \eqref{eq:enhanced} and
\eqref{eq:pin-split}. Its multiplicity is given by the
Temperley--Lieb recurrence \eqref{eq:scan} on the core, multiplied
by the factor \eqref{eq:bg-index} for the omitted rows.
\end{maintheorem}

\begin{figure}[!htbp]
\centering
\begin{tikzpicture}[x=1.03cm,y=1.02cm,line cap=round,font=\small]
\foreach \x/\lab/\eps in {0/{\varepsilon=0,\quad n_0=9}/0, 6.9/{\varepsilon=1,\quad n_1=3}/1}{
  \node[rounded corners=2.5pt,draw=figNavy,fill=figIce,text=figNavy,font=\small\bfseries,inner sep=3.5pt]
    at (\x+2.4,1.82) {$\lab$};
  \fill[figSand,rounded corners=2pt] (\x+0.92,-2.38) rectangle (\x+3.88,0.32);
  \draw[figAmber,dashed,rounded corners=2pt] (\x+0.92,-2.38) rectangle (\x+3.88,0.32);

  \node[figNavy,font=\small\bfseries] at (\x-0.65,0) {$A$};
  \node[figTeal,font=\small\bfseries] at (\x-0.65,-1.72) {$B$};

  \draw[figRule,line width=0.8pt] (\x-0.25,0)--(\x+3.85,0);
  \draw[figRule,line width=0.8pt] (\x+0.95,-1.72)--(\x+5.05,-1.72);

  \foreach \k in {1,2,3}{
    \draw[figRule,dotted,thick] (\x+1.2*\k,0)--(\x+1.2*\k,-1.72);
  }

  \fill[figCoral] (\x,0) circle (2.2pt);
  \node[below=3pt,figCoral] at (\x,0) {$0^*$};
  \foreach \k in {1,2,3}{
    \fill[figNavy] (\x+1.2*\k,0) circle (2.0pt);
    \node[below=3pt,fill=figSand,inner sep=1.6pt] at (\x+1.2*\k,0) {$\k$};
  }
  \foreach \k in {1,2,3}{
    \fill[figTeal] (\x+1.2*\k,-1.72) circle (2.0pt);
    \node[below=3pt] at (\x+1.2*\k,-1.72) {$\k$};
  }
  \draw[figTeal,fill=white,thick] (\x+4.8,-1.72) circle (2.3pt);
  \node[below=3pt,figTeal] at (\x+4.8,-1.72) {$4$};
}

\draw[figNavy,very thick] (0,0) to[out=85,in=95,looseness=1.25] (1.2,0);
\draw[figCoral,very thick] (2.4,0) to[out=85,in=95,looseness=1.25] (3.6,0);
\draw[figCoral,very thick] (1.2,-1.72) to[out=85,in=95,looseness=1.25] (2.4,-1.72);
\draw[figTeal,very thick] (3.6,-1.72) to[out=85,in=95,looseness=1.25] (4.8,-1.72);

\draw[figNavy,very thick] (6.9,0) to[out=68,in=112,looseness=0.92] (10.5,0);
\draw[figCoral,very thick] (8.1,0) to[out=85,in=95,looseness=1.25] (9.3,0);
\draw[figTeal,very thick] (8.1,-1.72) to[out=68,in=112,looseness=0.92] (11.7,-1.72);
\draw[figCoral,very thick] (9.3,-1.72) to[out=85,in=95,looseness=1.25] (10.5,-1.72);
\end{tikzpicture}
\caption{The two admissible pairs for $(2^3)$ in $\Sp_6$.
The shaded columns are the three equal rows. The red arcs cover
the two adjacent pairs in opposite matchings. The labels $\varepsilon=0,1$
distinguish the trivial and nontrivial multiplier classes. The numbers
$n_0,n_1$ are their multiplicities.}
\label{fig:222}
\end{figure}
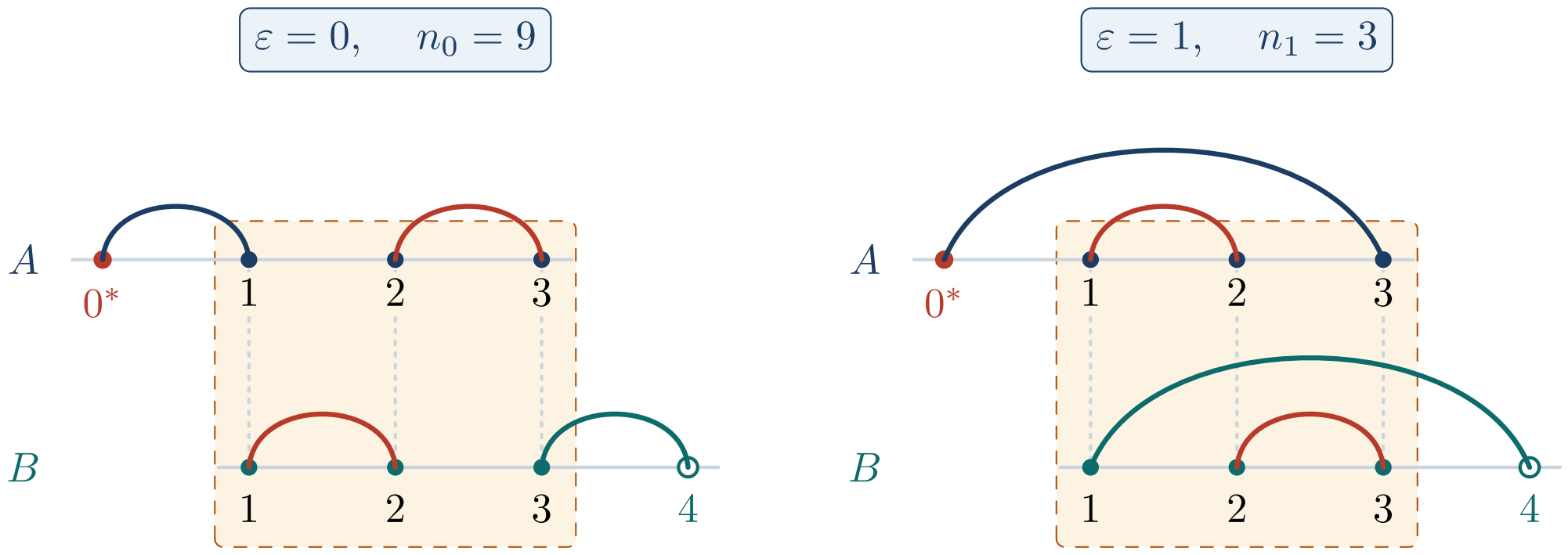

For $\lambda=(2^3)$, the arcs $(1,2)$ and $(2,3)$ must both occur.
Since they meet at $2$, they lie in different matchings. The
choice of which arc belongs to $A$ forces all remaining arcs.
The two pairs in \cref{fig:222} give the same stabilizer and
different multipliers. Their multiplicities explain the two
blocks in \cref{fig:sp6-222}.

For a distinguished orbit all row lengths are distinct. Thus every
pair occurs. If the two ordered sets have sizes $2a$ and $2b$, the
number of decorated $F_{\rm lin}$-orbit types is
\[
 \operatorname{Cat}_a\operatorname{Cat}_b,\qquad
 \operatorname{Cat}_j=\frac{1}{j+1}\binom{2j}{j}.
\]
Even with repeated rows, the ordered multiplicities of the distinct
core lengths determine the admissible pairs (\cref{prop:type-count}).
In particular, for partitions consisting entirely of core rows,
changing the gaps between distinct lengths preserves the orbit types
as long as their order is unchanged. Their multiplicities can change.
This proves Hoang's Conjecture~9.7 (\cref{cor:hoang97}).

\paragraph{\emph{Reading the stabilizer and its multiplier.}}
Assign a bit to each arc and give its endpoints that bit. Arcs
meeting a star have label zero. All other labels are independent.
For the values $A_i,B_i$ at the original row positions put
\[
 s_i=A_i+B_i,\qquad x_i=\sum_{j\le i}s_j,\quad x_0=0,\qquad
 q_i=\begin{cases} A_i+x_{i-1}&i\text{ odd},\\
                    A_i+x_i&i\text{ even}.\end{cases}
\]
The row signs $(-1)^{s_i}$ act on the Jordan chains. Their group
$P$ is $\F_2^r$ in type $B$ and the even-sum subspace in types
$C,D$. For a diagram $D=(A,B)$ the vectors $s$ obtained in this
way form the row stabilizer $H_D\le P$. The map
$\partial:P\to\pi_0(F_{\rm lin})$ sums the bits in each block
of equal rows, recording its determinant. The stabilizer in
$F_{\rm lin}$ is the inverse image of $\partial H_D$.

For $s,t\in H_D$ the commutator of their lifts is
$(-1)^{\alpha_D(s,t)}$, where $\alpha_D(s,t)=q\cdot t$ for
any labeling giving $s$. This alternating form determines the
extension class on the full stabilizer (\cref{prop:rows-detect}).

There is a group-theoretic reason for the short arcs in
\eqref{eq:intro-rule}. If $\lambda_i=\lambda_{i+1}$, the
simultaneous sign change $z_i=e_i+e_{i+1}$ in the standard
coordinates of $\F_2^r$ lies in the connected group $\SO_2$
rotating the two equal chains. It must therefore
fix every point. By \cref{cor:local-extension} an algebraic
multiplier must also satisfy
\[
 \alpha_D(z_i,t)=\varepsilon_i(t_i+t_{i+1})
 \quad(t\in H_D),\qquad \varepsilon_i\in\F_2.
\]
By \eqref{eq:short} this means that $(i,i+1)$ is an arc of $A$
if $i+\varepsilon_i$ is even and of $B$ if it is odd. If both choices work, the arc occurs in both matchings.
For instance, in \cref{fig:222} the arc $(1,2)$ lies in $B$ on
the left and in $A$ on the right. The value of
$\alpha_D(z_1,z_2)$ is $0$ on the left and $1$ on the right.
The choice of matching thus distinguishes the two extensions.

\paragraph{\emph{Why these diagrams occur.}}
The local test identifies the algebraically possible decorations
among planar diagrams. Two geometric steps remain. Every orbit
in the model gives a planar diagram (\cref{thm:planarity}), and
every admissible diagram occurs (\cref{thm:occurrence}).
For the first step we induct on dimension by fixing the first line
of a flag. In the two-row step
we compare two compactifications. A reflection exchanges the
boundary pieces on each side, so their contributions vanish in
coinvariants (\cref{fig:first-line}). The two summands from the
projective line give the two possible short arcs. For the converse, consecutive complete Jordan
chains cut out a product with an orthogonal flag variety. A spinor
line on this factor detects a multiplier that restriction to fewer
rows can miss.

\paragraph{\emph{How the multiplicities are recovered.}}
The first-line recurrence shortens or deletes rows. In either
matching a Temperley--Lieb generator joins two consecutive positions
and reconnects their former partners. If the arc is already present,
it multiplies the diagram by two (\cref{thm:scan}).

Traces explain why the multiplicities are unique. For $s,t\in P$,
one orbit of type $D$ contributes
\[
 \Theta_D(s,t)=
 \begin{cases}
 [P:H_D](-1)^{\alpha_D(s,t)}&s,t\in H_D,\\
 0&\text{otherwise}
 \end{cases}
\]
to $\eul(\cB_e^{s,t})$, the Euler characteristic of the common
fixed locus (\cref{prop:pairs}, \eqref{eq:classical-F}).
By \eqref{eq:phi} the normalized Fourier transform in $t$ is
the indicator of the pairs $(s,q)$ obtained from arc labels.
These indicators admit an integral unitriangular evaluation
matrix (\cref{lem:pivots}). Thus fixed flags distinguish even
diagrams with the same stabilizer. In the opening example take
$s=(1,1,0)$ and $t=(0,1,1)$. The two orbit types contribute
opposite signs. The three common eigenspaces give $3!$ shuffles
of flags (\cref{ex:222}), so $n_0+n_1=12$ and $n_0-n_1=6$.
This gives $n_0=9$ and $n_1=3$.

For the linear model, the left cell modules for distinct decorated
types give a basis of a direct summand of the Grothendieck group
of finitely generated projectives over the complexified cell ring
(\cref{thm:modules}). For distinguished $e$ their classes are
linearly independent in the Grothendieck group of finite-dimensional
modules, proving Hoang's Conjecture~9.4 (\cref{cor:hoang94}).

\Needspace{5\baselineskip}
For distinguished orbits in pure affine types $B,C,D$, every
nonzero structure constant is a power of two. In the model of
\cref{thm:multiplication} the possible intermediate points form
an affine space over $\F_2$ whenever they exist. The stabilizer
of the two endpoints acts by translations. Each orbit contributes
once to each allowed coefficient.

\Cref{sec:class-return} gives the descents from $F_{\rm lin}$ to
$\bF$ and their multiplicities. For orthogonal groups we also
retain the spin cover, with the quadratic correction
\eqref{eq:det-quadratic} and the central lift of
\cref{subsec:spin-orientation}.

\subsection{Recovering the exceptional orbit data}

The calculation for $(2^3)$ illustrates a general principle.
One element counts fixed points. A commuting pair also detects
their extension classes. More precisely, for commuting
finite-order elements $g,t\in\bF$ we have
\[
 \eul(\cB_e^{g,t})=\sum_{y\in Y^{g,t}}
       [\widetilde t_y,\widetilde g_y],
 \qquad [a,b]=aba^{-1}b^{-1},
\]
where the lifts are taken in the extension at $y$ (\cref{prop:pairs}).
At $t=1$ the formula gives $\eul(\cB_e^g)=|Y^g|$.
A second element can distinguish points even when the entire group
acts trivially on $Y$. In the opening example $z_1$ and $z_2$ commute in $\SO_3$,
but their lifts anticommute in $\SL_2$. Each point therefore
contributes $+1$ or $-1$ according to its extension class.

How much of the decorated set can we recover from these traces?
The answer depends on the effective component group
$\bar A_e=\pi_0(\bF)=F/(F^\circ Z(G))$.

\paragraph{\emph{Recovering the group that acts.}}
We recover $F$ and the embedding $Z(G)\hookrightarrow F$ from
the Cartan matrix and weighted Dynkin diagram using the adjoint
representation and, in type $E_7$, the $56$-dimensional minuscule
representation. The quotient $F\to\bar A_e$ admits a section
preserving a pinning of $F^\circ$ except for the six orbits
\[
\begin{array}{c|lll}
 E_7 & A_4 & A_4+A_1 & E_6(a_1)\\
 E_8 & A_4+A_1 & D_7(a_2) & E_6(a_1)+A_1 .
\end{array}
\]
In these cases there is no section at all (\cref{thm:pinned-recovery}).
Splitting this quotient and lifting a projective action at a point
are separate questions.

\paragraph{\emph{Cyclic recovery.}}
For $145$ of the $157$ exceptional nilpotent orbits, $\bar A_e$ is
cyclic, possibly trivial. For each cyclic $C\le\bar A_e$, let
$\bF_C$ denote its inverse image in $\bF$. From the cocharacter lattice, the component action and the
$|C|$-th power of a pinned lift of a generator we obtain a finite
abelian group $D_C$ whose characters classify the algebraic
multipliers of $\bF_C$ (\cref{thm:cyclic-lattice}).

Let $M_C(\eta)$ count the points of $Y^C$ whose extension restricts
to $\eta$ on $\bF_C$. For each $d\in D_C$ we construct a commuting
pair $t_d,n$ of finite order with $t_d\in\bF^\circ$ and $n$
mapping to a generator of $C$. At a point counted by $M_C(\eta)$
we have $[\widetilde n,\widetilde t_d]=\eta(d)$. Fourier inversion gives
\[
 M_C(\eta)=\frac{1}{|D_C|}\sum_{d\in D_C}
          \eul(\cB_e^{t_d,n})\,\eta(d)^{-1}.
\]
When $\bar A_e$ is cyclic these tests include every stabilizer
in $\bar A_e$. Working downwards from $\bar A_e$, we subtract
the contributions of larger stabilizers, restricting their
characters at each step. Grouping the remaining points with exact
stabilizer $C$ into orbits recovers the multiplicities
(\cref{thm:cyclic-recovery}).

For the pullbacks to $F$ we separate off the ambient central
degrees. The period groups $D_C^0$ in \eqref{eq:neutral-cyclic}
are all trivial in $130$ cases, so ordinary fixed-point counts
suffice. In each of the other $15$ cases only one additional trace
is needed. The nontrivial group has order two in fourteen cases
and order three in one, where both generators give the same trace
(\cref{prop:cyclic-screen,fig:cyclic-funnel}).

\Needspace{11\baselineskip}
\paragraph{\emph{The missing integer for $S_3$.}}
In ten cases $\bar A_e=S_3$. The ambiguity in the permutation
character is visible in the relation
\[
 \C[S_3]\oplus\one^{\oplus 2}
     \simeq \C[S_3/C_3]\oplus\C[S_3/C_2]^{\oplus 2}.
\]
Even counting common fixed points of commuting pairs in $S_3$
cannot distinguish these two sets, since each pair generates a
cyclic subgroup. Yet the set on the right has a two-point orbit
and the one on the left has none. By \eqref{eq:eg-s3-recovery}
the number $\kappa$ of such orbits is the only missing integer.

Passing to the integral permutation module $M=\Z_{(3)}[Y]$
recovers $\kappa$ as the dimension of the negative eigenspace of
a transposition on the norm quotient
\[
 \kappa=\dim_{\F_3}\left(M^{C_3}/N_{C_3}M\right)^-,
 \qquad N_{C_3}=\sum_{g\in C_3}g .
\]
Indeed, the quotient retains the $C_3$-fixed points, and each
copy of $S_3/C_3$ contributes one negative eigenvector. We compute
$\kappa$ by separating open and closed parts of the Dynkin fixed
flags before taking the quotient. It vanishes in nine cases.
For the sole exception, $E_8(b_6)$, we obtain
\[
 Y=12380[S_3/S_3]\sqcup1650[S_3/C_3]\sqcup175[S_3/C_2],
\]
with coefficients counting copies of transitive sets
(\cref{thm:actual-s3-support,tab:eg-s3}).

\paragraph{\emph{A vanishing multiplicity for $S_4$ and $S_5$.}}
For $F_4(a_3)$ and $E_8(a_7)$ the triple centralizers are $S_4$
and $S_5$. In either group a double transposition $d$ has dihedral
centralizer of order eight. Its character trivial on rotations and
negative on reflections is absent from $G_0(\cB_e^d)_\C$.
The reason comes from \cref{main:classical}. On the smaller
orthogonal Springer fibers the character has row support
$\{1,3\}$, or equivalently $\{2,4\}$ in the four-row case.
At $s=0$ in \eqref{eq:phi} the two positions would have to be
paired. Every noncrossing perfect matching pairs positions of
opposite parity (\cref{prop:missing}).

The multiplicity of this character is a sum of nonnegative terms,
including contributions from commutators on Klein four subgroups. Its vanishing
forces every point multiplier to be trivial (\cref{lem:missing}).
For $S_5$ we also obtain $\kappa=0$ for the residual $S_3$-action
at a transposition by reduction to $E_7(a_5)$. These restrictions
and common fixed-point counts determine both sets
(\cref{sec:large-symmetric}).

\Needspace{14\baselineskip}
\begin{maintheorem}[Exceptional reconstruction]\label{main:exceptional}
For all $157$ exceptional nilpotent orbits we recover the
decorated orbits and their multiplicities from the root datum and
the weighted Dynkin diagram. When $\bar A_e$ is cyclic, the
traces of commuting pairs determine all these data. For the remaining twelve orbits we use
the additional integral and character calculations in
\cref{sec:S3,sec:large-symmetric}. The tables listed in
\cref{sec:exceptional} give the resulting classification, with
internal covering characters and ambient central degrees recorded
separately in types $E_6$ and $E_7$.
\end{maintheorem}

The effective component groups are distributed as follows.
\[
\begin{array}{c|rrrrr|r}
 &G_2&F_4&E_6&E_7&E_8&\text{total}\\ \hline
 \text{cyclic, including trivial}&4&15&20&43&63&145\\
 S_3&1&0&1&2&6&10\\
 S_4\text{ or }S_5&0&1&0&0&1&2\\ \hline
 \text{all orbits}&5&16&21&45&70&157 .
\end{array}
\]

\Needspace{15\baselineskip}
\paragraph{\emph{Compatibility under change of translation lattice.}}
The theorem of Bezrukavnikov and Ostrik applies to each lattice
separately. Our construction realizes all the rings $J_e(L)$
inside a single graded based ring. We retain the extensions on the stabilizers in $\bF$. When
distinct decorated $\bF$-orbits become isomorphic after pullback
to $F$, length-zero elements force their multiplicities to agree
(\cref{thm:length-zero-decorated-transport,thm:cd-torsor}).
For example, for $D_4(a_1)$ in $E_6$ the $240$ points of $Y^{\bF}$
carry three extension classes, each occurring $80$ times. All
three pull back to the trivial class on $F$ (\cref{sec:e6}).
The grading still distinguishes them. The linearizations on
$F$ have three different central characters of $\mu_3$, one for
each class. For these fixed points, an entry with trivial
coefficient has degree zero precisely when the two characters
agree (\cref{sec:central}, \eqref{eq:exceptional-central-degree}).

Take $L=P_G$ in \eqref{eq:intro-exceptional-basis}. In the
pullback to $F$, the canonical lifts $(z,1)$ of $z\in Z(G)$ give
each coefficient a central character $\gamma\in X^*(Z(G))=P_G/Q_G$.
Degrees add under convolution. A bundle descends to $F/Z_L$
precisely when $\gamma$ is trivial on $Z_L$. Thus
\cref{prop:lattice} gives
\begin{equation}\label{eq:intro-lattice}
 J_e(L)\simeq\bigoplus_{\gamma\in L/Q_G} J_e(P_G)_\gamma,
 \qquad Q_G\subseteq L\subseteq P_G .
\end{equation}
For $L_1\subseteq L_2$ the basis for $J_e(L_1)$ is the subset of
the basis for $J_e(L_2)$ of degrees in $L_1/Q_G$. The pure affine
ring is the degree-zero part. In type $A$ the full extended ring
is the matrix ring of Xi \cite[\S8.4]{XiA}. Even here the degree of
an entry can depend on its row and column as well as on the central
character of its coefficient (\cref{thm:typeA}).

\Needspace{11\baselineskip}
\subsection{When is the cell ring an ordinary matrix ring?}

Which cells share the matrix ring description of the lowest and
second lowest cells in the full extended group? For any lattice $L$
put $K'=(F')^\circ$ and $N=|Y|=\eul(\cB_e)$. The answer requires
only the triple centralizer $F'=C_{G'}(e,h,f)$ and the ambient center.

\begin{maintheorem}[Matrix criterion]\label{main:matrix}
The cell ring for $W_L$ is isomorphic as a based ring to
$\Mat_N R(F')$ if and only if
\begin{equation}\label{eq:matrix-criterion}
         F'=Z(G')K'
         \qquad\text{and}\qquad
         (K')_{\rm der}\text{ is simply connected}.
\end{equation}
If either condition fails, the cell ring has no based presentation as a
full matrix ring of any size over a representation ring with its usual
matrix basis.
\end{maintheorem}

The first condition says that $\bar A_e=F'/(Z(G')K')$ is trivial.
Every point is then fixed, giving $N^2$ matrix positions.
Conversely, a full matrix basis forces the transitive
decorated orbits to be isomorphic (\cref{lem:matrix-equivalence}).
Each element of $\bar A_e$ fixes a point of $Y$, hence one in
each orbit (\cref{lem:faithful}). On a transitive set the average
number of fixed points is one. Since the identity fixes the entire
orbit, every orbit is a singleton. Faithfulness gives $\bar A_e=1$.

\Needspace{8\baselineskip}
Once every point is fixed, why does the second condition enter?
A priori the point classes might all agree on $K'$ even when
$\Malg(K')$ is nonzero. Write
$\alpha_y^\circ$ for the restriction of the point class to $K'$.
For every cell and every lattice, \cref{thm:all-differences} gives
\[
 \big\langle\alpha_y^\circ-\alpha_x^\circ:x,y\in Y\big\rangle
      =\Malg(K').
\]
The generators on the left are precisely the restrictions of
the multipliers in \eqref{eq:intro-exceptional-basis}. Hence a
nontrivial multiplier group forces a twist in some coefficient. A full matrix presentation would force all the point
classes to agree. The group on the right is trivial
precisely when $(K')_{\rm der}$ is simply connected. Conversely,
under the first condition, linearizations on $K'$ extend to $F'$
by extending their scalar characters from $K'\cap Z(G')$ to $Z(G')$.

For the pure affine group, $G'$ is adjoint. The criterion reduces
to connectedness of $F'$ and simple connectedness of its derived
group. For a distinguished orbit and any lattice, $K'=1$, so the
sole requirement is $F'=Z(G')$. Even for the zero orbit the lattice
matters. The full extended ring is a matrix ring, whereas the pure
affine ring fails the second test whenever $Z(G)\ne1$.

\Needspace{10\baselineskip}
\subsection{When do ordinary equivariant bundles suffice?}

Now allow the centralizer to permute the points. Can we dispense
with the central extensions? Following \cite[\S10.5(a),(b)]{LusIV},
we ask for a finite $F'$-set $X$ and a based isomorphism
\[
 J_e(L)\simeq K_0\big(\operatorname{Coh}_{F'}(X\times X)\big)
\]
with ordinary equivariance and the transpose-dual involution.
We call this an \emph{ordinary presentation}. We impose no grading
and allow $X$ to differ from $Y$. A nontrivial point class in
the geometric model need not preclude an ordinary presentation.

Part (c) of Lusztig's conjecture asks in addition that for every
semisimple $s\in F'$ the same set $X$ satisfy
\[
 \C[X^s]\simeq\bigoplus_i H^{2i}(\cB_e^s,\C)
 \qquad\text{as }\pi_0(C_{F'}(s))\text{-modules}.
\]
\Needspace{7\baselineskip}
We call this the \emph{fixed-point condition}. By
\cref{lem:c-criterion} it is equivalent to the equalities
\[
 |X^{s,t}|=\eul(\cB_e^{s,t})
 \qquad\text{for all commuting finite-order }s,t\in F'.
\]
The same numbers that arose as sums of commutators must now count
common fixed points on a single finite set. The further matching
of irreducible modules in part (d) lies outside our classification.

The cyclic subgroups in the recovery formula give a test in every
type. Write $\bF_C$ and $F'_C$ for the inverse images of
$C\le\bar A_e$ in $\bF$ and $F'$.

\begin{maintheorem}[Ordinary presentations]\label{main:ordinary}
For the pure affine Weyl group an ordinary presentation exists
if and only if
\[
 \Malg(\bF_C)=0\qquad\text{for every cyclic }C\le\bar A_e,
\]
including $C=1$. For an arbitrary lattice $L$ a necessary condition is
\[
 \operatorname{im}\big(\Malg(\bF_C)\longrightarrow\Malg(F'_C)\big)=0
 \qquad\text{for every cyclic }C\le\bar A_e .
\]
This condition suffices if $G$ is not of type $B$ or $D$.
For $G=\Spin(V)$ of type $B$ or $D$, it suffices whenever
$G\to G'$ kills the covering involution. If that involution
survives, an ordinary presentation exists if and only if the
projective action at every $y\in Y$ lifts to a linear action
of $F'_y$.
\end{maintheorem}

The traces used for Fourier inversion also explain why the
criterion detects actual twists. By \cref{thm:cyclic-detection},
\[
 0\le\eul(\cB_e^{t_d,n})<|Y^C|\qquad(0\ne d\in D_C).
\]
If a nonzero period annihilated every difference of classes on
$\bF_C$ at points of $Y^C$, all terms in the trace would have
the same phase, giving absolute value $|Y^C|$. Thus the differences
generate $\Malg(\bF_C)$ by finite duality. Pullback gives the
image in \cref{main:ordinary}.

For the pure affine group the test uses only the centralizer.
In \cref{fig:sp6-222} already $C=1$ rules out every ordinary
presentation. See \cref{thm:cyclic-ordinary,thm:spin-ordinary}
for the full argument.

\Needspace{10\baselineskip}

\paragraph{\emph{The two questions in classical types.}}
For pure affine groups the criteria are as follows
(\cref{thm:ordinary-classical}). In type $A$ put $b=\gcd_d m_d$
for the part multiplicities $m_d$. In types $B,C,D$, $r$ counts
all core rows and \emph{distinct} means that their lengths are
pairwise distinct.

\[
\begin{array}{c|l|l}
 &\text{ordinary presentation}&\text{with the fixed-point condition}\\\hline
 \widetilde A & b=1 & b=1\\
 \widetilde B & r>0\text{ and distinct} & 1\le r\le2\text{ and distinct}\\
 \widetilde C & \text{distinct} & r=1\\
 \widetilde D & r=2\text{ or }(r>0\text{ and distinct}) & r=2
\end{array}
\]
\paragraph{\emph{Distinguished orbits in all types.}}
For the pure affine group, \cref{main:matrix,main:ordinary} give
the same test when $\bF$ is connected. At the other extreme,
if $e$ is distinguished then $\bF$ is finite, so $\bF_C=C$.
Every central extension of a cyclic group by $\Gm$ splits, since
one can rescale a lift of a generator to have the prescribed order.
Thus for every distinguished $e$ the ring $J_e(Q_G)$ admits an
ordinary presentation. It is a full matrix ring precisely when
$\bar A_e=1$.

The fixed-point condition is stronger. In pure affine type $B$,
take a partition into at least three pairwise distinct even parts.
A single two-cocycle gives an ordinary presentation on a new set
(\cref{thm:common-cocycle}). Yet no finite set satisfies the
fixed-point condition. For any finite set $X$ with an action of
the abelian row group $P$, the function $t\mapsto |X^{s,t}|$ is
the character of the submodule $\C[X^s]\subseteq\C[X]$. Thus no
character multiplicity can increase when we pass from $X$ to $X^s$.
In the geometric trace $t\mapsto\eul(\cB_e^{s,t})$, the multiplicity
of $t\mapsto(-1)^{t_1+t_2}$ strictly increases as $s$ goes from
$0$ to $e_1+e_2$ (\cref{prop:c-obstruction}). The change of finite
set preserves the multiplication but loses the fixed-point data.

\paragraph{\emph{Spin groups.}}
For the full spin group the two answers agree for arbitrary $e$.
Arrange the odd rows in order of length around a circle. In odd orthogonal dimension
insert a singleton between the last and first rows. Mark the cuts
between blocks of equal rows. An ordinary presentation exists exactly
when no two marked cuts leave at least three positions on each side
(\cref{cor:spin-cuts}). For a half-spin quotient one must also test
whether every character of $Z_L$ extends to each stabilizer in the
full spin centralizer (\cref{thm:spin-ordinary}).

\paragraph{\emph{Exceptional types.}}
Here changing the finite set never enlarges the list.
For every lattice the existence of an ordinary presentation, with
or without the fixed-point condition, is equivalent to lifting all
geometric point actions. Of the $157$ cells,
$113$ admit an ordinary presentation for the pure lattice and $142$
for the full lattice. In every case of failure a cyclic subgroup
of order at most three detects the obstruction
(\cref{thm:ordinary-exceptional}, \eqref{eq:ordinary-failure-count}).

\subsection{Organization of the paper}\label{subsec:organization}

\begin{figure}[!htbp]
\centering
\begin{tikzpicture}[
  font=\footnotesize, >=Stealth,
  box/.style={rounded corners=2.5pt,draw=#1,fill=#1!6,thick,align=center,inner sep=5pt},
  flow/.style={->,thick,figSlate}, branch/.style={thick,figSlate}]
  \node[box=figSlate,minimum width=13.65cm] (input) at (0,0)
    {\textbf{Input}\qquad Weighted Dynkin diagram $h$\qquad Translation lattice $Q_G\subseteq L\subseteq P_G$};
  \node[box=figNavy,minimum width=6.4cm,minimum height=1.58cm] (p1) at (-3.62,-1.65)
    {\textbf{Part \ref{part:foundations}. Foundations}\quad \S\S\ref{sec:conventions}--\ref{sec:kernels}\\[3pt]
     Cells, Springer fibers and fixed pairs\\Decorated convolution};
  \node[box=figTeal,minimum width=6.4cm,minimum height=1.58cm] (p2) at (3.62,-1.65)
    {\textbf{Part \ref{part:general}. General theory}\quad \S\S\ref{sec:source}--\ref{sec:honesty}\\[3pt]
     Marked centralizers, periods and descent\\Cyclic and integral detection};
  \node[box=figAmber,minimum width=6.4cm,minimum height=1.58cm] (p3) at (-3.62,-3.94)
    {\textbf{Part \ref{part:classical}. Classical groups}\quad \S\S\ref{sec:A}--\ref{sec:spin-ordinary}\\[3pt]
     Matchings, first lines and spin covers\\\cref{main:classical}};
  \node[box=figCoral,minimum width=6.4cm,minimum height=1.58cm] (p4) at (3.62,-3.94)
    {\textbf{Part \ref{part:exceptional}. Exceptional groups}\quad \S\S\ref{sec:exceptional}--\ref{sec:ordinary-exceptional}\\[3pt]
     Fixed flags and the $157$ orbits\\\cref{main:exceptional}};
  \node[box=figPlum,minimum width=13.65cm] (result) at (0,-5.84)
    {\textbf{Reconstruction for each lattice $L$}\quad \eqref{eq:intro-lattice}\\[2pt]
     Basis, product, involution and grading\\[2pt]
     Matrix rings (\cref{main:matrix})\qquad Ordinary presentations (\cref{main:ordinary})};
  \foreach \p in {p1,p2}{\draw[flow] (input.south -| \p.north) -- (\p.north);}
  \draw[flow] (p1.east) -- (p2.west);
  \draw[flow] (p3.east) -- (p4.west);
  \draw[branch] (p2.south) -- ++(0,-.35) coordinate (fork);
  \draw[flow] (fork) -| (p3.north);
  \draw[flow] (fork) -- (p4.north);
  \foreach \p in {p3,p4}{\draw[flow] (\p.south) -- (\p.south |- result.north);}
  \node[figSlate,align=center] at (0,-7.07)
    {\textbf{Appendices A--F}\quad Traces, multiplication, counting, sections, root data and character checks};
\end{tikzpicture}
\caption{Reconstruction of the based ring. The arrow from
\cref{part:classical} to \cref{part:exceptional} records the use
of noncrossing matchings in \cref{sec:large-symmetric}.}
\label{fig:roadmap}
\end{figure}
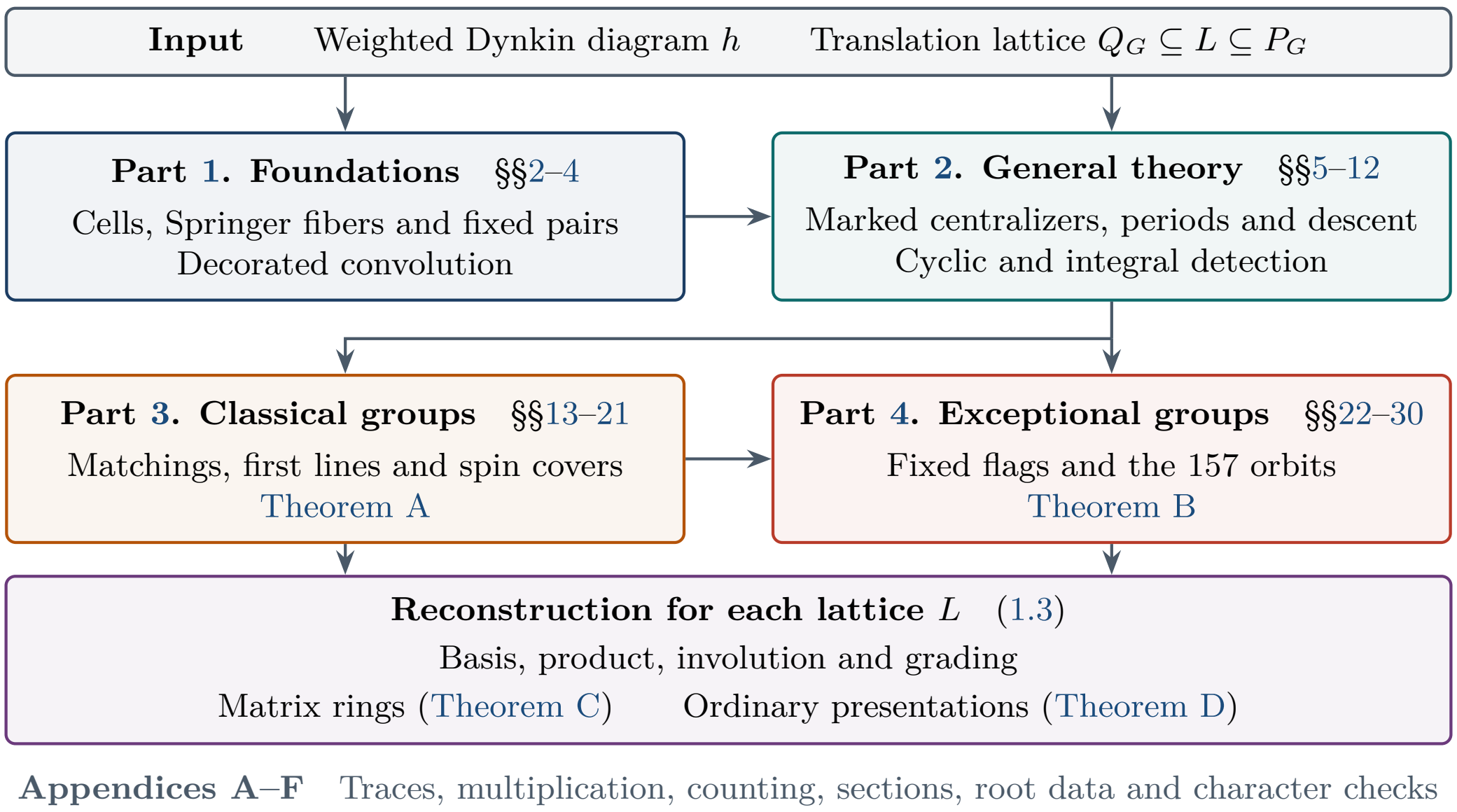

\Cref{fig:roadmap} shows how the four parts fit together.
Both classifications use the trace formula for commuting pairs.
The appendices give the integral arguments, structure constants
and counting formulas, followed by the calculations with
component groups, root data and characters.

\paperpart{part:foundations}{Foundations: Cells, geometry, and equivariant convolution}{Foundations}
\noindent We begin by relating the geometry of Springer fibers to convolution of bimodules. In \cref{sec:conventions} we fix conventions for root data, Kazhdan--Lusztig
cells, and nilpotent centralizers, and define decorated sets and algebraic
multipliers. In \cref{sec:geometry} we realize the extended based ring as the Grothendieck ring of equivariant bimodules over a finite-dimensional semisimple algebra and record the fixed-pair trace formula on the Springer fiber. Finally, in \cref{sec:kernels} we show that the decorated point orbits
determine the convolution ring up to based isomorphism and derive the
Mackey induction formula for products.

\section{Cells, root data and notation}\label{sec:conventions}

\subsection{The two root systems}

We work over $\C$. All representations of algebraic groups are rational.  Fix a simply connected simple group $G$, a maximal torus
$T_G$ and a Borel subgroup containing it. Write $\Phi$ for its root
system, $W_0$ for its Weyl group, $P_G=X^*(T_G)$ and
$Q_G=\Z\Phi$.  Set $Z=Z(G)$.  We consider the affine Coxeter system associated with $\Phi^\vee$.  Thus the translation lattice
of its affine Weyl group is the \emph{root} lattice of $G$.
For $Q_G\subseteq L\subseteq P_G$ let
\[
 W_L=W_0\ltimes L,\qquad
 \Waff=W_{Q_G},\qquad \Wext=W_{P_G}.
\]
We write $\ell$ for the alcove length. The stabilizer $\Omega$ of the
fundamental alcove in $\Wext$ maps isomorphically to
$P_G/Q_G=X^*(Z)$.  Each $w\in\Wext$ has a unique expression
$x\omega$ with $x\in\Waff$ and $\omega\in\Omega$. Its degree
$\partial w$ is the image of $\omega$. We choose the sign of the
translation so that a weight $\lambda$ acts through the line bundle
of central character $\lambda|_Z$.

\begin{table}[ht]
\centering
\caption{Root conventions. Classical partitions refer to the natural
module of the middle column, using the orthogonal image of a spin group.}
\label{tab:groups}
\small
\begin{tabular}{@{}lll@{}}
\toprule
Affine Coxeter type & Geometric $G$ & $Z$\\ \midrule
$\widetilde A_{n-1}$ & $\SL_n$ & $\mu_n$\\
$\widetilde B_n$ & $\Sp_{2n}$ & $\mu_2$\\
$\widetilde C_n$ & $\Spin_{2n+1}$ & $\mu_2$\\
$\widetilde D_n$ & $\Spin_{2n}$ & $\mu_4$ for $n$ odd, $\mu_2^2$ for $n$ even\\
$\widetilde E_6,\widetilde E_7$ & $E_6,E_7$ & $\mu_3,\mu_2$, respectively\\
$\widetilde G_2,\widetilde F_4,\widetilde E_8$ & $G_2,F_4,E_8$ & $1$\\
\bottomrule
\end{tabular}
\end{table}

In particular, a short-root label in a table of nilpotent orbits
always refers to the geometric root system.  The conventions also
specify the based ring for products. For a product of simple groups, the Hecke algebra and its self-dual basis
are tensor products. The $a$-values add, and the cells are products. A translation lattice
between the sum of the root lattices and the sum of the weight
lattices can impose a joint central condition on the resulting
tensor product.

\subsection{Leading coefficients}

Let $\mathcal H_L$ be the equal-parameter Hecke algebra over
$\Z[v,v^{-1}]$ with standard basis $T_w$.  Multiplication is
length-additive on reduced products, and
$(T_s-v^2)(T_s+1)=0$ for each simple affine reflection $s$.
The bar involution sends $v$ to $v^{-1}$ and $T_w$ to
$T_{w^{-1}}^{-1}$. Use the self-dual basis $C_w$ with leading term
$v^{-\ell(w)}T_w$ and lower coefficients in $v^{-1}\Z[v^{-1}]$
in the normalized standard basis. In particular,
\[
             C_s=v^{-1}(T_s+1),\qquad C_{x\omega}=C_xT_\omega .
\]
Define $h_{x,y,z}$ and $a(z)$ by
\[
 C_x C_y=\sum_z h_{x,y,z} C_z,\qquad
 a(z)=\max_{x,y}\deg_v h_{x,y,z}.
\]
The affine boundedness theorem guarantees that $a(z)$ is finite.  The left
preorder is generated by $z\le_L y$ when some $h_{x,y,z}\ne0$.
Using right multiplication gives the right preorder. Allowing multiplication
on either side gives the two-sided preorder. Their equivalence classes are the
corresponding cells.  In equal parameters $a$ is constant on each
two-sided cell. For one such cell $\mathbf c$ define
\[
 J_{\mathbf c}=\bigoplus_{w\in\mathbf c}\Z t_w,\qquad
 t_xt_y=\sum_{z\in\mathbf c}[v^{a(z)}]h_{x,y,z}\,t_z,\qquad
 t_w^*=t_{w^{-1}}.
\]
The coefficient of $t_z$ is often written $\gamma_{x,y,z^{-1}}$.
We use the equal-parameter properties P1--P15 of \cite[\S14]{Lusztig}
and the geometric positivity theorem. In particular, $J$ is the direct sum of its two-sided cell rings, and
\begin{equation}\label{eq:recip}
       [t_z](t_xt_y)=[t_y](t_{x^{-1}}t_z)=[t_x](t_z t_{y^{-1}}).
\end{equation}

Here $[t_z]$ extracts the coefficient of $t_z$, and we use the same
convention for $C_z$. By a based
isomorphism we mean a unital ring isomorphism that maps one specified basis bijectively
onto the other. For the rings considered here, the coefficients of the unit summands
in basis products determine the involution. We keep track of it explicitly.

\subsection{Distinguished involutions and columns}

For $w$ in the affine Coxeter group write
\[
 C_w=v^{-\ell(w)}\sum_{x\le w}P_{x,w}(v^2)T_x,\qquad
          \Delta(w)=\ell(w)-2\deg P_{1,w}.
\]
Here $P_{x,w}$ are the Kazhdan--Lusztig polynomials and
$\le$ without a subscript denotes Bruhat order. For clarity
we record the equal-parameter properties we use. By P1,
$a(w)\le\Delta(w)$. Equality defines a distinguished element,
and P6 and P13 give an involution, unique in its left cell.
By P4 the $a$-value is weakly decreasing along the two-sided
preorder, so $x\le_{LR}y$ gives $a(x)\ge a(y)$.
By P9--P11, comparable elements with equal $a$-value are in
the same cell for the corresponding preorder. By P12, $a_I(w)=a(w)$ for $w$ in a standard parabolic subgroup $W_I$.
The polynomials $P_{x,w}$ with $w\in W_I$ are unchanged since
its Bruhat interval and its self-dual basis are the same in
the ambient algebra. These facts allow us to compare the
distinguished elements before and after a parabolic embedding.

The identity of a cell summand is the sum of $p_d=t_d$ over its
distinguished involutions.  They are mutually orthogonal idempotents.
There is a unique $p_{l(w)}$ with $p_{l(w)}t_w=t_w$ and a unique
$p_{r(w)}$ with $t_wp_{r(w)}=t_w$. The right unit indexes the left
cell. In fact P8 and P13 identify $r(w)$ with the distinguished
involution in the left cell of $w$, and $l(w)=r(w^{-1})$.
In the extended group use the distinguished units of the
affine subgroup and translate the cells by length-zero elements.
We call $J_{\mathbf c}p_d$ the left cell module of $d$.  The word \emph{distinguished} has two uses here. A \emph{distinguished
involution} is an element of the Weyl group. For a \emph{distinguished
nilpotent element} in the Lie algebra of a semisimple group, the
centralizer of the associated triple has trivial identity component.

Multiplication respects $\partial$.  The constants for $W_L$ are
obtained by restriction from $\Wext$. Indeed, moving length-zero
factors past the other factors just applies diagram automorphisms
to elements of $\Waff$. For fixed output $z=z_0\omega$ the set of
degrees of the polynomials contributing to $a(z)$ is already
obtained from products $C_x C_{y\omega}$ with $x,y\in\Waff$.
Thus the restriction to $W_L$ preserves $a(z)$ for $z\in W_L$.
In \cref{sec:central} we show that the union of the homogeneous
pieces of an extended two-sided cell with degrees in $L/Q_G$
forms a single two-sided cell of $W_L$.

\subsection{The groups attached to a nilpotent element}

Write $\lieg=\operatorname{Lie}G$. Lusztig's cell--orbit correspondence \cite{LusIV} assigns to $\mathbf c$
an orbit $\mathcal O=G e$ with
\[
           a(\mathbf c)=\dim\cB_e
             =\tfrac12\operatorname{codim}_{\mathcal N}\mathcal O .
\]
Here $\mathcal N$ is the nilpotent cone and
$\cB_e=\{\mathfrak b\in G/B:e\in\mathfrak b\}$.
Choose an $\mathfrak{sl}_2$-triple $(e,h,f)$, with the zero triple
for $e=0$. We use the following groups and varieties.
\begin{center}\small
\begin{tabular}{@{}ll@{}}
\toprule
Symbol & Meaning\\ \midrule
$F=F_e=C_G(e,h,f)$ & Reductive part of $C_G(e)$, possibly disconnected\\
$\bF=F/Z$ & Its image in the adjoint group\\
$K=F^\circ$ & Identity component, with the given isogeny type\\
$A=\pi_0(F)$, $\bar A_e=\pi_0(\bF)$ & Component groups before and after the scalar quotient\\
$T_h$ & Source $\Gm$ of the Dynkin cocharacter with differential $h$\\
$X_e=(\cB_e)^{T_h}$ & Fixed flags, with the induced $F$-action\\
$S_e$, $Y_e$ & Semisimple fiber algebra and its ordinary simple classes\\
$F_x,F_{xy},F_{xyz}$ & Stabilizers of a point, an ordered pair and a triple\\
\bottomrule
\end{tabular}
\end{center}
The effective component group $\bar A_e$ can be larger than
Lusztig's canonical quotient \cite{Sommers}. The row-sign group
used below can in turn be larger than either component group.

The choice of the triple does not affect these data up to
conjugacy.  The triple gives a grading
$\lieg=\bigoplus_i\lieg(i)$, where $[h,x]=ix$ on $\lieg(i)$.
Write $h(t)$ for the Dynkin cocharacter. The action of $t\in T_h$
on the base is $x\mapsto t^{-2}\operatorname{Ad}(h(t))x$,
which fixes $e$. On flags it is the action of $h(t)$.
We use the source torus even when its action on flags has a kernel.

\begin{lemma}\label{lem:smooth}
The variety $X_e$ is smooth and projective. The assertion also
holds for fixed points in $X_e$ of a finite subgroup of $F$.
\end{lemma}
\begin{proof}
Each component of $(G/B)^{T_h}$ is a flag variety of $C_G(h)^\circ$.
The equation for $X_e$ on it is the vanishing of the section
defined by $e$ in the bundle with fiber
$\lieg(2)/(\mathfrak b\cap\lieg(2))$.  At a zero the derivative is
onto, since $[\lieg(0),e]=\lieg(2)$ by the weight strings in each
irreducible $\mathfrak{sl}_2$-summand.  A finite group in
characteristic zero acts linearly in suitable formal coordinates
at a fixed point, which proves the last assertion.
\end{proof}

\subsection{Terminology for decorated sets and central extensions}

We use the following terminology throughout.
\begin{itemize}
\item \emph{Algebraic multiplier group and honest actions.} For a complex reductive group $H$, write $\mathcal E_D(H)$ for the group
of algebraic central extensions $1\to D\to\widetilde H\to H\to 1$ by a
finite diagonalizable group $D$, with the Baer sum as group law. Write
$\Malg(H)=H^2_{\rm alg}(H,\Gm)$ for the corresponding group of algebraic
central extensions by $\Gm$. A projective representation $H\to\PGL(V)$ lifts to
a rational representation $H\to\GL(V)$ if and only if its pullback
class in $\Malg(H)$ vanishes. We call a genuinely linear action
\emph{honest}. For $\alpha\in\Malg(H)$, fix an extension representing
$\alpha$. Write $\Irr^\alpha(H)$ for the irreducible rational
representations of this extension, up to linear isomorphism, on
which the central $\Gm$ acts with weight one. Their Grothendieck
group is $R^\alpha(H)=\Z\Irr^\alpha(H)$. In particular
$\Irr^0(H)=\Irr(H)$ for the split model.
\item \emph{Decorated orbits and points.} Given $F=C_G(e,h,f)$, a
\emph{decorated orbit} is a pair $(F/H,\alpha)$ consisting of a
transitive finite $F$-set (so $F^\circ\subseteq H\subseteq F$) together
with a class $\alpha\in\Malg(H)$, considered up to $F$-conjugacy.
A finite decorated $F$-set $Y$ is a finite disjoint union of decorated
orbits, with multiplicities. Each element $x\in Y$ carries its stabilizer extension $\alpha_x\in\Malg(F_x)$.
\item \emph{Effective and marked centralizers.} Writing $Z=Z(G)$, the
quotient $\bF=F/Z$ is the \emph{effective centralizer}, with
\emph{effective component group} $\bar A_e=\pi_0(\bF)$ (as opposed to
$A_e=\pi_0(F)$). The \emph{marked centralizer} is $F$ with the embedding
$Z\hookrightarrow F$. To determine the grading, we also retain the
effective point extensions, as explained in \cref{sec:central}.
\item \emph{Ordinary presentation.} A based ring $J_{\mathbf c}$ for $W_L$ admits an \emph{ordinary presentation}
if it is isomorphic, as a based ring with involution, to the convolution
ring $K_0(\operatorname{Coh}_{F'}(Y'\times Y'))$ of untwisted equivariant
vector bundles on the square of a finite $F'$-set $Y'$. We allow this set
to differ from the geometric set $Y$. Here $F'=F/Z_L$ is the
centralizer in $G'=G/Z_L$.
\end{itemize}

\subsection{Conventions for group actions and $K$-groups}

For a variety $X$ we write $G_0^D(X)$ for the Grothendieck group
of $D$-equivariant coherent sheaves, and $R(D)$ for the Grothendieck
ring of finite-dimensional rational representations.  We take
$G_0$ before extension of scalars.  On smooth varieties it agrees
with vector bundle $K_0$. We specify a derived tensor product
whenever an intersection of supports is involved. All Euler
characteristics of varieties are topological, with compact support
for locally closed strata. For a coherent complex $\mathcal E$,
$\chi(X,\mathcal E)$ denotes its coherent Euler characteristic.

Write $\Malg(H)$ for the group of algebraic central extensions of
$H$ by $\Gm$ up to equivalence, with addition given by Baer sum.
For the groups here one may realize such an extension by a
projective representation. Indeed, a faithful representation of
the extension has scalar weights of greatest common divisor one.
Tensor products of weight spaces and their duals give weight one.
For a finite group $H$ this is the usual Schur multiplier
$H^2(H,\C^\times)$.  A representation with multiplier $\alpha$ is
a weight-one representation of the corresponding extension. We
write $\Irr^\alpha(H)$ for its irreducible classes.

If $H$ is elementary abelian of exponent two, we identify $\alpha$
with the alternating form on $H$ over $\F_2$ determined by
\[
                  B_sB_tB_s^{-1}B_t^{-1}=(-1)^{\alpha(s,t)}
\]
for any implementing matrices.  This is a complete invariant since
$\C^\times$ is divisible.  We use additive notation for such groups,
their characters and their forms.  In particular a character $q$
takes the complex value $(-1)^{q(s)}$ at $s$.

\section{A geometric realization of the based ring}\label{sec:geometry}

\subsection{Simple objects and the central action}

The same algebra describes both the points of the finite model and the
basis of the cell ring. Its ordinary simple left modules give the points,
and its simple equivariant bimodules give the basis elements.

Write $R=\C[\lieg]$. The Grothendieck resolution
$\widetilde{\lieg}\to\lieg$ also maps to the Cartan space
$\mathfrak h$, with fiber $X=\widetilde{\mathcal N}$ over zero.
We use the tilting bundle $\mathcal T$, denoted by $T_{\mathfrak h}$
in \cite[\S4.3]{BL}. Our convention is that
$R\Gamma(\mathcal T\otimes-)=R\Hom(\mathcal T^\vee,-)$ takes
values in left modules over $\End(\mathcal T)$. We equip the ordinary Hom space with its induced group action and do
not pass to invariants.

Decompose $\mathcal T=\bigoplus_\eta\mathcal T_\eta$ under $Z$.
For each summand take a nonzero $G$-module $V_{-\eta}$ of central
character $-\eta$ and trivial dilation weight. Such a module exists
since every coset of the root lattice has a dominant representative.
Set
\[
 \mathcal T^0=\bigoplus_\eta\mathcal T_\eta\otimes V_{-\eta},
 \qquad E=\mathcal T^0|_X,\qquad
 A_{\mathfrak h}=\End(\mathcal T^0),\qquad A=\End(E).
\]
The new bundle is central-neutral, meaning that $Z$ acts trivially.
Its additive closure after forgetting equivariance is unchanged,
also after restriction to $X$. Thus both
tilting equivalences change by equivariant Morita equivalences.
Indeed the two Hom bimodules are equivariant and their evaluation
maps are isomorphisms after forgetting equivariance. This preserves
the underlying hearts. Between two such choices the Morita
bimodule itself descends to $G/Z$.

The Koszul complex of the Cartan coordinates gives
$A=A_{\mathfrak h}\otimes_{\C[\mathfrak h]}\C_0$ with no higher
Tor. In fact $\widetilde{\lieg}\to\mathfrak h$ is flat, being locally
over the flag variety the projection of a vector space onto a quotient. Apply derived global
sections to the Koszul resolution tensored with
$\mathcal T^0\otimes(\mathcal T^0)^\vee$. The higher self-extensions vanish
on both resolutions by \cite[Lemma~4.4]{BL}.
For the maximal ideal $\mathfrak m_e\subset R$ put
\[
 R_e=A/\mathfrak m_e A,\qquad S_e=R_e/\rad R_e,\qquad
 Y_e=\Irr(S_e).
\]
Properness makes $A_{\mathfrak h}$ and $A$ finite over $R$. The map
$A_{\mathfrak h}/\mathfrak m_e A_{\mathfrak h}\to R_e$
has nilpotent kernel, since the fiber of
$\mathfrak h\to\mathfrak h/W_0$ over the invariant of $e$ is
supported at zero. In particular both fibers have the same
semisimple quotient. The action of $F$ on $S_e$ factors through
$\bF$. We retain the action of $F$ on bimodules.

The based ring isomorphism below realizes the model of
Bezrukavnikov and Ostrik \cite[Theorem~4]{BO} in terms of semisimple
bimodules \cite[(3)]{BDD}. Bezrukavnikov and Losev give the argument
in \cite[Proposition~8.25]{BL} for a distinguished element with
abelian component group. See also \cite[(2.5.1)]{BKK}.
For later applications we give a detailed proof, tracking the central
character of each basis element and the functoriality of the Springer
fiber comparison under changes of equivariance group.

\begin{proposition}[Geometric comparison]\label{hyp:model}
For the extended cell of $e$ there is a based ring isomorphism
\begin{equation}\label{eq:actual-algebra}
 J_{\mathbf c}^{\rm ext}\simeq K_0\bigl(\Bimod_{S_e}^{F}\bigr).
\end{equation}
The category on the right consists of finite-dimensional
$F$-equivariant bimodules with product $\otimes_{S_e}$.
The simple corresponding to $t_w$ has central character
$\partial w\in P_G/Q_G=X^*(Z)$.

For a finite or diagonalizable group $D$ acting through a
homomorphism $\varphi:D\to\bF$, the same $S_e$ gives isomorphisms
\begin{equation}\label{eq:all-subgroups}
 G_0^D(\cB_e)\simeq K_0\big((S_e\text{-}\mathrm{mod})^D\big).
\end{equation}
They preserve restriction, tensoring by characters, induction
for finite groups and transport by normalizers. For a homomorphism
the latter means transport by $g\in\bF$ and $\sigma\in\operatorname{Aut}(D)$
with $g\varphi(d)g^{-1}=\varphi(\sigma d)$. The same holds after
adjoining the combined Dynkin action.
\end{proposition}

\begin{proof}
\emph{The two comparisons.}
Let $\mathrm{Fl}$ be the affine flag variety of the dual group,
$I$ its Iwahori subgroup and $I^0$ the pro-unipotent radical.
For $\mathrm{St}_0=X\times^{\mathbf L}_{\lieg}X$ and
$\mathrm{St}_B=\widetilde{\lieg}\times_{\lieg}X$ we use the square
\[
 \begin{array}{ccc}
 D_I^b(\mathrm{Fl}) &\xrightarrow{\quad\tau\quad}&
             D^b\operatorname{Coh}^G(\mathrm{St}_0)\\
 {\scriptstyle\operatorname{For}}\downarrow &&\downarrow{\scriptstyle Rj_*}\\
 D_{I^0}^b(\mathrm{Fl}) &\xrightarrow{\quad\tau_B\quad}&
             D^b\operatorname{Coh}^G(\mathrm{St}_B).
 \end{array}
\]
Here $j$ is induced by $X\hookrightarrow\widetilde{\lieg}$ on the
first factor. We use the upper row to compute products and the lower row to identify
the orbit layers. Both horizontal arrows are equivalences, and the
upper one preserves convolution \cite[Theorem~1, (3)--(4)]{BezTwo}.
The square commutes by \cite[Remark~5.2]{BL}. In the bimodule
equivalence of \cite[Theorem~5.1]{BL} we take the source category to be
$D^b_{I^0}(\mathrm{Fl})$, following \cite[(3)]{BezTwo} and
\cite[Remark~5.2, Theorem~5.3]{BL}. The left arrow is perverse
exact and preserves the simple labels \cite[Remark~5.5]{BL}.
On $\mathrm{St}_B$ use the mixed tilting functor with values in
$G$-equivariant
$A_{\mathfrak h}\otimes_R A^{\rm op}$-modules, as in
\cite[(4.2), Remarks~5.4--5.5]{BL} and the corrected
version of \cite[(26), Theorems~54--55]{BezTwo}.

Write $i:\mathrm{St}_0\to X^2$ for the map to the ordinary
product. For a kernel $K$ on $\mathrm{St}_0$ put
\[
 \underline K=Ri_*K,\qquad
 B(K)=R\Gamma\bigl(X^2,(E\boxtimes E^\vee)
                         \otimes\underline K\bigr).
\]
This is a complex of $G$-equivariant $A$-bimodules. The mixed
functor on $Rj_*K$ uses $\mathcal T^0\boxtimes E^\vee$.
After restriction of scalars to $A_{\mathfrak h}\otimes_\C A^{\rm op}$
the projection formula identifies its value with $B(K)$. The left action
factors through $A_{\mathfrak h}\to A$. In particular
the two $R$-actions on $H^iB(K)$ agree. We use $Rj_*$ for this comparison and $Ri_*$ to compute multiplication.

\smallskip\noindent
\emph{Convolution on the ordinary product.}
We use matrix order, placing $K$ in positions $1,2$ and $L$ in positions $2,3$,
as in \cite[\S1.2]{BezTwo}. Thus $K*L$ is $L\star K$ in
\cite[\S4.1]{BR}. Put $S=\mathrm{St}_0$. The square
\[
 \begin{array}{ccc}
 S\times_X^{\mathbf L}S&\xrightarrow{\quad q\quad}& S\times S\\
 {\scriptstyle h}\downarrow &&\downarrow{\scriptstyle i\times i}\\
 X^3&\xrightarrow{\quad\delta\quad}&X^4
 \end{array}
 \qquad \delta(x,y,z)=(x,y,y,z)
\]
is derived Cartesian. Its upper left corner is the derived
triple product over $\lieg$. Write $q_{13}$ for its projection to $S$
on the outer factors and $p_{ij}$ for ordinary projections.
Then $i q_{13}=p_{13}h$. By definition
$K*L=R(q_{13})_*Lq^*(K\boxtimes L)$. Derived base change and
then projection give
\[
 \begin{aligned}
 Rh_*Lq^*(K\boxtimes L)&\simeq L\delta^*(\underline K\boxtimes\underline L),\\
 Ri_*(K*L)&\simeq Rp_{13*}L\delta^*(\underline K\boxtimes\underline L).
 \end{aligned}
\]
Indeed $i$ is affine as a base change of the diagonal of $\lieg$.
On affine opens, with $C$ the middle coordinate ring and $M,N$
the two complexes of sections, both ways around the square compute
\[
 (M\otimes_\C N)\otimes^{\mathbf L}_{C\otimes_\C C}C
        \simeq M\otimes_C^{\mathbf L} N .
\]
This retains the derived intersection along the middle factor.
Since $X$ is smooth, $\delta$ has finite Tor dimension. The
support lies in $X\times_{\lieg}X\times_{\lieg}X$, where $p_{13}$
is proper by base change from $X\to\lieg$.
The relative diagonal unit pushes forward to $\mathcal O_{\Delta_X}$.
For three kernels the two comparisons paste to the same base
change along the two middle diagonals. See
\cite[Propositions~3.7.1 and~4.1.2, Remark~4.2.2]{BR}.

\smallskip\noindent
\emph{The diagonal and the middle algebra.}
We claim that
\[
                  B(K*L)\simeq B(K)\otimes_A^{\mathbf L}B(L).
\]
We work over $\C$ throughout the diagonal calculation.
The flatness over $R$ used in \cite[Lemma~4.3]{BL}
holds for $A_{\mathfrak h}$ by \cite[Lemma~4.4]{BL} and passage
to direct summands. It fails for $A$, which is nonzero and
supported on the nilpotent cone.
Put $\Lambda=A\otimes_\C A^{\rm op}$ and
$P=E^\vee\boxtimes E$, with right action
$(\varphi\otimes v)(a\otimes b^{\rm op})=\varphi a\otimes bv$.
We will use the evaluation
\[
 E^\vee\boxtimes_A^{\mathbf L}E
 \simeq P\otimes_\Lambda^{\mathbf L}A
 \xrightarrow{\ \sim\ }\mathcal O_{\Delta_X},
 \qquad (\varphi\otimes v)\otimes c\longmapsto\varphi(cv)
 \quad\text{on }\Delta_X .
\]
Here the balanced exterior product tensors the two pullbacks
over $A\otimes_\C\mathcal O_{X^2}$. This is the absolute
diagonal calculation of \cite[Theorem~3.4, Corollary~3.6]{BH}.
We include the argument to specify the bimodule actions and the finiteness
properties needed below.

By tilting and K\"unneth, $R\Hom_{X^2}(P,P)\simeq\Lambda^{\rm op}$
in degree zero. For every $H$ in the thick subcategory generated
by $P$, the left $\Lambda$-complex $R\Hom_{X^2}(P,H)$ is perfect and
\[
 P\otimes_\Lambda^{\mathbf L} R\Hom_{X^2}(P,H)\longrightarrow H
\]
is an isomorphism. Both assertions hold for $P$ and pass to
shifts, cones and direct summands. This subcategory contains
$\mathcal O_{\Delta_X}$. Indeed, $E^\vee$ and $E$ each generate
the perfect complexes on $X$ by \cite[\S4.2, Lemma~4.4]{BL}.
Taking exterior products in turn gives all negative powers of
an ample exterior product line bundle. Resolve $\mathcal O_{\Delta_X}$
by finite sums of these powers, using quasi-projectivity.
A sufficiently long initial segment of the resolution has
$\mathcal O_{\Delta_X}$ as a direct summand in the derived category.
Indeed, the connecting class lies in $\operatorname{Ext}^m_{X^2}
(\mathcal O_{\Delta_X},H_m)$, where $H_m$ is the $m$th syzygy.
Smoothness and finite cohomological dimension force this class to
vanish for large $m$.
Finally, restriction to the diagonal gives
\[
 R\Hom_{X^2}(P,\mathcal O_{\Delta_X})
     \simeq R\Gamma(X,E\otimes E^\vee)\simeq A,\qquad
 (a\otimes b^{\rm op})c=acb.
\]
This proves the evaluation isomorphism and the perfectness of
$A$ over $\Lambda$.

For bounded complexes $M,N$ of right and left $A$-modules,
respectively, we have
\[
 (M\otimes_\C N)\otimes_\Lambda^{\mathbf L} A
          \simeq M\otimes_A^{\mathbf L} N .
\]
Indeed a bounded finite projective $\Lambda$-resolution $Q$ of $A$
splits over the right copy of $A$. Thus $Q\otimes_A N$ resolves
$N$ by projective left $A$-modules, with terms direct summands
of sums of $A\otimes_\C N^j$. Tensoring on the left by $M$ gives
the formula. On affine rectangles it gives the first isomorphism
in the diagonal calculation.

On $X^4$ put
$D_{K,L}=p_1^*E\otimes(\underline K\boxtimes\underline L)
\otimes p_4^*E^\vee$. By K\"unneth and balancing,
\[
 \begin{aligned}
 B(K)\otimes_A^{\mathbf L} B(L)
   &\simeq R\Gamma(X^4,D_{K,L}\otimes p_{23}^*P)
                         \otimes_\Lambda^{\mathbf L} A\\
   &\simeq R\Gamma(X^4,D_{K,L}\otimes^{\mathbf L}p_{23}^*\mathcal O_{\Delta_X})\\
   &\simeq R\Gamma(X^3,L\delta^*D_{K,L})\simeq B(K*L).
 \end{aligned}
\]
Since $A$ is perfect over $\Lambda$, we can commute the derived tensor
product with global sections by passing through finite direct sums,
direct summands, and cones. The last line uses flatness of $p_{23}$,
$p_{23}^*\mathcal O_{\Delta_X}=\delta_*\mathcal O_{X^3}$ and
the projection formula. The comparison preserves both outer actions.
For three kernels the two middle evaluations commute.
If one kernel is the diagonal unit, evaluation gives the usual left
or right action of $A$.

All comparison maps are $G$-equivariant. To check that they are
isomorphisms, it suffices to forget the $G$-action. Indeed, we can
choose $Q$ equivariantly.
At each step choose a free cover using the finite-dimensional
$G$-span of finitely many generators. This is possible since
$\Lambda$ is finite over $R\otimes_\C R$ and hence Noetherian.
Stop at a syzygy that is projective after forgetting $G$.

The unit explains why the middle algebra matters. The diagonal
kernel maps to $A$ in degree zero. Tensoring two such images
over $A_{\mathfrak h}$ would introduce an extra term in degree
$-1$, since the Koszul resolution above gives
$\operatorname{Tor}_1^{A_{\mathfrak h}}(A,A)
 \simeq A\otimes_\C\mathfrak h^*\ne0$.

\smallskip\noindent
\emph{The simple objects.}
Let $\mathcal O=Ge$ and $a=a(\mathbf c)=
\tfrac12\operatorname{codim}_{\mathcal N}\mathcal O$.
By \cite[Theorem~5.3]{BL}, on the mixed side the support
filtration corresponds to the cell filtration, and the shift
$[a]$ is exact from the perverse heart to the ordinary module
heart on this layer. Thus for $w\in\mathbf c$ the complex
$B(\tau\operatorname{IC}_w)$ has cohomology only in degree $a$
off the boundary of $\overline{\mathcal O}$. Here
$\operatorname{IC}_w$ is perversely normalized.
These cohomology modules exhaust the simple objects of the layer,
each occurring once, since the mixed perverse simples have the same labels.

On this open base the orbit is closed. The heart of the layer
is the category of equivariant modules supported on the orbit
in this open set, by localization. For essential surjectivity,
push forward along the open immersion into $\lieg$. A finite
number of sections generate on the open set by quasi-compactness.
Take their finite-dimensional $G$-span and the coherent submodule
it generates over the algebra. Extending graphs inside direct
sums gives fullness in the Serre quotient. Powers of the orbit
ideal filter each module on the open set,
so a simple is annihilated by that ideal. Equivariance on the
orbit now amounts to an action of $C_G(e)$ on the fiber at $e$.
The radicals from both fiber algebras act by zero on a simple,
since they generate invariant nilpotent ideals. Thus we obtain
the simple $C_G(e)$-equivariant $S_e$-bimodules.

Write $C_G(e)=F\ltimes U$ with $U$ its unipotent radical.
Since $U$ is connected, it preserves each matrix block of $S_e$. On each block its action
has a unique unipotent lift, since a unipotent subgroup of a
projective linear group is conjugate into the image of the
upper unitriangular group. Together these lifts give
$r:U\to S_e^\times$, compatible with conjugation by $F$ by
uniqueness. On a bimodule $M$ the corrected action
\[
              m\longmapsto r(u)^{-1}(u\cdot m)r(u)
\]
commutes with both algebra actions. For $M\ne0$ its invariants are nonzero
and stable under $F$ and both algebra actions, hence also under
the original $U$-action. On a simple they are all of $M$.
Conversely the rule $u\cdot m=r(u)mr(u)^{-1}$ extends any
$F$-equivariant bimodule, and every $F$-stable sub-bimodule is
then $U$-stable. Thus we have a bijection from $\mathbf c$ to
the simple $F$-equivariant $S_e$-bimodules, given by
\[
        w\longmapsto M_w=
        \left.\bigl(\C_e\otimes_R H^a B(\tau\operatorname{IC}_w)\bigr)
                      \right|_F,\qquad \C_e=R/\mathfrak m_e .
\]
We take the ordinary fiber \emph{after} passing to cohomology. The
target category is semisimple by semisimplicity of $S_e$ and
linear reductivity of $F$.

\smallskip\noindent
\emph{Top cohomology and the ordinary fiber.}
Put $B_w=B(\tau\operatorname{IC}_w)$ and $N_w=H^a(B_w)$
for $w\in\mathbf c$. For $x,y\in\mathbf c$ set
$T=B_x\otimes_A^{\mathbf L}B_y$. We compare its cohomology on
$V=\lieg\setminus(\overline{\mathcal O}\setminus\mathcal O)$
before taking any fiber.

For a prime $\mathfrak p$ of $R$ write
$A_{\mathfrak p}=R_{\mathfrak p}\otimes_R A$ and
$B_w^{(\mathfrak p)}=A_{\mathfrak p}\otimes_A B_w\otimes_A A_{\mathfrak p}$.
The natural map $A_{\mathfrak p}\otimes_A B_w\to B_w^{(\mathfrak p)}$
is a quasi-isomorphism. Indeed, after flat localization on the left,
each $s\notin\mathfrak p$ already acts invertibly on cohomology
on the right, since the two $R$-actions agree there.
Localize $T$ on the outer left and apply this observation first
to $B_x$ and then to $B_y$. Associativity gives
\[
 \begin{aligned}
 R_{\mathfrak p}\otimes_R T
   &\simeq B_x^{(\mathfrak p)}\otimes_{A_{\mathfrak p}}^{\mathbf L}
                             (A_{\mathfrak p}\otimes_A B_y)\\
   &\simeq B_x^{(\mathfrak p)}\otimes_{A_{\mathfrak p}}^{\mathbf L}
                                    B_y^{(\mathfrak p)} .
 \end{aligned}
\]
In particular $T$ is supported on $\overline{\mathcal O}$.

The natural product of classes
\[
 N_x\otimes_A N_y\longrightarrow H^{2a}(T)
\]
is $G$-equivariant. Represent the classes by maps from $A[-a]$
to $B_x$ and $B_y$ in the derived categories of right and left
modules, respectively. Tensor the maps over $A$ and evaluate
on $1\otimes 1$. The equality $b\otimes 1=1\otimes b$ in
$A\otimes_A A$ gives the balancing relation.
At every prime in $V$ the two localized complexes have cohomology
only in degree $a$. After removing both shifts the map identifies
the ordinary tensor product with $\operatorname{Tor}_0$.
All $\operatorname{Tor}_i$ for $i>0$ occur in degrees $2a-i$.
Thus the map is an isomorphism on $V$.

To identify the contribution of the cell in this highest possible degree, form
$\operatorname{IC}_x*\operatorname{IC}_y$ in the $I$-equivariant
category. Its mixed image after forgetting to $I^0$ agrees with
$T$ upon restriction of scalars to
$A_{\mathfrak h}\otimes_\C A^{\rm op}$. On cohomology the actions
on both sides factor through $A\otimes_R A^{\rm op}$.
Forgetting commutes with perverse cohomology. On the layer,
$H^{2a}(T)=H^a(T[a])$ corresponds to perverse degree $a$ by
\cite[Theorem~5.3]{BL}. This truncated convolution is semisimple
by the decomposition theorem, with multiplicities given by
\cite[\S3.3]{BO}. Hence on $V$ we have isomorphisms of
equivariant bimodules
\[
 (N_x\otimes_A N_y)|_V \simeq H^{2a}(T)|_V
    \simeq \bigoplus_{z\in\mathbf c}
                   (N_z|_V)^{\oplus m_z},
 \qquad m_z=[v^a]h_{x,y,z}.
\]
The two extreme coefficients agree by bar invariance.

Now take the ordinary fiber at $e$ and restrict to $F$.
It suffices that this functor preserves isomorphisms and
finite direct sums. No exactness on infinitesimal thickenings
is required. For $r\in R$ we have
$ru\otimes v=ur\otimes v=u\otimes rv$ in $N_x\otimes_A N_y$.
Thus killing $\mathfrak m_e$ on one side kills it on both, giving
\[
 \left.\bigl(\C_e\otimes_R(N_x\otimes_A N_y)\bigr)\right|_F
     \simeq M_x\otimes_{R_e}M_y
     \simeq M_x\otimes_{S_e}M_y .
\]
The last isomorphism holds because the radical annihilates each factor.
Thus $[M_x\otimes_{S_e}M_y]=\sum_z m_z[M_z]$.
This proves multiplicativity of the
basis bijection $t_w\mapsto[M_w]$. Surjectivity then implies that the map preserves the unit. A basis element and its dual are characterized by
the occurrence of a unit summand in their product, by
\eqref{eq:recip} on one side and rigidity on the other.

\smallskip\noindent
\emph{The central character.}
Since $Z$ acts trivially on the Steinberg space, complexes of
different central characters are orthogonal. By
\cite[Proposition~5.8]{BL} the ordinary Iwahori equivalence
intertwines the extended braid actions. The finite simple
generators have kernels of trivial central character, and
the Bernstein element $\theta_\lambda$ acts by the diagonal
line bundle of character $\lambda|_Z$ in the convention of
\cref{sec:conventions}. See \cite[Theorem~1.1.1]{BM} and
\cite[Theorem~1.3.2]{BR}. These elements generate the extended
braid group by the Bernstein presentation. Their characters
give the composite projection through $\Wext$ to $P_G/Q_G$,
since characters
add under convolution and change sign on inversion.
Thus $\tau(\nabla_w)$ has character $\partial w$ for the
costandard lift of $w$. The map $\operatorname{IC}_w\to\nabla_w$
restricts to the identity on the open stratum. Its nonvanishing and
indecomposability of $\tau\operatorname{IC}_w$ now force this
same character on $\tau\operatorname{IC}_w$.
Both factors $E,E^\vee$ are trivial on $Z$. Consequently
$B$, cohomology and evaluation at $e$ retain this character
on $M_w$. In the convention of \cref{sec:kernels} the second
coordinate labels the left cell. Passing to the opposite
convention by $w\mapsto w^{-1}$ also negates the degree.

\smallskip\noindent
\emph{The same fiber for the forgetful maps.}
Start with $R\Gamma(E\otimes-)$ on the entire resolution $X$,
as in equivariant tilting \cite[Proposition~5.2.1]{BM}.
Its inverse is $E^\vee\otimes_A^{\mathbf L}-$.
The unit and counit can be tested nonequivariantly. Since
$E$ descends to the adjoint group, any $D\to\bF$ acts on
this construction without a choice of lifts into $F$.
Now restrict to objects supported on $\cB_e$ and on $\{e\}$,
respectively, as in the supported comparison of \cite[(4.4)]{BL}.
This follows from $R$-linearity and localization off $e$ after
forgetting equivariance.
On the geometric side d\'evissage by the fiber ideal gives
$G_0^D(\cB_e)$. On the module side, we first use powers of $\mathfrak m_e$ and then
filter by the radical of $R_e$. This gives
\eqref{eq:all-subgroups} integrally. This argument requires no vanishing of Tor for the ordinary fiber over $e$. Restriction, character twists,
finite induction and transport commute with the tilting functor
and the inclusions inducing d\'evissage. In particular, the underlying object of a finite induction is a sum of translates. The combined action lifts to $E$, commutes with $F$
and fixes $e$, proving the last assertion.
\end{proof}

\noindent\emph{Comparison with the rotation parameter.}
Equation (2.5.1) of \cite{BKK} describes the semisimple bimodule
ring with a further $\C^\times$-equivariance. Its variable $v$
records that character. In our model the commuting torus acts
on each matrix block by conjugation. Lift it to a linear action
on a representative of each $F$-orbit of blocks. Such a lift
exists by lifting a cocharacter of a projective linear group.
Conjugating the lift by a block stabilizer element changes it
by a scalar character. Evaluating determinants shows that the
block size kills this character, so it is trivial. Transport
the lifts to obtain $u:\C^\times\to(S_e^\times)^F$.
Replacing $t\cdot m$ by $u(t)^{-1}(t\cdot m)u(t)$ makes the
action bimodule-linear. The two middle factors cancel in a
balanced tensor product. Decomposing into weights therefore gives
\[
 K_0(\Bimod_{S_e}^{F\times T_h})\simeq
          K_0(\Bimod_{S_e}^{F})[v^{\pm1}]
\]
for this choice. Forgetting the torus sets $v=1$ and preserves
every $Z$-character. The pure affine part is obtained by
selecting the trivial $Z$-character. The description in terms of simple
objects makes the central grading explicit. We will use this grading
to pass to other isogeny types.

\begin{remark}\label{subsec:affine-finite-associator-boundary}
The affine comparison of \cite[Theorem~4]{BO} should be kept
separate from the assertion that a \emph{finite} Weyl group
family has the usual convolution associator. For the exceptional
finite families $A_4+A_1$ in $E_7$ and $A_4+A_1$, $E_6(a_1)+A_1$
in $E_8$, the associator carries the nonzero class in
$H^3(C_2,\C^\times)$ \cite[\S6.7]{LO},
\cite[Theorem~1.1]{OExc}. The multiplication law in the finite based ring does not detect this class. For \eqref{eq:actual-algebra}
we used the affine truncated product \cite[\S3.3]{BO}.
\end{remark}

\subsection{The cyclic character of a fixed fiber}

We first fix the convention for inverses in the trace formula.
For a point fixed by $g$, choose an operator $B_g$ that implements
the action of $g$ on the corresponding simple matrix block. If $g,t$ commute and fix
that point, put
\[
        \xi_{g,y}(t)=B_t B_g B_t^{-1} B_g^{-1}.
\]
For fixed $g$, this defines a character of its centralizer in the point
stabilizer. The character is independent of the choice of scalars.

\begin{proposition}[Fixed pairs]\label{prop:pairs}
For commuting finite-order elements $g,t$ of $F$ or $\bF$,
\begin{equation}\label{eq:pairs}
 \eul(\cB_e^{g,t})=\sum_{y\in Y_e^{g,t}}\xi_{g,y}(t).
\end{equation}
In particular $|Y_e|=\eul(\cB_e)$ and
$|Y_e^g|=\eul(\cB_e^g)$. The right side of
\eqref{eq:pairs} can be computed with the original flag variety
and the specified elements, even for a disconnected centralizer.
\end{proposition}

\begin{proof}
Specialize $G_0^{\langle g\rangle}(\cB_e)_\C$ by evaluating characters at $g$. On the right of \eqref{eq:all-subgroups},
a nontrivial cyclic orbit contributes zero. To see this, choose a character that is trivial on the stabilizer and
nontrivial at $g$. At a fixed
point the possible cyclic linearizations constitute a free
rank-one module over $R(\langle g\rangle)$. Transport by $t$
on its specialization multiplies the chosen generator by the
commutator, with inverse if one uses pullback instead of pushforward.
The trace with $t^{-1}$ gives the other convention and has the
same geometric fixed locus.

For the geometric calculation adjoin the combined Dynkin action
and extend scalars in its variable to $\C(v)$. This preserves the
trace on the finite model because the torus lifts on each block
can be transported along the finite orbits as in
\cref{sec:concentration}. Concentrate for that torus and evaluate
the cyclic factor at $g$, as in \cref{lem:exterior}. The trace on
$G_0(X_e^g)_\C$ is $\eul(X_e^{g,t})$ by
\cref{prop:diagonal-Lefschetz}. A projective variety with a torus action has the same Euler characteristic
as its fixed locus. Thus
$\eul(X_e^{g,t})=\eul(\cB_e^{g,t})$. All these comparisons use the
same transport action.
\end{proof}

If $g,t$ lie in a common torus of the ambient group, put
$H=C_G(g,t)^\circ$ using that torus or its adjoint image.
The fixed flags are the disjoint union of $[W_G:W_H]$ copies of
the flag variety of $H$, by intersection of Borels with $H$.
The triple belongs to its Lie algebra. Restriction to $\cB_e$
therefore gives
\begin{equation}\label{eq:common-centralizer}
           \eul(\cB_e^{g,t})=[W_G:W_H]\eul(\cB_e^H),
\end{equation}
where the superscript $H$ on the right denotes the Springer fiber
\emph{in} $H$. If the elements do not lie in a common torus there
are no fixed flags. Indeed, a finite abelian subgroup of a Borel
is conjugate into a maximal torus. In a simply connected semisimple
group two commuting semisimple elements lie in a common torus
by connectedness of the centralizer of one element. When the elements are given in an adjoint quotient, we must apply this
last test to their actual lifts.

\subsection{How much does a fixed-pair trace determine?}

Two elementary observations explain the need for both characters
and integral maps. First suppose a Klein group $E=\langle g,t\rangle$
acts on a finite model. The restriction of a multiplier to $E$
is either zero or the unique nonzero class. If $m$ points
are fixed by $E$ and $b$ of them have the latter class, then
\[
                  \eul(\cB_e^{g,t})=m-2b .
\]
Thus, given the number of fixed points, we can use the Euler characteristic
of the common fixed locus to distinguish extensions. The Euler characteristic
alone need not determine the number of fixed points. Even a group acting trivially on $Y$ can have a
nontrivial commutator on a matrix block.

Second, even the traces of all commuting pairs need not determine a finite set. For $A=S_3$ the two honest $A$-sets
\[
         2[A/A]\sqcup[A/1],
                  \qquad [A/C_3]\sqcup 2[A/C_2]
\]
have character $(8,2,2)$ at the identity, a transposition and a
three-cycle. Every abelian subgroup of $S_3$ is cyclic, so their
marks on all pairs of commuting elements agree. Yet the first set
has two fixed points and the second has none. Comparing the characters of the four transitive sets shows that every
integral relation among them is a multiple of the displayed relation. We resolve this ambiguity in \cref{sec:S3}.

In \cref{sec:integral} we address both questions by comparing the images
of the forgetful maps in a common integral lattice. These images retain
information lost on passing to characters.

\section{Equivariant semisimple algebras and their convolution rings}
\label{sec:kernels}\label{sec:universal-semisimple}

Throughout this section the ground field is $\C$. Let $F$ be an
algebraic group whose identity component is reductive, and let $R$ be a
nonzero finite-dimensional semisimple algebra with an algebraic action of
$F$ by algebra automorphisms. Write
\[
 R=\bigoplus_{y\in Y}\End(V_y),\qquad d_y=\dim V_y.
\]
The finite set $Y$ is the set of simple $R$-modules up to isomorphism.
The group $F$ acts on $Y$, preserving $d_y$. Denote by
$\Bimod_R^F$ the category of finite-dimensional $F$-equivariant
$R$-bimodules. Its monoidal product is tensor product over $R$.

\begin{theorem}\label{thm:universal-semisimple-cover}
There is a finite surjective homomorphism $\widehat F\to F$ with
normal abelian kernel
\[
 D=\prod_{y\in Y}\mu_{d_y},
\]
and an equivalence of monoidal categories between $\Bimod_R^F$
and the following category of kernels. A kernel is a
$\widehat F$-equivariant collection of finite-dimensional vector spaces
$E_{xy}$, for $(x,y)\in Y\times Y$, such that $D$ acts on $E_{xy}$ by
the character $\chi_y\chi_x^{-1}$, where
$\chi_y((z_u)_u)=z_y$. The product is
\[
 (E*E')_{xz}=\bigoplus_{y\in Y}E_{xy}\otimes E'_{yz}.
\]
The equivalence sends $E$ to
\[
 \mathcal M(E)=\bigoplus_{x,y\in Y}V_x\otimes E_{xy}\otimes V_y^*.
\]
It identifies simple objects, units, and the involution given by duality
and reversal of the two points. In particular, it induces an
isomorphism of based Grothendieck rings.
\end{theorem}

\begin{proof}
Choose identifications $V_y=\C^{d_y}$. Let $\Sigma$ be the group
of permutations of $Y$ preserving the dimensions. The automorphism group
of $R$ is
\[
 \operatorname{Aut}_{\mathrm{alg}}(R)
 =\left(\prod_{y\in Y}\PGL(V_y)\right)\rtimes\Sigma.
\]
Indeed, an automorphism permutes the primitive central idempotents, and
an automorphism of a matrix algebra is inner. The homomorphism
\[
 \left(\prod_{y\in Y}\SL(V_y)\right)\rtimes\Sigma
 \longrightarrow \operatorname{Aut}_{\mathrm{alg}}(R)
\]
is finite and surjective, with kernel $D$. Pull it back along the given
homomorphism $F\to\operatorname{Aut}_{\mathrm{alg}}(R)$ to define
$\widehat F$. Conjugation on the kernel
permutes its factors in the same way as $F$ permutes $Y$. No splitting
of $F$ over its component group is used.

The family $(V_y)_{y\in Y}$ now has a genuine $\widehat F$-action.
On the summand $V_x\otimes E_{xy}\otimes V_y^*$ the action of $D$ is
\[
 \chi_x\, (\chi_y\chi_x^{-1})\,\chi_y^{-1}=1.
\]
Consequently this action descends to $F$. The resulting left and right
$R$-actions are compatible with the $F$-action. Conversely, for an
$F$-equivariant bimodule $M$, its canonical matrix-block decomposition
has coefficient spaces
\[
 E_{xy}=\Hom_{R\text{-}R}
                 (V_x\otimes V_y^*,M).
\]
The lifted action gives these spaces the stated $D$-characters.
The two constructions are inverse, by the usual decomposition of a
module over the semisimple algebra $R\otimes R^{\mathrm{op}}$.

For the monoidal structure, the factors with mismatched middle
idempotents have zero tensor product. For matching middle idempotents,
the evaluation map gives
\[
 V_y^*\otimes_{\End(V_y)}V_y\simeq\C.
\]
Thus tensor product over $R$ is exactly the displayed convolution.
These evaluation maps are equivariant and satisfy the usual
associativity identities. They identify the diagonal kernel with
coefficient $\C$ with the unit $R$. Taking vector-space duals
interchanges the two points and replaces the coefficient by its
dual. All functors are equivalences between semisimple categories, so
they preserve the simple-object bases.
\end{proof}

\begin{corollary}\label{cor:mackey-convolution}
To specify a basis element of $K_0(\Bimod_R^F)$, choose an $F$-orbit of
ordered pairs with representative $(x,z)$. For this representative, choose
an irreducible rational representation of the preimage
$\widehat F_{xz}\subset\widehat F$ of $F_{xz}$ on which $D$ acts by
$\chi_z\chi_x^{-1}$. Similarly, write $\widehat F_{xyz}$ for the preimage
of $F_{xyz}$. At a fixed representative $(x,z)$, convolution is
given by
\[
 (E*E')_{xz}
 =\bigoplus_{[y]\in F_{xz}\backslash Y}
 \Ind_{\widehat F_{xyz}}^{\widehat F_{xz}}
 \left(
  \Res_{\widehat F_{xyz}}E_{xy}
  \otimes
  \Res_{\widehat F_{xyz}}E'_{yz}
 \right).
\]
Each induction has finite index. Its decomposition into irreducibles
gives nonnegative integral structure constants, and only finitely many
terms occur in the product of any two basis elements.
\end{corollary}

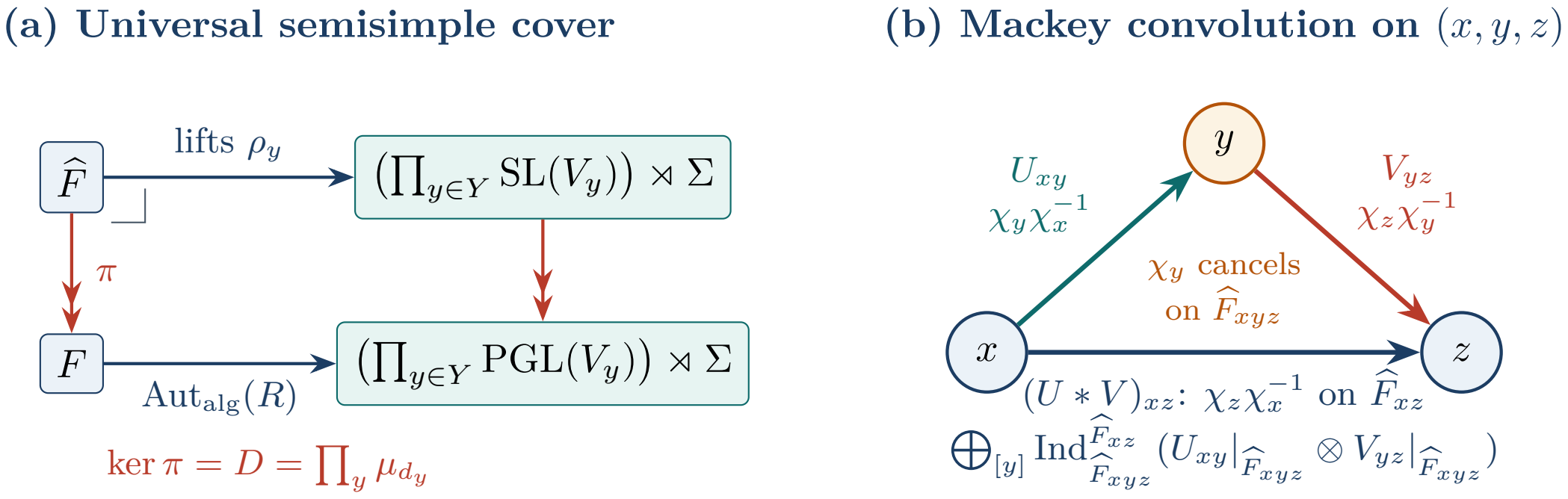
\begin{figure}[!htbp]
\centering
\begin{tikzpicture}[font=\small, >=Stealth]
  \begin{scope}
    \node[figNavy,font=\small\bfseries] at (2.1,2.98) {(a) Universal semisimple cover};
    \node[rounded corners=2pt,draw=figNavy,fill=figIce,inner sep=4pt] (Fhat) at (0,1.65) {$\widehat F$};
    \node[rounded corners=2pt,draw=figTeal,fill=figMint,inner sep=4pt] (SL) at (4.17,1.65) {$\bigl(\prod_{y\in Y}\SL(V_y)\bigr)\rtimes\Sigma$};
    \node[rounded corners=2pt,draw=figNavy,fill=figIce,inner sep=4pt] (F) at (0,0) {$F$};
    \node[rounded corners=2pt,draw=figTeal,fill=figMint,inner sep=4pt] (PGL) at (4.17,0) {$\bigl(\prod_{y\in Y}\PGL(V_y)\bigr)\rtimes\Sigma$};
    \node[figCoral,font=\footnotesize] (ker) at (1.75,-0.93) {$\ker\pi=D=\prod_y\mu_{d_y}$};

    \draw[->,thick,figNavy] (Fhat) -- node[above,font=\footnotesize] {lifts $\rho_y$} (SL);
    \draw[->,thick,figNavy] (F) -- node[below,font=\footnotesize] {$\operatorname{Aut}_{\rm alg}(R)$} (PGL);
    \draw[->>,thick,figCoral] (Fhat) -- node[right=2pt,font=\footnotesize] {$\pi$} (F);
    \draw[->>,thick,figCoral] (SL) -- (PGL);
    
    \draw[figSlate] (0.35,1.25) -- (0.65,1.25) -- (0.65,1.55);
  \end{scope}

  \begin{scope}[xshift=8.1cm]
    \node[figNavy,font=\small\bfseries] at (2.1,2.98) {(b) Mackey convolution on $(x,y,z)$};
    \node[circle,draw=figNavy,fill=figIce,thick,minimum size=20pt] (x) at (0,0.1) {$x$};
    \node[circle,draw=figAmber,fill=figSand,thick,minimum size=20pt] (y) at (2.1,1.95) {$y$};
    \node[circle,draw=figNavy,fill=figIce,thick,minimum size=20pt] (z) at (4.2,0.1) {$z$};

    \draw[->,very thick,figTeal] (x) -- node[above left=-1pt,align=center,font=\footnotesize] {$U_{xy}$\\$\chi_y\chi_x^{-1}$} (y);
    \draw[->,very thick,figCoral] (y) -- node[above right=-1pt,align=center,font=\footnotesize] {$V_{yz}$\\$\chi_z\chi_y^{-1}$} (z);
    \draw[->,very thick,figNavy] (x) -- node[below,align=center,font=\footnotesize] {$(U*V)_{xz}$: $\chi_z\chi_x^{-1}$ on $\widehat F_{xz}$\\[-1pt]$\bigoplus_{[y]}\Ind_{\widehat F_{xyz}}^{\widehat F_{xz}}(U_{xy}|_{\widehat F_{xyz}}\otimes V_{yz}|_{\widehat F_{xyz}})$} (z);
    \node[figAmber,font=\scriptsize,align=center] at (2.1,0.65) {$\chi_y$ cancels\\on $\widehat F_{xyz}$};
  \end{scope}
\end{tikzpicture}
\caption{Algebraic reconstruction (\cref{thm:universal-semisimple-cover,cor:mackey-convolution}).
(a) The pullback cover $\widehat F\to F$ with diagonalizable kernel $D$
linearizes all point actions simultaneously. (b) For a triple $(x,y,z)$,
the middle character $\chi_y$ cancels after restriction to $\widehat F_{xyz}$.
This gives the finite-index Mackey induction formula.}
\label{fig:universal-mackey}
\end{figure}

\begin{proof}
An equivariant vector bundle on an orbit is determined by its fiber
representation at one point. Apply this observation first to pair
orbits, then to the action of $F_{xz}$ on the middle index in the
formula of \cref{thm:universal-semisimple-cover}. The characters
of $D$ in each tensor product multiply to
$\chi_z\chi_x^{-1}$. Since all the stabilizers contain the identity
component, the displayed inductions have finite index. Complete
reducibility and finite dimensionality finish the proof (see \cref{fig:universal-mackey}).
\end{proof}

\subsection{Reconstruction from decorated orbits}\label{sec:decorations}

The dimensions $d_y$ used to construct a cover need not be known
in order to use the reconstruction.  To see this, let $y$ represent an
orbit, put $H=F_y$, and choose a matrix algebra $\End(V)$ on
which $H$ acts with the specified extension class $\alpha_y$.
Transport that algebra over the finite space $F/H$ and take its
sections.  The direct sum over the given orbits is a semisimple
$F$-algebra.  Include \emph{every} copy of each orbit in this sum.

\begin{proposition}\label{prop:realization}
The based ring of the resulting bimodules depends only on the
decorated orbits with their multiplicities.  If the construction
is made on $\bF$ and pulled back to $F$, the resulting equivalence
preserves the full $X^*(Z)$-grading.
\end{proposition}
\begin{proof}
For two choices $V,V'$ at a point, identify the implementing
extensions. The scalars cancel in $V'\otimes V^*$, which is
therefore an honest equivariant Morita bimodule. Transport it
over the orbit. Summing over the orbits gives an equivariant
Morita bimodule $P$ for the two algebras. The functor
$M\mapsto P\otimes_R M\otimes_R P^\vee$ is monoidal by evaluation
and sends simple objects to simple objects. If $P$ comes from
$\bF$, its two occurrences introduce no central character.
\end{proof}

In this language a coefficient at $(x,y)$ has multiplier
$\alpha_y-\alpha_x$.  The factors in the middle cancel in
\cref{cor:mackey-convolution}.  When the extensions
are presented by different groups, take their fiber product on
each common stabilizer before applying this cancellation.  Thus the diagonal corners alone do not determine the ring.

\begin{corollary}\label{cor:cells}
The unit summands of $K_0(\Bimod_R^F)$ are the diagonal
identity bundles on the individual $F$-orbits $O\subset Y$.
Two simple kernels are in the same left cell exactly when their
second coordinates belong to the same orbit. There is one
two-sided cell.
\end{corollary}
\begin{proof}
Write $p_O$ for such a unit summand. A simple kernel supported on
$F(x,y)$ satisfies $U p_{Fy}=U$, and $U^*U$ contains $p_{Fy}$
with multiplicity one by Schur's lemma. Multiplication on the left
preserves the right unit. Finally, for any two orbits
$Fx,Fy$ the pair stabilizer admits a weight-one representation of
the difference extension. Thus $p_{Fx}K_0(\Bimod_R^F)p_{Fy}$
is nonzero. This establishes the claim.
\end{proof}

\begin{proposition}\label{prop:honest-morita}
Suppose $F$ acts algebraically on a finite-dimensional semisimple
algebra $S$, and every point projective action lifts on its
actual stabilizer.  With $Y=\Irr(S)$, there is an
equivalence of semisimple monoidal categories
\[
 \Bimod_S^F\simeq\operatorname{Coh}_F(Y\times Y).
\]
When $F$ fixes every point of $Y$ (in particular, when $F$ is connected), its Grothendieck ring is
$\Mat_{|Y|}R(F)$.  The representation ring here is that
of the actual group, including any central-torus identifications.
\end{proposition}

\begin{proof}
Apply the Morita construction of \cref{prop:realization}
with the one-dimensional trivial module at each representative
in the second model. The linearizations identify the extensions
with split ones. The resulting algebra $\C^Y$ has equivariant
bimodules precisely the kernels on $Y\times Y$, with balanced
tensor product equal to convolution. This single equivalence
preserves duals and the $R(F)$-action on all corners. When $F$ fixes every point of $Y$ (for instance when $F$ is connected), every pair $(x,y)$ forms a singleton orbit, giving the matrix formula.
\end{proof}

\Needspace{39\baselineskip}
\subsection{Computing a product}

We can carry out the operations in \cref{cor:mackey-convolution} directly
on the original stabilizers with their specified extensions. We include the argument since these
stabilizers are often disconnected and of positive dimension.
\begin{proposition}\label{prop:coefficient-clifford}
Let $H$ be a complex algebraic group with reductive identity component
and finite component group $A$. Suppose we are given its root datum and representatives of its components,
together with their multiplication rules and conjugation actions. Then irreducible rational representations of $H$ are
parametrized by an $A$-orbit of dominant weights $\lambda$ of $H^\circ$
and an irreducible projective representation of the inertia subgroup
$A_\lambda$, with a computable multiplier. The same assertion holds
in a prescribed central-character sector of a given algebraic central
extension of $H$.

We can compute finite decompositions into irreducibles for restriction
to a specified subgroup containing $H^\circ$, for induction from such a
subgroup, and for tensor products of any finite list of these representations.
\end{proposition}

\begin{proof}
Fix a pinning of $H^\circ$. Each component acts on dominant weights.
Adjusting a representative by an element of $H^\circ$ makes its
automorphism preserve the chosen pinning. Let $V_\lambda$ be the
irreducible highest-weight module. For each element of $A_\lambda$,
the two corresponding $H^\circ$-modules are isomorphic. Choose an
intertwining operator. Correct the product of two such operators using the multiplication rule
for component representatives. The result and the chosen intertwiner for
the product differ by a scalar, by Schur's lemma. These scalars
form a $2$-cocycle $c_\lambda$ on $A_\lambda$.

If $U$ is an irreducible projective $A_\lambda$-module with multiplier
$c_\lambda^{-1}$, the tensor product $V_\lambda\otimes U$ has an
honest action of the inverse image $H_\lambda$ of $A_\lambda$.
Inducing it to $H$ gives an irreducible module. Its distinct
isotypic summands on $H^\circ$ are indexed by $A/A_\lambda$. A
nonzero submodule meets one of them, contains that entire summand
by irreducibility of its inertia multiplicity space, and hence
contains all the others.
Conversely, an irreducible $H$-module restricts to an isotypic sum over
one orbit of $H^\circ$-types. Its $\lambda$-multiplicity space is just
such a projective $A_\lambda$-module. This proves existence and
uniqueness of the parametrization.

For a central extension, perform the same construction in that
extension and retain only weights and inertia modules with the
prescribed central character. When multiplying component representatives in the given group, we must
retain all central factors, including those in powers of the representatives. Highest-weight
modules and their intertwining operators are obtained by finite
linear algebra from the Chevalley generators. A tensor product has
finitely many highest weights. The Weyl character formula determines
their connected-group multiplicities. The finite inertia groups act
on these multiplicity spaces, and decomposition of their twisted
group algebras determines the remaining multiplicities. Restriction
and finite-index induction are treated by the same decomposition.
For any given input representations, this procedure terminates.
\end{proof}

\paperpart{part:general}{General reconstruction, periods, and detection criteria}{General theory}
\noindent We first recover the marked triple centralizer and study the squares of
pinned lifts (\cref{sec:source,sec:pinned-squares}). The period lattice
then gives a classification of algebraic central extensions of point
stabilizers (\cref{sec:general-lifting}). After accounting for the ambient
center, we use Fourier inversion on cyclic subgroups and integral
fixed-point calculations (\cref{sec:central,sec:cyclic,sec:integral}) to
derive the criteria for matrix rings and ordinary presentations
(\cref{sec:matrix,sec:honesty}).

\section{Recovering the triple centralizer from the grading}
\label{sec:source}

Given a weighted Dynkin diagram for the simply connected group $G$,
we first recover the group acting on coefficients. We then determine
the possible extensions of its point stabilizers. The distinction matters
because the group acting on points can be a proper quotient of the group
acting on coefficients.

In this section and the next, write
\[
   F=C_G(e,h,f),\qquad K=F^\circ,\qquad Z=Z(G),\qquad
   \bar A_e=F/(KZ).
\]
We retain the embedding of $Z$, since $F/K$ and $\bar A_e$ can differ.
The term
\emph{effective component group} means the component group
after dividing by the ambient center. We do not assume that the action on the finite set is faithful, nor do
we pass to Lusztig's canonical quotient. We denote the
image of $\bar A_e$ on the based root datum of $K$ by $\Xi$.

\subsection{The Levi subgroup and its lattice}

Write $\Phi$ for the roots of a maximal torus $T$ and $\Delta$
for a base. Identify the characteristic of a triple with its
cocharacter $h$, so that $\lieg(j)$ is its weight-$j$ space.
For $I\subseteq\Delta$ put $L=L_I$ and $\mathfrak l'=[\mathfrak l,\mathfrak l]$.
Take an $I$-dominant element $h$ in the rational span $\Q I^\vee$ of the coroots in $I$
with labels $d_i$ on $I$. The test for a distinguished source is
\begin{equation}\label{eq:dist-grade-test}
 d_i\in\{0,1,2\},\qquad
 |I|+2\#\{\alpha\in\Phi_I^+:\alpha(h)=0\}
       =\#\{\alpha\in\Phi_I^+:\alpha(h)=2\}.
\end{equation}
Given a weighted diagram, retain a source exactly when the dominant
translate of $h$ in $G$ has the prescribed diagram. In calculations
inside the Levi we keep $h$ in its source position.

\begin{lemma}\label{lem:graded-source}
The test gives all orbits. For a retained source, the torus
$S=Z(L)^\circ$ is a maximal torus of $K$ and $L=C_G(S)$.
Different sources for a given orbit give conjugate pairs consisting
of a triple and a maximal torus of its centralizer.
\end{lemma}
\begin{proof}
For any grading, the action of the degree-zero group on
$\mathfrak l'(2)$ has an open orbit. Indeed, every element has
nilpotent adjoint action. At $x$ the tangent space to the
intersection of its nilpotent orbit with $\mathfrak l'(2)$ is
contained in
$[\mathfrak l',x]\cap\mathfrak l'(2)=[\mathfrak l'(0),x]$.
The reverse inclusion comes from the degree-zero orbit.
Each degree-zero orbit is locally closed and has the full tangent
space of the intersection at each of its points. The intersection
is therefore smooth there and the orbit is open. Finiteness follows
from quasi-compactness and finiteness of the nilpotent orbits. For $e$ in the open orbit, the equality
of dimensions in \eqref{eq:dist-grade-test} makes
$\operatorname{ad}e:\mathfrak l'(0)\to\mathfrak l'(2)$ an
isomorphism. Its transpose is surjective onto $\mathfrak l'(0)$.
In particular one can solve $[e,f]=h$ with $f\in\mathfrak l'(-2)$.
The triple has zero Lie centralizer in $\mathfrak l'$. Since
$C_G(S)=L$, this proves maximality of $S$.

Conversely, start with a maximal torus $S$ of $K$ and take its
centralizer $L$. The triple lies in $\mathfrak l'$, and
$S\subseteq Z(L)^\circ\subseteq C_K(S)=S$. Thus the triple is
distinguished in $\mathfrak l'$. The $\mathfrak{sl}_2$ strings
give the dimension equality. A dominant label greater than two would force both $e$ and
$f$ into the derived Levi on the other nodes. But $h=[e,f]$
would then have zero coefficient at that coroot, contradicting
positivity of the inverse Cartan matrix on its simple factor.
Finally a dominant characteristic
determines the triple up to conjugacy, by the open orbit
argument and injectivity of $\operatorname{ad}e$ in degree $-2$.
Maximal tori of $K$ are conjugate.
\end{proof}

The lattice and the roots of $K$ are now read in the same coordinates.
With $\Lambda=X_*(T)$ and $V_j$ the simple triple module of
highest weight $j$, put
\begin{equation}\label{eq:root-restriction}
 \Lambda_S=\bigcap_{i\in I}\ker(\alpha_i:\Lambda\to\Z),
 \qquad
 \operatorname{ch}_S\Hom_{\mathfrak{sl}_2}(V_j,V)
 =\operatorname{ch}_S V(j)-\operatorname{ch}_S V(j+2).
\end{equation}
Take $j=0$ and $V=\lieg$. The zero weight has multiplicity
$\rk S$ and the remaining weights are the roots of $K$.
Writing $\beta^\sharp$ for the element dual to $\beta$ under the restriction of the ambient invariant metric, the coroot of a root $\beta$ is
$2\beta^\sharp/(\beta,\beta)$, by orthogonality of its
reflection. This recovers the root datum on the saturated lattice
$\Lambda_S$. See also the connected calculation in \cite{AtlasCentral}.

In a basis of $\Lambda_S$, form the square matrix $P$ with columns
the simple coroots of $K$ followed by a basis of the integral kernel
of its roots. In additive torus coordinates, taken modulo the
cocharacter lattice, the kernel of the product cover is
\begin{equation}\label{eq:cover-kernel-grid}
 \ker(K_{\rm der,sc}\times Z(K)^\circ\to K)
       =P^{-1}\Lambda_S/\Z^{\rk S}.
\end{equation}
The elements with vanishing torus coordinates give the derived
kernel. Retain also the inverse images of the ambient central
elements in $S$. A central element belongs to $K$ exactly when
it belongs to $S$. This test will distinguish internal from
external ambient center in \cref{sec:e6,sec:e7}.

One can also recover the kernel from a branching rule.

\begin{proposition}\label{prop:central-weight-sieve}
Let $\pi:K_{\rm der,sc}\to K_{\rm der}$ be the simply connected
cover. On any faithful $K$-module the constituent characters
of $Z(K_{\rm der,sc})$ have common kernel $\ker\pi$.
For an adjoint ambient group it suffices to take the constituents
in $\operatorname{Lie}R_u(C_G(e))$.
\end{proposition}
\begin{proof}
The first assertion follows by faithfulness since $\ker\pi$
is central. In the adjoint case use
$\lieg=\bigoplus_{j\ge0} V_j\otimes M_j$. The center acts
trivially on $M_0=\operatorname{Lie}K$ and the highest lines
for $j>0$ give exactly $\operatorname{Lie}R_u(C_G(e))$.
\end{proof}

Even a partial list of characters generating the dual center
proves that $\pi$ is an isomorphism. In a nonadjoint group the
adjoint representation detects only the inverse image of the
ambient center. This explains the use of the lattice above.

Torus localization for
$S$ and its Levi $L$ also gives the cardinality of the set
\begin{equation}\label{eq:levi-euler-structure}
 |Y_e|=\eul(\cB_e^G)
      =[W_G:W_L]\eul(\cB_e^L).
\end{equation}
Indeed, the $S$-fixed flag variety is a disjoint union of
$[W_G:W_L]$ flag varieties of $L$, and the nilpotent condition cuts
out the corresponding Springer fiber in each.  The equality
$|Y_e|=\chi(\mathcal B_e^G)$ follows from \cref{prop:pairs}.  Point multipliers still have to be determined.

\subsection{The action of the component group on the torus}

Let $\Xi$ be the image on $S$ of the elements of $N_F(S)$
preserving a positive system for $K$. It acts on the based root
datum, including the central torus. Put
$A_{\rm dist}(L_i)$ for the centralizer of the source triple in
the $i$th simple factor of $L_{\rm ad}$. The description in terms of the relative Weyl group is related to
\cite[Lemma~15]{BG}. We also need the kernel of the action on the torus.

\begin{proposition}\label{prop:levi-components}
There is an exact sequence
\begin{equation}\label{eq:levi-actions}
 1\longrightarrow\prod_i A_{\rm dist}(L_i)
       \longrightarrow \bar A_e\longrightarrow\Xi\longrightarrow1 .
\end{equation}
To obtain $\Xi$, take the Weyl transformations preserving the
simple system $I$ and its labels. Restrict them to $S$ and correct
by $W_K$ to preserve the chosen positive system of $K$.
\end{proposition}
\begin{proof}
Every component normalizes $S$ after multiplication by an element
of $K$. The Weyl correction is unique on $S$. The kernel is
$C_F(S)/(S Z)$ since $C_K(S)=S$. We have $Z(L)=S Z$.
Indeed, the torsion in $X^*(T)/\Z I$ injects into
$X^*(T)/\Z\Phi$, as $\Z I$ is saturated in the root lattice.
Dualizing gives the assertion on centers. Now take the inverse
image of the triple centralizer under $L\to L_{\rm ad}$.

To see the assertion on Weyl transformations, a normalizer of
$S$ preserving the triple normalizes $L$ and preserves $h$.
Use $C_L(h)$ to align the maximal tori and the Levi positive
systems adapted to $h$. Conversely a Weyl transformation as in
the assertion preserves $h$ in the Levi coroot span. Its lift
can be corrected by $C_L(h)$ to fix the triple, by the unique
open orbit in degree two. Both corrections fix $S$ pointwise.
\end{proof}

There is a short way to generate the required transformations.
On a standard Levi base $J$ use the moves
\[
               w_{J\cup\{i\}}w_J,\qquad i\notin J ,
\]
where $w_U$ denotes a parabolic longest element. Transport
the labels along the images of the simple roots. Indeed, the
chambers cut out on $\Lambda_S\otimes\R$ by the nonzero root
restrictions are the open faces of the ambient chamber
decomposition with that span. In the standard position, crossing
a wall joins one node to the Levi. Opposition in the enlarged
system takes the face to the opposite side, and the factor
$w_J$ ensures that the transported Levi base is positive.
Any two chambers can be joined by a gallery. A transformation
fixing a chamber and the Levi base is the identity, since it
fixes a face point and belongs to the Levi Weyl group. Thus
closed walks in the graph of labeled bases generate the required
normalizer. A spanning tree supplies one path to each vertex.
Each additional edge yields a loop by comparison with the tree paths.

\subsection{A class equation for the finite kernel}

In this subsection $G$ is simple and the triple $(e,h,f)$ is
distinguished in $G$, so we set $D=F$ and $d(G,h)=|D/Z|$.  Following
Sommers \cite{SommersBC}, we parametrize component classes using centralizers of semisimple elements.
Explicit representatives are constructed in \cite{DiBella}. Here we need
only their conjugacy classes.

Let $\theta=\sum m_i\alpha_i$ be the highest root. For each
$m_i>1$, replace $\alpha_i$ by $-\theta$ to obtain the simple
roots of $H_i=C_G(\exp(2\pi i\omega_i^\vee/m_i))$.
Use \eqref{eq:dist-grade-test} in each simple factor of $H_i$.
Retain those characteristics $b$ whose dominant translate in
$G$ is $h$. For a product, let $d(H_i,b)$ be the product of the values obtained
for the adjoint (or simply connected) simple factors of $H_i$.
\begin{proposition}\label{prop:finite-equation}
With this indexing, the class equation is
\begin{equation}\label{eq:class-recursion}
 \frac1{d(G,h)} =
  1-\sum_{(i,b)}\frac1{|Z|m_i\,d(H_i,b)}.
\end{equation}
Each summand indexes one $D$-conjugacy class outside $Z(G)$.
Its image in $D/Z$ consists of elements of order $m_i$.
\end{proposition}
\begin{proof}
Every $s\in D$ is semisimple. Since $G$ is simply connected, the centralizer $H=C_G(s)$ is connected. Its connected center
centralizes the triple, hence is trivial. In the closed fundamental
alcove the roots taking integral values must therefore have full
rank. Hence the point is a vertex. Central vertices correspond to the
elements of $Z$, and the remaining vertices are exactly the ones
used above. The order modulo $Z$ is detected by the simple roots.
The triple in $H$ is distinguished.

Consider simultaneous $G$-conjugacy classes of pairs
$(s,\mathfrak t')$ with $\mathfrak t'$ conjugate to
$\mathfrak t=(e,h,f)$ and $s\in C_G(\mathfrak t')$.
Fixing $\mathfrak t'=\mathfrak t$ gives the conjugacy classes of $D$.
Fixing a noncentral vertex representative $s_i$ gives the
$H_i$-classes of triples with dominant translate $h$, indexed by
the retained labels $b$. Transporting the pair back to $\mathfrak t$
gives $s\in D$ with $|C_D(s)|=|Z(H_i)|\,d(H_i,b)$,
and since replacing the simple root introduces a determinant of absolute
value $m_i$, we have $|Z(H_i)|=|Z|m_i$.  Dividing the class equation of $D$
by $|D|$ yields the recursion, with the central classes contributing
$1/d(G,h)$.
\end{proof}

Each step reduces the number of roots. The recursion determines the
order of the kernel even when the action on the torus is trivial. In \cref{part:classical} the natural representation identifies that
kernel directly. In \cref{part:exceptional} the sizes of the classes also identify
the larger finite groups.

\subsection{Constructing generators in the ambient group}

For the based ring it suffices to determine the marked centralizer up to
isomorphism. The same calculation also gives generators in $G$. We show
why the remaining equations have only finitely many solutions.

\begin{proposition}\label{prop:transporter}
Keep a distinguished source and put $M_0=C_{L_{\rm ad}}(h)$,
$V=\mathfrak l'(2)$ and $d=|\ker(\bar A_e\to\Xi)|$.
For $e$ in the open orbit $V_*$ the map
$M_0\to V_*$, $m\mapsto me$, is finite \'etale of degree $d$.
For each element of $\Xi$ take one labeled Weyl transformation
as in \cref{prop:levi-components} and a lift $n$ of it.
The solutions of
\begin{equation}\label{eq:transport-in-Levi}
                 m\operatorname{Ad}(n)e=e,\qquad m\in M_0,
\end{equation}
lift to representatives of the $d$ effective components
over that element. More precisely, for each solution use
$\widetilde m n$ with any inverse image $\widetilde m$ in $L$.
\end{proposition}
\begin{proof}
The stabilizer in $M_0$ fixes the triple since $f$ is unique
for $h,e$ in the source. It is the finite group on the left in
\eqref{eq:levi-actions}. The open orbit is the quotient by this
group acting freely by translations. This proves the covering
assertion. The two vectors in \eqref{eq:transport-in-Levi}
belong to the same open orbit, and lifts of $m$ differ by
$Z(L)=SZ$. Distinct solutions differ by the full stabilizer
action and give distinct classes in $\bar A_e$ by \eqref{eq:levi-actions}.
The correction by $W_K$ used in passing to the positive system
is implemented in $K$.
\end{proof}

\begin{corollary}\label{cor:fixed-vector}
Suppose elements $g_1,\ldots,g_l$ of $M_0$ fix $x\in V$ and
$\mathfrak l'(0)\to V$, $y\mapsto[y,x]$, is invertible.
If their images in a quotient of $M_0$ generate a subgroup
of order at least $d$, then they generate the full stabilizer
of $x$ in $M_0$.
\end{corollary}
\begin{proof}
The differential puts $x$ in the open orbit. The subgroup
generated by the $g_i$ has order at least $d$ and is contained
in a group of order $d$ by \cref{prop:transporter}.
\end{proof}

We can also reverse the construction. First choose the projected group,
then test the determinant on a common fixed space. If the test succeeds,
the construction gives the entire kernel. The method also
works for any open orbit with finite stabilizer of known order.

\section{Opposition, component squares and invariant forms}
\label{sec:pinned-squares}

Consider inversion on a one-dimensional torus. A lift of this involution
can have square $1$ or $-1$. Multiplication by a torus element leaves its square
unchanged. We first give a splitting criterion and construct a representative for
components acting by inversion on the torus. For the other components
we use invariant pairings to detect the class.

\subsection{The central coefficient group}

Fix a pinning of $K$ with torus $S$. Each class in $\bar A_e$ has
a representative preserving the pinning. The subgroup of all
these representatives fits into an extension of $\bar A_e$ by
\[
                         B=Z(K)Z .
\]
Indeed, the elements of $K$ preserving the pinning are its center.
The action on $K$ is the pinned action of \cref{prop:levi-components}
and the action on $Z$ is trivial. The extension defines a class
in $H^2(\bar A_e,B)$, using complex points. It determines the marked
group $F$. Explicitly, multiply on $(KZ)\times \bar A_e$ by the pinned
action and the central cocycle, identifying $K\cap Z$ as in
\eqref{eq:cover-kernel-grid}. Changes of section give isomorphic
marked centralizers. Such a presentation is algebraic since there
are finitely many components.

For an involution in $\bar A_e$ let $c$ be a pinned lift, $u$ its
action and $N_u(b)=b\,u(b)$. Writing $X=X^*(B)$, we have the
perfect pairing
\begin{equation}\label{eq:tate-square}
  B^u/N_uB\quad\times\quad
  \frac{\ker(1+u:X\longrightarrow X)}{(1-u)X}
          \longrightarrow \{\pm1\}.
\end{equation}
Indeed, the character group of $B^u$ is $X/(1-u)X$, and the kernel
condition says precisely that the character annihilates the norm. Both sides have
exponent two. The first group contains the class of $c^2$.
The second can be computed by integral linear algebra. For
$Z(K)$ use $X^*(S)/\Z\Phi_K$. In general $B$ is
the quotient of $Z(K)\times Z$ by the antidiagonal $Z(K)\cap Z$.
The corresponding characters are pairs that agree on the intersection.
This description also applies when the ambient center is noncyclic.

\subsection{When does a component have a lift of the same order?}

The first test applies to any complex reductive group $F$,
possibly disconnected. Suppose $K=F^\circ$, $Z\subseteq Z(F)$ is finite, and $c$
is a pinned lift of an element of order $m$ in $F/(KZ)$.
Write $u$ for its action and $Z^m=\{z^m:z\in Z\}$.

\begin{proposition}\label{prop:equal-order}
The coset $KZc$ contains an element of order $m$ if and only if
\begin{equation}\label{eq:equal-order}
                       c^m\in Z^m(S^u)^\circ .
\end{equation}
\end{proposition}
\begin{proof}
More generally $KZc$ contains an element of order dividing
$mr$ if and only if $c^{mr}\in Z^{mr}(S^u)^\circ$, for $r\ge1$.
Sufficiency follows by extracting an $mr$th root in the connected
fixed torus. Conversely suppose $(kzc)^{mr}=1$. Lift $k$ to
$\widehat K=K_{\rm der,sc}\times Z(K)^\circ$. The automorphism
$u$ lifts canonically and satisfies $u^m=1$ there. The product
\[
              p=\widehat k\,u(\widehat k)\cdots
                         u^{mr-1}(\widehat k)
\]
maps to the central element $z^{-mr}c^{-mr}$. It is central,
since its commutators lie in the finite kernel and $\widehat K$
is connected. Hence $u(p)=p$ by cyclic permutation.
In the simply connected factor the fixed maximal torus of
the pinning is connected, since $u$ permutes the simple coroot
basis. The first coordinate of $p$ belongs to that fixed torus.
The second is a torus norm, which belongs to the identity
component of the fixed torus as well. This proves necessity.
\end{proof}

\subsection{Constructing a lift of opposition}

For the triple centralizer in \cref{sec:source}, we can construct a lift
directly from the grading before applying any character tests. Let $w=w_K$ be the longest
element of $W_K$, and $z_J=(2\rho_J^\vee)(-1)$ for a connected
reductive group $J$.

\begin{theorem}\label{thm:opposition}
Let $G$ be simply connected and semisimple with $Z=Z(G)$. Suppose $-1\in W_G$. There is a pinned component representative
$c$ inducing $u=-w$ on $S$ with
\begin{equation}\label{eq:single-square}
                  c^2=z_*:=z_G\,h(-1)\,z_K^{-1}.
\end{equation}
When $\bar A_e\to\Xi$ is injective and $u\ne1$, this specifies
the lift class of the unique effective component inducing $u$.
If the component has order two in $\bar A_e$, it admits a lift of
order two precisely when
\begin{equation}\label{eq:opposition-period}
              2\rho_G^\vee-h\ \in\ Q_K^\vee+2X_*(T).
\end{equation}
Here $Q_K^\vee$ is the coroot lattice embedded by
\eqref{eq:root-restriction}.
\end{theorem}

\begin{proof}
We first arrange that the triple is compatible with a Chevalley
involution. The following construction keeps the Levi and $h$
in their prescribed positions. Use the split real form of the
derived Levi algebra $\mathfrak d=\mathfrak l'$. Let $\theta$
be the restriction of the split Cartan involution sending each
simple positive generator to the negative of the corresponding
negative generator. Let $B_0$ be the
Killing form of $\mathfrak d$. We seek $f=-\theta e$, with
$[e,f]=h$. This is the real Cayley triple convention with
the sign of the negative root vector adjusted to our bracket
convention, cf.\ \cite{Cayley}. For $h=0$ take the zero triple.

Otherwise choose real bases and on $\mathfrak d(2)$ form
\[
  \Delta(x)=\prod_{j>0}
   \det\big((\operatorname{ad}x)^j:
                \mathfrak d(-j)\to\mathfrak d(j)\big)^j ,
   \qquad n=\sum_{j>0}j^2\dim\mathfrak d(j).
\]
This real polynomial is nonzero since every factor is nonzero
at a complex triple of characteristic $h$. It is homogeneous
of degree $n$. In the metric $(x,y)=-B_0(x,\theta y)$ maximize
$|\Delta|$ on the real sphere $(x,x)=n$. At a maximum $e$,
tangential differentiation and homogeneity give
$d\log|\Delta|_e(v)=(e,v)$. For $X\in\mathfrak d(0)$ the
transformation law of the determinants gives
\[
\begin{split}
 B_0(X,[e,-\theta e])&=(e,[X,e])\\
 &=2\sum_{j>0} j\,\Tr(\operatorname{ad}X|_{\mathfrak d(j)})
   =B_0(X,h).
\end{split}
\]
Here degrees $j,-j$ are dual. The powers $j$ in the product
are precisely what gives the Killing pairing with $h$.
Nondegeneracy in degree zero proves $[e,-\theta e]=h$.

The Chevalley involution is inner since $-1\in W_G$. Take a
representative $n_G$ inverting $T$. Multiplying a longest
representative by a torus element allows one to prescribe the
simple-root signs without changing its square $z_G$. Let $n_h$
be the image of $\left(\begin{smallmatrix}0&1\\-1&0\end{smallmatrix}\right)$
in the triple group. Thus $n_h^2=h(-1)$. The two representatives act identically
on the triple. Hence
\[
 b=n_Gn_h^{-1}\in F,\qquad b|_S=-1,\qquad b^2=z_Gh(-1).
\]
Indeed, $n_h$ commutes with $S$ and $b$ commutes with the triple
group. Start with $\dot w^{-1}b$ and multiply by an element
of $S$ to obtain a pinned lift $c$. Now $\dot w c$ differs
from $b$ by an element of $S$, so its square is unchanged.
Since $c$ fixes the Tits lift $\dot w$ and $\dot w^2=z_K$,
we get \eqref{eq:single-square}.

Finally $Z^2=1$, as inversion on $T$ fixes $Z$ pointwise.
The cocharacter $2\rho_K^\vee$ is $u$-invariant, so
$z_K\in(S^u)^\circ$. By \cref{prop:equal-order} we must test
$b^2\in(S^u)^\circ$. Since $u$ inverts $Z(K)^\circ$, this
connected fixed torus is the image of the fixed maximal torus
of $K_{\rm der,sc}$. This follows by taking invariants on
Lie algebras of the product cover. A lift of $b^2$ there
is central, and $u=-w$ inverts the center. Hence it has square
one. Thus it equals $\lambda(-1)$ for a cocharacter in the
coroot lattice of $K$. Projecting to $S$ gives
\eqref{eq:opposition-period}, since $h(-1)=(-h)(-1)$.

Conversely, assume \eqref{eq:opposition-period}. Then
$b^2=\lambda(-1)$ for some $\lambda\in Q_K^\vee$, so in particular
$b^2\in K_{\rm der}$. It centralizes $K$ by its expression
$z_Gh(-1)$. The lift given by $\lambda(-1)$ in $K_{\rm der,sc}$
is central, since its commutators lie in a finite kernel and the
group is connected. Its square is one, so $u$ fixes it. The fixed
maximal torus upstairs is connected, proving the converse.
\end{proof}

When there is a kernel in \eqref{eq:levi-actions}, the action on
$S$ need not specify the component constructed in the proof.
The following test works with a prescribed component.

\subsection{A determinant test on a single weight}

\begin{lemma}[Odd weight multiplicity]\label{lem:pinned-square-form}
For an involution in $\bar A_e$ with pinned lift $c$, action $u$, and coefficient group $B=Z(K)Z$ as in \eqref{eq:tate-square}, let $V$ be an irreducible self-dual $G$-module with invariant
form of sign $\epsilon_V$. In the $j$th multiplicity space
of \eqref{eq:root-restriction}, suppose an $S$-weight
$\lambda$ has odd multiplicity and $(wu)^*\lambda=-\lambda$.
Denote by $\bar\lambda$ the corresponding character of $B$,
using the central character of $V$ on $Z$. Then
\[
          \bar\lambda(c^2)=
             \epsilon_V(-1)^j\lambda(z_K)^{-1}.
\]
In particular $\bar\lambda$ gives a test in \eqref{eq:tate-square}.
\end{lemma}
\begin{proof}
The multiplicity space has a nondegenerate form of sign
$\delta=\epsilon_V(-1)^j$ since $V_j$ has sign $(-1)^j$.
The Tits lift $\dot w$ is fixed by pinned automorphisms, and
$\dot w^2=z_K$. Hence $b=\dot w c$ satisfies $b^2=z_Kc^2$.
It interchanges the opposite weight spaces. On the
$\lambda$-space $U$ write $t$ for the scalar of $b^2$.
The form $D(x,y)=(x,by)$ on $U$ is nondegenerate and satisfies
\[
                  D(y,x)=\delta\,t^{-1}D(x,y).
\]
Transposition twice gives $(\delta/t)^2=1$. Taking determinants
gives $(\delta/t)^{\dim U}=1$, whence $t=\delta$.
The Weyl group acts trivially on $Z(K)$ and a self-dual central
character has square one. This proves the kernel condition.
\end{proof}

The Tits square follows by pairing a reduced word with its reverse.
The factors are the coroots of the inversion set evaluated at $-1$.
The same argument on the highest weight line gives
$\epsilon_V=\chi_V(z_G)$ for the central character $\chi_V$.
See \cite[Lemmas~5.1 and 5.2]{Adams}. The degree contributes
the scalar of $h(-1)$. If the source labels on $I$
are all even, $h(-1)\in Z(L)=S Z$ and it centralizes $K$. The
expression $z_*$ in \eqref{eq:single-square} therefore belongs
to $B^u$ for every prescribed involution, including those
outside \cref{thm:opposition}. Every character in the lemma takes the same
value on $c^2$ and $z_*$. Whenever the tests span the second
space of \eqref{eq:tate-square}, one can therefore choose the
pinned lift with $c^2=z_*$.

We use the order test in \cref{sec:cyclic} and the explicit lift of
opposition in \cref{sec:exceptional}. The square of a component representative
enters the description of the group. We turn next to its effect on point
multipliers.

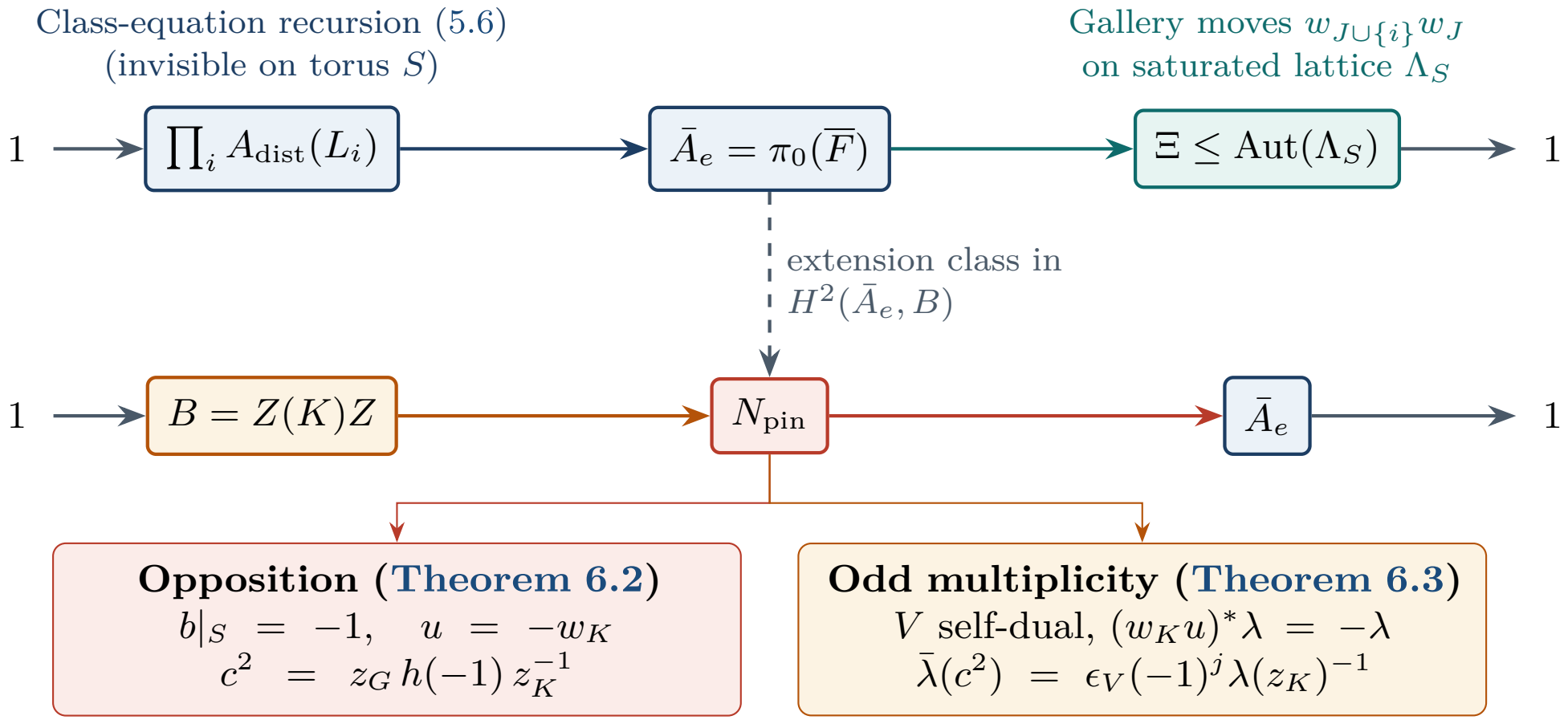
\begin{figure}[!htbp]
\centering
\begin{tikzpicture}[font=\footnotesize, >=Stealth]
  \node[rounded corners=2pt,draw=figNavy,fill=figIce,thick,inner sep=4.5pt] (K1) at (0,2.2) {$\prod_i A_{\rm dist}(L_i)$};
  \node[rounded corners=2pt,draw=figNavy,fill=figIce,thick,inner sep=4.5pt] (A1) at (4.1,2.2) {$\bar A_e=\pi_0(\bF)$};
  \node[rounded corners=2pt,draw=figTeal,fill=figMint,thick,inner sep=4.5pt] (X1) at (8.2,2.2) {$\Xi\le\operatorname{Aut}(\Lambda_S)$};
  \node at (-2.1,2.2) {$1$};
  \node at (10.55,2.2) {$1$};
  \draw[->,thick,figSlate] (-1.8,2.2) -- (K1);
  \draw[->,thick,figNavy] (K1) -- (A1);
  \draw[->,thick,figTeal] (A1) -- (X1);
  \draw[->,thick,figSlate] (X1) -- (10.25,2.2);

  \node[align=center,figNavy,font=\scriptsize] at (0,3.05) {Class-equation recursion \eqref{eq:class-recursion}\\(invisible on torus $S$)};
  \node[align=center,figTeal,font=\scriptsize] at (8.2,3.05) {Gallery moves $w_{J\cup\{i\}}w_J$\\on saturated lattice $\Lambda_S$};

  \node[rounded corners=2pt,draw=figAmber,fill=figSand,thick,inner sep=4.5pt] (B2) at (0,0) {$B = Z(K)Z$};
  \node[rounded corners=2pt,draw=figCoral,fill=figRose,thick,inner sep=4.5pt] (N2) at (4.1,0) {$N_{\rm pin}$};
  \node[rounded corners=2pt,draw=figNavy,fill=figIce,thick,inner sep=4.5pt] (A2) at (8.2,0) {$\bar A_e$};
  \node at (-2.1,0) {$1$};
  \node at (10.55,0) {$1$};
  \draw[->,thick,figSlate] (-1.8,0) -- (B2);
  \draw[->,thick,figAmber] (B2) -- (N2);
  \draw[->,thick,figCoral] (N2) -- (A2);
  \draw[->,thick,figSlate] (A2) -- (10.25,0);

  \draw[->,dashed,thick,figSlate] (A1) -- node[right,font=\scriptsize,align=left] {extension class in\\$H^2(\bar A_e,B)$} (N2);

  \node[rounded corners=3pt,draw=figCoral,fill=figRose,align=center,inner sep=4.5pt,text width=5.35cm] (t1) at (1.03,-1.76)
    {\textbf{Opposition (\cref{thm:opposition})}\\$b|_S=-1,\quad u=-w_K$\\$c^2=z_G\,h(-1)\,z_K^{-1}$};
  \node[rounded corners=3pt,draw=figAmber,fill=figSand,align=center,inner sep=4.5pt,text width=5.35cm] (t2) at (7.17,-1.76)
    {\textbf{Odd multiplicity (\cref{lem:pinned-square-form})}\\$V$ self-dual, $(w_Ku)^*\lambda=-\lambda$\\$\bar\lambda(c^2)=\epsilon_V(-1)^j\lambda(z_K)^{-1}$};
  \draw[->,figCoral] (N2.south) -- ++(0,-0.40) -| (t1.north);
  \draw[->,figAmber] (N2.south) -- ++(0,-0.40) -| (t2.north);
\end{tikzpicture}
\caption{Reconstruction of the marked triple centralizer from the weighted Dynkin diagram
(\cref{sec:source,sec:pinned-squares}). The first row describes $\bar A_e$
in terms of its image $\Xi$ on the torus and the finite kernel. The second
row gives the pinned extension $N_{\rm pin}$. The two tests below use
opposition and odd multiplicities to study the squares of pinned lifts.}
\label{fig:triple-pinned}
\end{figure}

\Cref{fig:triple-pinned} summarizes the two steps in the reconstruction of the marked triple centralizer in \cref{sec:source,sec:pinned-squares}.

\section{Periods and extensions of point stabilizers}
\label{sec:general-lifting}

Every point stabilizer contains the identity component. The remaining
components can contribute additional multipliers. We compute these
for any complex reductive $F$ with $K=F^\circ$ and $A=F/K$.

Let $\mathcal E_D(F)$ denote the group of algebraic central extensions by
a finite diagonalizable group $D$, up to equivalence fixing
both ends. Write $\Malg(F)$ for the analogous group with kernel $\Gm$.
In both groups the operation is Baer sum. A projective representation lifts
exactly when the pullback of $\GL(V)\to\PGL(V)$ has zero
class in $\Malg(F)$.

\subsection{Two coefficient groups}

For a maximal torus $T$ of $K$ put
\[
      L_K=X_*(T)/Q_K^\vee,\qquad
      L_A=L_K/\langle a l-l:a\in A,\ l\in L_K\rangle .
\]
Conjugation gives the indicated action since the Weyl group acts
trivially on periods. For $B\le A$ we write $L_B$ for the
coinvariants of the same $L_K$ under $B$. The analytic universal
cover
\[
       \widetilde K=K_{\rm der,sc}\times\operatorname{Lie}Z(K)^\circ
\]
has kernel $L_K$. Indeed, the cocharacters on the semisimple
factor upstairs are the coroots and the vector factor has no
periods. We use exponential coordinates of period one. The
extensions produced below are algebraic. In group cohomology
we write $D$ for its complex points with trivial action.

\begin{proposition}\label{prop:connected-lifting}
If $K$ is connected and reductive, then
\[
 \mathcal E_D(K)=\Hom(L_K,D),\qquad
 \Malg(K)=\Hom((L_K)_{\rm tors},\C^\times)
        =X^*(\ker(K_{\rm der,sc}\to K_{\rm der})).
\]
\end{proposition}

\begin{theorem}[Split components]\label{thm:split-period}
For $F=K\rtimes A$ the specified section gives isomorphisms
\begin{align}
 \mathcal E_D(F)&\simeq H^2(A,D)\oplus\Hom(L_A,D),
                  \label{eq:split-finite}\\
 \Malg(F)&\simeq H^2(A,\C^\times)\oplus
                \Hom((L_A)_{\rm tors},\C^\times).
                  \label{eq:split-multipliers}
\end{align}
On $K\rtimes B$, $B\le A$, restrict the first entry to $B$
and the second along $L_B\to L_A$, on torsion in the scalar
formula.
\end{theorem}
\begin{proof}[Proof of \cref{prop:connected-lifting,thm:split-period}]
A finite central extension of $K$ is generated by its identity
component and the kernel. This connected cover corresponds to
an intermediate cocharacter lattice of finite index containing
the coroots. Its kernel maps into $D$. Equivalently a homomorphism
$\eta:L_K\to D$ gives
\begin{equation}\label{eq:period-model}
       K_\eta=(\widetilde K\times D)/
             \{(l,\eta(l)^{-1}):l\in L_K\}.
\end{equation}
To see that the extension is algebraic, first take the connected cover
whose lattice is the inverse image of $\ker\eta$, then take a finite
central quotient.

Saturating $Q_K^\vee$ in $X_*(T)$ gives the cocharacters
of $T\cap K_{\rm der}$. Thus $(L_K)_{\rm tors}$ is the kernel
of the simply connected derived cover. We now
compute the two extension groups simultaneously, allowing
$A=1$ throughout.

For finite coefficients, the period character on $K$ must be invariant.
Conversely, an invariant character $\eta$ permits
the action of $A$ on $\widetilde K$ to descend to
\eqref{eq:period-model}. The lift fixing $D$ is unique,
since $\Hom(K,D)=0$. Take the semidirect product. The only
remaining data are the products of lifts of the section in
its inverse image. They give precisely the extension of
$A$ in \eqref{eq:split-finite}. Compare the topological
lifting argument with discrete kernel in
\cite[Proposition~3.10]{JJS}.

For any $F$ a scalar extension is affine, being a $\Gm$-torsor
over an affine group. Take a representation of central weight
one as in \cref{sec:conventions}. Its determinant kernel gives a
$\mu_n$-extension recovering the original by pushout, where
$n$ is the dimension. This pushout splits exactly for the
$n$th-root extensions of characters of $F$. Indeed, a splitting
gives a character upstairs restricting to the identity on
$\mu_n$, whose $n$th power descends. Conversely the tautological
root gives such a character.

For a semidirect product $F=K\rtimes A$, we have
$X^*(F)\cong X^*(K)^A\times X^*(A)$, where $X^*(K)^A\cong\Hom(L_A,\Z)$.
Given $\chi\in\Hom(L_A,\Z)$ and $n\ge 1$, the $n$-th root construction
produces the character $l\mapsto\exp(2\pi i\chi(l)/n)$; as $n$ varies,
these yield precisely all finite-order characters of $L_A$ vanishing on
$(L_A)_{\rm tors}$.  Since every character of $(L_A)_{\rm tors}$ extends
to $L_A$ with finite image, and the same determinant-and-root argument
on the factor $A$ accounts for $H^2(A,\C^\times)$, we obtain
\eqref{eq:split-multipliers} together with the restriction rule.
\end{proof}

The order of operations in \eqref{eq:split-multipliers} matters.
A one-dimensional torus has no torsion periods, but inversion
creates a period of order two in the coinvariants. Several
such factors can contribute independently even when inverted
by the same component.

The splitting in \cref{thm:split-period} need not preserve
a pinning. Its choice matters for the first entry. If a second
section is $s'(a)=r_a s(a)$, choose lifts $\tilde r_a$ to
$\widetilde K$. With the action defined by $s$ the factors
\[
      \ell(a,b)=\tilde r_a\,a(\tilde r_b)\,\tilde r_{ab}^{-1}
\]
belong to $L_K$. They are a two-cocycle since $r$ is a crossed
homomorphism. In \eqref{eq:period-model} the component cocycle
is multiplied by $\eta(\ell(a,b))$ and the period character
is unchanged. This also computes the change for scalar classes
by taking a finite reduction. In particular conjugate sections
give the same classes, as one may then choose $\tilde r_a$
to be a coboundary.

\subsection{The relation for a nonsplit group}

Choose pinned representatives $n_a$ with $n_1=1$. Their
actions $\theta_a$ on $K$ form a group action and
$z_{a,b}=n_an_bn_{ab}^{-1}\in Z(K)$ is a two-cocycle. Choose
central lifts $\tilde z_{a,b}\in\widetilde K$. They are central
because their commutators with a connected group take values
in a discrete kernel. The three-cocycle
\[
 \tau(a,b,c)=
 \theta_a(\tilde z_{b,c})\,\tilde z_{a,bc}\,
                    \tilde z_{ab,c}^{-1}\tilde z_{a,b}^{-1}
          \in L_K
\]
is the Taylor obstruction in pinned coordinates
\cite[Theorem~3.1 and the preceding construction]{RVW}.
Changing the lifts adds a coboundary. Changing the pinned
section modifies $z$ by a central coboundary, which can itself
be lifted before taking the differential.

\begin{theorem}\label{thm:period-obstruction}
For arbitrary $F$ put
$\operatorname{tr}(\chi)=[\chi(z_{a,b})]$ for $\chi\in X^*(K)^A$.
There are exact sequences
\begin{gather}
 0\longrightarrow H^2(A,D)\longrightarrow\mathcal E_D(F)
       \longrightarrow\Hom(L_A,D)\xrightarrow{o_D} H^3(A,D),
       \label{eq:period-finite}\\
 0\longrightarrow \frac{H^2(A,\C^\times)}{\operatorname{tr}X^*(K)^A}
    \longrightarrow\Malg(F)
    \longrightarrow\Hom((L_A)_{\rm tors},\C^\times)
    \xrightarrow{o}H^3(A,\C^\times).
       \label{eq:period-scalar}
\end{gather}
In each sequence the last map evaluates the period character on $\tau$.
For scalar coefficients, first extend the character to $L_A$ so that its
image is finite.
\end{theorem}
\begin{proof}
For finite $D$, over $K$ take \eqref{eq:period-model}. The
conjugation actions lift uniquely as in \cref{thm:split-period}.
The factors multiplying the component representatives must
be $[\tilde z_{a,b},v_{a,b}]$ with $v_{a,b}\in D$. Associativity
is exactly $\delta v=(\eta\tau)^{-1}$. Conversely such a
cochain defines multiplication on the finite disjoint union
of copies of $K_\eta$ by the lifted actions and these factors.
The maps are algebraic by the lattice construction of the covers.
For trivial period the remaining datum is just the class of
$v$. This proves \eqref{eq:period-finite}.

Pass to the direct limit over all roots of unity. In positive
degrees their cohomology for the finite group $A$ agrees with
that of $\C^\times$ since $\C^\times/\mu_\infty$ is uniquely
divisible and the action is trivial. The determinant and root
argument in \cref{thm:split-period} shows that the restriction
of the period character to torsion is well defined on scalar
classes. Two finite reductions of one class can be compared over
a common $\mu_n$. Their difference comes from a character of $F$
and vanishes on torsion.

A finite character on $L_A$ trivial on torsion extends on
$\widetilde K$ to the exponential of an invariant rational
linear form on the central vector factor. Indeed, it is the
exponential of an integral functional on $L_A$ divided by some
integer, and $\Hom(L_K,\Z)=X^*(K)$. Consequently it sends $\tau$
to a coboundary, by applying the exponential to $\tilde z$.
Thus $o$ is well defined. Its kernel is the image in
\eqref{eq:period-scalar}, by the finite case after enlarging
the group of roots of unity.

Finally, when the period character vanishes on torsion, the
same invariant exponential cancels the periods of the scalar
extension over $K$ and gives an $F$-equivariant splitting there.
The rational functional becomes integral on a finite torus
cover and the corrected splitting descends from it, proving
algebraicity. The remaining extension is inflated from $A$.
Changing the splitting by an invariant character of $K$ changes
the scalar cocycle by the corresponding transgression. This
proves exactness at the first two terms of \eqref{eq:period-scalar}.
\end{proof}

\begin{corollary}\label{prop:disconnected-lifting}
Suppose that the derived group of $K$ is simply connected.
If $H^1(A,X^*(K))=0$ and $H^2(A,\C^\times)=0$, every
algebraic projective representation of $F$ lifts.
\end{corollary}
\begin{proof}
Now $L_K$ is free. Apply $\Hom(L_K,-)$ to
$0\to\Z\to\Q\to\Q/\Z\to0$ and take invariants. Averaging over
$A$ identifies $H^1(A,X^*(K))$ with the character group of
$(L_A)_{\rm tors}$. Use \eqref{eq:period-scalar}.
\end{proof}

\begin{corollary}\label{cor:cyclic-lifting}
Let $F$ be reductive, let $A=F/F^\circ$ be cyclic, and suppose that
$(F^\circ)_{\rm der}$ is simply connected.  If $X^*(F^\circ)$ is a
direct summand of a permutation $A$-lattice, then every projective
point action of every finite $F$-set lifts on its actual
stabilizer.  Moreover the ordinary permutation character determines
the finite $F$-set.
\end{corollary}

\begin{proof}
The stabilizers are the inverse images $F_B$ of subgroups $B\leq A$.
Restriction preserves the permutation-lattice direct-summand
condition.  Shapiro's lemma gives $H^1(B,X^*(F^\circ))=0$, while
$H^2(B,\C^\times)=0$ for a cyclic group.  Apply
\cref{prop:disconnected-lifting}.  If $g_B$ generates $B$,
then $\chi_Y(g_B)=|Y^B|$.  Writing $n_L$ for the number of $A/L$
orbits gives the triangular integer system
\[
 \chi_Y(g_B)=\sum_{L\supseteq B}[A:L]n_L.
\]
Its diagonal entries are nonzero, so it determines all $n_L$.
For $A=C_2$ and $\chi_Y=t\mathbf1+s\operatorname{sgn}$ this reads
$Y=(t-s)[C_2/C_2]\sqcup s[C_2/1]$.
\end{proof}

\subsection{Squares on elementary abelian subgroups}
\label{subsec:quadratic}

When the components form an elementary abelian two-group, the two
entries of \eqref{eq:split-finite} can both be computed on tori,
even if the finite subgroup under study lies in no common torus.

\begin{proposition}\label{prop:squares-polar}
Let $\widehat J\to J$ be a central isogeny of connected complex
reductive groups with kernel $D$. Write
$\widehat\Lambda\subset\Lambda$ for the cocharacter lattices
of corresponding maximal tori. Identify $D$ with
$\Lambda/\widehat\Lambda$ by lifting loops. For each element
$s$ of an elementary abelian two-subgroup $P$ of $J$, conjugate
$s$ into the torus and write it as $\lambda_s(-1)$. The square
of a lift has class
\[
                  q(s)=\lambda_s\bmod(\widehat\Lambda+2\Lambda)
                         \quad\text{in }D/2D .
\]
If $2D=0$, then $q$ is the actual square and its polarization
\begin{equation}\label{eq:square-polar}
          b(s,t)=q(s+t)-q(s)-q(t)
\end{equation}
is the commutator of lifts, in additive notation. The full
extension of $P$ by $D$ is determined by $q$.
\end{proposition}
\begin{proof}
Lift the point in torus coordinates by $\lambda_s/2$.
Squaring gives the asserted period. A different lift adds an
element of $2D$ and a change of positive system has no effect
since the Weyl group acts trivially modulo the coroot lattice.
When $2D=0$, expand the square of a product. Centrality gives
bilinearity of the commutator. Lifts of an ordered basis,
with these squares and commutators, give a presentation since
every element has a unique ordered word with exponents zero
or one, times an element of $D$.

Conversely a quadratic form $\sum_i q_i x_i+
\sum_{i<j} b_{ij}x_i x_j$ gives the cocycle
$\sum_i q_i x_i y_i+\sum_{i<j}b_{ij}x_i y_j$.
This is the usual description of elementary abelian central
extensions by quadratic maps, cf.\ \cite{PY}.
\end{proof}

In particular $\mathcal E_{\mu_2}(K\rtimes P)$ is the direct
sum of the characters $L_P\to\mu_2$ and the quadratic forms on
$P$. A simultaneous section of the restricted finite extension
exists exactly when its quadratic form vanishes. In a scalar
extension the basis lifts may be rescaled independently to
have square one. The finite datum then reduces to the alternating
form $b$. On the period group, changing coefficients restricts the character to
the torsion subgroup. Both changes matter in
\cref{sec:rows}.

For a larger kernel, polarization need only give the reduction
of the commutator modulo $2D$. One may still compute a commuting
pair directly. Put $s=\exp(2\pi i x)$ in a maximal torus and
let $t$ centralize $s$. Multiply $t$ by an element of
$C_J(s)^\circ$ so that it normalizes that torus, using conjugacy
of maximal tori there. If its Weyl element is $w$, then
\[
                   [\widehat t,\widehat s]
                        =wx-x\bmod\widehat\Lambda.
\]
Indeed, the correction has trivial commutator with a lift of $s$
by connectedness. For this reason we retain a marked lift of the scalar in even orthogonal
dimension.

\section{The center and the translation lattice}\label{sec:central}

\subsection{Two conditions on central characters}

Let $F$ act on a semisimple algebra through $F/Z$ for a finite
central subgroup $Z$.  In the canonical pullback in
\cref{thm:universal-semisimple-cover} the element $(z,1)$ is a
specified central lift of $z$. It acts trivially on each $V_x$.
In the model of \cref{hyp:model} this is the splitting coming from
the action of $\bF$ on $S_e$.
Consequently the degree of $U_{xy}$ is its character on these
lifts. If we choose linearizations of the point modules with central characters
$\zeta_x$, the degree is given by
\begin{equation}\label{eq:exceptional-central-degree}
       \deg(x,U,y)=\kappa_Z(U)+\zeta_x-\zeta_y .
\end{equation}
Here $\kappa_Z$ denotes the character of the indicated central
subgroup. This follows by acting on $V_x\otimes U\otimes V_y^*$.
If the two linearizations change by characters $\nu_x,\nu_y$,
the coefficient changes by $\nu_x^{-1}\nu_y$ on the common
stabilizer. Hence the total character is unchanged, and the two
middle characters cancel in a convolution.

Suppose an auxiliary cover $q:\widehat F\to F$ with finite kernel
$D$ is used, with point characters $\varphi_x$ on
$\widehat Z=q^{-1}Z$. In the central case a coefficient is
allowed precisely when
\begin{equation}\label{eq:internal-descent}
           \kappa_D(U)=\varphi_y|_D-\varphi_x|_D .
\end{equation}
For an allowed coefficient,
$\kappa_{\widehat Z}(U)+\varphi_x-\varphi_y$ descends to the
original degree on $Z$. If the kernel is only normal abelian, the
same statement on $D$ uses the character at the given pair and
its conjugates along the pair orbit. The degree is then read on
the descended bimodule. Condition \eqref{eq:internal-descent} is
needed even when $Z=1$.

\begin{proposition}[Restriction of the lattice]\label{prop:lattice}
Let $Z_L$ be the annihilator of $L/Q_G$ in $Z(G)$.  The sum of
the homogeneous parts with degrees in $L/Q_G$ is the based ring
of $(F/Z_L)$-equivariant $S_e$-bimodules. It is the based ring
of a single two-sided cell of $W_L$.
\end{proposition}
\begin{proof}
An equivariant bimodule factors through $F/Z_L$ if and only if
$Z_L$ acts trivially. This gives the first assertion since the
algebra itself is trivial on the center. On the Hecke side the constants
of the indicated basis are unchanged by restriction, as shown in
\cref{sec:conventions}. A two-sided cell in $W_L$ is contained in
one extended cell. Hence its intersection with the extended
summand is a union of two-sided summands for $W_L$. The kernel
description for $F/Z_L$ and \cref{cor:cells} show that this
union is a single summand. It is nonempty since it contains the
unit summands.
\end{proof}

\subsection{Length-zero elements transport stabilizer extensions}
\label{sec:length-zero-transport}

For a character $\chi$ of $Z$ write $\delta\chi$ for the pushout
of $F\to\bF$ by $\chi$. In the next result the multipliers
$\bar\alpha_y$ are on the stabilizers in $\bF$. Their pullbacks
forget some of the original data.

\begin{theorem}\label{thm:length-zero-decorated-transport}
For every $\chi\in X^*(Z(G))$ there is an $\bF$-equivariant
permutation $\phi_\chi$ of $Y_e$ satisfying
\[
       \bF_{\phi_\chi(y)}=\bF_y,\qquad
       \bar\alpha_{\phi_\chi(y)}
             =\bar\alpha_y+(\delta\chi)|_{\bF_y}.
\]
The same conclusion holds for any intermediate central cover of
the effective group, using the characters of its kernel.
\end{theorem}
\begin{proof}
Choose $\omega\in\Omega$ of degree $\chi$. On a two-sided
summand let $U_\omega$ be the sum of $t_{\omega d}$ over its
distinguished involutions.  Left or right translation by $\omega$
preserves the extended two-sided cell, and
\[
           U_\omega t_x=t_{\omega x},\qquad
           U_\omega U_{\omega^{-1}}=1_{\mathbf c}.
\]
Indeed, the structure constants with first index $\omega d$ are
obtained from those with first index $d$ by translating the output.
In the second equality one sums the first over $x=\omega^{-1}d$.
By \eqref{eq:actual-algebra}, $U_\omega$ is represented by an
invertible equivariant bimodule of degree $\chi$. After forgetting
equivariance, the matrix of its coefficient dimensions and that
of its inverse are nonnegative integral matrices inverse to one
another. Such matrices are permutation matrices. Thus the kernel
is supported on the graph $(\phi_\chi(y),y)$, with a line as
coefficient. Equivariance gives the asserted stabilizer identity.

Put $x=\phi_\chi(y)$.  Tensoring a module at $y$ with the
invertible bimodule transports its implementing extension.
On the fiber product over $\bF_y$ of this extension and $F_y$,
the scalar pair $(a,z)\in\Gm\times Z$ acts on the transported
module as $a\chi(z)$. Pushing out by this character gives exactly
$\bar\alpha_y+(\delta\chi)|_{\bF_y}$. This argument uses the
actual line in the kernel, so no section of an algebraic central
extension is required. Characters of a subgroup of $Z(G)$ extend
to $Z(G)$, which gives the intermediate assertion.
\end{proof}

The preceding proof uses a homogeneous positive unit with
positive inverse in each degree. In particular it does not require a choice of coherent
lifts of every point. When a lift to the original stabilizer
exists, its central character is well defined modulo restrictions
of ordinary characters of that stabilizer. The next result records
the further identification forced by a change of base point.

\subsection{Descent fibers and the normalizer quotient}\label{subsec:descent}

For a finite central quotient $H\to H/Z$, a scalar extension
of $H$ descends precisely when the inverse image of $Z$ is
central. Indeed, a pullback has a central splitting over $Z$.
Conversely, in a central inverse image one can rescale lifts
of cyclic generators to have the required orders, then quotient
by the resulting splitting. The next theorem counts the choices.

\begin{theorem}\label{thm:cd-torsor}
Let $q:F\to\bF$ have finite central kernel $Z$.  Fix a
stabilizer $\overline H\subset\bF$, put
$H=q^{-1}(\overline H)$, and fix a class $\alpha\in \Malg(H)$ which
occurs as the pullback of a class on $\overline H$.  Set
\[
 C_H=X^*(Z)/\operatorname{res}_Z X^*(H),\qquad
 \mathcal D_\alpha=(q^*)^{-1}(\alpha)\subset \Malg(\overline H).
\]
Then $\mathcal D_\alpha$ is a torsor under $C_H$.  Let $\mathcal N_\alpha$
be the subgroup of $N_{\bF}(\overline H)$ preserving the
pullback class $\alpha$.  Its action on $\mathcal D_\alpha$ consists
of translations by a canonically defined subgroup $L_\alpha\subset C_H$.
The distinct decorated $\bF$-orbit types over the given
decorated $F$-orbit type form a torsor under $C_H/L_\alpha$.

Suppose moreover that $Y\simeq Y\otimes\delta\chi$ for every
$\chi\in X^*(Z)$.  If the multiplicity of the given pullback
decorated orbit type in $Y|_F$ is $N_\alpha$, then every one of its
descended decorated orbit types has multiplicity
\begin{equation}\label{eq:cd-balanced-multiplicity}
 \frac{N_\alpha}{d_\alpha},\qquad
 d_\alpha=|C_H/L_\alpha|.
\end{equation}
In particular, this is a nonnegative integer.
\end{theorem}

\begin{proof}
The exact sequence needed here is
\[
 X^*(H)\longrightarrow X^*(Z)\xrightarrow{\delta}
 \Malg(\overline H)\xrightarrow{q^*}\Malg(H).
\]
To check exactness directly, let a central extension of
$\overline H$ split after pullback to $H$.  A splitting restricted
to $Z$ is a scalar character.  Taking the quotient of the trivial
extension of $H$ by its graph reconstructs the original extension
as the corresponding pushout of $H\to\overline H$.  Changing the
splitting changes this character by the restriction of a character
of $H$.  Conversely every such pushout becomes split after
pullback.  Subtracting one chosen descent of $\alpha$ proves the
torsor assertion.

Conjugation by a lift of an element of $\mathcal N_\alpha$ is the identity
on the central subgroup $Z$.  Thus it acts trivially on $C_H$ and
commutes with its simply transitive action on $\mathcal D_\alpha$.
It therefore acts by translation, and the translation element is independent
of the choice of origin on the torsor. The image
of the resulting homomorphism is $L_\alpha$.  A transitive decorated orbit determines the extension at the base point
only up to this normalizer action. This proves the assertion about $C_H/L_\alpha$.

Because the global twist symmetries act transitively on these orbit
types via the surjection $X^*(Z)\to C_H/L_\alpha$, all of them occur
with the same multiplicity.  Moreover, pullback preserves the underlying
ordinary orbit, so their multiplicities sum to $N_\alpha$, yielding
\eqref{eq:cd-balanced-multiplicity} (note that divisibility of $N_\alpha$
by $|C_H|$ is neither required nor true in general).
\end{proof}

We can compute the normalizer action explicitly.
Choose an extension $E_\alpha$ of $H$ and a central homomorphic lift
$s:Z\to E_\alpha$ defining one descent.  For $n\in\mathcal N_\alpha$,
choose an extension isomorphism $\phi_n$ over conjugation by a lift
of $n$.  The ratio
\[
       z\longmapsto\phi_n(s(z))s(z)^{-1}
\]
is a character of $Z$. Its class modulo
$\operatorname{res}_Z X^*(H)$ is the translation element for pullback
along conjugation by $n$. Indeed, with this convention the
new splitting is $\phi_n^{-1}s$, which changes the quotient
extension by the pushout of the displayed ratio. Forward
transport changes its sign and gives the same subgroup $L_\alpha$.
A different choice of $\phi_n$ changes the ratio by a restricted character,
so the resulting class is well defined and can be computed in finitely many steps.  For $Z=C_4$ the value on a
generator determines the value on its square.  For $Z=C_2^2$ the two lifts must satisfy the commutator and square relations simultaneously.
Choosing the characters independently would lose this information.

\begin{figure}[!htbp]
\centering
\begin{tikzpicture}[font=\footnotesize, >=Stealth]
  \draw[rounded corners=4pt,draw=figNavy,fill=figIce,thick] (0,0) rectangle (7.45,4.05);
  \node[text=figNavy,font=\footnotesize\bfseries,anchor=center] at (3.725,3.7) {Descent fiber $\mathcal D_\alpha=(q^*)^{-1}(\alpha)$ \enspace ($C_H$-torsor)};

  \foreach \k/\y/\lab in {1/2.15/$\gamma_1+L_\alpha$, 2/1.25/$\gamma_2+L_\alpha$, 3/0.35/$\gamma_{d_\alpha}+L_\alpha$}{
    \draw[rounded corners=2.5pt,draw=figTeal,fill=figMint,thick] (0.35,\y) rectangle (5.95,\y+0.56);
    \node[text=figTeal,anchor=west] at (0.55,\y+0.28) {\lab};
    \foreach \x in {2.6,3.5,4.4,5.3}{
      \fill[figNavy] (\x,\y+0.28) circle (2pt);
    }
    \draw[->,figAmber,thick] (2.7,\y+0.34) to[bend left=22] (3.4,\y+0.34);
    \draw[->,figAmber,thick] (3.6,\y+0.34) to[bend left=22] (4.3,\y+0.34);
  }
  \node[text=figAmber,font=\scriptsize,align=center] at (3.3,3.12) {$\mathcal N_\alpha$ acts within each coset via $\phi_n(s(z))s(z)^{-1}$};

  \draw[->,very thick,figCoral] (6.15,2.4) to[bend left=28] node[right,figCoral,font=\scriptsize] {$\phi_\chi$} (6.15,1.55);
  \draw[->,very thick,figCoral] (6.15,1.45) to[bend left=28] node[right,figCoral,font=\scriptsize] {$\phi_{\chi'}$} (6.15,0.62);

  \node[rounded corners=3pt,draw=figSlate,fill=white,thick,align=center,
        minimum width=5.35cm,minimum height=4.05cm,inner sep=5pt] at (10.66,2.025)
    {\textbf{Balanced multiplicity}\\[5pt]
     Each coset is one orbit of $\mathcal N_\alpha$.\\[3pt]
     The maps $\phi_\chi$ permute the\\
     $d_\alpha=|C_H/L_\alpha|$ cosets transitively.\\[5pt]
     \textcolor{figNavy}{$N_\alpha/d_\alpha$ orbits per coset}
     \eqref{eq:cd-balanced-multiplicity}};
\end{tikzpicture}
\caption{Partition of the descent fiber $\mathcal D_\alpha=(q^*)^{-1}(\alpha)$ in \cref{thm:length-zero-decorated-transport,thm:cd-torsor}. The normalizer $\mathcal N_\alpha$ acts by translation within each
coset of $L_\alpha$. Length-zero elements act transitively on the
$d_\alpha=|C_H/L_\alpha|$ cosets, so each has multiplicity $N_\alpha/d_\alpha$.}
\label{fig:descent-torsor}
\end{figure}
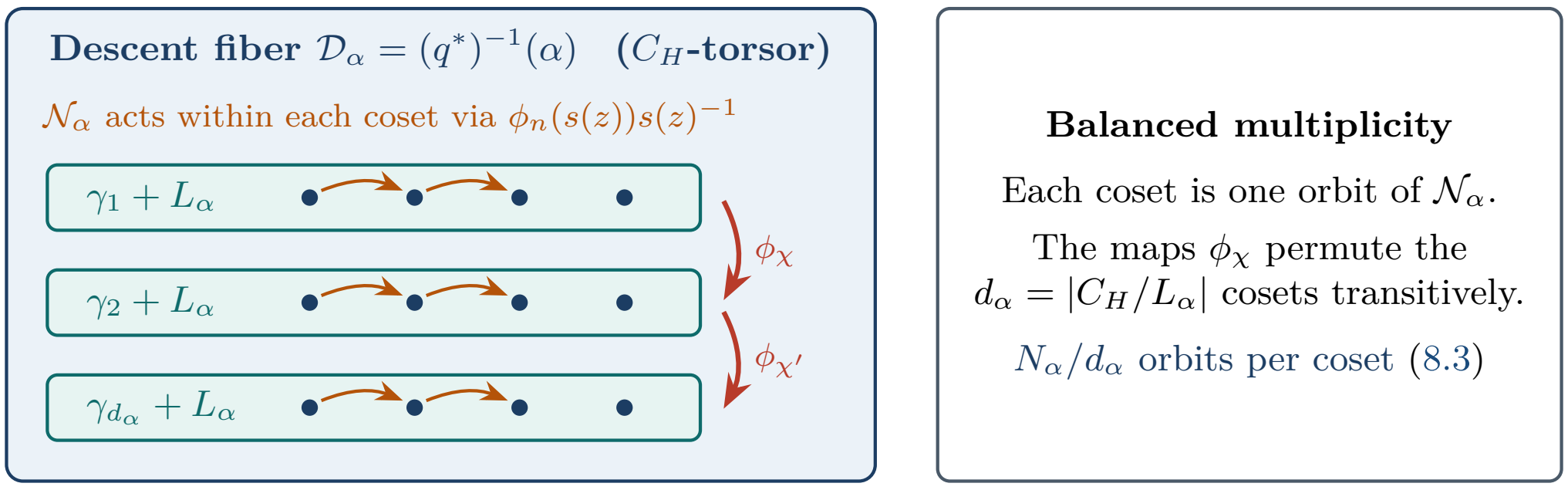

\Cref{fig:descent-torsor} illustrates the partition of the descent fiber $\mathcal D_\alpha$ into normalizer cosets and their permutation by length-zero transport.

\subsection{Which classes descend to a central quotient?}
\label{subsec:central-period}

Before counting descents using \cref{thm:cd-torsor}, we need to decide
whether a descent exists. Let $K=F^\circ$, $A=F/K$,
and let $Z_0\le Z(F)\cap K$ be finite. Retain the period
notation of \cref{sec:general-lifting}. The universal cover
of $K$ also covers $K/Z_0$. Its new period group $L'$ fits
into $0\to L_K\to L'\to Z_0\to0$. For $a\in A$, $z\in Z_0$
choose a lift $\tilde z\in L'$ and put
\begin{equation}\label{eq:central-period}
   \partial_0(a,z)=[a(\tilde z)\tilde z^{-1}]
                            \in (L_A)_{\rm tors}.
\end{equation}
Conjugation on $L'$ is independent of the representative of
$a$ by centrality. Passing to coinvariants makes the expression independent of the lift.
It is additive in each variable and hence takes torsion values.

\begin{theorem}\label{thm:central-period}
Let $J_0$ be the image of $A_{\rm ab}\otimes Z_0$ under
\eqref{eq:central-period}. Then
\[
       J_0=\ker(L_A\longrightarrow L'_A).
\]
A scalar class on $F$ descends to $F/Z_0$ exactly when its
period character in \eqref{eq:period-scalar} annihilates $J_0$.
This test requires no splitting of the component group.
\end{theorem}
\begin{proof}
In forming $L'_A$ the new relations on the old lattice are
precisely the differences of translates of lifts of $Z_0$.
Indeed, $A$ acts trivially on $L'/L_K$, so every such
difference already lies in $L_K$. This proves the kernel
formula. Reduce to an extension with finite kernel as in the proof of \cref{thm:split-period}. In \eqref{eq:period-model} the
commutator of lifts of a representative of $a$ and of $z$
is the period character evaluated at $\partial_0(a,z)$.
This follows from uniqueness of the lifted conjugation
on the finite cover. Since lifts of $z$ commute with the connected group,
annihilating $J_0$ is exactly the centrality condition preceding
\cref{thm:cd-torsor}.
\end{proof}

For a finite coefficient group, we also require a splitting over $Z_0$ itself. For instance, for a double cover
and $Z_0$ of exponent two this requires the squares on $Z_0$
to be trivial. A central subgroup outside $K$ need not be
detected by \eqref{eq:central-period}.

\subsection{A central product with simply connected identity component}

The next proposition treats most of the connected effective
centralizers in type $E_7$ at once. It is stated for an arbitrary
finite abelian center.

\begin{proposition}\label{prop:central-product-normal-form}
Suppose that $F/Z$ is connected and that $K=F^\circ$ is simply connected
and semisimple. The trivial group is allowed. Put $Z_0=K\cap Z$,
with its specified embeddings into $K$ and $Z$, and let
$N=\eul(\cB_e)$. Then
\[
 F=(K\times Z)/\{(a,a^{-1}):a\in Z_0\}.
\]
All points are fixed. Their intrinsic characters are the characters
of $Z_0$, and each character occurs $m=N/|Z_0|$ times.

Index the points by $x=(\alpha,i)$, where
$\alpha\in X^*(Z_0)$ and $1\leq i\leq m$.
On the cover $K\times Z$, a coefficient from
$x=(\alpha,i)$ to $y=(\beta,j)$ is an irreducible representation
$V_\lambda\otimes\xi$ satisfying
\begin{equation}\label{eq:central-product-coefficient}
 \kappa_{Z_0}(V_\lambda)-\xi|_{Z_0}=\beta-\alpha.
\end{equation}
Its original degree is $\xi$. Tensor product in $K$ and addition of
characters of $Z$ give every product. The pure affine ring is the
part with $\xi=0$.
\end{proposition}

\begin{proof}
The image of $F^\circ$ in $F/Z$ is its identity component. Thus $F=KZ$,
and the stated multiplication map has precisely the displayed
kernel. Both $K$ and $Z$ fix every ordinary point.

By \cref{prop:connected-lifting} each point lifts to $K$,
uniquely since $X^*(K)=0$. Its scalar action on $Z_0$ is a
character $\alpha$. Extend $\alpha$ to $Z$ to obtain an action
of $K\times Z$ trivial on the antidiagonal kernel, hence a lift
to $F$. The ambiguity is $X^*(F)=X^*(Z/Z_0)$, so the intrinsic
characters are $X^*(Z_0)$ with equal multiplicities by
\cref{thm:length-zero-decorated-transport}.

For the displayed presentation, choose the
point module on $K\times Z$ to have trivial action of the second
factor. The antidiagonal covering kernel then acts by $\alpha$.
Descent of $P_x\otimes(V_\lambda\otimes\xi)\otimes P_y^*$ is
exactly \eqref{eq:central-product-coefficient}. The specified lift
$(1,z)$ of the ambient center acts trivially on the points, so the
degree is $\xi$. The evaluation at the middle point gives the
asserted products and their associativity.
\end{proof}

If $Z_0=Z=\mu_2$, write $R(K)_0$ and $R(K)_1$ for the two central
character summands. The pure ring in this proposition is
\begin{equation}\label{eq:binary-central-matrix}
 C(K,z;m)=\Mat_m
 \begin{pmatrix}R(K)_0&R(K)_1\\R(K)_1&R(K)_0\end{pmatrix}.
\end{equation}
If $Z_0=1$, the pure ring is $\Mat_N R(K)$ and the
full ring is its tensor product with $\Z[X^*(Z)]$, with the
indicated grading. These two cases must be distinguished even when
their ungraded matrix sizes agree.

For completeness, when $Z_0\ne1$ the full ring of the proposition
cannot be a based graded tensor product of its degree-zero part
with $\Z[X^*(Z)]$. Such a tensor product has an invertible
positive basis element of every degree in each primitive unit corner.
In \eqref{eq:central-product-coefficient}, a positive basis element
invertible in a diagonal corner must have $\dim V_\lambda=1$.
The semisimple group $K$ then forces $V_\lambda$ to be trivial, so
its degree restricts trivially to $Z_0$. This excludes the required
invertible element for any character nontrivial on $Z_0$.

\section{Cyclic components and an integral lattice}\label{sec:cyclic}

Let $K=F^\circ$ and $A=F/K$ for a complex reductive group
$F$. To recover multiplicities, we evaluate a Fourier transform on a finite
quotient of the period group in
\cref{sec:general-lifting}. The power of a component
representative determines the extra relation.

\subsection{The group of possible multipliers}

For a cyclic subgroup $C\le A$ of order $m$, let $F_C$ be its
inverse image. Choose a lift $c$ of a generator so that conjugation by $c$ preserves
a pinning of $K$. Write $\theta=\operatorname{Ad}(c)|_K$,
$z=c^m\in Z(K)^\theta$.  We may choose $c$ to have finite order.
Indeed, some positive power of $z$ lies in the identity component of
$Z(K)^\theta$. Multiplying $c$ by a suitable element of this torus
makes that power trivial.  If $C=1$,
take $c=1$.

Write $\Lambda=X_*(T)$ for the lattice of the pinned torus
and $L_\theta$ for the coinvariants of $L_K=\Lambda/Q_K^\vee$.
Lift $\theta$ to $\widetilde K$ and choose a central lift $\tilde z$
of $z$. Define
\begin{equation}\label{eq:Dcyc}
  d_c=[\theta(\tilde z)\tilde z^{-1}]\in L_\theta,\qquad
  D_C=(L_\theta)_{\rm tors}/\langle d_c\rangle .
\end{equation}
Changing $\tilde z$ adds a coboundary. Multiplication of the $m$
successive translates gives $m d_c=0$. Replacing $c$ by another
lift of the same generator preserving the pinning changes $z$ by
a norm of a central element. A lift of that norm is fixed by
$\theta$. Thus $d_c$ is independent of these choices. In computations
one may lift $z=\exp(2\pi i H)$ and take the class of $\theta H-H$.

\begin{theorem}\label{thm:cyclic-lattice}
There is an isomorphism
\[
                 \Malg(F_C)\simeq \Hom(D_C,\C^\times).
\]
For $C=1$ it is the character description of the kernel of the
simply connected derived cover. In general it includes the obstruction
to a splitting on $K$ being compatible with the component.
\end{theorem}
\begin{proof}
Since $H^2(C,\C^\times)=0$, only the obstruction in
\eqref{eq:period-scalar} remains. Choose a finite period
character $\eta$ extending the torsion character. In
\eqref{eq:period-model} the lift of $c$ must act by the unique
lift of $\theta$ and have $m$th power $[\tilde z,1]$ up to
a central scalar. This power is fixed exactly if $\eta(d_c)=1$.
Conversely, when fixed it gives a consistent power relation
since the lifted action has $m$th power one. This evaluates
the obstruction and proves the formula.
\end{proof}

\begin{corollary}\label{cor:period-order}
The least order of a finite-order representative in $Kc$
is $m\operatorname{ord}(d_c)$. In particular a representative
of order $m$ exists exactly when $d_c=0$.
\end{corollary}
\begin{proof}
There is a natural injection
\[
 \pi_0(T^\theta)\simeq(\Lambda_\theta)_{\rm tors}
                             \hookrightarrow (L_\theta)_{\rm tors}.
\]
For the first map send $\exp(2\pi i H)$ to the class of
$(\theta-1)H$. Its kernel on $T^\theta$ is the exponential of
the invariant subspace, and a torsion class has a representative
in $(\theta-1)\Lambda_\Q$. For the second map, coinvariants
of the coroot lattice are free since $\theta$ permutes its
basis. They inject into $\Lambda_\theta$ by rational exactness,
so the kernel of $\Lambda_\theta\to L_\theta$ is torsion-free.
The image of $z$ under the composite is $d_c$. By the proof
of \cref{prop:equal-order} with trivial central subgroup a lift
of order dividing $mr$ exists exactly when $z^r\in(T^\theta)^\circ$,
or equivalently $r d_c=0$. Every lift has order divisible by
$m$ if finite.
\end{proof}

This identifies the power relation in the multiplier formula
with the obstruction to lifting the component generator with
its order unchanged. It concerns the actual component quotient.
For a further finite central quotient the $Z^m$ in
\eqref{eq:equal-order} must also be retained.

\subsection{The effect of an ambient center}

Take $Z_0$ as in \cref{thm:central-period} for $F_C$. Write
$J_0=\partial_0(C\otimes Z_0)$ and $T_C=(L_\theta)_{\rm tors}$.
The subgroup of multipliers pulled back from $F_C/Z_0$ is
\begin{equation}\label{eq:neutral-cyclic}
 \Hom(D_C^0,\C^\times),\qquad
           D_C^0=T_C/(\langle d_c\rangle+J_0).
\end{equation}
All points on which $Z_0$ acts projectively trivially
therefore use only these characters. There is a numerical
relation with the order of a representative. If $\ell_0$
is the least finite order in the image of $Kc$ in $F_C/Z_0$,
then
\begin{equation}\label{eq:order-count}
             \ell_0\, |D_C^0|=m\,|T_C/J_0|.
\end{equation}
Indeed, the new obstruction is the image of $d_c$ in $L'_\theta$,
whose order is its order modulo $J_0$. Apply
\cref{cor:period-order}. Thus an increase in the least order
can reduce the number of possible multipliers.

\begin{corollary}\label{lem:neutral-center-square}
Suppose $C=C_2$, $K_{\rm der}$ is simply connected and the
nontrivial component acts by inversion on $X=X^*(K)$.
The group in \eqref{eq:neutral-cyclic} identifies with the kernel of
\begin{equation}\label{eq:neutral-square-map}
 X/2X\longrightarrow\Hom(Z_0,\C^\times)\times\{\pm1\},\qquad
       [\beta]\longmapsto(\beta|_{Z_0},\beta(c^2)).
\end{equation}
If the map is injective, all point actions of a semisimple
$F_C$-algebra on which $Z_0$ acts trivially lift to their
stabilizers.
\end{corollary}
\begin{proof}
Here $L_K$ is free with dual $X$, so $T_C=L_K/2L_K$.
For a fixed central element $z=\exp(2\pi i H)$ evaluation
of $[\beta]$ on $[(\theta-1)H]$ gives
$(-1)^{-2\beta(H)}=\beta(z)$, since $\beta(z)^2=1$.
Use this for $z\in Z_0$ and for $c^2$. The latter value does
not change under replacing the pinned lift by $kc$, since
$\beta(k\theta(k))=1$. This proves the kernel assertion.
A moving point has stabilizer $K$ and lifts by
\cref{prop:connected-lifting}.

Explicitly, lift the connected action at a fixed point to
$\rho$ and represent $c$ by $U$. The character in
\eqref{eq:neutral-square-map} can be read from
\[
            U\rho(\theta^{-1}k)U^{-1}=\beta(k)\rho(k).
\]
To see the identification, take $\beta$ representing the
period character $\eta(l)=(-1)^{\beta(l)}$. On $\widetilde K$
take the square root $f$ of $\beta$ by halving its logarithm.
Then $f(l)=\eta(l)$ and $f\theta=f^{-1}$. In the scalar
pushout of \eqref{eq:period-model} the connected splitting is
$k\mapsto[\tilde k,f(\tilde k)^{-1}]$. Conjugating this
splitting at $\theta^{-1}k$ gives $[\tilde k,f(\tilde k)]$,
which proves the formula. Changing $\rho$ by a character changes
$\beta$ by twice a character. When $\beta$ is even, twist it
away and rescale $U$ so that $U^2=\rho(c^2)$.
\end{proof}

The kernel describes all possible pullbacks. A given geometric algebra
may realize only a subset of them.

\subsection{Detecting all characters with one representative}

\begin{lemma}\label{lem:elliptic}
There exists $w\in W(K,T)$ such that $\sigma=w\theta$ has no nonzero fixed vector in the real span of the coroots. We may choose $w$ of length at most the semisimple rank.
\end{lemma}
\begin{proof}
Start with $g=\theta$ on this space, with an invariant Euclidean
metric. If $U=\ker(g-1)\ne0$, choose a normal $\alpha$ to a simple root hyperplane such that $\alpha$
is not perpendicular to $U$. The equation $s_\alpha gx=x$
implies
\[
 (g-1)x=(s_\alpha-1)x\in U^\perp\cap\R\alpha=0.
\]
The new fixed space is $U\cap\alpha^\perp$, of codimension one in
$U$. Iterate.
\end{proof}

Choose a finite-order representative $n=\dot w c$ using the pinned
representatives of the simple reflections. Such products have finite
order because the Tits group is finite and normalized by the pinned
action. For $d\in D_C$ choose a representative in the torsion of
$L_\theta$ and lift it to $\lambda\in\Lambda$. Solve
\begin{equation}\label{eq:elliptic}
          (\sigma-1)x=\lambda,\qquad
          x\in\Lambda_\Q,\qquad t_d=\exp(2\pi i x).
\end{equation}
The projection to the central coinvariant space vanishes by torsion,
and $\sigma-1$ is invertible on the semisimple space. Thus a solution
exists.  The element $t_d$ has finite order and commutes with $n$.
The path defined by $x$ lifts their commutator to the period
$\lambda\bmod Q_K^\vee$. Consequently, in a block with the class
$\eta$ of \cref{thm:cyclic-lattice},
\[
                 B_nB_{t_d}B_n^{-1}B_{t_d}^{-1}=\eta(d).
\]

\begin{theorem}[Cyclic recovery]\label{thm:cyclic-recovery}
Let $M_C(\eta)$ count the points fixed by $C$ whose extension
restricts to $\eta$ on $F_C$. For the actual Springer model put
$E_C(d)=\eul(\cB_e^{t_d,n})$. Then
\begin{equation}\label{eq:cyc-fourier}
 E_C(d)=\sum_\eta M_C(\eta)\eta(d),\qquad
 M_C(\eta)=\frac{1}{|D_C|}\sum_{d\in D_C} E_C(d)\eta(d)^{-1}.
\end{equation}
If $A$ is cyclic these numbers determine the decorated $F$-set.
\end{theorem}
\begin{proof}
The connected group $K$ fixes every ordinary point, and $n$ acts
on the set as a generator of $C$. Apply \cref{prop:pairs} with
$(g,t)=(t_d,n)$ to obtain the first formula with the displayed
commutator convention. Inverting the character table of $D_C$ gives the second formula. For cyclic $A$ let $N_C$ count the points with exact
component stabilizer $C$, keeping their characters. Descending induction on the subgroups gives
\[
         N_C=M_C-\sum_{B>C}(\Res_{F_C}^{F_B})_*N_B.
\]
The subscript indicates that we sum the counts for characters with
the same restriction. Use powers of a common pinned representative
to compute restriction. On the periods this is dual to the
natural map $L_{\theta_C}\to L_{\theta_B}$ on torsion modulo the
power relations, as follows by telescoping their defining
differences.  For each $A$-orbit of remaining labels, divide its
total number of points by $[A:C]$ to get its number of orbits.
\end{proof}

We can simplify \eqref{eq:cyc-fourier} because $E_C(d)$ depends only
on the cyclic subgroup generated by $d$.
For another generator $kd$, choose the representative of $k$ modulo
$|d|$ to be coprime to $|t_d|$. We may then use $t_d^k$, which fixes exactly the same flags.  Each nonzero frequency can be evaluated by
\eqref{eq:common-centralizer}. If $Z_0\le K$ acts trivially on
the algebra, the first equality of \eqref{eq:cyc-fourier}
factors through $D_C^0$ by \eqref{eq:neutral-cyclic}. Both sums
can then be taken on this smaller group and its dual, with
denominator $|D_C^0|$.

\section{Integral information in fixed-point calculations}\label{sec:integral}

We use two methods to recover information lost on passing to the ordinary
character. The first retains the centralizer action when we localize
with respect to a cyclic subgroup. The second compares the images of
several forgetful maps in a common vector space. Their relative positions
distinguish individual alternating forms even on large elementary abelian groups.

\subsection{Cyclic localization and the residual action}

Let $A$ be a finite subgroup acting on the geometric model, let
$g\in A$ have order $m$, and put $D=C_A(g)/\langle g\rangle$.
If $y\in Y^g$, the character $\xi_{g,y}$ of \cref{sec:geometry}
descends to $D_y$ and has order dividing $m$. In this subsection
we use a finite group acting on the fiber itself. A quotient known
to act only on its ordinary Grothendieck group does not by itself
supply such a subgroup.

\begin{proposition}\label{prop:residual}
Let $p\nmid m$, let $\mathcal R$ be the localization of
$\Z[\zeta_m,1/m]$ at a prime above $p$, and fix a compatible
choice of roots of unity.  There is an isomorphism of
$\mathcal R[D]$-modules
\begin{equation}\label{eq:residual}
 \mathcal R\otimes G_0(\cB_e^g)
   \simeq\bigoplus_{y\in D\backslash Y^g}
                  \Ind_{D_y}^D\mathcal R_{\xi_{g,y}} .
\end{equation}
Here evaluation uses the convention in \cref{prop:pairs}.
The case $g=1$ gives the ordinary permutation lattice.
\end{proposition}
\begin{proof}
In $R(\langle g\rangle)\otimes\mathcal R$ take the direct
summand corresponding to the generator $g$.  On its complement
in the variety, meaning $\cB_e\setminus\cB_e^g$, one can cover
by invariant opens where two coordinates of different weights
in an equivariant projective embedding are nonzero.  Their ratio
trivializes tensoring by a nontrivial character. Thus
$1-\zeta_m^i$ annihilates the indicated summand for some
$i\not\equiv0\bmod m$. It is a unit in $\mathcal R$.
Stratify by these opens. Equivariant localization shows that both
$G_1$ and $G_0$ of the complement vanish on the summand, so closed
pushforward from the fixed locus is an isomorphism there.  The
pushforward is equivariant for the centralizer regardless of
the choice of opens. On the fixed locus the cyclic action is
trivial, and specialization gives the left hand side of
\eqref{eq:residual}. On the finite model, exactly the lines used
in \cref{prop:pairs} survive. They give the indicated induced
modules. If transport is defined by the inverse pullback, use the
inverse evaluation throughout.
\end{proof}

For a finite $p$-group $U$ acting on a vector space $M$ in
characteristic $p$, define its Brauer quotient by
\[
   \br_U M=M^U\Big/\sum_{V<U}\Tr_V^U M^V,\qquad
      \Tr_V^U a=\sum_{u\in U/V}u a.
\]
Reduce \eqref{eq:residual} at the chosen prime and take $U\le D$.
On a line fixed by its stabilizer in $U$ the scalar character
has both $p$-power order and order prime to $p$, so it is trivial.
A nontrivial $U$-orbit of lines contributes only a transfer, and
a fixed line survives.  The resulting $N_D(U)/U$-module consists
of the lines over $(Y^g)^U$ with the residual action. In particular,
when all the scalar characters are trivial one can count fixed
points of the inverse image of $\langle U,t\rangle$ for $t$
normalizing $U$ of order prime to $p$, using the Brauer trace of
$t$.  This inverse image can be nonabelian.  This computation uses the monomial structure of the module. It does not
require the Brauer quotient to preserve arbitrary short exact sequences.

\subsection{Recovering a stabilizer and its multiplier from ranks}
\label{subsec:cyclic-test}

Let $P$ be elementary abelian of exponent two and $k$ a field of
characteristic two. From now on, $P$ denotes a finite test group. We reserve $P_G$ for the
weight lattice. For a $P$-variety
$X$ let $S$ be either the trivial group or an auxiliary cyclic
group of order two acting on $X$ and commuting with $P$. Set
\[
 M=k\otimes G_0^S(X),\qquad
 M_s=k\otimes G_0^{S\times\langle s\rangle}(X),\qquad
 f_s:M_s\longrightarrow M.
\]
The last map forgets the cyclic factor $\langle s\rangle$.
Write $R_h$ for transport and $J_s$ for tensoring with the
nontrivial character of $\langle s\rangle$. The notation $J_s$
for this operator is local to the cyclic calculation. All
equivariant operations are taken over $\C$ before the integral
groups are tensored with $k$.

For $H\le P$ with a basis $B_H$ and an alternating form $\gamma$
on $H$, define
\begin{align}
 U_{H,\gamma}&=M^H\cap\bigcap_{s\in B_H}
  f_s\{a\in M_s: J_s^{\gamma(s,h)}R_ha=a\ (h\in H)\},
       \label{eq:joint-image}\\
 b_{H,\gamma}(X;S)&=
 \rk_k\left(U_{H,\gamma}\xrightarrow{\Tr_H^P}M^P
                 \longrightarrow M_H\right),
 \qquad M_H=M\Big/\sum_{h\in H}(1+h)M . \label{eq:exact-rank}
\end{align}
For $H=0$ take $U_{0,0}=M$.  The last map in
\eqref{eq:exact-rank} is inclusion followed by passage to
coinvariants. In particular the intersection in
\eqref{eq:joint-image} is formed \emph{before} taking the quotient.

\begin{lemma}\label{lem:exact-rank}
Suppose the displayed groups and maps are identified with those of
a single finite semisimple model. Then $b_{H,\gamma}$ counts the
$P$-orbits on the $S$-equivariant simple objects with stabilizer
exactly $H$ and multiplier exactly $\gamma$. The ranks are additive
for decompositions into invariant open and closed parts.
\end{lemma}
\begin{proof}
Work on one $P$-orbit $P/L$ of the $S$-equivariant simple classes.
Its $H$-orbit sums are a basis for the invariants. Transfer sends
each such sum to the whole $P$-orbit sum times $[L:L\cap H]$.
On passage to coinvariants each $H$-orbit sum becomes its
representative times $[H:L\cap H]$.  Both indices are odd exactly
when $H=L$. Thus no other stabilizer contributes.

Assume $H=L$ and let $\alpha$ be the point multiplier.  Each point
admits two lifts to the cyclic group generated by $s\in B_H$, and the
adjusted action of $h\in H$ interchanges these lifts with parity
$\alpha(s,h)+\gamma(s,h)$.  When $\alpha=\gamma$ on $\{s\}\times H$,
either lift forgets to the original point; otherwise the invariant sum
forgets to twice the point.  Consequently, the simultaneous test retains
precisely those points with $\alpha=\gamma$.  Since the images of
distinct $P$-orbit sums are linearly independent, this proves the
formula, and additivity follows from direct sums at all levels.
\end{proof}

\smallskip\noindent
\emph{Uniqueness from the images of the forgetful maps.}
There is a useful comparison which needs no compatibility with
character twists. For an elementary abelian two-group $P$, a finite
model in the sense of \cite[Definition~3.2]{Hoang}, if it exists,
is unique up to isomorphism of decorated $P$-sets. In fact, it suffices to know $M=\F_2\otimes G_0(X)$ as a $P$-module and the
images of $G_0^E(X)$ in this same $M$ for the Klein four subgroups
$E\le P$.

To prove this, put $V=M^P$ and consider the subspaces
\[
 D_u=V\cap(1+u)M\quad(u\in P),\qquad
 Z_E=V\cap\operatorname{im}\bigl(G_0^E(X)\longrightarrow M\bigr).
\]
In any such model the sums $v_O$ over single orbits form a basis
of $V$. All the displayed subspaces are coordinate subspaces in
this basis. For $O=P/H$ with multiplier $\alpha$ the tests are
\[
 v_O\in D_u\ \Longleftrightarrow\ u\notin H,\qquad
 v_O\in Z_E\ \Longleftrightarrow\
       E\not\subseteq H\ \text{or}\ \alpha|_E=0.
\]
Indeed $u$ either fixes the orbit pointwise or acts by disjoint
transpositions. On each $E$-orbit forgetting gives the orbit sum
times the dimension of the projective coefficient. Proper subgroups
of $E$ are cyclic. For a fixed point the nonzero multiplier on $E$
gives the matrix algebra of size two, so all dimensions are even.
This proves both tests. Inclusion--exclusion on the dimensions of
intersections counts the orbits with any prescribed joint pattern.
The first test recovers $H$ and the second recovers all entries
of the alternating form on $H$. Thus the pattern determines the decoration and its multiplicity. The
argument uses the relative positions of the images in the same space.

\subsection{Passage to a torus-fixed locus}\label{sec:concentration}

We explain when \cref{lem:exact-rank} applies in the geometric setting.  Suppose a torus $T$ commutes with $P$ and acts on
the supported tilting model. Let
$k_T=\operatorname{Frac}(\F_2[X^*(T)])$.  For a finite elementary
abelian subgroup $D$ used in a cyclic calculation, closed
pushforward gives an isomorphism
\begin{equation}\label{eq:concentrate}
 k_T\otimes_{R(T)}G_0^{T\times D}(X^T)
     \ \xrightarrow{\ \sim\ }\ k_T\otimes_{R(T)}G_0^{T\times D}(X).
\end{equation}
In fact, localize at the prime generated by $2$ and all
$\chi-1$ for $\chi\in D^\vee$.  The support subgroup is $T$,
so the concentration theorem applies
\cite[Theorem~6.1]{Hoang}. The character group algebra
$k_T[D^\vee]$ is local with nilpotent augmentation ideal. Every
element outside the prime has already become a unit, hence the
specialization of the localized isomorphism gives
\eqref{eq:concentrate}. Performing the operations in this order avoids any flatness assumption
on reduction modulo two. On $X^T$ the factor $R(T)$
separates. The same argument works over
$\Z[X^*(T)]_{(2)}$.

On the finite side $T$ fixes all ordinary points and its action on
each matrix block lifts to a linear action. For instance, lift a
maximal torus of the projective linear group to the diagonal torus.
The commutator with a finite stabilizer element defines a character
of $T$ and is a homomorphism in that element. It vanishes because
the character lattice is torsion-free. Choose the lifts coherently
along the finite orbits by transport. This separates the factor
$R(T)$ on the finite side as well. Thus the ordinary and cyclic
diagrams of $\cB_e$ and of $X_e$ compute the same exact ranks
after extension of the coefficient field. This also works for a
torus in the triple centralizer if the remaining tests commute
with it. The argument does not extend to a normalizer acting by inversion on $T$,
since its action on $k_T$ would be semilinear.

\begin{remark}
Only ordinary equivariance of rank at most two is needed in
\eqref{eq:joint-image} when $S$ has order two. The group transporting the lifts may have arbitrarily large rank. In
\cref{app:fixed-splitting} we give an integral splitting lemma
showing that every invariant open and closed part of $X_e$
selects an actual submultiset of the decorated orbits.
\end{remark}

\subsection{A boundary exchanged by an involution}

\begin{lemma}[Graph and transfer]\label{lem:graph}
Let $X,C$ be smooth projective varieties with $P$-actions, with an
additional commuting action of $S=C_2$ on $C$. Suppose there is a
$P$-equivariant $S$-torsor $\pi:C^\circ\to U$ on invariant open
subsets of $C,X$. Let $R$ be its graph closure in $C\times X$.
Assume that
\[
 R\cap(C^\circ\times X)=R\cap(C\times U)=\Gamma_\pi .
\]
Suppose the complement of $U$ is the union of two disjoint closed
parts interchanged by $h\in H\le P$. Then for every alternating
form $\gamma$ on $H$,
\[
                 b_{H,\gamma}(X;1)\le b_{H,\gamma}(C;S).
\]
If $C\setminus C^\circ$ is also the union of two disjoint
$S$-stable closed parts exchanged by $h$, equality holds.
\end{lemma}
\begin{proof}
Let $F$ denote the operator from $C$ to $X$ with kernel
$\mathcal O_R$, taking $S$-invariants after pushforward, and $G$
the operator with transpose kernel in the opposite direction,
retaining $S$-equivariance. Use derived pullback and tensor product.
Both products are smooth, so these operations are bounded on
coherent complexes. Invariants are taken on complex sheaves and
are exact. In particular we do not divide by two after changing
coefficients. Both operators are defined on the ordinary and
cyclic levels of \eqref{eq:joint-image}. They commute with
transport, tensoring by the cyclic character and forgetting.
They therefore map the images in \eqref{eq:exact-rank} to one
another.

The convolution kernel of $FG$ over $X\times U$ equals the identity
kernel there. Indeed, the middle coordinate belongs to $C^\circ$,
the two graphs project isomorphically to that coordinate, and the
pushforward along the diagonal has coefficient
$(\pi_*\mathcal O_{C^\circ})^S=\mathcal O_U$. There is no higher
intersection term since both graphs are flat over the middle
coordinate.  By equivariant localization the difference from
the identity is the pushforward of a class supported on
$X\times(X\setminus U)$. On restricting equivariance to
$\langle h\rangle$, the two disjoint parts of this support are
exchanged. Forgetting that equivariance, the class is a sum of
a kernel $B$ and its translate.  Hence for an $H$-invariant
ordinary class $a$,
\[
               (FG-1)a=B(a)+hB(h^{-1}a)=(1+h)B(a).
\]
Here $B$ is pushed into the smooth ambient product before applying
the operator. This difference vanishes in $M_H$. Applying it to
the transferred classes proves the inequality. Here we need to localize the equivariant kernel itself. Invariance of
an ordinary class alone would not guarantee an equivariant lift on
the boundary.

For the reverse inequality, use the two independent $S$-actions on
$C\times C$. Over the open set the composite kernel is
$\mathcal O_{C^\circ\times_U C^\circ}$ by flatness of the torsor.
The fiber product is the disjoint union of the graphs of the
deck transformations. With invariants on the input side their
sum is the equivariant identity kernel. On the whole product use
as identity kernel the direct sum of the graph sheaves, with the
two $S$-actions permuting the summands. The same localization
argument on the output boundary of $C$ proves the other inequality.
\end{proof}

\section{Cyclic detection and the matrix criterion}\label{sec:matrix}

We prove \cref{main:matrix} by detecting point multipliers
on cyclic component subgroups, including the trivial subgroup.
The only step that uses the classification is the proof that the
effective component group acts faithfully on the underlying set.
We prove this first, using the support theorem of \cref{part:classical}
and the ordinary Springer characters computed in \cref{part:exceptional}.
Both results are proved independently of the matrix criterion.

\subsection{Faithfulness after the scalar quotient}

\begin{lemma}\label{lem:faithful}
Let $G'$ be connected reductive, let $F'=C_{G'}(e,h,f)$ and
$K'=(F')^\circ$. For $g\in F'$ of finite order,
\begin{equation}\label{eq:one-faithful}
 \eul(\cB_e^g)=\eul(\cB_e)
       \quad\Longleftrightarrow\quad g\in Z(G')K'.
\end{equation}
Moreover $\eul(\cB_e^g)>0$. Equivalently the effective component
group acts faithfully on the set of ordinary points.
\end{lemma}
\begin{proof}
The assertions are unchanged by a central isogeny. Indeed, the
flag varieties agree, a lift of $g$ centralizes the triple,
and the images of the triple centralizers in the adjoint group
are the same. The connected groups have the same image as well.
Central torus factors have no effect. For products the fixed
Euler numbers multiply. Thus we may use simply connected simple
groups. The fixed-point numbers are at most $\eul(\cB_e)$ by
\cref{prop:pairs}, and positive by
\eqref{eq:common-centralizer}, since the smaller Springer fiber
has positive Euler characteristic. This last fact also follows from
\cref{prop:pairs} in the simple factors of the smaller group.
The implication from right to left is immediate.

In type $A$ the effective group is connected. In the exceptional
types every nontrivial component group in the adjoint group is
$S_m$ for $2\le m\le5$. For each of them
\cref{sec:graded-flags} computes a strictly smaller trace
on every nonidentity class than on the identity. Thus the
permutation action is faithful.

For the other classical groups we need only the following consequence
of the support theorem. Use the row signs of \cref{sec:rows}, after removing
the background. Let $0=b_0<b_1<\cdots<b_l=r$ be the boundaries
of the equal-length blocks. For each nonempty interval
$I=(b_i,b_j]$ of even length, there is an orbit with row data
\begin{equation}\label{eq:interval-det}
          H_I=\{s\in P:\textstyle\sum_{k\in I}s_k=0\},
                 \qquad \alpha_I=0 .
\end{equation}
We verify this directly on the diagrams. For $(P,0)$ the words
\eqref{eq:words} pair consecutive positions at every even cut
in $A$ and every odd cut in $B$. A cut at $u$ pairs $u$ with
$u+1$. Use the auxiliary ends of \cref{tab:words}, and in type
$D$ pair the two remaining ends through the cut $0=r$.
For \eqref{eq:interval-det} impose $x_{b_i}=x_{b_j}$ and allow
the additional character $\one_I$ in $q$. The two cuts have
the same parity. In their word replace their two pairs by
\[
              (b_i,b_j+1),\qquad (b_i+1,b_j),
\]
using circular notation in $D$. If the cuts coincide in $D$
there is no change. The outside values agree by the prefix
condition, and the inside values can change together by
$\one_I$. All other pairs retain their equalities. Equality
of dimensions gives exactly the space for this diagram. The
new matching is noncrossing, and no short arc internal to a
block was removed. Hence \cref{thm:occurrence} applies.

If $s$ fixes all points, \eqref{eq:interval-det} forces the
prefix values $x_{b_i}$ to coincide at all boundaries of the
same parity. As $x_0=0$, they have the form
$x_{b_i}=c(b_i\bmod2)$ for one bit $c$. Thus the block
determinants are those of the scalar $(-1)^c$. In odd
orthogonal dimension $x_r=0$ forces $c=0$. The background
is connected, so in every case the effective component of $s$
is trivial. Row signs represent all components, as required.
\end{proof}

\subsection{When does a second element preserve the Euler characteristic?}
\label{subsec:cyclic-detection}

Let $s,t\in F'$ commute and have finite order. Put
$H=C_{G'}(s)^\circ$. The basic reduction is
\[
 \eul(\cB_e^{s,t})=\eul(\cB_e^s)
 \quad\Longleftrightarrow\quad
 t\in Z(H)C_{F'}(s)^\circ .
\]
Indeed, equality forces a common fixed flag by \cref{lem:faithful}.
Thus $s,t$ lie in a common torus and $t\in H$. For $t\in H$
every copy of the Springer fiber of $H$ in $\cB_e^s$ is
preserved and has the same fixed Euler number. Apply
\cref{lem:faithful} in $H$, where the connected triple
centralizer is $C_{F'}(s)^\circ$. This proves both directions
since the right side is contained in $H$.

\begin{proposition}\label{prop:pair-toral}
For commuting elements $s,t$ of finite order in $K'$ one has
\[
 \eul(\cB_e^{s,t})=\eul(\cB_e)
 \quad\Longleftrightarrow\quad
 s,t\text{ belong to a common torus of }K'.
\]
\end{proposition}
\begin{proof}
A common torus gives equality by localization. Conversely
$\eul(\cB_e^s)=\eul(\cB_e)$ since $s\in K'$. For a maximal
torus $T$ of $K'$ containing $s$ we have $T\subset H$, hence
$Z(H)\cap K'\subset C_{K'}(T)=T$. The reduction above now puts
$t$ in $C_{K'}(s)^\circ$. Every maximal torus there containing
$t$ contains the central semisimple element $s$ as well.
\end{proof}

For arbitrary components take the simple adjoint group
$\bar G=G/Z$ and $\bF=F/Z$.
\begin{proposition}\label{prop:two-faithful}
For commuting finite-order $s,t\in\bF$ one has
\begin{equation}\label{eq:two-faithful}
  \eul(\cB_e^{s,t})=\eul(\cB_e^s)
    \quad\Longleftrightarrow\quad
          t\in\langle s\rangle\, C_{\bF}(s)^\circ .
\end{equation}
\end{proposition}
\begin{proof}
Put $H=C_{\bar G}(s)^\circ$. We use the center formula for
a pseudo-Levi in an adjoint simple group
\cite[\S2]{SommersBC}, \cite[Lemmas~33--34]{McNS}
\begin{equation}\label{eq:pseudo-center}
                      Z(H)=\langle s\rangle Z(H)^\circ .
\end{equation}
To see the generator directly, place a logarithm $x$ of $s$
in the closed fundamental alcove. The simple roots of $H$
come from its walls through $x$. The character lattice of the
ambient torus is the root lattice. Modulo the simple roots
vanishing at $x$ it is free on the remaining nodes. Without
the affine wall the center is connected. On the affine wall
there is one further relation with coefficients $m_i$ of
the highest root on those nodes. If their gcd is $d$, the
torsion is generated by the relation vector divided by $d$.
Its value on $x$ is $1/d$, proving \eqref{eq:pseudo-center}.

Since the triple lies in $\operatorname{Lie}H$,
$Z(H)^\circ\subset C_{\bF}(s)^\circ$. Substituting
\eqref{eq:pseudo-center} in the reduction proves the assertion.
\end{proof}

\subsection{Detecting multipliers from fixed points}

For $G'=G/Z_L$ write $F'=F/Z_L$. Throughout this argument, let $C\le\bar A_e$ be cyclic, allowing $C=1$.
Write $F'_C,\bF_C$ for the inverse images of $C$ in the two groups,
using the \emph{same} quotient $\bar A_e$ in both cases. Put
\begin{equation}\label{eq:cyclic-image}
          \mathcal I_{G'}(C)=
     \operatorname{im}\big(\Malg(\bF_C)\to\Malg(F'_C)\big).
\end{equation}
In the adjoint group this is the full multiplier group of
\cref{thm:cyclic-lattice}.

\begin{theorem}[Detection on cyclic subgroups]\label{thm:cyclic-detection}
Restrict the actual point classes of $Y^C$ to $F'_C$. Their pairwise differences
generate $\mathcal I_{G'}(C)$.
More precisely, in the adjoint group the Fourier sum in
\eqref{eq:cyc-fourier} satisfies
\[
            0\le E_C(d)<E_C(0)=|Y^C|
                       \qquad(0\ne d\in D_C).
\]
\end{theorem}
\begin{proof}
Use $n,t_d$ of \eqref{eq:elliptic} in $\bF_C$. We have
$t_d\in\bF^\circ$, and $n$ maps to a generator of $C$.
Equality of the two Euler numbers would put
$t_d\in\langle n\rangle C_{\bF}(n)^\circ$ by
\cref{prop:two-faithful}. In any scalar extension of $\bF_C$
the commutator of a lift of $n$ with lifts of this subgroup
is trivial. Indeed, it is trivial on powers of $n$, and on
the connected centralizer it is a character killed by the
order of $n$. The connected centralizer lies in $\bF_C$.
But these commutators run through $\eta(d)$ for all characters
of $D_C$ by \eqref{eq:elliptic}. Thus $d=0$. Nonnegativity
and the weak inequality follow from the fixed flag formula
and \eqref{eq:cyc-fourier}.

A period annihilating all differences would make all terms of
the fixed-pair sum equal, giving absolute value $|Y^C|$.
Finite duality proves generation in the adjoint group. Pull
back to $F'_C$ to obtain \eqref{eq:cyclic-image}.
\end{proof}

In particular, when the image group has prime order, every
class in it occurs on restriction. Indeed, the restricted Fourier
sums on the dual of the image are nonnegative and strictly
smaller than $|Y^C|$ away from zero. They have a common value
there by the generator observation following \cref{thm:cyclic-recovery}.
Inversion gives positive multiplicity both for the trivial
character and for each nontrivial character. For a larger group
the theorem asserts generation by differences.

\begin{corollary}\label{thm:all-differences}
Let $\alpha_y^\circ$ be the restriction of the point class
to $K'$. Then
\[
     \big\langle\alpha_y^\circ-\alpha_x^\circ:x,y\in Y\big\rangle
                         =\Malg(K').
\]
\end{corollary}
\begin{proof}
Apply \cref{thm:cyclic-detection} with $C=1$. The map
$\Malg(\bF^\circ)\to\Malg(K')$ is onto. Indeed, the central
isogeny $K'\to\bF^\circ$ identifies the kernel of the simply
connected derived cover of $K'$ with a subgroup of the
corresponding kernel for $\bF^\circ$. Characters extend across
this inclusion, so \cref{prop:connected-lifting} gives the claim.
In fact restriction identifies $\mathcal I_{G'}(1)$ with
$\Malg(K')$. If a pullback to $Z(G')K'$ splits on $K'$, compare
the splitting with the canonical lift of $Z(G')$ on their
intersection. Extend the ratio character to $Z(G')$ and adjust
the central lift. The two splittings then agree and combine.
\end{proof}

\begin{corollary}[Change of lattice on a fixed set]\label{cor:fixed-balance}
For $B\le\bar A_e$, use \eqref{eq:cyclic-image} also for noncyclic
$B$. Let $M_{G',B}(\alpha)$ count points of $Y^B$ whose
multiplier on $F'_B$ is $\alpha\in\mathcal I_{G'}(B)$.
If $p:F_B\to F'_B$ is the natural quotient, then
\begin{equation}\label{eq:fixed-balance}
 M_{G',B}(\alpha)=
   \frac{|\mathcal I_G(B)|}{|\mathcal I_{G'}(B)|}
                         M_{G,B}(p^*\alpha).
\end{equation}
In particular full occurrence on $F_B$ implies full occurrence
on $F'_B$.
\end{corollary}
\begin{proof}
The map $\mathcal I_{G'}(B)\to\mathcal I_G(B)$ is surjective.
Its kernel consists of the boundaries of characters of $Z_L$
by \cref{thm:cd-torsor}. Each character extends to $Z$, so
each boundary comes from the effective group and is implemented
on $Y^B$ by \cref{thm:length-zero-decorated-transport}.
The counts are constant on each fiber. Summing over the fiber gives the
formula. Since we count points, there is no need to take a normalizer quotient.
\end{proof}

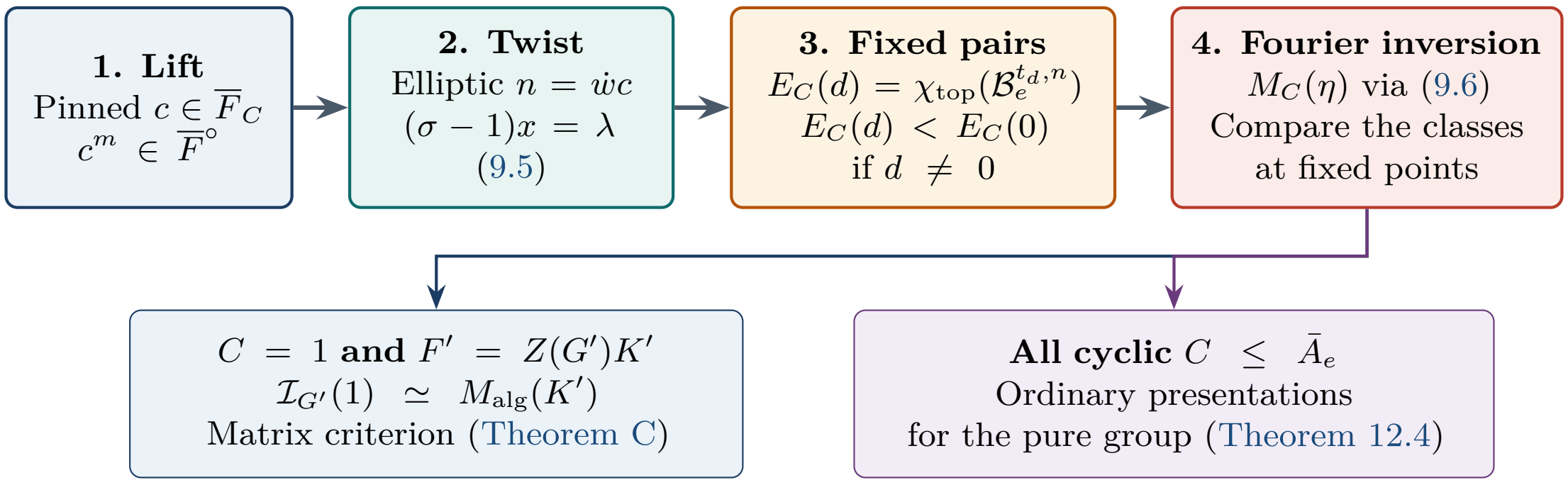
\begin{figure}[!htbp]
\centering
\begin{tikzpicture}[
  font=\footnotesize, >=Stealth,
  stepbox/.style={rounded corners=3pt, draw=#1, fill=#1!10, thick, align=center, inner sep=4.5pt, minimum height=53pt}
]
  \node[stepbox=figNavy, fill=figIce, text width=2.35cm] (s1) at (0,0)
    {\textbf{1. Lift}\\Pinned $c\in\bF_C$\\$c^m\in\bF^\circ$};
  \node[stepbox=figTeal, fill=figMint, text width=2.7cm] (s2) at (3.38,0)
    {\textbf{2. Twist}\\Elliptic $n=\dot w c$\\$(\sigma-1)x=\lambda$\\\eqref{eq:elliptic}};
  \node[stepbox=figAmber, fill=figSand, text width=3.26cm] (s3) at (7.22,0)
    {\textbf{3. Fixed pairs}\\$E_C(d)=\eul(\cB_e^{t_d,n})$\\$E_C(d)<E_C(0)$\\if $d\ne0$};
  \node[stepbox=figCoral, fill=figRose, text width=3.32cm] (s4) at (11.36,0)
    {\textbf{4. Fourier inversion}\\$M_C(\eta)$ via \eqref{eq:cyc-fourier}\\Compare the classes\\at fixed points};

  \draw[->,very thick,figSlate] (s1) -- (s2);
  \draw[->,very thick,figSlate] (s2) -- (s3);
  \draw[->,very thick,figSlate] (s3) -- (s4);

  \node[rounded corners=3pt,draw=figNavy,fill=figIce,align=center,inner sep=4.5pt,minimum height=1.56cm,text width=5.4cm] (c1) at (2.68,-2.67)
    {\textbf{$C=1$ and $F'=Z(G')K'$}\\$\mathcal I_{G'}(1)\simeq\Malg(K')$\\Matrix criterion (\cref{main:matrix})};
  \node[rounded corners=3pt,draw=figPlum,fill=figLavender,align=center,inner sep=4.5pt,minimum height=1.56cm,text width=5.65cm] (c2) at (9.56,-2.67)
    {\textbf{All cyclic $C\le\bar A_e$}\\Ordinary presentations\\for the pure group (\cref{thm:cyclic-ordinary})};

  \draw[->,thick,figNavy] (s4.south) -- ++(0,-0.44) -| (c1.north);
  \draw[->,thick,figPlum] (s4.south) -- ++(0,-0.44) -| (c2.north);
\end{tikzpicture}
\caption{Cyclic detection in \cref{sec:cyclic,sec:matrix,sec:honesty}.
In the adjoint group the strict drop holds for every nonzero period
$d\in D_C$. Fourier inversion recovers the multiplicities.
After pullback to $F'_C$, differences of the occurring classes
generate the image $\mathcal I_{G'}(C)$ of \eqref{eq:cyclic-image}.}
\label{fig:cyclic-pipeline}
\end{figure}

\Cref{fig:cyclic-pipeline} summarizes the cyclic detection pipeline leading from \cref{sec:cyclic} through \cref{thm:cyclic-detection} to the matrix and ordinary-presentation criteria.

\subsection{Detecting a matrix ring from its positive basis}

\begin{lemma}\label{lem:matrix-equivalence}
If the based ring of a decorated $F'$-set is a full matrix
ring over a representation ring with its matrix basis, then
all its transitive decorated orbits are isomorphic.
\end{lemma}
\begin{proof}
A based isomorphism matches the individual summands of the unit.
For each pair of summands, the elementary matrix entries with trivial
coefficient give two mutually inverse basis elements between
the corresponding summands. In a presentation by
\cref{thm:universal-semisimple-cover}, forget equivariance and
take dimensions of the coefficient spaces. These two matrices
with nonnegative integer entries compose in both orders to the
respective identity matrices. They therefore give a bijection
of the two orbits, with a one-dimensional coefficient at each
entry of its graph. The bijection is equivariant and the line
trivializes the difference of the two extensions on the common
stabilizer.
\end{proof}

\begin{proof}[Proof of \cref{main:matrix}]
Suppose a full matrix presentation exists. All transitive orbits
are isomorphic by \cref{lem:matrix-equivalence}. Every component
has a finite-order representative, as in \cref{sec:cyclic}.
Each such element has a fixed point by \cref{lem:faithful},
hence one on every orbit. The average number of fixed points
on a transitive set is one. As the identity fixes the whole
set, each orbit has just one point. Faithfulness now gives
$F'=Z(G')K'$. The extensions at these points are all equivalent.
By \cref{thm:all-differences}, $\Malg(K')=0$, which is the
second condition by \cref{prop:connected-lifting}.

Conversely, assume \eqref{eq:matrix-criterion}.  Since $F'=Z(G')K'$ and
$Z(G')$ acts trivially on the finite set $Y$, every point of $Y$ is fixed
by $F'$.  Because $(K')_{\rm der}$ is simply connected,
\cref{prop:connected-lifting} lifts the projective action on each block
algebra to a linear action of $K'$.  On the intersection $K'\cap Z(G')$,
this action is scalar (since $Z(G')$ acts trivially on each matrix
factor) and hence defines a character, which extends to the
diagonalizable group $Z(G')$.  Combining the actions of $K'$ and $Z(G')$ produces a genuine
linearization of $F'$ on each block, so \cref{prop:honest-morita} yields
the ordinary matrix ring $\Mat_N R(F')$.
\end{proof}

\subsection{Left cells and the highest root}

\begin{corollary}\label{cor:count-left}
The number of left cells in the cell for $e$ is independent of
the lattice $L$. It equals
\[
       |Y/\bF|=\frac{1}{|\bar A_e|}
            \sum_{a\in\bar A_e}\eul(\cB_e^{\dot a})
                 =\dim H^*(\cB_e,\C)^{\bar A_e},
\]
where $\dot a$ is any finite-order representative. For the
minimal nonzero orbit this number is $|W_0|/2$, and the full
extended based ring is $\Mat_{|W_0|/2}R(F)$.
\end{corollary}
\begin{proof}
Each $F'$ maps onto the effective group, with kernel fixing all
points. By \cref{cor:cells,prop:lattice} its orbits count left
cells. Apply the orbit counting formula and \cref{prop:pairs}.
Ordinary Springer fibers have no odd cohomology \cite{DCLP},
so the same average computes the dimension of the invariants.

For the last assertion take a root vector of the highest root
$\theta$ of $G$, and let $M_\theta=C_G(\theta^\vee)$ be the
Levi centralizing the coroot torus. Every root perpendicular to
$\theta$ has neither sum nor difference with $\theta$ a root,
since $\theta$ is long. Thus the Levi acts on the root line
by a character extending $\theta$, and the triple centralizer
is the kernel of this character. In the adjoint group the
character is primitive on the maximal torus, since $\theta$ is
conjugate to a simple root and the character lattice is the root
lattice. Its kernel is connected there. In the original group
the connected derived group of the kernel is the derived
group of the Levi, which is simply connected. Apply
\cref{main:matrix} for the full lattice. Finally the connected
kernel of $\theta$ in the maximal torus has centralizer of
semisimple type $A_1$. The root vector is regular in that
factor, so torus localization gives $\eul(\cB_e)=|W_0|/2$.
\end{proof}

This recovers the result on the second lowest cell in
\cite[Theorems~1.1--1.3]{XieZhou}. It also explains why changing the lattice can preserve the number of
left cells even when it destroys the ordinary matrix presentation.

\section{A cyclic test for ordinary presentations}\label{sec:honesty}

For $G',F'$ as in \cref{main:matrix}, parts (a) and (b) of
\cite[\S10.5]{LusIV} ask for a finite $F'$-set $X$ and a
based isomorphism
\begin{equation}\label{eq:honest}
               J_{\mathbf c,L}\ \simeq\
                   K_0\big(\operatorname{Coh}_{F'}(X\times X)\big)
\end{equation}
with ordinary equivariance and the transpose-dual involution.
We impose no grading. Part (c) also asks, for every semisimple
$s\in F'$, for an isomorphism of $\pi_0(C_{F'}(s))$-modules
\begin{equation}\label{eq:condition-c}
          \C[X^s]\ \simeq\
                \bigoplus_i H^{2i}(\cB_e^s,\C).
\end{equation}
We call this the fixed-point condition. The matching of
simple modules in part (d) is a further requirement. In particular, a tensor equivalence between two presentations does not
by itself identify their forgetful functors.

\subsection{An obstruction from a finite subring}

\begin{proposition}\label{prop:finite-obstruction}
Suppose the geometric set has a fixed point $x$. If
\eqref{eq:honest} holds with any $X$, then for every $y\in Y$
the relative class
\[
                \alpha_y-\alpha_x|_{F'_y}
\]
is inflated from $\pi_0(F'_y)$, and $(K')_{\rm der}$ is simply
connected. In particular the relative commutator is trivial
on any commuting pair in $F'_y$ of which one member belongs
to $K'$.
\end{proposition}
\begin{proof}
In the proposed ordinary model, consider the kernels on which $K'$ acts
trivially. They give a based subring of finite rank, namely the convolution
ring for $\pi_0(F')$. It contains all summands
of the unit, is closed under duality, and has a nonzero entry
between every two summands. Transport it to a based subring
$B$ of the geometric model.

Let $p$ be the summand at $x$ and $q$ the summand for the orbit
of $y$. Every basis element of $pBp\subset R(F')$ restricts
trivially to $K'$. Indeed, a nonzero weight on a maximal torus
of $K'$ would give infinitely many weights in the tensor powers.
The union of the weights in the finite basis of $pBp$ is finite.
Choose a basis element of $pBq$, with coefficient $V$ at
$(x,y)$. Its product with its dual has coefficient
$\Ind_{F'_y}^{F'}\End(V)$ at $(x,x)$. On $K'$ this contains
$\End(V)$ as a summand. Hence $K'$ acts projectively trivially
on $V$. The homomorphism to $\PGL(V)$ factors through
$F'_y/K'$, proving the assertion about the class. All point
classes thus have the same restriction to $K'$, and
\cref{thm:all-differences} proves the remaining claim.
\end{proof}

\begin{corollary}\label{cor:small-schur}
Assume there is a fixed point with split extension, and that
\[
  H^2(\pi_0(F'_y),\C^\times)=0 \quad\text{for every }y.
\]
Then
\eqref{eq:honest} holds if and only if all the geometric point
actions lift on their original stabilizers. When they do lift,
one can also satisfy \eqref{eq:condition-c}.
\end{corollary}
\begin{proof}
Necessity is \cref{prop:finite-obstruction}. For sufficiency
use \cref{prop:honest-morita} and the following observation.
\end{proof}

\begin{lemma}\label{lem:c-criterion}
For a finite $F'$-set $X$, the fixed-point condition is equivalent
to
\begin{equation}\label{eq:ordinary-pair}
        |X^{s,t}|=\eul(\cB_e^{s,t})
\end{equation}
for every commuting pair of finite-order elements of $F'$.
In particular $X=Y$ satisfies it if the geometric multipliers
vanish on $F'$.
\end{lemma}
\begin{proof}
The fixed flags of a semisimple $s$ form a disjoint union of
Springer fibers for $C_{G'}(s)^\circ$. Their odd cohomology
vanishes \cite{DCLP}. Thus the trace of any finite-order $t$
centralizing $s$ on their cohomology equals the Euler number of
the common fixed locus by the finite-order Lefschetz formula.

For the converse, every component of $C_{F'}(s)$ has a
finite-order representative. For each such $t$ we may replace
$s$ by a torsion element in the diagonalizable closure of
$\langle s\rangle$ without changing either fixed locus.
Indeed, for the flag variety use an equivariant projective
embedding. Avoid the kernels of the finitely many weight
differences nontrivial at $s$ and keep the same image in the
finite permutation group. Torsion points are dense in each
component of a diagonalizable group. The replacement still
commutes with $t$. This proves the equality of characters in
\eqref{eq:condition-c}. The last assertion follows from
\cref{prop:pairs}.
\end{proof}

\subsection{The effect of cyclic restriction}
\label{subsec:cyclic-ordinary}

The image in \eqref{eq:cyclic-image} is computable without
knowing $Y$. Let $Z'=Z(G')$, $K'=(F')^\circ$ and $Z'_0=Z'\cap K'$.
Compute $D_C$ in the adjoint group. Then
\begin{equation}\label{eq:cyclic-size}
 |\mathcal I_{G'}(C)|=
    \frac{|D_C|}
    {[X^*(Z'_0):\Res_{Z'_0} X^*(K')^C]} .
\end{equation}
Indeed, \cref{thm:cd-torsor} gives the denominator initially
with $Z'$ and $F'_C$. A character of $Z'$ extends to $F'_C$
exactly when it agrees on $Z'_0$ with a $C$-invariant character
of $K'$. The two characters then combine to give a character of $K'Z'$. Choose
a lift $c$ of a generator and take an $|C|$th root of the value
at $c^{|C|}$ to define its value at $c$. This proves extension,
and every character of $Z'_0$ extends to $Z'$.

\begin{theorem}[Cyclic test]\label{thm:cyclic-ordinary}
For every simple type and every lattice, an ordinary presentation
\eqref{eq:honest} implies
\begin{equation}\label{eq:cyclic-zero}
              \mathcal I_{G'}(C)=0
                       \quad\text{for all cyclic }C\le\bar A_e .
\end{equation}
Conversely, \eqref{eq:cyclic-zero} suffices for every pure
affine Weyl group. More generally it suffices for every lattice
in types other than geometric $B,D$, and in those types whenever
$\Spin(V)\to G'$ kills the covering involution.

If all Sylow subgroups of $\bar A_e$ are cyclic, the converse
holds for every lattice and implies a lift at every point.
\end{theorem}
\begin{proof}
There is a point $x$ of $Y$ fixed by $\bar A_e$. In the classical
groups use \cref{sec:A,lem:maximum}. In the exceptional groups
use \cref{lem:faithful} for cyclic groups and the ordinary
orbit counts in \cref{sec:S3,sec:large-symmetric} otherwise.
Only the existence of a fixed point is needed here.

Suppose \eqref{eq:honest} holds. For $y\in Y^C$ the difference
from $x$ restricted to $F'_C$ is inflated from $F'_C/K'$
by \cref{prop:finite-obstruction}. This finite group is abelian,
being central by cyclic. Its alternating commutator pairs
the image of $Z'$ trivially with every element. Indeed, the
extension is also pulled back from $\bF_C$, so all lifts of $Z'$
are central. Thus the commutator factors through $C$ and vanishes.
A scalar extension of a finite abelian group with zero
commutator splits. All differences vanish on restriction,
proving \eqref{eq:cyclic-zero} by \cref{thm:cyclic-detection}.

Now assume \eqref{eq:cyclic-zero}. On a point stabilizer
lying over $B\le\bar A_e$, the extension splits over every
$F'_C$ with $C\le B$ cyclic. Over this subgroup choose a
character of the extension of central weight one, induce
to the entire extension and take the determinant. This gives
a character of weight $[B:C]$. If all Sylow subgroups are cyclic, the indices have greatest common
divisor one, so a product of powers of these characters has weight one.
This splits the original extension. Apply
\cref{prop:honest-morita,lem:c-criterion}.

The only other exceptional component groups are $S_4,S_5$.
There the point actions lift by \cref{sec:large-symmetric}.
For the remaining classical groups the converse follows in
\cref{sec:ordinary-classical} by applying the test to two
row signs and treating the distinct lengths by
\cref{thm:common-cocycle}. This last step can change the
finite set.
\end{proof}

For the pure affine group, the test reduces to
\begin{equation}\label{eq:pure-test}
       \big(\pi_1(\bF^\circ)_{\theta_C}\big)_{\rm tors}
                           =\langle d_c\rangle
                      \qquad(C\le\bar A_e\text{ cyclic}).
\end{equation}
Here $\pi_1$ is the period group of \cref{sec:general-lifting}.
Equivalently, the least order of a representative of a
generator of $C$ is $|C|$ times the order of the torsion
group on the left. The test at $C=1$ asks for a simply
connected derived group. The remaining tests measure precisely
what the connected test misses.

\subsection{A common cocycle for all columns}

Changing the finite set can eliminate nontrivial multipliers.
For an elementary abelian two-group $A$ write $X_0=A^\vee$
additively. \Cref{app:columns} gives a test for the common form below using mixed corners, together
with an explicit product formula.
For each transitive decorated orbit
$i$, let its group and form be $H_i,\alpha_i$ and put
\[
 L_i=\{(s,q)\in A\oplus X_0:s\in H_i,\ q|_{H_i}=\alpha_i(s,-)\},
                 \qquad K_i=\pr_{X_0}L_i .
\]
These are the usual totally singular subspaces for the quadratic
form $q(s)$, cf.~\cite[Proposition~10.3]{ENO}.

\begin{theorem}\label{thm:common-cocycle}
Suppose a single alternating form $b$ on $X_0$ has the property
\begin{equation}\label{eq:simultaneous-form}
        L_i=\{(a+b^\sharp q,q):a\in K_i^\perp,\ q\in K_i\}
                 \quad\text{for every }i ,
\end{equation}
where $r(b^\sharp q)=b(q,r)$. Then the category of all
equivariant bimodules for this model is tensor equivalent to
the ordinary $X_0$-equivariant kernel category on
\[
                    Y_0=\coprod_i X_0/K_i .
\]
One summand is taken per orbit, with repetitions. Identifying
$X_0$ with $A$ gives an ordinary $A$-set presentation.
\end{theorem}
\begin{proof}
For the equivariant semisimple algebra $R$ of the model let
$\mathcal M$ be its category of equivariant left modules over
$\Rep(A)=\Vect_{X_0}$. Its module endofunctors are equivariant
$R$-bimodules. Indeed, evaluation at $R$ gives the right action
via multiplication and the module constraint. Tensoring by this
bimodule recovers the functor on free modules $R\otimes V$,
then on all modules by free presentations. Evaluation recovers
morphisms too, and composition is balanced tensor product.

On orbit $i$ the simple objects of $\mathcal M$ are the
irreducible projective $H_i$-modules of the inverse multiplier.
The center of the twisted group algebra is supported on
$\rad\alpha_i$. Tensoring by $X_0$ is transitive on the simples
because every character of this radical extends to $A$. The
stabilizer of a simple is $\ann(\rad\alpha_i)=K_i$.

For $q\in K_i$ put $s_q=b^\sharp q$. By
\eqref{eq:simultaneous-form}, $s_q\in H_i$ and
$\alpha_i(s_q,-)=q|_{H_i}$. In a projective representation
$\rho$ the operators $\rho(s_q)$ thus implement the stabilizing
character twists. Their commutators are $(-1)^{b(q,r)}$.
There is a single scalar two-cocycle on $X_0$ with this
commutator, up to coboundary. In an ordered basis one may take
\[
             c(q,r)=(-1)^{\sum_{u<v}b_{uv}q_u r_v}.
\]
Change the tensor constraint of the identity on $\Vect_{X_0}$
by $c^{-1}$ and transport the module structure along this
monoidal autoequivalence. Every stabilizer cocycle becomes a
coboundary. The same change was made on both sides of each
module functor, so the module endofunctors and their composition
are preserved.

Rescale the stabilizer intertwiners to satisfy the group law.
Transport from one representative in each orbit, using a
transversal for $X_0/K_i$. This identifies the new module category with families of vector spaces
indexed by $Y_0$, with the action given by permuting indices.
Module endofunctors of this category are matrices of vector
spaces with the simultaneous $X_0$-action. Composition is
ordinary convolution. The equivalence preserves the unit,
simple objects and duals. We make no claim that this equivalence intertwines the forgetful functors
to the original category of $R$-modules.
\end{proof}

\paperpart{part:classical}{Classical groups}{Classical groups}
\noindent We apply the results of \cref{part:general} to the classical groups.
In type $A$, we recover Xi's description and compute the central
grading in \cref{sec:A}. For affine types $B,C,D$, we use the natural
orthogonal or symplectic representation to introduce row signs and pairs
of matchings (\cref{sec:rows,sec:words}).
\Cref{sec:first-line,sec:occurrence} show that the pairs that occur are
precisely the noncrossing matchings satisfying \eqref{eq:intro-rule}.
We then compute multiplicities by a recurrence and prove independence of
cell modules (\cref{sec:multiplicities,sec:modules}). Finally, we classify
ordinary presentations for each translation lattice
(\cref{sec:ordinary-classical,sec:spin-ordinary}). For the full spin group
the criterion uses cuts on a circle. Half-spin quotients require an
additional character test.

\section{Matrix entries and their degrees in type \texorpdfstring{$A$}{A}}\label{sec:A}

We begin with a case in which all point actions lift to the original
group, although the lifts may have different degrees. Let
$\lambda=(d^{m_d})_d$ be a partition of $N$ and let $G=\SL_N$.
An index $d$ in a product over block sizes always has $m_d>0$.
Set
\[
 H=\prod_d \GL_{m_d},\quad
 F=\ker\left(H\xrightarrow{\ (g_d)\mapsto\prod_d(\det g_d)^d\ }
                       \Gm\right),\quad
 b=\gcd_d m_d,\quad a_\lambda=\frac{N!}{\prod_d(d!)^{m_d}} .
\]
The scalar $z\in\mu_N$ acts as $(zI_{m_d})_d$.

The matrix ring description in the first sentence is due to Xi
\cite[Theorems~8.4.2 and~8.4.5]{XiA}. We recover it from the general
construction and record the central degree of each matrix entry
to treat all intermediate translation lattices at once.

\begin{theorem}\label{thm:typeA}
In the full extended group the cell ring is $\Mat_{a_\lambda}R(F)$
with its matrix basis.  Index its rows by
$(u,i)$ with $0\le u<b$ and $1\le i\le a_\lambda/b$.
If an irreducible $F$-module $V$ has scalar character
$\kappa(V)\in\Z/N$, the entry
$E_{(u,i),(w,j)}\otimes[V]$ has degree
\begin{equation}\label{eq:type-A-degree}
                       \kappa(V)+u-w\pmod N .
\end{equation}
Restricting the degrees in this formula gives the based ring for each
intermediate lattice.
\end{theorem}
\begin{proof}
Writing the natural module as $\bigoplus_d V_d\otimes\C^{m_d}$,
where $V_d$ is the $d$-dimensional irreducible
$\mathfrak{sl}_2$-module, gives exactly $H$ in $\GL_N$ and $F$
in $\SL_N$.  Multiplication by a scalar adjusts any determinant,
so $F/\mu_N=H/\Gm$ is connected. Every point is fixed.
A maximal torus of $H$ separates the chains. Its fixed complete
flags stable under $e$ are the shuffles of one flag in each
chain. There are $a_\lambda$ of them, so \cref{prop:pairs} gives
$|Y|=a_\lambda$.

Pulling each projective action back to $H$ makes it linear by
\cref{prop:connected-lifting}. The possible changes of scalar
character are generated by the characters of the determinants,
whose scalar weights are $m_d$. Thus the intrinsic character of a
point is in $\Z/b$. The same result follows on $F$, since its
characters are the characters of $\prod_d\Gm$ modulo the one
relation $(d)_d$ under the determinant map. This includes the
torsion when $F$ is disconnected. By
\cref{thm:length-zero-decorated-transport} all $b$ values occur
equally often. Choose lifts of the corresponding weights
$0,\ldots,b-1$. Apply \cref{prop:honest-morita} and
\eqref{eq:exceptional-central-degree}.
\end{proof}

For the regular orbit, $F=\mu_N$ and the partition has a single row. For the zero orbit $F=\SL_N$ and $b=N$.
Even in this last case, the degree-zero condition depends on both matrix indices.
\section{Natural representations and row signs}\label{sec:rows}

\subsection{Removing the symplectic multiplicity spaces}

Write $V$ for the natural symplectic or orthogonal space, of dimension
$N$. The acting linear group $G_{\rm lin}$ is $\Sp(V)$ or
$\SO(V)$.  In the orthogonal case we return later to $\Spin(V)$, using the original space $V$.  The partition condition is that each odd part occur with even multiplicity
in the symplectic case and each even part occur with even multiplicity
in the orthogonal case.  In even orthogonal geometry a partition
consisting entirely of even parts has two orbit labels.  We retain
the chosen label and use one specified component of the variety
of complete isotropic flags.

The triple gives an orthogonal direct sum $V=\bigoplus_d V_d\otimes M_d$.
The form on $V_d$ is symmetric for odd $d$ and alternating for
even $d$. Consequently the linear centralizer is
\begin{equation}\label{eq:linF}
 F_{\rm lin}=
 \begin{cases}
 \displaystyle\prod_{d\ {\rm even}}\mathrm O(M_d)
             \times\prod_{d\ {\rm odd}}\Sp(M_d),&G_{\rm lin}=\Sp(V),\\[4pt]
 \displaystyle\mathrm S\!\left(\prod_{d\ {\rm odd}}\mathrm O(M_d)\right)
             \times\prod_{d\ {\rm even}}\Sp(M_d),&G_{\rm lin}=\SO(V).
 \end{cases}
\end{equation}
Here $\mathrm S$ means that the product of the determinants is one. Indeed,
on $V_d\otimes M_d$ the determinant is $(\det g_d)^d$.

The summands with orthogonal multiplicity spaces $M_d$ define a partition,
which we call the \emph{core} $\mu$.  For the other summands write $\dim M_d=2b_d$
and $K_{\rm bg}=\prod_d\Sp_{2b_d}$.  We call these remaining summands the background.  Let $G_\mu$ be the natural group on the core
and take $|W(G_\mu)|=1$ in dimensions zero and one. For $\SO_2$
the Weyl group also has order one.

\begin{proposition}[Background]\label{prop:background}
On the natural linear centralizer, the decorated set for the
original partition is obtained from the core set by inflation and
multiplication of all its multiplicities by
\begin{equation}\label{eq:bg-index}
              c_{\lambda,\mu}=
       \frac{|W(G_{\rm lin})|}
            {|W(G_\mu)|\prod_d(d!)^{b_d}} .
\end{equation}
The factor $K_{\rm bg}$ remains in the coefficient groups of the ring.
\end{proposition}
\begin{proof}
Take the torus with independent inverse weights on each pair of
a hyperbolic basis of the symplectic multiplicity spaces.  Its
centralizer in the ambient group is a Levi with factors $G_\mu$
and one copy of $\GL_d$ for each pair.  On each general linear
factor $e$ is regular. The fixed Springer flags are thus the
disjoint union of \eqref{eq:bg-index} copies of the core Springer
fiber.  The remaining row signs lie in the connected Levi and
preserve each copy.  Apply \eqref{eq:concentrate} and
\cref{lem:exact-rank} to these signs. This gives the claimed
formula for their full decorated set. The row signs detect the
linear-group extensions by \cref{prop:rows-detect} below.  The
background is connected, semisimple and simply connected, and
adds neither components nor characters nor projective classes.
\end{proof}

This recovers Hoang's reduction to even rows for symplectic groups and
odd rows for orthogonal groups \cite[\S9.1]{Hoang}, while retaining the
multiplicity in the original group and the point multipliers. In particular there is
no factor $b_d!$ in the denominator. For the rest of the
combinatorial construction we use $\lambda$ for the core itself.

\subsection{Coordinates on the row group}

Number the $r$ rows in decreasing order of length, fixing an order within
each block of equal rows. Choose the corresponding orthonormal
bases of the multiplicity spaces. We use the group
\[
 P=\begin{cases}
     \F_2^r &\text{in affine type }B,\\
     \{s\in\F_2^r:\sum_i s_i=0\}&\text{in affine types }C,D.
    \end{cases}
\]
The element $s$ multiplies the $i$-th chain by $(-1)^{s_i}$.
At this stage we retain the all-ones vector whenever it belongs to $P$. For a block
$I$ put $\partial_I(s)=\sum_{i\in I}s_i$ and
\[
  \beta_I(s,t)=s_I\cdot t_I+\partial_I(s)\partial_I(t).
\]
Let $A_{\rm det}$ be the image of $\partial=(\partial_I)_I$.
It is the component group of $F_{\rm lin}$. The reflection of the
first coordinate of each block gives a section
$\sigma:A_{\rm det}\to P$.  Each $F_{\rm lin}$-orbit in the
finite set is a single $P$-orbit.

\subsection{The component action in the natural representation}

Write $m_I=|I|$ and let $d_I$ be the common length in block $I$.
The identity component in the natural group is
\[
              K_0=\prod_I\SO(M_{d_I})\times K_{\rm bg}.
\]
Use $\SO_1=1$. The first-coordinate reflections give
$F_{\rm lin}=K_0\rtimes A_{\rm det}$. Write
$p_*=(m_I\bmod2)_I$ when there is a scalar $-I_V$ in the
linear group, and set $p_*=0$ in odd orthogonal dimension.

\begin{proposition}\label{prop:visible-blocks}
In \eqref{eq:levi-actions} the effective component group is
$A_{\rm det}/\langle p_*\rangle$ and the map to $\Xi$ is the
projection to the even multiplicity blocks, with target its
image. Thus the kernel consists of the allowed determinant
signs supported on odd multiplicities, modulo $\langle p_*\rangle$.
\end{proposition}
\begin{proof}
In odd multiplicity the nonidentity determinant can be represented
by a scalar. In multiplicity $2k$ choose a hyperbolic basis and
exchange the two vectors of its last pair. On the torus this changes
the sign of one coordinate, which lies outside the even signed
Weyl group. This includes the exchange of the two simple factors
of $\SO_4$ up to isogeny, and inversion on $\SO_2$.
The central isogenies from the spin group and to the adjoint
group preserve the rational torus and its Weyl group. In
particular they preserve this test for an inner action.
The natural scalar has exactly the stated determinant vector.
\end{proof}

Both the image and the kernel can therefore occur in the same
orbit. The row coordinates retain the kernel as well as the
action on the connected group.

\subsection{Orthogonal double covers from the lattice}

For $\SO_N$ the cocharacter lattice in hyperbolic coordinates
is $\Z^{\lfloor N/2\rfloor}$. The spin lattice is the sublattice
of even coordinate sum, by the coroots of types $B$ and $D$.
In dimension two take the squaring cover. If an involution
negates a space of dimension $2k$, choose $k$ coordinates equal
to one and the rest zero. By \cref{prop:squares-polar} its
lifts have square $z^k$, where $z$ is the nonidentity kernel
element. This is the cocharacter test for a spin lift in these
coordinates, cf.\ \cite[Proposition~2]{JS}.

For a quadratic space $U$ pull back the spin covering along
\[
       \mathrm O(U)\longrightarrow
       \SO\big(U\oplus(\det U)^{\oplus a}\big),\qquad
           g\longmapsto g\oplus(\det g)^{\oplus a}.
\]
For $a=3$ a reflection has square one upstairs. For $a=1$ it
has square $z$. These are the $\mathrm{Pin}^+$ and
$\mathrm{Pin}^-$ covers, respectively, with this convention
for the two signs. Indeed, they have the specified squares
and restrict to the spin cover on $\SO(U)$, which determines
them by \eqref{eq:split-finite}. For $m=\dim U=1$ this just
specifies a double cover of $C_2$.

If $x$ negates $k$ coordinates of $U$, the two square exponents
are
\[
              q^+(x)=\binom{k}{2},\qquad
              q^-(x)=\binom{k}{2}+k\pmod2 ,
\]
as follows by adding $a$ negative coordinates when $k$ is odd.
In a row block put $w_I(s)=|\{i\in I:s_i=1\}|$. The polarization
of $q_I^+(s)=\binom{w_I(s)}2$ is exactly $\beta_I$. With scalar coefficients, the two covers therefore define the same class.
We call it the Pin class.

\subsection{Which row data extend?}

Let $B_0\le A_{\rm det}$ and put $F_{B_0}=K_0\rtimes B_0$,
$H=P\cap F_{B_0}$. A block of size two is called active if
$\partial_I(H)\ne0$. The coinvariant periods of $K_0$ under
$B_0$ are the direct sum over the blocks, with one generator
$l_I$ for the turn of a single plane when $m_I\ge2$.
\begin{equation}\label{eq:block-periods}
\begin{array}{c|c}
\text{block}&\text{summand in }(L_{K_0})_{B_0}\\\hline
m_I\ge3&\Z/2\\
m_I=2\ \text{active}&\Z/2\\
m_I=2\ \text{inactive}&\Z\\
m_I=1\text{ or a symplectic factor}&0
\end{array}
\end{equation}
In fact the period group for $\SO_m$ is of order two for
$m\ge3$, with trivial action, even for $m=4$. For $\SO_2$ it
is infinite cyclic with the determinant action. This proves
the table for arbitrary simultaneous inversions.

\begin{theorem}[Restriction to row signs]\label{prop:rows-detect}
Restriction to $H$ is injective on $\Malg(F_{B_0})$. Its
image consists of the alternating forms
\begin{equation}\label{eq:pin-split}
 \alpha(s,t)=\eta(\partial s,\partial t)+
                \sum_I\varepsilon_I\beta_I(s,t),\qquad
 \eta(b,c)=\alpha(\sigma b,\sigma c),
\end{equation}
with one independent bit per torsion summand of
\eqref{eq:block-periods}. The algebraic realization is the
inflation of $\eta$ plus the Baer sum of the indicated Pin
classes. With coefficients $\mu_2$ the analogous statement holds
for quadratic forms, replacing $\beta_I$ by $q_I^+$ and allowing
one bit also for each inactive block of size two.
\end{theorem}
\begin{proof}
Apply \cref{thm:split-period,prop:squares-polar}. Each Pin
cover records the period on its own block and is trivial over
the first-coordinate section. Every period character to $\mu_2$
is obtained this way. For finite coefficients, the square of a lift of a double flip within the
block determines the corresponding bit.
After passage to scalars the free periods disappear. For
$m_I\ge3$ the commutator of two double flips meeting in one
position gives the bit. For an active two-row block use its
double flip and a member of $\sigma(B_0)$ reflecting the block.
Finally, restriction to the section recovers the entire component class. These tests prove injectivity as well as the description
of the image.
\end{proof}

\begin{corollary}[Local extension criterion]\label{cor:local-extension}
Let $H\le P$ and let $\alpha$ be an alternating form on $H$.
There exist a subgroup containing $K_0$ and an algebraic multiplier on it
whose restriction to the row group is $(H,\alpha)$ if and only if each
adjacent pair of equal rows satisfies
\begin{equation}\label{eq:local-extension}
 z_i=e_i+e_{i+1}\in H,\qquad
 \alpha(z_i,s)=\varepsilon_i(s_i+s_{i+1})\quad(s\in H)
\end{equation}
for some $\varepsilon_i\in\F_2$. The subgroup and class are
then unique. For a double cover apply the same criterion to
the polarization and require $\varepsilon_i=q(z_i)$.
\end{corollary}
\begin{proof}
Necessity follows from \cref{prop:rows-detect}. Conversely the
$z_i$ generate the kernel of $\partial$, so $H$ is the full
preimage in $P$ of $B_0=\partial H$. Evaluating overlapping
double flips against each other makes their bits equal. After
subtracting the corresponding block forms every $z_i$ is in
the radical. The remainder descends to $B_0$. In the quadratic
case it also vanishes on these generators and hence on their
span. Use \cref{prop:rows-detect} again.
\end{proof}

The criterion tests algebraic extension without assuming planarity.
The occurrence theorem determines which of these data arise geometrically.

\subsection{The spin cover of the full stabilizer}
\label{subsec:whole-spin}

In orthogonal geometry $d_I$ is odd for every core block.
The original triple centralizer is
\begin{equation}\label{eq:spin-pullback}
                F=F_{\rm lin}\times_{\SO(V)}\Spin(V).
\end{equation}
A lift of a centralizing element commutes with the triple group
since its commutators there lie in a finite kernel.
For $p\in A_{\rm det}$ set
\begin{equation}\label{eq:det-quadratic}
 q_{\rm det}(p)=
       \sum_I \frac{d_I-1}{2}\,p_I+\sum_{I<J}p_Ip_J
                           \quad\text{in }\F_2 .
\end{equation}

\begin{theorem}\label{thm:spin-cover-sum}
The class of \eqref{eq:spin-pullback} in
$\mathcal E_{\mu_2}(F_{\rm lin})$ is
\begin{equation}\label{eq:spin-baer}
        \sum_I[\mathrm{Pin}^+_I]+\partial^*[q_{\rm det}] .
\end{equation}
In particular on the row group its square exponent and
commutator exponent are
\begin{equation}\label{eq:spin-polar}
 Q_V(s)=\frac{\sum_I d_Iw_I(s)}2\bmod2,\qquad
                     \beta(s,t)=s\cdot t .
\end{equation}
These formulas restrict simultaneously to all $F_{B_0}$.
\end{theorem}
\begin{proof}
The negative space of $s$ gives the first formula in
\eqref{eq:spin-polar}. Its dimension is even. For an even
integer $D$ one has $D/2\equiv\binom D2\bmod2$, while
$\binom{dw}2\equiv\binom w2+\frac{d-1}2w\bmod2$ for $d$ odd.
Expanding the binomial coefficient of the sum gives
$Q_V=\sum_I q_I^++q_{\rm det}\circ\partial$ on $P$.
The double-cover assertion of \cref{prop:rows-detect}
now gives the equality of algebraic extensions.
Since $\sum_Ip_I=0$, polarization of the cross terms in
\eqref{eq:det-quadratic} gives $\sum_I p_Ip'_I$.
This cancels the determinant products in $\sum_I\beta_I$,
leaving $s\cdot t$.
\end{proof}

In particular changing a row length by two can change a square
while leaving the commutator unchanged. The correction in
\eqref{eq:spin-baer} belongs to the ambient covering. The Baer
sum of point multipliers in \eqref{eq:pin-split} has exactly the
component term $\eta$ specified there.

\begin{corollary}\label{cor:spin-components}
Write $\widetilde P$ for the inverse image of $P$ in $F$.
If a core length is repeated, $F/F^\circ=A_{\rm det}$.
Otherwise $F=K_{\rm bg}\times\widetilde P$.
\end{corollary}
\begin{proof}
A repeated block contributes a period mapping onto the spin
kernel by \eqref{eq:block-periods} and \eqref{eq:spin-baer}.
The inverse image of $K_0$ is therefore connected. Without
repetitions $K_0=K_{\rm bg}$ lifts isomorphically by simple
connectedness. Its lift commutes with $\widetilde P$ since the
commutators take values in a finite kernel. The factors intersect
trivially and together map onto $F_{\rm lin}$ with the kernel
already in $\widetilde P$.
\end{proof}

\subsection{The scalar and its two lifts}\label{sec:class-return}

We can now recover the stabilizer and its multiplier from the row diagram.
Multiply the orbit count for the core by \eqref{eq:bg-index}, take the
inverse image of $B_0$ in \eqref{eq:linF}, and use
\eqref{eq:pin-split} on that group. In odd orthogonal dimension
this already gives the effective group. In the symplectic and
even orthogonal groups, we must also descend to the quotient by the scalar
\[
            a=-I_V=\big((-I_{M_d})_{\rm core},k_*\big),
              \qquad k_*=\prod_{\rm background}(-I_{M_d}).
\]
A row stabilizer must contain the all-ones vector $\one$ on the
core. For the empty core use the zero vector.

\begin{proposition}\label{prop:row-descent}
A linear class descends exactly when $\alpha(\one,H)=0$.
Descent is unique if some orthogonal multiplicity is odd or
some two-row block is inactive. Otherwise, fixing the base point gives two descents, corresponding to
the two solutions of
\begin{equation}\label{eq:scalar-phase}
            \xi^2=(-1)^{\sum_I (m_I/2)\varepsilon_I}.
\end{equation}
An element of determinant vector $p\in A_{\rm det}$ takes
$\xi$ to $(-1)^{\sum_I\varepsilon_I p_I}\xi$.
\end{proposition}
\begin{proof}
A lift of $a$ commutes with $K_0$ since the commutator is a
character of order at most two on a connected group. Commutation
with the section is therefore equivalent to $\alpha(\one,H)=0$,
the centrality criterion of \cref{subsec:descent}.
An odd block determinant or an
unreflected $\SO_2$ character is nontrivial on $a$, giving
uniqueness by \cref{thm:cd-torsor}.

For the remaining cases $a\in K_0$ and the quotient still
has the same section of $B_0$. Choose positive hyperbolic
coordinates on the factors of $K_0$. The cocharacter lattice
of $K_0/\langle a\rangle$ adds the vector $u$ with all
coordinates $1/2$. On taking periods and then coinvariants
the presentation in \eqref{eq:block-periods} acquires
\begin{equation}\label{eq:half-period}
             2u=\sum_I (m_I/2)l_I,\qquad
             \sum_I b_I l_I=0\quad(b\in B_0).
\end{equation}
Indeed, the old lattice has index two and the coroots are
unchanged. Each selected reflection reverses one coordinate,
so the second relation is the difference between $u$ and its
translate. We may choose the hyperbolic pairs to realize the
first-coordinate reflections this way. The background has no
periods. All old periods here are torsion. These translate differences are the
central periods of \cref{thm:central-period}. Their vanishing
under the character is the radical condition on $\alpha$. The first
gives \eqref{eq:scalar-phase} for the value $\xi$ of the new
period character at $u$. Conjugating by the section of
$A_{\rm det}$ fixes the component cocycle and translates $u$
by the same rule as in \eqref{eq:half-period}. This proves
the formula, including the case of an empty core.
\end{proof}

The distinct orbit types correspond to the orbits of this action on the
two solutions. Every $p\in A_{\rm det}$ preserves the linear class,
as is also seen from the abelian row group and
\cref{prop:rows-detect}. Thus one keeps the multiplicity if
the two signs are exchanged, and divides it equally otherwise,
by \cref{thm:length-zero-decorated-transport,thm:cd-torsor}.
When a descent is unique one may realize it by the rescaling
in the proof. These rules also specify pulled-back point
extensions, by retaining the chosen central splitting as in
\cref{sec:central}.

\subsection{Oriented coordinates for the center of the spin group}
\label{subsec:spin-orientation}

Suppose $\dim V=2n$ in orthogonal geometry and fix a family
of maximal isotropic spaces. For $U$ in this family choose
hyperbolic coordinates positive on $U$, and let $\omega_U$
be the exponential of $(1/2,\ldots,1/2)$ in the spin torus.
It maps to $-I_V$. With $z$ the covering involution we have
\begin{equation}\label{eq:orient-spin}
  \omega_U^2=z^n,\qquad
  \omega_{U'}=z^{\,n-\dim(U\cap U')}\omega_U,\qquad
  Z(\Spin(V))=\langle z,\omega_U\rangle .
\end{equation}
Indeed, lifts of the scalar are central by connectedness.
A change of one hyperbolic sign changes the exponent by an
integral vector of odd sum. A basis adapted to $U\cap U'$
gives exactly the stated parity. These are the four original
central elements, including when $\omega_U$ has order four.

For the computation of \eqref{eq:half-period} choose maximal
isotropic subspaces $L_d\subset M_d$ in every factor.
All multiplicities are even in this computation. The path of
$u$ in the natural orthogonal group ends at $-I_V$ and its
lift ends at $\omega_{U_0}$, where
\[
                     U_0=\bigoplus_d V_d\otimes L_d.
\]
Indeed, the positive coordinates are repeated $d$ times by the
embedding. With nonempty core we can choose $U_0$ in the
reference family by exchanging the choice on a single odd
length. For an empty core the family is forced. In this
case there is an intrinsic description in terms of the orbit.

\begin{proposition}\label{prop:very-even-sign}
For a very even partition the maximal isotropic subspace
\[
               U_e=\sum_{j\ge1}(\ker e^j\cap\operatorname{im}e^j)
\]
distinguishes the two orbits by its family. The lift of the
natural scalar belonging to the connected background is
\begin{equation}\label{eq:very-even-lift}
                         \omega_{U_0}=z^{n/2}\omega_{U_e}.
\end{equation}
\end{proposition}
\begin{proof}
On a chain of even length $d$ the sum selects its top $d/2$
positions. They are isotropic by the invariant form and have
half the total dimension. The construction is orthogonally
equivariant and a determinant-minus-one isometry exchanges
the two families. The background is simply connected, so
the lift of the path of $u$ lies in the connected background.
Writing $\dim M_d=2b_d$, we find
$\dim(U_e\cap U_0)=\sum_d(d/2)b_d=n/2$. Now use
\eqref{eq:orient-spin}.
\end{proof}

The two orbit labels give the same flag counts and different marked embeddings. For convolution pull back the effective
extensions along the actual maps from \eqref{eq:spin-pullback}
and use the character conditions of \cref{sec:central} on
the elements of \eqref{eq:orient-spin}.
\section{Two words for a stabilizer and a multiplier}\label{sec:words}

We now introduce the coordinates used in \cref{main:classical}. In a
diagram, the letters $A$ and $B$ denote the two words. We use the same
letters elsewhere for root systems.

\subsection{Characters and their lifts}

Put $Q=\{q\in\F_2^r:\sum_iq_i=0\}$ and write $q(t)=q\cdot t$.
In type $B$ these are the characters trivial on the scalar. In
type $C$ the number of rows is odd and every character of $P$
has a unique even representative. In type $D$ keep both even
representatives, which differ by $\one=(1,\ldots,1)$. When
$B,D$ have a nonempty core, $\one$ belongs to every actual
stabilizer and has zero commutator there. This follows on the core
from central neutrality, and then from \cref{prop:background}.
For a point with row stabilizer $H$ and form $\alpha$, define its
\emph{enhanced space} by
\begin{equation}\label{eq:enhanced}
 L(H,\alpha)=\{(s,q)\in P\times Q:s\in H,\quad
                    q(t)=\alpha(s,t)\ \text{for all }t\in H\}.
\end{equation}
Projection to $s$ recovers $H$, and evaluation recovers $\alpha$.
This space is totally singular for $q(s)$, with polar form
\[
             [(s,q),(t,p)]=q(t)+p(s).
\]
Its dimension in types $B,C,D$ is $r,r-1,r$, respectively.
Indeed, the fiber for a fixed $s$ is a translate of the annihilator
of $H$, including both representatives in type $D$.

Let $x_i=\sum_{j\le i}s_j$, with $x_0=0$. For the real row positions
$1,\ldots,r$ put
\begin{equation}\label{eq:words}
        A_i=q_i+x_{i-1+[i\ {\rm even}]},\qquad
        B_i=q_i+x_{i-1+[i\ {\rm odd}]} .
\end{equation}
Brackets denote indicators. Add the positions in
\cref{tab:words}. A star fixes the value to zero. A position
labeled $x_r$ is free to vary with the word.

\begin{table}[ht]
\centering\small
\caption{Additional positions in the two words (read in increasing order of position). A star ($0^*$) fixes the position value to $0$, whereas $x_r$ is free to vary with the word.}
\label{tab:words}
\begin{tabular}{@{}lcc@{}}
\toprule
Affine type & Extra positions of $A$ & Extra positions of $B$\\ \midrule
$B$ ($r$ even) & $A_0=0^*,\ A_{r+1}=x_r$ & none\\
$B$ ($r$ odd) & $A_0=0^*$ & $B_{r+1}=x_r$\\
$C$ ($r$ odd) & $A_0=0^*$ & $B_{r+1}=0^*$\\
$D$ ($r$ even) & none & none\\ \bottomrule
\end{tabular}
\end{table}

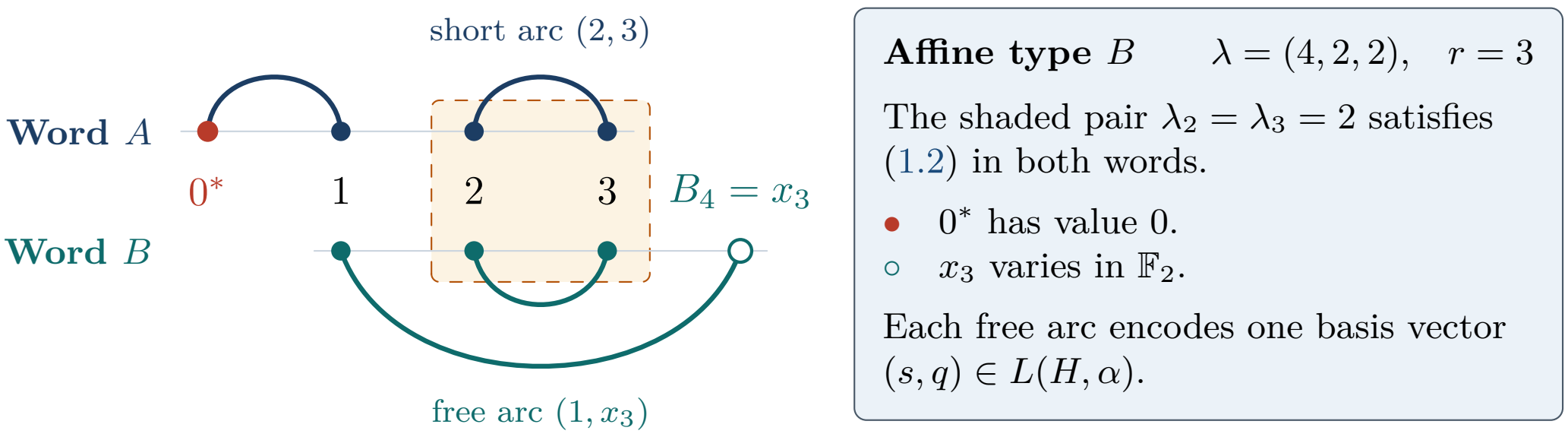
\begin{figure}[!htbp]
\centering
\begin{tikzpicture}[x=1.16cm,y=1.0cm,line cap=round,font=\small]
  \fill[figSand,rounded corners=2pt] (1.68,-.79) rectangle (3.32,.79);
  \draw[figAmber,dashed,rounded corners=2pt] (1.68,-.79) rectangle (3.32,.79);
  \draw[figRule] (-.2,.52) -- (3.2,.52);
  \draw[figRule] (.8,-.52) -- (4.2,-.52);
  \node[text=figNavy,font=\footnotesize\bfseries,anchor=east] at (-.3,.52) {Word $A$};
  \node[text=figTeal,font=\footnotesize\bfseries,anchor=east] at (-.3,-.52) {Word $B$};
  \foreach \a/\b in {0/1,2/3}{
    \draw[figNavy,very thick] (\a,.52) to[out=85,in=95,looseness=1.4] (\b,.52);
  }
  \draw[figTeal,very thick] (1,-.52) to[out=-70,in=-110,looseness=1.05] (4,-.52);
  \draw[figTeal,very thick] (2,-.52) to[out=-80,in=-100,looseness=1.4] (3,-.52);
  \fill[figCoral] (0,.52) circle (2.6pt);
  \node[figCoral] at (0,0) {$0^*$};
  \foreach \x in {1,2,3}{
    \fill[figNavy] (\x,.52) circle (2.4pt);
    \fill[figTeal] (\x,-.52) circle (2.4pt);
    \node at (\x,0) {$\x$};
  }
  \draw[figTeal,fill=white,thick] (4,-.52) circle (2.8pt);
  \node[figTeal] at (4,0) {$B_4=x_3$};
  \node[figNavy,font=\scriptsize] at (2.5,1.38) {short arc $(2,3)$};
  \node[figTeal,font=\scriptsize] at (2.5,-1.94) {free arc $(1,x_3)$};
  \node[rounded corners=3pt,draw=figSlate,fill=figIce,align=left,font=\footnotesize,
        inner sep=7pt,anchor=west] at (4.85,-.2)
    {\textbf{Affine type $B$}\qquad $\lambda=(4,2,2)$,\quad $r=3$\\[5pt]
     The shaded pair $\lambda_2=\lambda_3=2$ satisfies\\
     \eqref{eq:intro-rule} in both words.\\[4pt]
     \textcolor{figCoral}{$\bullet$}\quad $0^*$ has value $0$.\\
     \textcolor{figTeal}{$\circ$}\quad $x_3$ varies in $\F_2$.\\[4pt]
     Each free arc encodes one basis vector\\
     $(s,q)\in L(H,\alpha)$.};
\end{tikzpicture}
\caption{The two words in \eqref{eq:words} and \cref{tab:words} for $\lambda=(4,2,2)$
in affine type $B$. The upper arcs give the matching for word $A$ on
$\{0^*,1,2,3\}$. The lower arcs give the matching for word $B$ on
$\{1,2,3,4\}$, with $B_4=x_3$.}
\label{fig:two-word-example}
\end{figure}

Both words have even length and even sum (see \cref{fig:two-word-example} for a worked example in affine type $B$). Indeed, prefix terms
in $A$ cancel in pairs starting at even positions and those in $B$
in pairs starting at odd positions, with the extra term supplied
at the end when required. Since $s_i=A_i+B_i$, one recovers
$s$ and then $q$. Comparing dimensions shows that this map is a bijection from $P\times Q$
onto the pairs of words satisfying the parity and fixed-value conditions. For $r=0$ use two empty words in type $D$ and the
two-position zero word with an empty second word in type $B$.

\begin{definition}
A diagram is a pair of perfect matchings of the two ordered sets
of positions. It is \emph{planar} if neither matching has two arcs
$(i,j),(k,l)$ with $i<k<j<l$. Its space consists of the word pairs
constant on each arc. Every arc has an independent value in
$\F_2$ except an arc containing a starred position, which has
value zero. We also call a space $L$ planar if its image under
\eqref{eq:words} is exactly the space of a planar diagram.
\end{definition}

Every arc of a noncrossing perfect matching joins positions of
opposite parity. In each word at most one arc is fixed at zero.
We can therefore recover the matching by grouping positions whose values
agree throughout the space. In particular, different diagrams
cannot describe the same enhanced space.

\begin{lemma}\label{lem:formal}
Every planar diagram arises from a unique formal pair $(H,\alpha)$
as in \eqref{eq:enhanced}. If $K_L$ is the projection of its
space to $q$, then that space is
\begin{equation}\label{eq:common-shear}
       \{(s,q)\in P\times Q:q\in K_L,\ 
                          (s+q)\cdot K_L=0\}.
\end{equation}
The last condition requires vanishing on all of $K_L$.
\end{lemma}
\begin{proof}
For each free arc, take the generator that is one at its two endpoints
and zero everywhere else. Its $s$-coordinate is the indicator of the real
endpoints. For an arc of $A$, the $q$-coordinate is
$x_{h-1}+[h\text{ odd}]s_h$ at position $h$, and for $B$
interchange odd and even. If both endpoints are real, the two values agree. For an arc ending in the active extra position
the value at the sole real point is zero. Thus $q(s)=0$.

For a generator in $A$, $q$ is constant on each pair
$(1,2),(3,4),\ldots$ and vanishes on a remaining last position.
For $B$ it is constant on $(2,3),(4,5),\ldots$ and vanishes
on the unpaired real positions. In the same word, $q\cdot p=0$
and $s\cdot p$ is the crossing number modulo two for distinct
arcs, by the prefix formula. In opposite words $s+q$ is constant
on each of the pairs supporting the other character. It follows
that $(s+q)\cdot p=0$ for every two generators.

This proves inclusion in \eqref{eq:common-shear}. In type $D$ the
projection $K_L$ contains $\one$, obtained by setting both words
to one. Counting the independent arc values on the left and the
dimension of the annihilator on the right gives $r,r-1,r$ on
both sides for $B,C,D$. Thus equality holds. Put $H=\pr_s L$.
The formula $\alpha(s,t)=q(t)$ for $(s,q)\in L$ is independent
of the choice of $q$, by total singularity. It gives an
alternating form and the defining conditions of
\eqref{eq:enhanced} now give equality by dimension.
\end{proof}

\subsection{The effect of a short arc}

For two adjacent real positions put
\[
 z_i=e_i+e_{i+1},\qquad
 \delta_i(t)=t_i+t_{i+1},\qquad v_{i,j}=(z_i,j\delta_i)
 \quad(j=0,1).
\]
We represent $\delta_i$ by its two-position indicator.  The local
operation needed below is
\begin{equation}\label{eq:contraction}
             T_{i,j}L=(L\cap v_{i,j}^{\perp})+\F_2 v_{i,j}.
\end{equation}
If $i$ is even, $v_{i,0}$ changes just positions $i,i+1$ of $A$
and $v_{i,1}$ just those of $B$. If $i$ is odd interchange the
words. Orthogonality is the condition that the two corresponding
positions be equal.

\begin{figure}[!htbp]
\centering
\begin{tikzpicture}[x=1.02cm,y=1cm,line cap=round,font=\small,>=Stealth]
  \node[figNavy,font=\footnotesize\bfseries,anchor=center] at (5.55,1.92)
    {(a) $v_{i,j}\notin L$: rewiring in the active word ($A$ if $i+j$ even, $B$ if $i+j$ odd)};
  \foreach \a in {0,6.8}{
    \draw[figRule,line width=0.85pt] (\a-0.35,0)--(\a+4.65,0);
    \node[figSlate,font=\scriptsize] at (\a+0.78,-0.25) {$\cdots$};
    \node[figSlate,font=\scriptsize] at (\a+3.52,-0.25) {$\cdots$};
    \foreach \x/\name in {0/u, 1.65/i, 2.65/{i+1}, 4.3/v}{
      \fill[figNavy] (\a+\x,0) circle (2.1pt);
      \node[below=3pt,font=\footnotesize] at (\a+\x,0) {$\name$};
    }
  }
  \draw[figNavy,very thick] (0,0) to[out=85,in=95,looseness=1.28] (1.65,0);
  \draw[figNavy,very thick] (2.65,0) to[out=85,in=95,looseness=1.28] (4.3,0);
  \draw[figTeal,very thick] (6.8,0) to[out=78,in=102,looseness=0.92] (11.1,0);
  \draw[figCoral,very thick] (8.45,0) to[out=85,in=95,looseness=1.45] (9.45,0);
  \draw[->,very thick,figNavy] (4.95,0.62)--(6.15,0.62) node[midway,above] {$T_{i,j}$};

  \begin{scope}[yshift=-3.13cm]
    \node[figNavy,font=\footnotesize\bfseries,anchor=center] at (5.55,1.92)
      {(b) $v_{i,j}\in L$: short arc $(i,i+1)$ already present (weight $2$ in \cref{lem:sign})};
    \foreach \a in {0,6.8}{
      \draw[figRule,line width=0.85pt] (\a-0.35,0)--(\a+4.65,0);
      \foreach \x/\name in {0/u, 1.65/i, 2.65/{i+1}, 4.3/v}{
        \fill[figNavy] (\a+\x,0) circle (2.1pt);
        \node[below=3pt,font=\footnotesize] at (\a+\x,0) {$\name$};
      }
    }
    \draw[figNavy,very thick] (0,0) to[out=78,in=102,looseness=0.92] (4.3,0);
    \draw[figCoral,very thick] (1.65,0) to[out=85,in=95,looseness=1.45] (2.65,0);
    \draw[figTeal,very thick] (6.8,0) to[out=78,in=102,looseness=0.92] (11.1,0);
    \draw[figCoral,very thick] (8.45,0) to[out=85,in=95,looseness=1.45] (9.45,0);
    \draw[->,very thick,figNavy] (4.95,0.62)--(6.15,0.62) node[midway,above] {$T_{i,j}$};
    \node[rounded corners=2.5pt,draw=figAmber,fill=figSand,text=figAmber,font=\footnotesize\bfseries,inner sep=3.5pt]
      at (12.12,0.55) {$\times 2$};
  \end{scope}
\end{tikzpicture}
\caption{The local Temperley--Lieb operation $T_{i,j}$ of \cref{lem:surgery,prop:two-arcs}, acting on one word while leaving the other unchanged. (a) When $v_{i,j}\notin L$, the partners $u,v$ are reconnected and $(i,i+1)$ becomes a new short arc. (b) When $(i,i+1)$ is already paired ($v_{i,j}\in L$), $T_{i,j}$ preserves the matching. Its weighted version in \cref{lem:sign} gives multiplicity two.}
\label{fig:TL}
\end{figure}
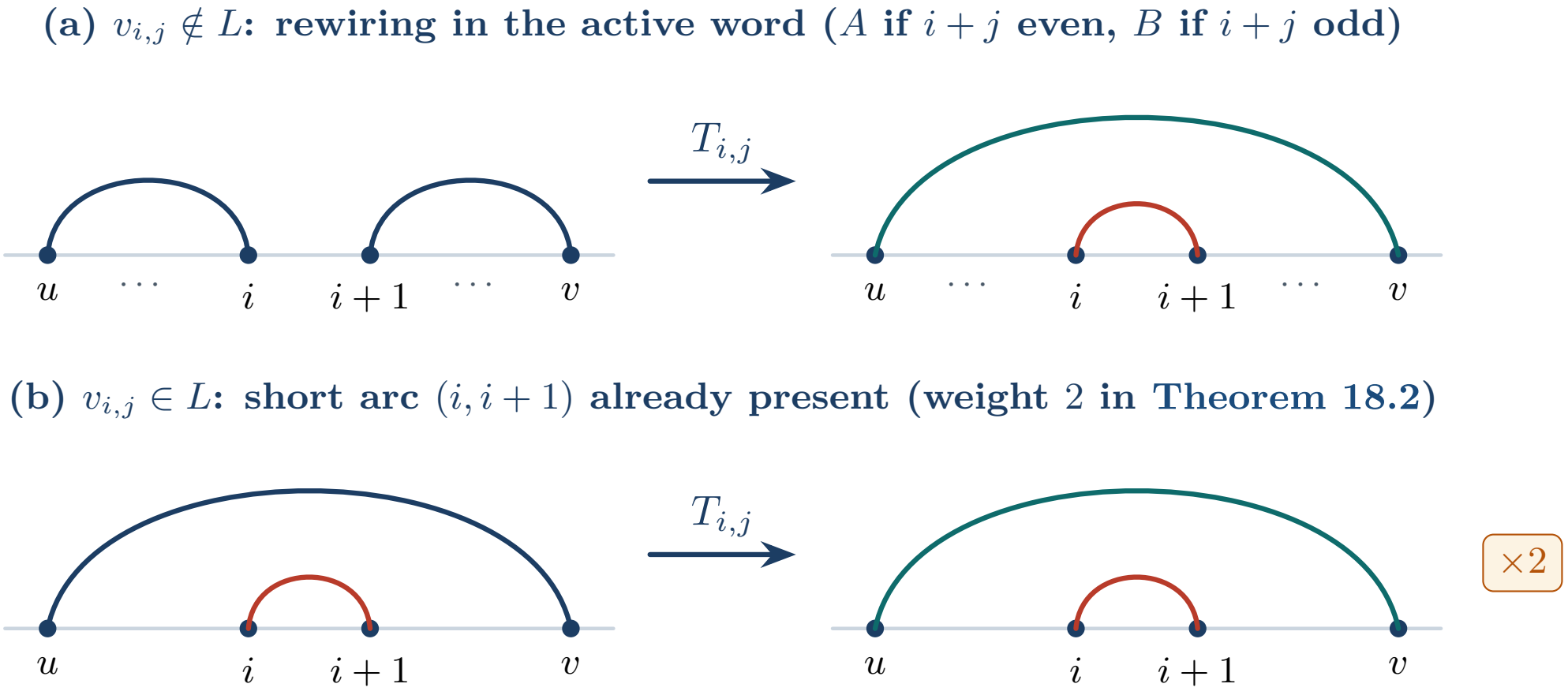

\begin{lemma}\label{lem:surgery}
If $L$ is planar, so is $T_{i,j}L$. This operation forces the
short arc $(i,i+1)$ in the specified matching. If it is already
there, the diagram is unchanged. Otherwise the former partners
are joined. The other word is unchanged.
\end{lemma}
\begin{proof}
Taking the intersection forces the values on the two incident arcs to agree. Adding
$v_{i,j}$ makes the new short arc free. The former partners retain their common value, which is zero if either
position is fixed.
Connecting them along the two old arcs and the interval between
$i$ and $i+1$ creates no crossing (see \cref{fig:TL}).
\end{proof}

\subsection{Constraints from equal rows without assuming planarity}

For adjacent equal rows, \cref{cor:local-extension} says exactly
that for some $\varepsilon\in\F_2$
\begin{equation}\label{eq:short}
      \alpha(z_i,t)=\varepsilon\delta_i(t)\quad(t\in H),\qquad
      v_{i,\varepsilon}\in L\subseteq v_{i,\varepsilon}^{\perp}.
\end{equation}
Membership of $v_{i,\varepsilon}$ includes $z_i\in H$.
Thus in one word the two positions agree and can be flipped
independently of all other positions. When $\delta_i|_H=0$
both words have this property. Conversely, the data extend algebraically whenever such a vector exists
for every adjacent pair of equal rows. When $L$ is planar, it is exactly the
short-arc condition of \eqref{eq:intro-rule}.

\begin{lemma}[Removing two equal rows]\label{lem:delete}
Delete two adjacent equal rows of length $d$ to obtain $\mu$.
Embed the remaining row group by setting these positions to zero.
Every orbit in the model restricts to a union of orbits occurring for $\mu$.  If the space is already planar, its restriction is
obtained in each matching by deleting the two positions and
joining their old partners when necessary.
\end{lemma}
\begin{proof}
Use the rotation torus with inverse weights on the two isotropic
axes of the multiplicity plane. It commutes with the remaining
row signs. Its fixed flags are copies of the smaller flags times
the regular flag of $\GL_d$, indexed by the Weyl cosets for the
Levi $G_\mu\times\GL_d$. The argument of \cref{prop:background}
gives equality of the restricted decorated multiset with
\[
              \frac{|W(G_{\rm lin})|}{|W(G_\mu)|\,d!}
\]
copies of the smaller one. A single orbit can split when a whole
length disappears. Its restricted orbits all have the same
decoration since the row group is abelian.

For the linear assertion impose $s_i=s_{i+1}=0$ and delete these
two positions from $q$. The result is the full restricted
enhanced space. Indeed, a prescribed remaining character and
$\alpha(s,-)$ on $H$ agree on the intersection, hence glue and
extend. The scalar condition in types $B,D$, or the unique even
representative in type $C$, gives an even word. By \eqref{eq:short}
the deleted entries of $q$ are equal. In type $D$ taking the
complement realizes the other representative on the remaining
rows. In the two words the constraints are
$A_i=B_i,A_{i+1}=B_{i+1}$. The freely variable short arc on one
side imposes precisely equality of the two values on the other.
This joins the former partners. Prefix sums and parities at the
remaining positions are unchanged after reindexing.
\end{proof}

\begin{corollary}\label{cor:easy-delete}
If the smaller spaces are planar, an actual $L$ is planar as soon
as some equal pair has $\delta_i|_H=0$ or there are three
consecutive equal rows.
\end{corollary}
\begin{proof}
In the first case two independent short arcs can be inserted back.
In the second, evaluate \eqref{eq:short} for the two adjacent pairs
at each other's double flip. The two values of $\varepsilon$ agree,
so the short arcs belong to opposite words. Suppose their values
are $a=A_i=A_{i+1}$ and $b=B_{i+1}=B_{i+2}$. Both can be changed
independently. Restricting the first two rows to zero sets just
$a=B_i=b$. This imposes no condition on the other free coordinates.
In the smaller word the surviving position $B_{i+2}$ represents
the old $B_i$. Therefore reconstruction amounts to inserting an
independent short arc into each word at the prescribed places,
with the other positions in the same order. This proves planarity
without assuming in advance that $L$ is a matching space.
\end{proof}
\section{The first line of a fixed flag}\label{sec:first-line}

It remains to treat a block of exactly two rows. An open subset of the
variety of first lines admits a natural double cover.
Its completion is a product with $\mathbb P^1$. \Cref{lem:graph} specifies the stabilizers for which the two
compactifications give the same ranks.

\subsection{The open set of nonisotropic lines}

Let $X_\lambda=(\cB_e)^{T_h}$. Apart from the initial cases of dimension zero and the groups $\SO_1,\SO_2$,
we project each isotropic flag to its first line $\ell$. This is a weight
line annihilated by $e$. If its weight is $d-1$, then
$\ell\subset V_d^{\rm top}\otimes M_d$. These weights define
$P$-stable open and closed parts $X_d$ of $X_\lambda$.
The remaining flag is a flag in $\ell^\perp/\ell$ with the
induced data.  For even orthogonal spaces we use the induced
maximal-isotropic component.

Assume for now that every multiplicity is at most two.
For $d=1$ the line must be isotropic in $M_1$. There is no such
line when the multiplicity is one. When it is two, the two
possibilities are exchanged by any element with $\delta_i=1$.
For $H$ containing such an element, the rank
$b_{H,\gamma}(X_1;1)$ vanishes. Indeed, the two summands of every
invariant class are exchanged and their sum is zero in
coinvariants.

For $d>1$ every line in the highest-weight space is isotropic
in $V$, even if it is nonisotropic in $M_d$. Choose as $\ell_0$
the last coordinate axis in $M_d$. The fiber there is
\begin{equation}\label{eq:shorten}
          Z_d=X_{\lambda^\downarrow_d},\qquad
              \lambda^\downarrow_d:\quad d\longmapsto d-2
\end{equation}
on the last occurrence of $d$, with a zero row removed.
Removing the top and bottom of the chosen chain leaves one
chain of length $d-2$ with its usual Dynkin weights. A scalar
change of basis normalizes its form.  In the orthogonal case
a reflection of a remaining odd chain, commuting with all row
signs, can adjust the orientation. The row order is still
nonincreasing, even if the shortened chain joins an existing
block. When the multiplicity is one, $X_d$ coincides with $Z_d$.

A row disappears only when $d=2$ in type $B$, where $P$ acts on $Z_d$
by forgetting the last bit. In \eqref{eq:enhanced} this amounts to adjoining a free
coordinate $s_r$ with $q_r=0$.  When $r$ is even, the former last extra
position of $B$ becomes the real position $B_r=x_{r-1}$ while $A$ gains
the free short arc $(r,r+1)$, and when $r$ is odd the roles of $A$ and
$B$ are interchanged.  In both cases inflation preserves planarity.

Now let $d>1$ have multiplicity two on $i,i+1$. Write $z=z_i$,
$\delta=\delta_i$. In isotropic coordinates of the orthogonal
plane $M_d$ let $\rho(u)$ have diagonal entries $u,u^{-1}$.
Thus $\rho(-1)=z$ and $t\rho(u)t^{-1}=\rho(u^{(-1)^{\delta(t)}})$.
Let $U\subset X_d$ be the locus where the line in $M_d$ is
nonisotropic. Give $C=\mathbb P^1\times Z_d$ the action of
$\Gamma=S\times P$, $S=\F_2$, defined by
\begin{equation}\label{eq:torsor-action}
 (a,t)(u,F_\bullet)=
        \big((-1)^a u^{(-1)^{\delta(t)}},\,(az+t) F_\bullet\big).
\end{equation}
Here a flag of $Z_d$ is regarded as a flag with first line
$\ell_0$. The map
\[
       \Gm\times Z_d\longrightarrow U,\qquad
              (u,F_\bullet)\longmapsto \rho(u)F_\bullet
\]
is a $P$-equivariant $S$-torsor. It is the pullback of the map
$u\mapsto \rho(u)\ell_0$ on first lines. In isotropic coordinates
this is $u\mapsto c u^2$ for a nonzero constant $c$.
The latter map extends to the two projective lines, so the graph
closure lies in their closed fiber product. Both open restrictions
in \cref{lem:graph} are therefore exact. Zero and infinity correspond to the two isotropic lines. An element with
$\delta=1$ exchanges the two parts of each boundary, even if an
entire component of $X_d$ maps to an isotropic line. It follows that
\begin{equation}\label{eq:graph-equality}
   b_{H,\gamma}(X_d;1)=b_{H,\gamma}(\mathbb P^1\times Z_d;S)
                  \qquad(\delta|_H\ne0).
\end{equation}

\subsection{The two summands and the mixed commutator}

In homogeneous coordinates for $\mathbb P^1$, the matrices
implementing \eqref{eq:torsor-action} are
\[
       D^a J^{\delta(t)},\qquad
       D=\begin{pmatrix}-1&0\\0&1\end{pmatrix},\qquad
       J=\begin{pmatrix}0&1\\1&0\end{pmatrix}.
\]
They satisfy $JD=-DJ$. The resulting commutator form is
\begin{equation}\label{eq:mixed-sign}
              b((a,t),(a',t'))=a\delta(t')+a'\delta(t).
\end{equation}
Its restriction to each of the two factors is zero.

\begin{lemma}\label{lem:line-summands}
Take the smaller actual model, inflated to $P$ as in
\eqref{eq:shorten}. Pull it back to $\Gamma$ by
$\phi(a,t)=az+t$. Take two copies, adding $jb$ to the
point multipliers of copy $j=0,1$. The ordinary and cyclic
diagrams for $\mathbb P^1\times Z_d$ with auxiliary group $S$
are those of the $S$-equivariant simple objects of this model
over the coefficient field of \eqref{eq:concentrate}.
\end{lemma}
\begin{proof}
Let $V_2$ be the two-dimensional space carrying the displayed
matrices.  The bundle
$\mathcal E=\mathcal O\oplus(\mathcal O(-1)\otimes V_2^\vee)$
has an honest $\Gamma$-linearization, since the two scalar actions
in its second summand cancel. After forgetting equivariance it
is a tilting generator of the projective line. Its endomorphism
algebra is triangular with semisimple quotient
$\C\oplus\End(V_2^\vee)$, the last block carrying conjugation by
the projective action. Use the exterior product of this bundle
with the smaller tilting generator. The relative projective-line
resolution of the diagonal gives generation and the K\"unneth
formula gives vanishing of higher self-extensions. After taking
support on the smaller fiber the radical quotient is
\[
                 S_{\rm small}\otimes
                       (\C\oplus\End(V_2^\vee)).
\]
The sum of the two radical ideals is nilpotent and the displayed
quotient is semisimple.  The smaller Dynkin torus acts on the first
factor only. Apply \eqref{eq:concentrate} with the finite groups
$S$ and $S\times\langle s\rangle$. The second matrix block retains
\eqref{eq:mixed-sign}. In particular transport by $t$ on its
$S$-lifts includes tensoring by $a\mapsto(-1)^{a\delta(t)}$.
\end{proof}

\begin{proposition}\label{prop:two-arcs}
For an orbit $(H_0,\alpha_0)$ of the inflated smaller model write
$L_0=L(H_0,\alpha_0)$. The summand indexed by $j$ in \cref{lem:line-summands} gives the space
$T_{i,j}L_0$. The corresponding orbit type occurs twice in this summand
if $v_{i,j}\in L_0$, and once otherwise.
\end{proposition}
\begin{proof}
If $z\notin H_0$, the auxiliary group acts freely on the orbit.
There is one lift per two-point orbit. Its stabilizer in $P$ is
$H'=H_0+\langle z\rangle$. Projection of the stabilizer in
$\Gamma$ is an isomorphism onto $H'$ with inverse
$h+az\mapsto(a,h+az)$. Its form is
\[
 \alpha'(h+az,h'+a'z)=\alpha_0(h,h')
             +j\{a\delta(h')+a'\delta(h)\}.
\]
For $s=h+az$ the equations on $q$ are
$q|_{H_0}=\alpha_0(h,-)+ja\delta$ and $q(z)=j\delta(h)$.
Subtracting $a v_{i,j}$ gives exactly
$L_0\cap v_{i,j}^\perp$.

When $z\in H_0$, each point admits two $S$-lifts, interchanged by the
character $\xi(h)=\alpha_0(z,h)+j\delta(h)$.  Because any
implementation of $H'=\ker(\xi|_{H_0})$ commutes with that of $S$, the
resulting stabilizer is $H'$ with form $\alpha_0|_{H'}$, giving two
orbits if $\xi=0$ and one orbit if $\xi\ne 0$.  In
\eqref{eq:contraction}, intersecting restricts $s$ to $\ker\xi$: when
$\xi\ne 0$, adjoining $v_{i,j}$ accommodates both extensions of a given
character from $\ker\xi$ to $H_0$, whereas when $\xi=0$ the vector
$v_{i,j}$ already lies in $L_0$.  This establishes all assertions.
\end{proof}

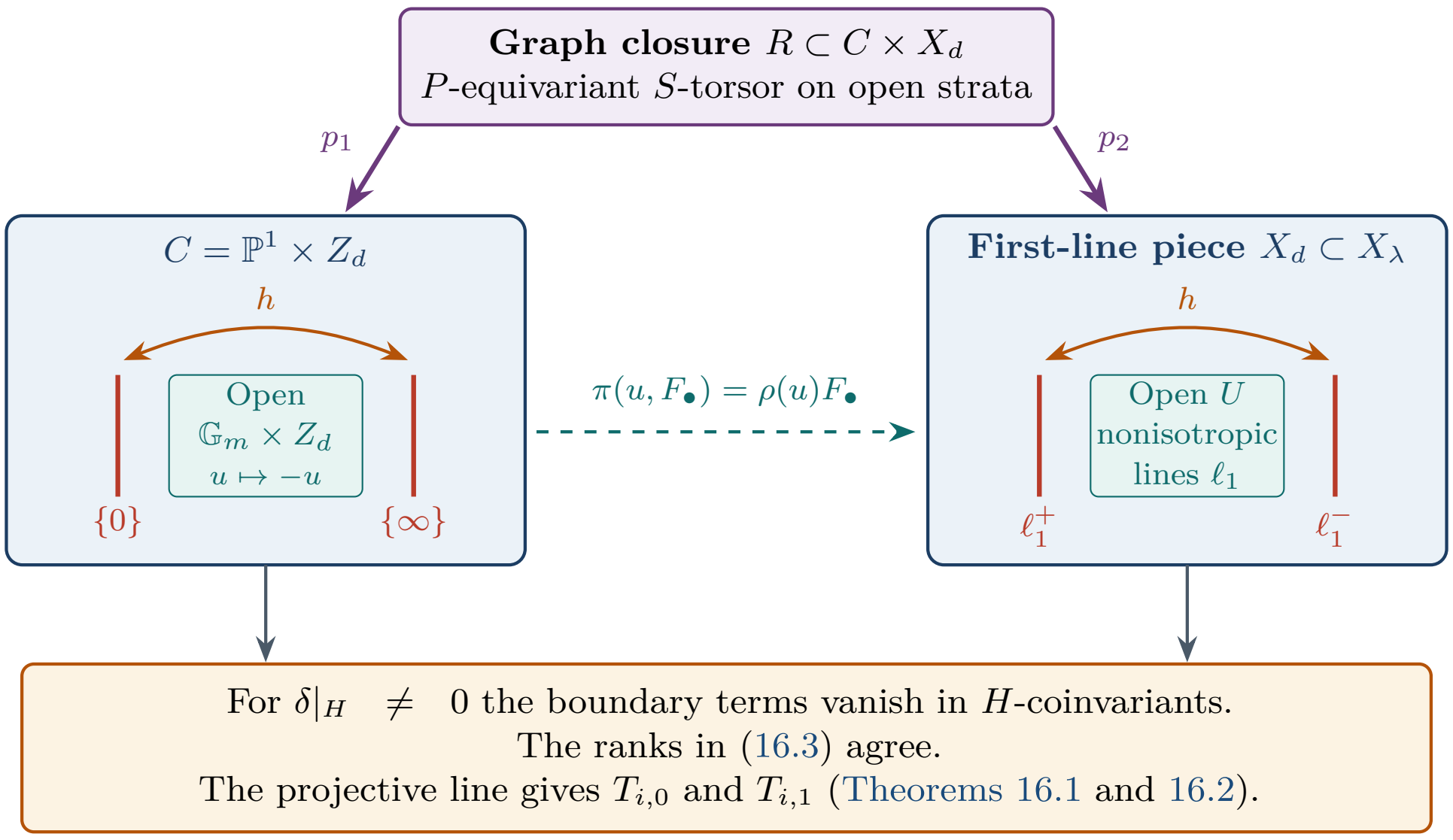
\begin{figure}[!htbp]
\centering
\begin{tikzpicture}[font=\footnotesize, >=Stealth]
  \node[rounded corners=3pt,draw=figPlum,fill=figLavender,thick,align=center,inner sep=5pt] (R) at (5.75,4.16)
    {\textbf{Graph closure $R\subset C\times X_d$}\\$P$-equivariant $S$-torsor on open strata};

  \begin{scope}[xshift=0cm,yshift=0cm]
    \draw[rounded corners=4pt,draw=figNavy,fill=figIce,thick] (-0.58,-0.22) rectangle (3.98,2.85);
    \node[text=figNavy,font=\footnotesize\bfseries] at (1.7,2.56) {$C = \mathbb P^1\times Z_d$};
    \draw[rounded corners=2pt,draw=figTeal,fill=figMint] (0.85,0.38) rectangle (2.55,1.45);
    \node[text=figTeal,align=center,font=\scriptsize] at (1.7,0.92) {Open\\$\Gm\times Z_d$\\{\tiny $u\mapsto -u$}};
    \draw[figCoral,very thick] (0.4,0.38) -- (0.4,1.45);
    \draw[figCoral,very thick] (3.0,0.38) -- (3.0,1.45);
    \node[text=figCoral,font=\scriptsize,below=-1.5pt] at (0.4,0.38) {$\{0\}$};
    \node[text=figCoral,font=\scriptsize,below=-1.5pt] at (3.0,0.38) {$\{\infty\}$};
    \draw[<->,figAmber,thick] (0.45,1.58) to[bend left=22] node[above=1pt,font=\scriptsize] {$h$} (2.95,1.58);
  \end{scope}

  \begin{scope}[xshift=8.1cm,yshift=0cm]
    \draw[rounded corners=4pt,draw=figNavy,fill=figIce,thick] (-0.58,-0.22) rectangle (3.98,2.85);
    \node[text=figNavy,font=\footnotesize\bfseries] at (1.7,2.56) {First-line piece $X_d\subset X_\lambda$};
    \draw[rounded corners=2pt,draw=figTeal,fill=figMint] (0.85,0.38) rectangle (2.55,1.45);
    \node[text=figTeal,align=center,font=\scriptsize] at (1.7,0.92) {Open $U$\\nonisotropic\\lines $\ell_1$};
    \draw[figCoral,very thick] (0.4,0.38) -- (0.4,1.45);
    \draw[figCoral,very thick] (3.0,0.38) -- (3.0,1.45);
    \node[text=figCoral,font=\scriptsize,below=-1.5pt] at (0.4,0.38) {$\ell_1^+$};
    \node[text=figCoral,font=\scriptsize,below=-1.5pt] at (3.0,0.38) {$\ell_1^-$};
    \draw[<->,figAmber,thick] (0.45,1.58) to[bend left=22] node[above=1pt,font=\scriptsize] {$h$} (2.95,1.58);
  \end{scope}

  \draw[->,very thick,figPlum] (R.south west) -- node[above left,font=\scriptsize] {$p_1$} (2.4,2.88);
  \draw[->,very thick,figPlum] (R.south east) -- node[above right,font=\scriptsize] {$p_2$} (9.1,2.88);
  \draw[->,thick,figTeal,dashed] (4.08,0.95) -- node[above=2pt,font=\scriptsize] {$\pi(u,F_\bullet)=\rho(u)F_\bullet$} (7.41,0.95);

  \node[rounded corners=3pt,draw=figAmber,fill=figSand,thick,align=center,inner sep=5.5pt,text width=12cm] (bot) at (5.75,-1.83)
    {For $\delta|_H\ne0$ the boundary terms vanish in $H$-coinvariants.\\The ranks in \eqref{eq:graph-equality} agree.\\
     The projective line gives $T_{i,0}$ and $T_{i,1}$ (\cref{lem:line-summands,prop:two-arcs}).};
  \draw[->,thick,figSlate] (1.7,-.22) -- (bot.north -| 1.7,0);
  \draw[->,thick,figSlate] (9.8,-.22) -- (bot.north -| 9.8,0);
\end{tikzpicture}
\caption{The open map $\Gm\times Z_d\to U$ is an $S$-torsor.
For $h\in H$ with $\delta(h)=1$ the boundary pieces are exchanged on
both sides. The comparison in \cref{lem:graph} concerns the ranks
$b_{H,\gamma}$, with auxiliary group $S$ on the left.}
\label{fig:first-line}
\end{figure}

\Cref{fig:first-line} summarizes this two-compactification comparison and its reduction to the two local surgery operations of \cref{fig:TL}.

\begin{theorem}[Planarity]\label{thm:planarity}
Every actual enhanced space in the classical row model is planar,
and its matching satisfies \eqref{eq:intro-rule}.
\end{theorem}
\begin{proof}
Induct on the natural dimension. For the empty flag, $\SO_1$
and either specified flag component of $\SO_2$ the assertion is
immediate from a single point.  Let $b_{H,\gamma}(X_\lambda;1)>0$.
If \cref{cor:easy-delete} applies we are done. Otherwise every
multiplicity is at most two and on every double block
$\delta|_H\ne0$. By additivity there is a first weight with
$b_{H,\gamma}(X_d;1)>0$. The case $d=1$ has already been
excluded. For a singleton use \eqref{eq:shorten}, and for a
double block use \eqref{eq:graph-equality} and
\cref{prop:two-arcs}. Every contribution comes from a smaller
space by an operation preserving planarity. The condition on
equal rows follows from \eqref{eq:short}. The induction includes
strict partitions throughout.
\end{proof}
\section{Which diagrams occur?}\label{sec:occurrence}

Call a planar diagram \emph{admissible} if it satisfies
\eqref{eq:intro-rule}. We prove the converse to \cref{thm:planarity}.
The main difficulty in reversing the induction is that deleting two rows
can erase a local spin class.

\subsection{When is deletion injective?}

Start with a formal admissible diagram and its $(H,\alpha)$.
In a block $I$ of $m$ equal rows let
$E_I$ be the even signs supported just on $I$. By
\cref{cor:local-extension} its short arcs give the algebraic
stabilizer and multiplier, even before occurrence has been proved.
In particular $E_I\subset H$ and
\begin{equation}\label{eq:block}
             (\alpha+\varepsilon_I\beta_I)(E_I,H)=0
\end{equation}
for a common $\varepsilon_I$. When $m\ge3$ or when $m=2$ and
$\partial_I|_H\ne0$, the bit is unique. When $m=2$ and
$\partial_I|_H=0$, both words have the short arc and
$\beta_I|_H=0$. Here $\partial_I$ denotes the determinant of the entire block.

The linear argument in \cref{lem:delete} applies to these formal spaces,
since it uses only \eqref{eq:short}. Deleting the first
two rows of a block preserves admissibility. Each short arc still required after deletion already joined adjacent
positions and remains in place.

Suppose $m\ge4$ and $\partial_I|_H\ne0$. After deleting two
rows there are still at least two rows of the block. The
remaining signs map onto $P/E_I$, and the restricted stabilizer
still has nonzero determinant on the block. Thus the old
stabilizer is the sum of the restricted stabilizer and $E_I$.
The remaining diagram determines $\varepsilon_I$. Subtracting
$\varepsilon_I\beta_I|_H$ leaves a form that vanishes against $E_I$, so
\eqref{eq:block} recovers this form by inflation from $H/E_I$. If the smaller orbit occurs, the multiset assertion in \cref{lem:delete}
provides an orbit in the original model whose restriction contains it.
Uniqueness of this reconstruction forces the target orbit to occur.

\subsection{Complete chains in a flag}

Consider now a block of length $d$ with $m=2k+1\ge3$, or with
$m=2k\ge2$ and $\partial_I|_H=0$. Delete its first $2k$ rows
to obtain $\mu$. In the odd case put $P_0=P$, and in the even
case put $P_0=\ker\partial_I$. There is a surjection
\[
            \theta:P_0\longrightarrow P_\mu,\qquad
                   \ker\theta=E_I.
\]
It fixes all other signs and in the odd case assigns the sign
$\partial_I$ to the surviving row. If $(H_\mu,\alpha_\mu)$ is
the restriction obtained by setting the deleted signs to zero,
then
\begin{equation}\label{eq:chain-form}
 H=\theta^{-1}(H_\mu),\qquad
 \alpha=\theta^*\alpha_\mu+\varepsilon_I\beta_I|_H .
\end{equation}
Indeed, the zero-filled section has at most one nonzero position
in $I$, so the restriction of $\beta_I$ to the section is zero.

\begin{lemma}[Complete chains]\label{lem:complete}
Require the first $kd$ successive one-dimensional quotients of
the fixed flag to have weights
\begin{equation}\label{eq:chains}
                  (d-1,d-3,\ldots,1-d)^k .
\end{equation}
This open and closed part of $X_\lambda$ contains a $P_0$-stable
open and closed union isomorphic, as a $P_0$-variety, to
\[
                     \mathcal F(M_d)\times X_\mu ,
\]
where $\mathcal F(M_d)$ is the variety of complete isotropic
flags of the orthogonal space $M_d$, with one maximal-isotropic
component chosen in even dimension. The action on the second
factor is through $\theta$. If $P_0\ne P$ the other coset moves
this union to a disjoint union.
\end{lemma}
\begin{proof}
The successive weights are locally constant.  For the first string
take a nonzero vector $v$ of weight $1-d$ in $F_d$. As
$eF_j\subset F_{j-1}$, it satisfies $e^dv=0$. In a longer
chain containing this weight, $e^d$ is injective on that weight
space. A shorter chain has no such weight. Thus $v$ belongs to
the lowest weight space of the $d$-chains. Its iterates force the
first $d$ spaces to be the successive steps of one entire
$V_d\otimes\ell$. This subspace is totally isotropic exactly when
$\ell$ is isotropic in $M_d$. This includes $d=1$.

Quotienting by the whole chain replaces $M_d$ by
$\ell^\perp/\ell$. Iterate to obtain a maximal isotropic flag with
last member $L$. These operations in families take weight
subbundles, images of constant rank and perpendicular quotients.
Taking successive inverse images constructs the inverse algebraic
map. If $m$ is even the residual space in the block is zero.
If $m$ is odd, the determinant sequences for
$L\subset L^\perp\subset M_d$ give the canonical isomorphism
\[
                       L^\perp/L\simeq\det M_d .
\]
The factors $\det L$ and $\det L^\vee$ cancel. The two forms
differ by a nonzero constant on the connected projective base.
The resulting constant line carries exactly the determinant
character. This proves the product assertion including the
action on the remaining row.

For even $m$, determinant one preserves each component of
$\mathcal F(M_d)$ and determinant minus one exchanges them.
In even orthogonal geometry, after choosing the component of this
factor, the induced component on the residual space is constant.
When the latter space is nonzero its orientation may be adjusted
by a reflection of an odd row commuting with all remaining signs.
When it vanishes, $d$ is odd and the codimension of the intersection
of two maximal isotropic subspaces is multiplied by $d$ on tensoring
with $V_d$. Exactly one component then gives the specified ambient
orientation, and $P_0=P$. This proves all assertions.
\end{proof}

\subsection{The missing spin class}

Put $Y_0=\mathcal F(M_d)$ in \cref{lem:complete}. The trivial line
$\mathcal L_0$ and a spinor line $\mathcal L_1$ have projective
$P_0$-actions with forms $0$ and $\beta_I$. Indeed, choose on this flag variety the homogeneous
line bundle of the spin group for the weight
\[
                    \tfrac12(e_1+\cdots+e_k),
           \qquad k=\lfloor \dim M_d/2\rfloor ,
\]
using hyperbolic coordinates adapted to the base flag.
It is an integral weight on the even-sum cocharacter lattice
and takes value $-1$ on the covering involution. Thus it
defines a projective line bundle action on the orthogonal
flags with multiplier the scalar pushout of the spin cover.
In dimension two use the same character on the covering torus
over a point.

For even $m$ only even flips act on the chosen family. For
odd $m$ the action on flags of $x=t_I$ is the action of
$x^\circ=x+|x|\one$, with $|x|$ its parity. By
\cref{prop:squares-polar} the commutator exponent on even flips
is the dot product. For odd $m$,
$x^\circ\cdot y^\circ=x\cdot y+|x||y|$. Both cases give
precisely $\beta_I$.

\begin{lemma}\label{lem:spinor-occurrence}
If $(H_\mu,\alpha_\mu)$ occurs for $\mu$, both choices on the
right of \eqref{eq:chain-form} occur for $\lambda$. If the two
choices coincide, this asserts occurrence of the common type.
\end{lemma}
\begin{proof}
Pull back the smaller diagram of ordinary and cyclic groups by
$\theta$. Its stabilizer is $H$ and its form is
$\theta^*\alpha_\mu$. Write $p:Y_0\times X_\mu\to X_\mu$.
The two maps
\[
       a\longmapsto\mathcal L_j\boxtimes a,\qquad
       b\longmapsto Rp_*(\mathcal L_j^\vee\otimes b)
\]
commute with $P_0$ on ordinary groups and compose to the identity
in this order, since $R\Gamma(Y_0,\mathcal O)=\C$. The latter
identity follows by the tower of isotropic lines. Each base is
a smooth projective quadric with no higher structure sheaf
cohomology, by the degree-two hypersurface sequence. At the end
we take the specified point in dimension two.

For each $s\in H$ separately, choose an implementation on the
line with square one. Transport by $h\in H$ changes this
implementation by the sign $j\beta_I(s,h)$. Hence exterior
product takes the joint image in \eqref{eq:joint-image} to the
joint image with the form shifted by $j\beta_I$. We do not require the choices for individual cyclic subgroups to give a
simultaneous linearization. The ordinary left inverse is still a left inverse
after transfer and passage to coinvariants. The positive rank
in \eqref{eq:exact-rank} therefore survives.

Extending classes by zero from the open-and-closed product, note that
when $[P:P_0]=2$, transfer to $P$ followed by projection onto the chosen
factor reduces to transfer to $P_0$, because the complementary translate
has disjoint support.  Since projection commutes with $H$, the relation
persists on $H$-coinvariants, and \cref{lem:exact-rank} applies.
\end{proof}

\subsection{Reversing the first-line operation}

It remains to treat single rows and blocks of two rows whose determinant
is nontrivial on $H$. At a double block exactly one
matching has the short arc. If $d>1$ and the shorter diagram $D'$
gives the required diagram $D$ by $T_{i,j}$, then $D$ occurs whenever $D'$ does. Here the \emph{equality} in \eqref{eq:graph-equality} allows us to pass
from the product back to the original flag variety. For a singleton the assertion follows from
\eqref{eq:shorten} with no short-arc operation.

\begin{lemma}\label{lem:rightmost}
Except in the initial one-point cases, we can always shorten a row and
find an admissible preimage under the hypotheses above.
\end{lemma}
\begin{proof}
Suppose first that $r\ge3$. Each word has at most two extra
positions and they are at the ends. It therefore has an arc with
both ends real. An innermost such arc is a real short arc. If the
last two rows are equal, choose the word \emph{without} the
last short arc. Otherwise choose either word. Let $(p,p+1)$ be
the rightmost real short arc of the chosen word.

If $p$ is the last position in its block, shorten row $p$ by two. Its
length remains positive. The only possible new equality is between rows
$p$ and $p+1$, which are already joined by an arc. We can therefore keep
the same diagram for the smaller partition.  In particular, if the shortened row
was the second member of a pair, the operation restoring the old short
arc leaves this diagram unchanged.

Otherwise $p$ begins a double block and $p+1<r$ by the choice
of word. Shorten row $p+1$. The only possible new equality is
at $p+1,p+2$. If it is already satisfied, use the same diagram.
If it requires a new arc, let $v$ be the partner of $p+2$ in
the chosen word and make the replacement
\[
             (p,p+1),\ (p+2,v)
                    \longmapsto (p,v),\ (p+1,p+2).
\]
This slides the adjacent arc by one and preserves planarity.
By our choice of the rightmost real short arc, the old arc at $p+2$
could not have been a real short arc. No other required short arc is lost. A fixed or extra
partner $v$ keeps its prescribed convention. The operation
$T_{p,j}$ on this word recovers the desired diagram. In particular
the shorter partition is allowed to have a triple block.

For a single row, shorten it repeatedly and use inflation for the final
symplectic row of length two. For two unequal rows, the matching without
extra positions pairs the rows, so we shorten the first.  For two equal rows, the determinant is trivial in the orthogonal case.
In the symplectic case with nontrivial determinant, $B$ contains $(1,2)$
and $A$ contains $(0,1),(2,3)$. Shortening the second row preserves this
diagram. At length two, the diagram is the inflation of the one-row diagram.
\end{proof}

\begin{theorem}[Exact support]\label{thm:occurrence}
Every admissible diagram occurs in the model for the linear centralizer.
\end{theorem}
\begin{proof}
We argue by induction on the dimension of the natural representation,
treating all diagrams at once.
For an odd multiplicity at least three or an even multiplicity
with trivial block determinant on $H$, use
\cref{lem:complete,lem:spinor-occurrence}. For even multiplicity
at least four with nontrivial determinant use the injective
removal at the beginning of the section. In all other cases use
\cref{lem:rightmost} and the first-line comparison. Each operation
strictly decreases the dimension. Together with
\cref{thm:planarity} this proves \eqref{eq:intro-rule} in both
directions.
\end{proof}

\smallskip\noindent
\emph{Comparison of flag conventions.}
The uniqueness argument following \cref{lem:exact-rank} applies
to the row signs by \cref{hyp:model}. These signs meet every
component, and \cref{prop:rows-detect} recovers the multiplier
on the linear stabilizer. This gives the comparison with Hoang's finite model
\cite[\S1.2, Definition~3.2]{Hoang} without having to match individual
tilting generators.

We now explain how to pass to the full orthogonal group and all maximal
isotropic flags, as in \cite[\S9.2]{Hoang}.
For a nonempty all-odd partition put
$Q_0=F_{\rm lin}$ and $\widehat Q=\prod_d\mathrm O(M_d)$,
with full row group $\widehat P=\F_2^r$.
In odd dimension $\widehat Q=Q_0\times\langle-I_V\rangle$
and the action on flags is pulled back from $Q_0$.
In even dimension a single row flip exchanges the two families.
Writing $X^+$ for the chosen Springer fiber and $Y^+$ for its
model, use
\[
     \widehat Q\times^{Q_0}X^+,\qquad
     \widehat Q\times^{Q_0}Y^+ .
\]
For any subgroup of $\widehat P$, equivariant sheaves on each
orbit of families are determined by their restriction to one
family with its stabilizer action. Forgetting takes the sum of
the translates. This gives the same ordinary and Klein images
on both sides. Uniqueness applies to $\widehat P$, and the proof
of \cref{prop:rows-detect} applies verbatim with unrestricted
determinant signs. The extra row flip commutes with $P$, so it
identifies no two distinct decorations from the chosen family.
Both conversions depend only on the ordered multiplicities.

\begin{corollary}[Hoang's Conjecture 9.7]\label{cor:hoang97}
Fix the geometric series. Assume all rows are even in symplectic
geometry or all rows are odd in orthogonal geometry. If the
multiplicities in decreasing order of distinct lengths are fixed,
the isomorphism types of centrally extended orbits for the
natural linear centralizer are independent of those lengths.
\end{corollary}
\begin{proof}
The linear group in \eqref{eq:linF}, the characters in
\eqref{eq:pin-split} and the condition \eqref{eq:intro-rule}
all use only the ordered multiplicities. The operation of
\cite[\S9.3]{Hoang} reduces positive multiplicities in the
transpose to one or two according to parity. This preserves the
ordered equalities of the original rows and the type of their
forms. The assertion follows. Neither the number of copies of
a given orbit nor the squares in the original spin cover are
part of this assertion. (Generating functions for the exact number of occurring orbit types and a characteristic-$2$ crossing-arc criterion are recorded in \cref{app:green}.)
\end{proof}
\section{A recurrence for the multiplicities}\label{sec:multiplicities}

\subsection{From fixed flags to diagram coefficients}

For each planar diagram $D$ let $(H_D,\alpha_D)$ be its row
decoration and put
\begin{align}
 \Theta_D(s,t)&=[P:H_D]\one_{s,t\in H_D}(-1)^{\alpha_D(s,t)},\\
 \Phi_D(s,q)&=|P|^{-1}\sum_{t\in P}\Theta_D(s,t)(-1)^{q(t)}
                 =\one_{(s,q)\in L_D} . \label{eq:phi}
\end{align}
Write $\mathcal N_\lambda=\sum_D n_D(\lambda)[D]$ for the formal
sum, with one copy per \emph{orbit}.  By \cref{prop:pairs,thm:planarity}
\begin{equation}\label{eq:classical-F}
           F_\lambda(s,t)=\eul(\cB_e^{s,t})
                         =\sum_D n_D(\lambda)\Theta_D(s,t).
\end{equation}
The planarity theorem is essential here. Linear independence
within a list of proposed columns cannot establish that the list
contains the geometric support.

\begin{lemma}\label{lem:pivots}
On the word space the incidence functions $\Phi_D$ admit an
integer unitriangular evaluation matrix. In particular all the
$\Theta_D$ are linearly independent.
\end{lemma}
\begin{proof}
For a noncrossing matching $T$ on $2l$ positions form its
parenthesis word $w_T$, with zero at a left point and one at
a right point. Flip the even-numbered positions in the word,
counting from the first position. This gives an even word $x_T$.
If there is a fixed position, complement the whole word if necessary
to make its value zero. For a second matching $U$ set
\[
           D_{TU}=\one_{\{x_T\text{ constant on the arcs of }U\}} .
\]
Every arc joins positions of opposite parity. Hence $D_{TU}=1$
exactly when $w_T$ has opposite values on the two ends of each
arc of $U$. Among these words $w_U$ is lexicographically first
for $0<1$. Noncrossing matchings are recovered from their
parenthesis words by the usual stack pairing. The resulting matrix
is lower unitriangular. For two words use the tensor product of
these matrices and invert \eqref{eq:words} on each test pair.
Both character representatives in type $D$ give the same incidence.
The same proof works for any subfamily by taking a principal
submatrix.
\end{proof}

\subsection{The sign of an adjacent transposition}

Let $E_i^A$ and $E_i^B$ act on the free abelian group of planar
diagrams. Force the short arc at $i,i+1$ in the indicated word
as in \cref{lem:surgery}. If the arc is already present, multiply the diagram by two. These are the two commuting actions of the
local \TL\ generators of loop value two. Let $J_i^+$ insert the
short arc at $i,i+1$ in \emph{both} words of a diagram with two
fewer rows, shifting old positions from $i$ on by two. Set
\begin{equation}\label{eq:signedswap}
                   S_i=-(1-E_i^A)(1-E_i^B).
\end{equation}
Here the plus on $J_i^+$ distinguishes insertion from the
cyclic character operation in \cref{subsec:cyclic-test}.
View a diagram as its function $\Theta_D$ and write
$c_i=(s_i,t_i)$ for the four possible joint signs.

\begin{lemma}\label{lem:sign}
For a diagram function $F$, the operator $S_i$ interchanges
$c_i,c_{i+1}$ and multiplies by $-1$ if they are equal and by
$1$ otherwise. Moreover
\begin{equation}\label{eq:insert}
 (J_i^+ F)(c)=u_r\,\one_{c_i=c_{i+1}}F(c_{\rm rem}),\qquad
 u_r=\frac{|P_r|}{2|P_{r-2}|}=
 \begin{cases}1& D,\ r=2,\\2&\text{otherwise}.\end{cases}
\end{equation}
Here $P_j$ denotes the row group on $j$ rows and we set $|P_0|=1$.
The remaining word is used only on the indicated support.
\end{lemma}
\begin{proof}
Write $z=z_i,\delta=\delta_i$ and order the two local operators
as $E_0,E_1$ according to $v_{i,j}$. On taking the Fourier
transform in $t$ we obtain
\[
  \widehat{E_jF}(s,q)=\one_{q(z)=j\delta(s)}
       \big(\widehat F(s,q)+\widehat F(s+z,q+j\delta)\big).
\]
This is precisely the equality of the two positions followed by
summing over their common value. It includes the factor two on
a pre-existing short arc. Transforming back gives
\[
 E_jF(s,t)=\tfrac12\sum_{a,b\in\F_2}
   (-1)^{j(a\delta(t)+b\delta(s))}F(s+az,t+bz).
\]
For distinct characters only the original and interchanged terms
remain in $E_0+E_1$, and $E_0E_1=0$ there. For equal characters
$E_0+E_1$ and $E_0E_1$ both sum over the four common changes
of character. This proves the sign rule. Simultaneous insertion
requires equality of both signs and adds $\langle z\rangle$
to the smaller stabilizer, with $z$ in the radical of the form.
The ratio of orbit sizes is $u_r$.
\end{proof}

\subsection{One pass through each block}

For a length $d$ with row interval $[a,b]$ write $\mu_d$ for
the partition obtained by deleting two complete rows of length
$d$ when $a<b$. Write $W_N$ for the finite Weyl group of the
natural group of dimension $N$ in the current series (with $|W_0|=1$). Define
\[
              K_d=\frac{|W_{N-2}|}
                         {|W_{N-2d}|\,(d-1)!}\qquad(a<b).
\]
The operator $\operatorname{Inf}$ in the next formula is the
identity except for the disappearing last row of length two.
There it is the insertion at the end described after
\eqref{eq:shorten}.

\begin{theorem}[First-line recurrence]\label{thm:scan}
Initialize the one-point cases with the unique diagram of
multiplicity one. These are the empty core, $\SO_1$, and one
chosen component for $\SO_2$. For each block $[a,b]$ of length
$d$ start anew at $b$, and compute
\begin{equation}\label{eq:scan}
 \begin{aligned}
 U_b&=\begin{cases}
       \operatorname{Inf}\mathcal N_{\lambda^\downarrow_d},&d>1,\\
       0,&d=1,
       \end{cases}\\
 U_i&=S_i U_{i+1}+\frac{2K_d}{u_r}J_i^+\mathcal N_{\mu_d},
                          &&a\le i<b,\\
 \mathcal N_\lambda&=\sum_{[a,b]}\ \sum_{i=a}^b U_i .
 \end{aligned}
\end{equation}
Each complete block sum has nonnegative integral coefficients and
is the contribution of $X_d$. Individual $U_i$ may have negative
coefficients.
\end{theorem}
\begin{proof}
Fix $s,t$ and the first weight $d-1$. Let $m_c$ be the number
of rows of character $c$ in the block. A joint eigenline in $M_d$
of character $c$ belongs to a nondegenerate space of dimension $m_c$.
The Euler characteristics of its nonisotropic and isotropic line
loci are respectively $m_c\bmod2$ and $2\lfloor m_c/2\rfloor$,
by subtracting the smooth quadric from projective space. At
$d=1$ only the isotropic locus is allowed.

For a nonisotropic line, move its character to the end of the block
and shorten the row. The fiber contribution is the corresponding
smaller fixed-pair value by \eqref{eq:shorten}. For an isotropic
line choose a hyperbolic plane of that character containing it.
Passing to the perpendicular quotient shortens two chains of
length $d$ to two of length $d-1$. One chain loses its highest weight and the other its lowest. The grading
inherited from the original chains need not be a Dynkin grading. Since
we need only the Euler characteristic, we first drop the fixed-point
condition for this grading and then use the torus that scales the two
chains with opposite weights.
It commutes with both signs. The Levi has a $\GL_{d-1}$ factor with a regular nilpotent element.
The remaining factor acts on a natural space of dimension $N-2d$. The fixed
flags thus give $K_d$ copies of the contribution for $\mu_d$,
with the indicated character pair removed. At $d=1$ the factor is
absent. In even orthogonal geometry we count the chosen component
throughout. The construction gives constant Euler characteristic
on each of these first-line strata. Permutations of equal chains
may be corrected by a sign to preserve the ambient determinant.

Consequently, if $w^{h,c}$ moves one instance of character $c$ to
the shortened row and $w^{v,c}$ removes two such instances, the
block contributes
\begin{equation}\label{eq:Euler-scan}
 [d>1]\sum_{m_c\ {\rm odd}} F_{\lambda^\downarrow_d}(w^{h,c})
   + K_d\sum_{m_c\ge2}2\lfloor m_c/2\rfloor F_{\mu_d}(w^{v,c}).
\end{equation}
An empty second sum requires no definition of $K_d$.

Expand \eqref{eq:scan} on the functions. A term from $U_b$
moves the selected position to the end with one minus sign per
equal character passed. Over the $m_c$ choices these signs sum to
$\sum_{h=0}^{m_c-1}(-1)^h=m_c\bmod2$. The insertion terms in
$U_p$ are
\[
       \frac{2K_d}{u_r}
         \sum_{q=p+1}^{b} S_p\cdots S_{q-2}J_{q-1}^+
                                        \mathcal N_{\mu_d}.
\]
For equal characters at $p,q$ this brings $p$ to the place just
before $q$, acquiring one minus sign per occurrence of the same
character strictly between them. All other pairs give zero. The
signed count for one character is
\[
             \sum_{1\le h<k\le m_c}(-1)^{k-h-1}
                   =\lfloor m_c/2\rfloor .
\]
Together with \eqref{eq:insert} this proves
\eqref{eq:Euler-scan}. Summing over blocks gives
\eqref{eq:classical-F}. The uniqueness in \cref{lem:pivots}
proves the recurrence. For the assertion about each block,
apply the open and closed splitting in \cref{app:fixed-splitting}
to $X_d$ and use the same uniqueness there.
\end{proof}

The recurrence requires linearly many operations on diagram
vectors per partition visited. The number of partitions visited
and the lengths of the vectors may both be large. No inverse of
a matrix indexed by all diagrams is required. An independent
formula using Green functions is given in \cref{app:green}.

\begin{example}\label{ex:222}
For $\lambda=(2^3)$ the word positions are $0,1,2,3$ and
$1,2,3,4$. The two equalities among the row lengths leave exactly the two pairs shown in \cref{fig:222}.
The first has the short arcs $(2,3)$ in $A$ and $(1,2)$ in $B$.
It has $\varepsilon=0$. The other has $(1,2)$ in $A$ and $(2,3)$
in $B$ and has $\varepsilon=1$. Both stabilizers are the full
row group. The total Euler characteristic is $12$ by
\eqref{eq:Euler-scan}. For $s=(1,1,0)$ and $t=(0,1,1)$ the
three joint eigenspaces are regular symplectic planes. Their flags
can be shuffled in $3!=6$ ways. Hence $n_0+n_1=12$ and
$n_0-n_1=6$. This gives the two parts of sizes nine and three
in \cite[\S3, Theorem~2 of the preprint]{BDD}. In a mixed corner the coefficient has
the nontrivial spin character. Thus the product detects the difference between the two classes.
\end{example}

\FloatBarrier
\section{Independence of cell modules}\label{sec:modules}

We now use the two words to construct an integral left inverse to the
map sending each orbit type to the class of its cell module.
Write $R_F^\mathrm{cell}=
\C\otimes_\Z K_0(\Bimod_{S_e}^F)$.
Let $p_O$ be the diagonal identity on one copy of an orbit of
type $O$. We begin with the natural linear centralizer. Throughout this section, $F$ denotes $F_{\rm lin}$ unless otherwise indicated.

\begin{theorem}\label{thm:modules}
For affine $B,C,D$ choose one orbit of each distinct decorated
type. The classes $[R_F^\mathrm{cell}p_O]$ generate a free direct
summand of the Grothendieck group of finitely generated projective
$R_F^\mathrm{cell}$-modules. The analogous assertion holds after
pullback to the original spin centralizer, indexing by distinct
types after pullback.
\end{theorem}
\begin{proof}
Put $R=R_F^\mathrm{cell}$. For $s\in P$ use the finite-dimensional
left $R$-module
\[
          M(s)=K_0((S_e\text{-}\mathrm{mod})^{\langle s\rangle})
              \otimes_{R(\langle s\rangle),\operatorname{ev}_s}\C .
\]
The action is restriction of the bimodule followed by tensor
product over $S_e$. It commutes with the transport action of $P$.
Write $M(s,q)$ for its $q$-isotypic space. For a diagram $D$
representing $O$, the fixed point lines in \cref{prop:pairs}
give
\begin{equation}\label{eq:hom-evaluation}
 \dim_\C\Hom_R(Rp_O,M(s,q))=\dim p_O M(s,q)=\Phi_D(s,q).
\end{equation}
Indeed, $P$ is transitive on the orbit. If $s$ fixes it the
representation is induced from $h\mapsto(-1)^{\alpha_D(s,h)}$
on $H_D$. Otherwise it vanishes at this evaluation. The Hom
dimensions define integer-valued homomorphisms on projective
$K_0$. The unitriangular evaluation of \cref{lem:pivots} proves
the first assertion.

For the spin assertion let $\widetilde P$ be the inverse image
of $P$ in the original spin centralizer.  By \eqref{eq:spin-polar} the commutator
exponent of two lifts is $\beta(s,t)=s\cdot t$.
Adding $\beta$ to the multiplier is the change
$q\mapsto q+s$ in \eqref{eq:enhanced}.  It exchanges the two
words, identifying the auxiliary points of type $C$ at the
same place in the circular order. Denote this exchange by $\tau$.

Two types become isomorphic under pullback exactly when they
are equal or exchanged by $\tau$. To see this, first compare
stabilizers through their determinant images.  If a multiplier
difference splits over the inverse image of a fixed stabilizer,
a splitting restricts on the central kernel to either the trivial
or the nontrivial character. In the first case it descends, and
in the second it descends after subtraction of the spin cover
class. This is the exact sequence of \cref{thm:cd-torsor}
applied to the spin cover. The algebraic class of this cover on
the stabilizer is detected by the displayed row commutator,
by \cref{prop:rows-detect}.  Conjugation adds no further
identification since the determinant group has representatives
in the abelian row group. Thus one indexes the pullback types
by unordered pairs.

Choose a lift $\tilde s$ of $s$, allowing order four. Specialize
at $\tilde s$ for its actual cyclic subgroup. The centralizer of
$\tilde s$ in $\widetilde P$ maps onto
$P_s=\ker\beta(s,-)$. Use the character pulled back from $q|_{P_s}$.
The calculation of \eqref{eq:hom-evaluation} now gives
\[
 \widetilde\Phi_D(s,q)=
   \begin{cases}
    \Phi_D(s,q),&P_s=P,\\
    \Phi_D(s,q)+\Phi_{\tau D}(s,q),&[P:P_s]=2 .
   \end{cases}
\]
For $s\in H_D$ there are $[P:P_s+H_D]$ orbits on $P/H_D$,
each contributing if $q$ agrees with $\alpha_D(s,-)$ on
$P_s\cap H_D$. This proves the formula, including when the two
summands agree. The kernel of the cover acts trivially in the
transport on the fixed point lines, because we use the pulled-back
algebra.

Order the single-word matchings as in \cref{lem:pivots}, using
the same circular starting point on both sides. Use the test
pairs $(x_i,x_j)$ with $i\le j$. Then $P_s=P$ exactly when
$i=j$. For type $D$ this is equality modulo complement, and two
different test words cannot be complements since the original
parenthesis words all begin with zero. For a column $\{u,v\}$ with
$u\le v$ the entry, writing $D_{iu}$ for the single-word tests, is
\[
    \begin{cases}
        D_{iu}D_{iv},& i=j,\\
        D_{iu}D_{jv}+D_{iv}D_{ju},& i<j .
    \end{cases}
\]
A nonzero entry requires $i\ge u,\ j\ge v$. The diagonal entries
are one, including those for a fixed diagram under $\tau$.
This proves the integral splitting on the pullback.
\end{proof}

\begin{corollary}[Hoang's Conjecture 9.4]\label{cor:hoang94}
In the distinguished case, the classes of the left cell modules
corresponding to nonisomorphic centrally extended orbits are
linearly independent in the Grothendieck group of finite-dimensional
modules.
\end{corollary}
\begin{proof}
Here the geometric centralizer is finite. The complexified
based ring is a finite-dimensional semisimple algebra. Indeed, in
the left regular representation the basis is orthonormal and
the adjoint is the involution by \eqref{eq:recip}. Its radical
is stable under the involution and cannot contain a nonzero
positive operator. Hence all finite-dimensional modules are
projective. Apply \cref{thm:modules}. For the effective group in
the distinguished case, use the scalar quotient directly in
\eqref{eq:hom-evaluation}. The stabilizers contain the scalar
and the characters used there are trivial on it. For the full orthogonal convention described before
\cref{cor:hoang97}, the same tests work on the induced or inflated
model. In even dimension take $s\in P$ and extend $q$ to
$\widehat P$. The stabilizer and form on the induced orbit
are the original ones, so \eqref{eq:hom-evaluation} has the
same value. In odd dimension inflate $q$ and use the lift of
$s$ in $P$. Thus the same triangular minor works, without
identifying the two convolution rings. Extension of scalars
also gives independence for the rational formulation.
\end{proof}

Hoang's conjecture \cite[Conjecture~9.4]{Hoang} concerns the finite case
of the corollary. In positive dimension our result concerns the group
$K_0$ of projective modules. The proof therefore does not require a
contravariant Hom functor to be exact on all modules. Taken together, \cref{thm:typeA,thm:planarity,thm:occurrence,thm:scan} and
\cref{sec:class-return} give the classical data of
\cref{main:classical} and the grading in \eqref{eq:intro-lattice}.
\section{Ordinary presentations in classical types}\label{sec:ordinary-classical}

We can now make the distinction between \eqref{eq:honest} and
\eqref{eq:condition-c} explicit. We give both
tests for the pure affine groups and for the natural linear
groups. The remaining spin lattices require a different test,
given in \cref{sec:spin-ordinary}.

\subsection{A test using the two projections}

\begin{lemma}\label{lem:maximum}
There is a fixed point with split extension for both the
linear and the effective centralizer. For $r\ge3$ there is
also a diagram with $K_L=Q$ in \eqref{eq:common-shear}.
\end{lemma}
\begin{proof}
The pair $(P,0)$ gives the adjacent pairs at alternating cuts
in \cref{lem:faithful}. It satisfies every required equality
of rows and occurs by \cref{thm:occurrence}. By
\cref{prop:rows-detect} its extension splits on the linear
group. Its descents to the effective group include the trivial
class. All such descents occur by
\cref{thm:length-zero-decorated-transport}, applied to the
scalar kernel of the linear group. This also applies to the
empty core.

For the second assertion take the subspace
\[
             q\in Q,\qquad s=q+c\one\in P
\]
with $c$ free in $B,D$ and zero in $C$. The real positions of
$A$ are paired at odd cuts, those of $B$ at even cuts. Pair
the two remaining ends in each word when there are any.
Indeed, substitution in \eqref{eq:words} exchanges the two prefix
patterns and adds $c$ to every real position. The end values
agree by $x_r=rc$ in $\F_2$. These equations give the entire
matching space by dimension. It too satisfies every required
short arc, proving the assertion.
\end{proof}

\begin{proposition}\label{prop:c-obstruction}
If $r\ge3$, no finite set for the linear or the effective
centralizer can satisfy \eqref{eq:condition-c}, irrespective of
any proposed multiplication.
\end{proposition}
\begin{proof}
Restrict such a set to $P$, using its image if necessary.
For an ordinary $P$-orbit with stabilizer $H$ the Fourier
transform of the common fixed-point counts is
$\one_{s\in H}\one_{q|_H=0}$. Consequently every ordinary
$P$-set has transform $\Phi$ satisfying
\[
                      \Phi(s,q)\le\Phi(0,q).
\]
On the geometric side $q\in Q$ is itself an element of $P$.
By \eqref{eq:common-shear},
\[
    \Phi_D(q,q)=\one_{q\in K_L},\qquad
    \Phi_D(0,q)=\one_{q\in K_L\cap K_L^\perp}.
\]
All diagrams satisfy the reverse inequality at this pair.
For $K_L=Q$ and $q=e_1+e_2$ it is strict, since
$q\cdot(e_2+e_3)=1$. This diagram has positive multiplicity.
Thus \eqref{eq:ordinary-pair} is impossible. A background factor
multiplies both transforms by the same positive integer.
\end{proof}

In particular one cannot apply this proof unchanged to a spin
cover. Two commuting row signs may have noncommuting lifts, so
some of the equations used in the Fourier transform would be
unavailable.

\subsection{Testing the row data on a single cyclic subgroup}
\label{subsec:row-period-test}

The test of \cref{thm:cyclic-ordinary} has a short expression
in row coordinates. Let $C\le\bar A_e$ be cyclic and let $p$
represent its generator in $A_{\rm det}$, with $p=0$ for $C=1$.
Write
\[
 a=\#\{I:m_I\ge3\},\qquad
 t=\#\{I:m_I=2\},\qquad b=\#\{I:m_I=2,\ p_I=1\}.
\]
Set $\iota=1$ if $-I_V\in K_0$, and $\iota=0$ otherwise.
Thus $\iota=1$ in affine $B,D$ when all core multiplicities
are even, including the empty core. It is zero in affine $C$.

\begin{proposition}\label{prop:row-period-size}
For the natural and adjoint groups, respectively, one has
\begin{equation}\label{eq:row-period-size}
\begin{aligned}
 u&=\log_2|\mathcal I_{G_{\rm lin}}(C)|
       =a+b-\iota\one_{p\ne0},\\
 v&=\log_2|\mathcal I_{\bar G}(C)|
       =u+\iota\one_{b=t}.
\end{aligned}
\end{equation}
The following choice of $p$ maximizes both orders at once. Reflect every
two-row block. If an even number of reflections is required
and their number is odd, also reflect a different block if
available, and otherwise omit one two-row block. If no
two-row block is reflected, use $p=0$.
\end{proposition}
\begin{proof}
The effective map has a section from the row signs, so the
power relation of \cref{thm:cyclic-lattice} is zero. When
$\iota=0$ the connected group is unchanged by the scalar
quotient. Now \eqref{eq:block-periods} gives $a+b$ independent
torsion bits. The choice modulo $p_*$ has no effect on the
two-row blocks. The internal center in \eqref{eq:cyclic-size}
is trivial.

Suppose $\iota=1$.  In \eqref{eq:half-period}, the translate relation
$\sum p_I l_I=0$ removes exactly one torsion bit when $p\ne 0$.
If $b=t$, adjoining the half-period doubles the order of the torsion
subgroup. Otherwise, a free generator occurs with coefficient $1$ on
the right-hand side of the doubling relation, so we can eliminate that
generator without changing the torsion subgroup.
This determines $v$.  The denominator in
\eqref{eq:cyclic-size} equals $2$ precisely when no unreflected plane
carries a character nontrivial on the scalar, which determines $u$.
Whenever the largest possible value of $b$ is positive, increasing $b$
from $0$ to that maximum recovers at least the cost of the single
translate relation.
\end{proof}

The formula concerns orders. A half-period can have order
four, so the exponents need not be dimensions over $\F_2$.

\subsection{The classification for the pure affine group}

\begin{theorem}\label{thm:ordinary-classical}
For affine type $A$ let $b=\gcd_d m_d$ as in \cref{sec:A}.
For $B,C,D$ let $r$ be the number of rows in the core, with
repetitions. The word \emph{distinct} means pairwise distinct
lengths in the core. The following are necessary and sufficient
conditions for the pure affine group, whose centralizer is
$\bF$. The last column requires both properties simultaneously.
\[
\begin{array}{c|l|l}
 &\eqref{eq:honest} &\eqref{eq:honest}\text{ and }\eqref{eq:condition-c}\\\hline
 \widetilde A & b=1 & b=1\\
 \widetilde B & r>0\text{ and distinct} & 1\le r\le2\text{ and distinct}\\
 \widetilde C & \text{distinct} & r=1\\
 \widetilde D & r=2\text{ or }(r>0\text{ and distinct}) & r=2
\end{array}
\]
For the natural linear groups $\Sp(V),\SO(V)$ in the last three
series, the conditions in the two columns are, respectively,
\[
 \text{distinct or }r\le2,\qquad r\le2 .
\]
For type $A$ and an intermediate lattice, put $m=|Z_L|$. Both
tests are equivalent to $\gcd(m,b)=1$.
\end{theorem}

\begin{proof}
For type $A$, $F'=F/Z_L$ has trivial effective component group.
Its connected derived group is the image of $\prod_d\SL_{m_d}$.
The kernel consists of scalars in $\mu_m$ whose $m_d$-th powers
are one for every $d$. Its order is $\gcd(m,b)$.
The stated condition is exactly the test at $C=1$
in \cref{thm:cyclic-ordinary}. The point actions lift in
this case.

For the natural symplectic and orthogonal groups we prove at
the same time the remaining converse of \cref{thm:cyclic-ordinary}.
If $r\le2$, all row forms vanish by the scalar radical condition
or the rank of $P$. Hence \cref{prop:rows-detect} gives the
required linear lifts.

Suppose that a length occurs with multiplicity at least two and $r\ge 3$.
If $a>0$, take $p=0$ in \cref{prop:row-period-size}; otherwise every
repeated block is a pair, so we reflect either one pair together with a
singleton (if a singleton exists) or two pairs (if none exists).  In every case $u>0$, so \eqref{eq:cyclic-zero} fails for both groups.
This detects the obstruction without requiring an explicit diagram.

Now suppose $r>0$ and the core rows are distinct. The linear
group is $K_{\rm bg}\times P$. The effective group has the
same form with $P$ replaced by $P_{\rm eff}$, the quotient
by the row scalar in $B,D$. Indeed, a vector-space complement
to the scalar in $P$ splits the quotient by the simultaneous
scalar on the two factors. All multipliers come from the
finite factor because $K_{\rm bg}$ is simply connected
semisimple. In $B,D$ the row form has the scalar in its radical
and descends to the indicated quotient.

Apply \cref{thm:common-cocycle} to the finite factor.
On the characters represented by $Q$ take $b(q,q')=q\cdot q'$,
passing to the quotient by $\one$ in type $D$. This is
well defined and alternating. Extend it by zero on a vector-space
complement in the full character space. By \eqref{eq:common-shear}
it gives exactly \eqref{eq:simultaneous-form}. Thus the new
finite set has one orbit $X_0/K_i$ for each copy of each
diagram. The common factor $\Rep(K_{\rm bg})$ is left unchanged.
This proves \eqref{eq:honest} for both groups. When $r\le2$
the geometric classes are already zero on the finite quotient,
so \eqref{eq:condition-c} also holds.

It remains to check the scalar quotient in three boundary cases.
If $r=0$, the effective group is a nontrivial product of
symplectic groups modulo the simultaneous central sign.
Its derived group is not simply connected, so the test
at $C=1$ fails. For two equal core
rows in $D$ the linear group is $\SO_2\times K_{\rm bg}$.
The simultaneous scalar has nontrivial torus coordinate,
so the effective group is connected with simply connected
derived group. The matrix criterion applies. For two equal
core rows in $B$ the linear group is $\mathrm O_2\times K_{\rm bg}$.
Every character is trivial on the simultaneous scalar.
Thus \cref{thm:cd-torsor} gives a nonzero central
boundary on the effective group. This obstructs
\eqref{eq:cyclic-zero} at $C=C_2$. Finally \cref{prop:c-obstruction}
settles the last column in all remaining cases.
\end{proof}

\begin{remark}\label{rem:propp}
The second assertion of \cite[Corollary~2.3.5]{Propp} fails for
$G'=\mathrm{PSp}_4$ and $e$ of type $(2,2)$. The cocycle that Propp associates with a canonical basis label represents
the projective action on the corresponding simple block
\cite[(2.2.14.2)]{Propp}. Its class is precisely the obstruction at that
point. The triple centralizer is
$\mathrm O_2/\{\pm I\}$, whose identity component has trivial derived group.
Let $s,t$ be the images of a reflection and a quarter-turn on
the multiplicity plane. They commute, and $t$ lies in the identity
component. The reflection splits the natural space into two
symplectic planes, each carrying a regular nilpotent. The two
$s$-fixed flags differ by the choice of the first kernel line,
and $t$ exchanges them.

For this check one may work with Propp's own equivariant
tilting bundle. Restrict \cite[(2.2.4.1)]{Propp} to support
over $e$ and use d\'evissage by the maximal ideal and the radical,
as in \cref{hyp:model}. For the cyclic group generated by $s$
this comparison commutes with transport by $t$.
Thus the trace computation of \cref{prop:pairs} applies to
these labels directly.
Thus \cref{prop:pairs} gives two
$s$-fixed labels with commutator sum zero. One commutator is
therefore $-1$. The passage from (2.3.3.6) to (2.3.5.1) in
\cite{Propp} drops the mixed term
$H^1(C_2,\Z_{\rm sgn})\simeq\Z/2$ arising from inversion on
the connected torus.
\end{remark}

For example, for any distinguished symplectic partition with at
least three rows, a change of the finite set removes the
multipliers from the full convolution category. No such change
can preserve the fixed-point condition. The same argument
continues to hold when symplectic multiplicity spaces are added
to the background.
\section{The spin and half-spin lattices}\label{sec:spin-ordinary}

In orthogonal geometry, let $G'=\Spin(V)/Z_L$.  We have already treated the case in which $-1\in\Spin(V)$ has trivial
image in $G'$. We now assume that its image $z$ is nontrivial. This
covers the full spin group and both half-spin quotients.  Put
$F'=C_{G'}(e,h,f)$, $K'=(F')^\circ$, and $A'=F'/K'$.

\begin{theorem}\label{thm:spin-ordinary}
Under this hypothesis \eqref{eq:honest} is possible if and only
if all the geometric point actions lift on $F'_y$. In that
case \eqref{eq:condition-c} can be required as well.

For the full spin group the test is that for every admissible
diagram the form on $H$ is either zero or the restriction of
\[
                       \beta(s,t)=s\cdot t .
\]
For a half-spin quotient impose also surjectivity of
$X^*(F_y)\to X^*(Z_L)$ for every stabilizer in the
\emph{full} spin centralizer $F$.
\end{theorem}

\subsection{Which individual point actions lift?}
\label{subsec:orbit-spin}

There is a refinement of the test in \cref{thm:spin-ordinary}
which decides the question on each descended orbit. Use the
central generators $z,\omega$ of \eqref{eq:orient-spin} with
$\omega$ in the chosen reference family. A half-spin kernel
has the form $\langle z^j\omega\rangle$, $j=0,1$, with $n$
even. When there are two based-point descents, use the
coordinates $U_0$ of \cref{subsec:spin-orientation} and put
$\omega_{U_0}=z^\delta\omega$. Thus $\delta=0$ with our
choice for a nonempty core. For a very even partition
$\delta=n/2+[U_e]\bmod2$, where $[U_e]=0$ in the reference
family and $1$ in the other family.

\begin{proposition}\label{prop:point-spin}
The point action on the full spin stabilizer lifts if and
only if $\alpha=0$ or $\alpha=\beta|_H$. For the half-spin
quotient by $\langle z^j\omega\rangle$ the test is the same
if descent from the linear group is unique. Otherwise it is
\begin{equation}\label{eq:orbit-spin}
   (\alpha=0,\ \xi=1)\qquad\text{or}\qquad
   (\alpha=\beta|_H,\ \xi=(-1)^{j+\delta}).
\end{equation}
Here $\xi$ is the character value in \eqref{eq:scalar-phase}.
\end{proposition}
\begin{proof}
On the full spin group use the exact sequence of
\cref{thm:cd-torsor} for the double cover of the linear
stabilizer. The two characters of its kernel give zero and
the spin class, detected by \eqref{eq:spin-polar}.

For the half-spin group apply the same exact sequence to the
map from the half-spin stabilizer to the effective stabilizer.
The remaining central kernel has order two. Its trivial character
gives the zero class. Its nontrivial character takes $z$ to $-1$
and $z^j\omega$ to $1$ on the original center. Pulling back its
boundary to the linear stabilizer gives the spin class, by
restriction to $\langle z\rangle$. Hence the linear test suffices
in the unique-descent case. Otherwise the period $u$ lifts to
$\omega_{U_0}$, on which this character has value
$(-1)^{j+\delta}$. The two indicated values identify the
boundaries by \cref{prop:row-descent}. Both boundary classes
are invariant under normalizer transport, so the test is
independent of the base point of a descended orbit.
\end{proof}

For the empty core the two linear forms in \eqref{eq:orbit-spin}
coincide. Both descents lift precisely for $j\ne\delta$.
This explains how the half-spin criterion depends on the choice between
the two very even orbits.

The logarithms of the cyclic image orders in
\eqref{eq:row-period-size} become $\max(u-1,0)$ for full spin
and, for nonempty core, $\max(v-1,0)$ for half-spin.
Indeed, if $u>0$, a large block or an active pair detects
the spin class by the double flips in \cref{prop:rows-detect}
and \eqref{eq:spin-polar}. This class descends past the scalar
since $\beta(\one,H)=0$ in even dimension. Thus the nontrivial
boundary in the preceding proof removes exactly one bit in
either case. If $u=0$ and the orthogonal core is nonempty,
then $v=0$ as well. For $\iota=1$, a nonzero $p$ reflects at
least two blocks, while $p=0$ and $a=0$ leave an unreflected
pair. For the empty core the half-spin image has order two precisely
when $j=\delta$.

\subsection{Stabilizers of simple coefficients}

By \cref{lem:maximum} and pullback, we can choose a fixed point
$x$ with split extension. Let $p$ be its unit, so
$pJp=R(F')$, with $J=J_{\mathbf c,L}$. In this section $f$ denotes
another unit summand, for an orbit of $y$. We give the proof
in three steps.

In $pJp$ consider the finite-order invertible basis elements.
Let $\Delta_p$ be the subgroup generated by those fixing at
least one basis element of $pJp$ under left multiplication.
This is a subgroup of the character group of $A'$, since an
invertible irreducible representation has dimension one and a
finite-order character is trivial on $K'$. For a
basis element $U\in pJf$ write $\Delta(U)$ for its stabilizer
in $\Delta_p$. These definitions use the multiplication of
the positive basis alone.

\begin{lemma}\label{lem:minimum}
Suppose \eqref{eq:honest} holds. Let $B$ be the finite subring
transported from that presentation as in
\cref{prop:finite-obstruction}. Suppose the stabilizer $D\le A'$
of the orbit corresponding to $p$ in that presentation is normal,
and $[A',A']$ is trivial or has order two with its generator
the image of a central element of $F'$. There is a basis element $W$ in $pBf$ with
\[
                       \Delta(W)\subseteq\Delta(U)
                   \qquad\text{for every simple }U\in pJf.
\]
\end{lemma}
\begin{proof}
In the ordinary presentation a basis element invertible in
$pJp$ has a line on the graph of an equivariant permutation
of $A'/D$, by the dimension argument of
\cref{lem:matrix-equivalence}. The group of these permutations
acts freely on the pair orbits in $(A'/D)^2$, since $D$ is
normal. An invertible element fixing a simple must therefore
have diagonal support. Finite order then makes its coefficient
a character of $D$.

These characters are invariant under $A'$. Indeed, if $D$
contains the commutator generator, its central lift acts by
a scalar on any irreducible coefficient in $pJp$. A character
fixing such a coefficient must be trivial on the generator.
If $D$ does not contain the commutator generator and the latter
has order two, $D$ is central by normality. In the present
application the only possible nontrivial generator has order two.

Choose a point on the orbit corresponding to $f$ in the ordinary
presentation and let $D_f$ be its stabilizer in $A'$. Each character
in $\Delta_p$ is fixed by conjugation. Thus a character trivial on
$D\cap D_f$ is trivial on $D\cap aD_fa^{-1}$ for every $a$ and fixes every simple object
in $pJf$.  In particular, the trivial coefficient on the base-point pair
$(p,f)$ lies in the finite subring and has stabilizer precisely this
subgroup.
\end{proof}

\subsection{The finite component group}

By \cref{cor:spin-components}, $A'$ is a quotient of
$A_{\rm det}$ if a length is repeated, and of $\widetilde P$
otherwise. In the second case the commutator is the image
of $z^{\beta(s,t)}$ by \eqref{eq:spin-polar}. The half-spin
quotient imposes the additional relation given by the chosen
lift of the row scalar modulo the connected background.
Thus when $A'$ is nonabelian its quotient by $\langle z\rangle$
is $P$ or $P/\langle\one\rangle$, writing $z$ also for its
image. The commutator form has rank
\[
                   u=r-1\quad(C),\qquad u=r-2\quad(D).
\]
The empty core gives an abelian component group.

If $A'$ is nonabelian and $u=2$, the effective row group
has dimension two. A form on any of its subgroups is zero or
the restriction of $\beta$. The core rows are distinct and
nonempty, so scalar descent is unique whenever required by
\cref{prop:row-descent}. Thus \cref{prop:point-spin} gives all
the lifts, including those on proper stabilizers.

\begin{lemma}\label{lem:spin-normal}
If $A'$ is nonabelian of commutator rank $u\ge4$ and
\eqref{eq:honest} holds, the stabilizer $D$ of \cref{lem:minimum}
is normal.
\end{lemma}
\begin{proof}
The irreducible degrees of $A'$ are $1$ and $2^{u/2}$.
Indeed, the nontrivial central character sector is the twisted
group algebra of $A'/\langle z\rangle$ with the indicated
commutator. Its center is supported on the radical, and after
fixing a central character the resulting matrix algebra has
dimension $2^u$.

Suppose $D$ were not normal. It would have to omit $z$. For
$a\notin N_{A'}(D)$, the homomorphism $d\mapsto [a,d]$ on
$D$ is onto $\langle z\rangle$ with kernel $D\cap aDa^{-1}$.
Thus the trivial coefficient on the pair $(D,aD)$ is a basis
element of the finite corner of dimension two, measured by
summing fiber dimensions along a row. This sum is a positive
unital ring homomorphism on the finite corner. It agrees with
ordinary dimension after transport to $pBp\subset R(F')$.
Indeed, any two positive dimension functions on a finite fusion
ring agree by the Perron theorem applied to multiplication by
the sum of its basis elements. That matrix is strictly positive
by reciprocity and the nonvanishing of products in the corner.
As shown in \cref{prop:finite-obstruction}, the transported basis
elements are irreducible representations of $A'$. Degree two
is impossible.
\end{proof}

\subsection{Changing the central character}

\begin{proof}[Proof of \cref{thm:spin-ordinary}]
Assume \eqref{eq:honest}. We have already treated the nonabelian case of rank two. In all other cases \cref{lem:minimum} applies,
using \cref{lem:spin-normal} when necessary. Fix $W$ as in
\cref{lem:minimum}. In the geometric presentation it is an
irreducible projective coefficient for $F'_y$ with the class
of the point $y$, since $x$ is split. By
\cref{prop:finite-obstruction} and its proof, $K'$ acts on $W$
by scalars. The same holds for $z$, since its action on the
algebra is trivial, so its canonical lift is central.

Consequently $F'_y\to\PGL(W)$ factors through the elementary
abelian quotient $F'_y/(K'\langle z\rangle)$. Pull the
commutator back to $H\le P$ and call it $\gamma$. The map
from $H$ to this quotient is onto. If the geometric class on
$F'_y$ is nonzero, then $\gamma\ne0$, since a class on an
elementary abelian group is detected by its commutator.

Both $\gamma$ and the linear row form $\alpha$ pull back to
the same class on the inverse image of $H$ in $\widetilde P$.
The exact sequence in \cref{thm:cd-torsor} gives
$\gamma=\alpha$ or $\gamma=\alpha+\beta|_H$. Either form has
a planar space, since adding $\beta$ exchanges the two words
as in \cref{thm:modules}. Write $K_L$ for its character
projection. Every $q\in K_L$ is constant within each block,
since even flips there map to the identity in
$F'_y/(K'\langle z\rangle)$. If the dot product were zero
on $K_L$, \eqref{eq:common-shear} would give $\gamma=0$.
Choose $u,v\in K_L$ with $u\cdot v=1$. That same equation
implies $u,v\in H$ and
\[
            \gamma(u,s)=u\cdot s,\qquad
            \gamma(v,s)=v\cdot s\qquad(s\in H).
\]

The row signs $u,v$ are scalar on each block. Hence their
lifts $\hat u,\hat v$ in $F'$ are central modulo $\langle z\rangle$.
Conjugation of $\hat u$ defines a character $\chi_u$ of $F'$
by $g\hat u g^{-1}=z^{a(g)}\hat u$,
$\chi_u(g)=(-1)^{a(g)}$. On row signs this is $(-1)^{u\cdot s}$.
Define $\chi_v$ in the same way. Both agree with the corresponding
commutator characters for $W$ on $F'_y$, by the displayed
identities and the scalar action of $K'$ and $z$.

Choose an irreducible ordinary $F'$-module $V$ on which $z$ acts by
$-1$ (for example, a constituent of a faithful module).  Then
$V(\hat u)$ implements the twist of $V$ by $\chi_u$, so
$\chi_u\in\Delta_p$, and likewise the action of $\hat u$ on $W$ gives
$\chi_u\in\Delta(W)$.  On $V|_{F'_y}\otimes W$ the two commutators at $\hat v$ cancel. Thus
$\hat v$ acts by a scalar on each irreducible projective summand.
Twisting by $\chi_u$ negates this scalar because $\chi_u(\hat v)=-1$.
Hence $\chi_u$ fixes no such summand.  Since each summand provides a basis
element of $pJf$, this contradicts \cref{lem:minimum} and proves
necessity.  Sufficiency follows from
\cref{prop:honest-morita,lem:c-criterion}.

The full spin test is \cref{prop:point-spin}.
For the half-spin test, once all
actions lift on the full group, a lift descends exactly when
its character on $Z_L$ can be canceled by a stabilizer
character. All possible characters modulo that image occur
by \cref{thm:length-zero-decorated-transport}. Hence every
lift can be so adjusted exactly under the stated surjectivity
condition. This proves the test.
\end{proof}

\subsection{A test on the boundaries of equal blocks}

For the full spin group this criterion admits a simple geometric
formulation.  Arrange the real positions of the core in order around a circle. In
type $C$, insert one extra position between the last and first positions
and treat it as a singleton block. In type $D$, use just the original positions.  Writing $R$ for the resulting even number of positions, mark each cut between consecutive blocks, including the initial cut.
An empty core has no cuts.

\begin{corollary}\label{cor:spin-cuts}
For the full spin group the two conditions in
\cref{thm:spin-ordinary} hold exactly when no two marked cuts
separate the circle into two intervals each of size at least
three. Equivalently, one of the following holds.
\begin{enumerate}
 \item $R\le4$.
 \item A block has size at least $R-2$.
 \item There are three blocks of size two.
\end{enumerate}
\end{corollary}
\begin{proof}
It suffices to use the even circle of type $D$. Indeed, in
type $C$ append a zero coordinate to every even sign and
every even character. These are the unique representatives
with last entry zero of the even words modulo the all-ones
word in the enlarged space. The pairing is unchanged. In
the two type $D$ words the extra position has value zero
on both sides with these representatives. Conversely the two
independent complements allow those two values to be set
to zero. Rotating the extra position to the front in $A$
gives exactly \cref{tab:words}. Thus the diagrams and the
classes modulo addition of $\beta$ agree. There is no new
required short arc.

Take an interval $I=[a,b]$ between two such cuts and let $J$
be its complement. Suppose both sizes are at least three.
For any set of positions $I$, including a union of blocks, write
$\beta_I(s,t)=s_I\cdot t_I+\partial_I(s)\partial_I(t)$.
Use the following formal data for the two parities of the interval.
\[
 \begin{array}{c|cc}
             &H&\alpha\\\hline
       |I|\text{ odd}&P&\beta_I\\
       |I|\text{ even}&\ker(\partial_I|_P)&\beta_I|_H .
 \end{array}
\]
They give admissible diagrams. We give the details in circular notation, with the points of $I$ chosen in the linear order.
Start from the alternating short arcs for $(P,0)$. Within $I$
exchange the two patterns of short arcs. In the odd case replace
the two boundary arcs by $(a-1,b)$ and $(a,b+1)$ in the respective
words which originally crossed the left and the right cut. Indeed
one can represent $q$ by $s_I+\partial_I(s)\one_I$, extended
by zero. In the even case the two boundary arcs were in the
same word. Pair $a-1$ with $b+1$ there, and pair $a$ with $b$
in the other word. Now $q$ is represented by $s_I+c\one_I$ for
a free bit $c$, since $x_{a-1}=x_b$. These assertions follow by
substitution in \eqref{eq:words}, allowing the other global
representative of $q$. The dimensions agree and the new arcs
create no crossing. Every internal equality is covered in one
word. This proves admissibility and hence occurrence.

On even signs $\beta=\beta_I+\beta_J$. Both summands are
nonzero on $H$, as is seen with two double flips meeting in
one position in the indicated interval. Thus $\alpha$ is
neither zero nor $\beta|_H$. This proves necessity.

Suppose no such cuts exist. For $R\le4$ the effective space
of signs has dimension at most two, where the assertion is
immediate. For $R\ge6$ the cuts are at pairwise circular
distance at most two. They lie among three consecutive cuts
unless $R=6$ and they are the alternate cuts. In fact, when
there is a pair at distance two, rotate it to $0,2$. Every
other cut belongs to $\{0,1,2\}$ except possibly $4$ when
$R=6$, and $1,4$ cannot occur together. This proves the
stated list of possibilities.

If all but at most two positions form one block, use
\eqref{eq:pin-split}. Adding $\beta$ if necessary makes the
bit on the large block zero. If there is a second block of
size two with active determinant, its bit must now vanish as
well, by evaluation on the scalar $\one$ in the radical.
The remaining form is inflated from the determinant group
of the stabilizer, of rank at most two. In rank two the two
outside positions are singletons. The image of $\one$ is
nonzero in that group, so a form with this radical is zero.
In smaller rank every alternating form vanishes.

Finally, if the three block sizes are two, the scalar radical
condition says that the vector of active bits annihilates
the block determinant image $B_0$. For $\dim B_0=2$ all
three bits are equal, and for $\dim B_0=1$ the two active
bits are equal. By adding $\beta$ we can again make every
active bit zero. The remaining form is inflated from $B_0$.
Its character projection consists of words constant on each
block. Their pairwise dot products vanish, so
\eqref{eq:common-shear} makes the remaining form zero.
This completes the proof.
\end{proof}

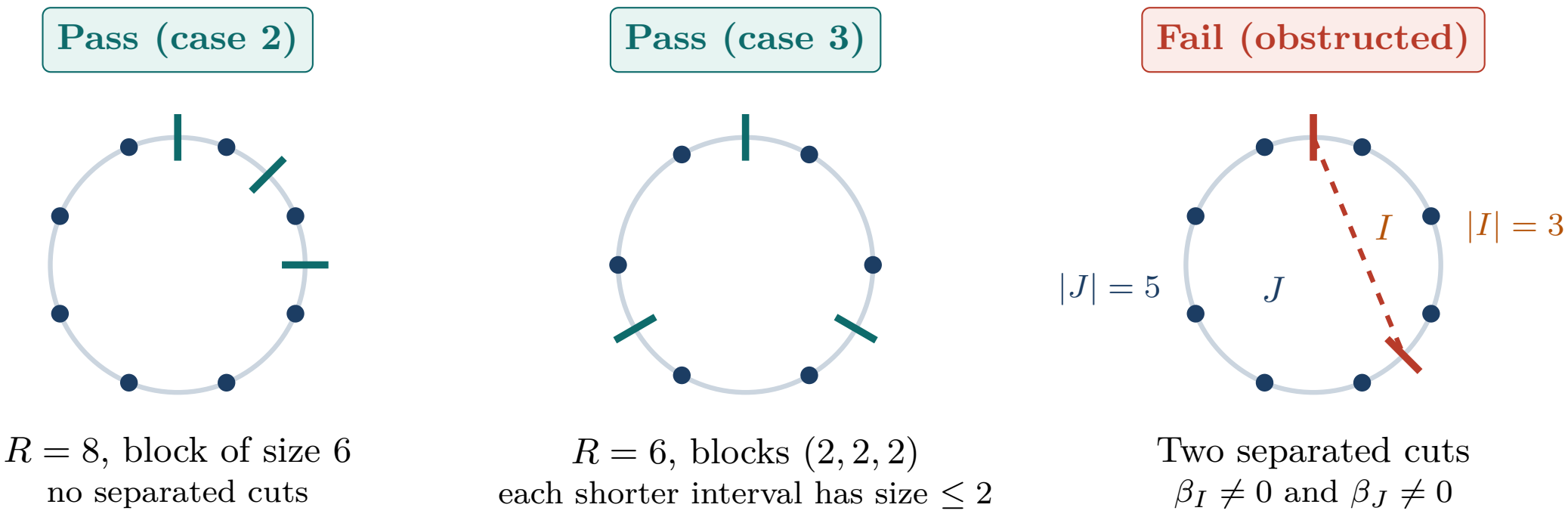
\begin{figure}[!htb]
\centering
\begin{tikzpicture}[x=.97cm,y=.97cm,font=\footnotesize]
  \begin{scope}[xshift=0cm]
    \node[rounded corners=2pt,draw=figTeal,fill=figMint,text=figTeal,font=\footnotesize\bfseries,inner sep=3.5pt] at (0,2.03) {Pass (case 2)};
    \draw[figRule,very thick] (0,0) circle (1.15);
    \foreach \j in {0,...,7}{\fill[figNavy] (0,0) ++(67.5-45*\j:1.15) circle (2.2pt);}
    \foreach \a in {90,45,0}{\draw[figTeal,line width=1.8pt] (0,0) ++(\a:0.94)--++(\a:0.42);}
    \node[align=center] at (0,-1.87) {$R=8$, block of size $6$\\[-1pt]{\scriptsize no separated cuts}};
  \end{scope}

  \begin{scope}[xshift=4.97cm]
    \node[rounded corners=2pt,draw=figTeal,fill=figMint,text=figTeal,font=\footnotesize\bfseries,inner sep=3.5pt] at (0,2.03) {Pass (case 3)};
    \draw[figRule,very thick] (0,0) circle (1.15);
    \foreach \j in {0,...,5}{\fill[figNavy] (0,0) ++(60-60*\j:1.15) circle (2.2pt);}
    \foreach \a in {90,-30,210}{\draw[figTeal,line width=1.8pt] (0,0) ++(\a:0.94)--++(\a:0.42);}
    \node[align=center] at (0,-1.87) {$R=6$, blocks $(2,2,2)$\\[-1pt]{\scriptsize each shorter interval has size $\le 2$}};
  \end{scope}

  \begin{scope}[xshift=9.94cm]
    \node[rounded corners=2pt,draw=figCoral,fill=figRose,text=figCoral,font=\footnotesize\bfseries,inner sep=3.5pt] at (0,2.03) {Fail (obstructed)};
    \draw[figRule,very thick] (0,0) circle (1.15);
    \foreach \j in {0,...,7}{\fill[figNavy] (0,0) ++(67.5-45*\j:1.15) circle (2.2pt);}
    \foreach \a in {90,-45}{\draw[figCoral,line width=1.8pt] (0,0) ++(\a:0.94)--++(\a:0.42);}
    \draw[figCoral,dashed,very thick] (90:1.15)--(-45:1.15);
    \node[text=figAmber,font=\footnotesize\bfseries] at (0.64,0.34) {$I$};
    \node[text=figAmber,font=\scriptsize] at (1.82,0.34) {$|I|=3$};
    \node[text=figNavy,font=\footnotesize\bfseries] at (-0.36,-0.22) {$J$};
    \node[text=figNavy,font=\scriptsize] at (-1.84,-0.22) {$|J|=5$};
    \node[align=center] at (0,-1.87) {Two separated cuts\\[-1pt]{\scriptsize $\beta_I\ne0$ and $\beta_J\ne0$}};
  \end{scope}
\end{tikzpicture}
\caption{The three regimes of the circular-cut criterion in \cref{cor:spin-cuts}. Heavy radial strokes mark boundaries between equal blocks of odd rows (with one extra singleton in odd orthogonal dimension). Only in the right panel do two cuts separate intervals $I,J$ of size at least three on each side, obstructing an ordinary presentation.}
\label{fig:spin-cuts}
\end{figure}
For the extra half-spin test in \cref{thm:spin-ordinary}, an
odd multiplicity block gives a determinant character nontrivial
on either lift of $-I_V$. For two equal core rows the unreflected
$\SO_2$ supplies such a character. If the nonempty core consists
of even multiplicity blocks and has more than two rows, the
split fixed point already prevents surjectivity. Indeed, both
lifts of $-I_V$ lie in the connected component. Any
torus factor from a two-row block is inverted by a component if
another block is present, and the other connected factors are
semisimple. Thus no character of the full centralizer is
nontrivial on these lifts. For an empty core use the explicit
sign in \eqref{eq:very-even-lift} to distinguish
the two possibilities.

The following example explains the restriction on the lattice in the
converse of \cref{thm:cyclic-ordinary}. Take any even orthogonal core
with at least six rows, all distinct. The effective group is
a product of its simply connected background and a finite
elementary abelian group. Therefore $\Malg(\bF_C)=0$ for
every cyclic $C$. But two cuts separate at least three
positions on each side, so \cref{cor:spin-cuts} excludes
an ordinary presentation for the full spin group. Passing
to a half-spin quotient cannot remove that obstruction, by
\cref{thm:spin-ordinary}.

\paperpart{part:exceptional}{Exceptional groups}{Exceptional groups}
\noindent We now treat the $157$ nilpotent orbits in the five exceptional types
$G_2,F_4,E_6,E_7,E_8$. We recover the marked centralizers and identify
the six nonsplit pinned extensions (\cref{sec:exceptional}). The degree-two
flag equations give all $231$ ordinary character values (\cref{sec:graded-flags}).
To recover the finite sets in the ten cases with effective component group $S_3$,
we use norm quotients on open and closed strata and reduction to torus-fixed
flags (\cref{sec:S3}). For $S_4$ and $S_5$, the absence of a certain
character constrains the stabilizers (\cref{sec:large-symmetric}). In the
cyclic case, we compute the fifteen additional traces one commuting pair
at a time. We then give the tables for $E_6,E_7,G_2,F_4,E_8$ and classify
ordinary presentations (\cref{sec:ordinary-exceptional}).

\section{Centralizers and square tests in exceptional types}\label{sec:exceptional}

We label orbits in the geometric group and use Bourbaki's numbering of
the simple roots. Starting with the simply connected group $G$, we write
\[
  F=C_G(e,h,f),\qquad K=F^\circ,\qquad Z=Z(G),\qquad
  A=F/(KZ)=\pi_0(\bF).
\]
Thus $A$ acts on $Y$ and the original $F$ acts on the coefficients.
For example, when $A$ has order two, the quotient map need not split
even if the generator acts on $Y$ as a permutation of order two. Write $C_j$ for a cyclic group of order $j$ and
$m[A/H]$ for $m$ copies of a transitive set. When a covering character is needed, we specify it separately for each copy.

\begin{center}\small
\begin{tabular}{@{}ll@{}}
\toprule
Data & Location\\ \midrule
Marked group, component action and extension &
\cref{sec:source,sec:pinned-squares} and this section\\
Ordinary character and its restrictions to fixed flags &
\cref{sec:graded-flags}\\
Noncyclic component groups &
\cref{sec:S3,sec:large-symmetric}\\
Internal and mixed characters & \cref{sec:exceptional-klein-probes}\\
$E_6,E_7$ with the ambient grading & \cref{sec:e6,sec:e7}\\
$G_2,F_4,E_8$ & \cref{sec:centerless-catalogues}\\
Ordinary presentations & \cref{sec:ordinary-exceptional}\\
\bottomrule
\end{tabular}
\end{center}

The grading plays two roles. In \cref{sec:source,sec:pinned-squares}
it determines the marked centralizer, with representatives
constructed in \cref{app:embedded}. In \cref{sec:graded-flags}
degree two supplies the flag equations used to compute traces.

The finite checks use Cartan matrices. Their bounds and a method
of reproducing them are given in \cref{app:root-algorithm,app:data}.
We can assign the orbit labels after completing the calculation. Lawther
and Testerman \cite{LT} give detailed centralizer data, including
root subgroup representatives. Kim \cite[Appendix A]{KimThesis}
tabulates the total Springer characters. The calculations below
recover the marked centralizers and the character values directly.
In particular, we need no tabulated representatives in root subgroups.
For a smaller lattice, we compute the extensions in the original group
before applying central descent as in \cref{part:general}.

\subsection{The image and the kernel}

We apply \cref{prop:levi-components,prop:finite-equation} with
$A=\bar A_e$. The component groups and the orders of their elements are small enough
to check \eqref{eq:levi-actions} directly. The procedure in
\cref{app:root-algorithm} gives the following counts.
\begin{equation}\label{eq:exceptional-orders}
\begin{array}{c|rrrrr|rr}
 G&1&C_2&S_3&S_4&S_5&
 |\Xi|>1&|\ker(A\to\Xi)|>1\\\hline
 G_2&4&0&1&0&0&0&1\\
 F_4&9&6&0&1&0&3&4\\
 E_6&18&2&1&0&0&2&1\\
 E_7&32&11&2&0&0&9&4\\
 E_8&38&25&6&0&1&19&13
\end{array}
\end{equation}
In every row of the orbit list either the image or the kernel
is trivial. Whenever the kernel is nontrivial, exactly one factor is nontrivial.
This settles the group and the action once we identify the
finite groups in the table.

For order six there are three involutions. For orders $24$ and
$120$ the ambient center is trivial and the nonidentity class sizes
computed above are respectively
\[
                    3,6,6,8\qquad\text{and}\qquad
                    10,15,20,20,24,30 .
\]
There are four Sylow three-groups in the first case and six
Sylow five-groups in the second, by the element orders. The
kernels of the actions on them have orders dividing $6$ and $20$
respectively. No nontrivial such order is one plus a sum of the
indicated class sizes. This gives $S_4$ in the first case and a
subgroup of index six in $S_6$ in the second. The action of $S_6$
on its six cosets is faithful since the subgroup cannot contain
$A_6$. Hence it is a point stabilizer up to an automorphism,
and is isomorphic to $S_5$. The transposition and the double
transposition are distinguished by their class sizes.

For exceptional groups, degree-one transport suffices for every nontrivial
outer action. Taking the identity Weyl transformation in
\eqref{eq:transport-in-Levi} gives the kernel itself. In \cref{app:embedded}
we construct the degree-one corrections by projective frames
and the finite kernels by \cref{cor:fixed-vector}.

\subsection{Completeness of the tests}

\begin{theorem}\label{thm:pinned-recovery}
For the five exceptional root systems it suffices to use the adjoint
module and, in $E_7$, the minuscule module of dimension $56$.
The class of a pinned involution square is represented by
\eqref{eq:single-square}. The extension $F\to A$ splits by
pinned representatives except for the following six entries.
\begin{equation}\label{eq:six-squares}
\begin{array}{c|lll}
 E_7&A_4&A_4+A_1&E_6(a_1)\\
 E_8&A_4+A_1&D_7(a_2)&E_6(a_1)+A_1
\end{array}
\end{equation}
In those entries there is no section, even without the pinning
condition.
\end{theorem}
\begin{proof}
The test \eqref{eq:dist-grade-test} gives only even labels
on each distinguished source. The ambient center, if nontrivial,
has prime order, so it is either internal to $K$ or a separate
factor of $B=Z(K)Z$. One involution suffices in each nontrivial group, since $B=1$
in the two larger symmetric groups. The following table groups the calculations by the test used.
\[
\begin{array}{c|rrr|r}
 &\text{opposition}&\text{zero test space}&
   \text{one weight}&\text{nonsplit}\\\hline
 G_2&0&1&0&0\\
 F_4&2&4&1&0\\
 E_6&0&3&0&0\\
 E_7&7&0&6&3\\
 E_8&14&13&5&3
\end{array}
\]
The first column uses \cref{thm:opposition} when $-1\in W_G$,
the action is faithful and $u=-w$. In these 23 cases, reduce
$2\rho_G^\vee-h$ modulo two against the columns of the coroots
in \eqref{eq:root-restriction}. The reduction is nonzero
exactly in \eqref{eq:six-squares}. For the other 17 entries in this column, direct evaluation
of \eqref{eq:single-square} gives $z_*=1$ already in $B$.

In the remaining columns compute \eqref{eq:tate-square} as in
\cref{app:root-algorithm}. For a one-dimensional test space use
the root weights with the Cartan zero weights, and in $E_7$
also the orbit of $\omega_7$ with multiplicity one.
For each weight, record its value on $h$ and its restriction to $S$.
Subtract as in \eqref{eq:root-restriction} and keep the odd
entries satisfying \cref{lem:pinned-square-form}. In each of
the twelve cases one such weight generates the character
space in \eqref{eq:tate-square} and gives $+1$ on the square.
As an independent check, the entries of odd multiplicity span the test
space even in the opposition column. Thus the computation of the
pinned class is separate from the test for splitting by any
choice of representative.

For $A=C_2$ this finishes the proof. For $S_3$ with $B$ finite
of order prime to three, restriction to a transposition detects
$H^2(A,B)$ by transfer, since the index three is invertible on
this group. The one remaining case is $D_4(a_1)$
in $E_6$. Here $B=K$ is the determinant-one diagonal torus in
$\SL_3$ with the permutation action, as computed on the integral
lattice in \cref{sec:e6}. The product sequence
\[
             1\longrightarrow B\longrightarrow(\C^\times)^3
                      \longrightarrow\C^\times\longrightarrow1
\]
gives $H^2(S_3,B)=0$. Indeed Shapiro's lemma gives
$H^2(S_3,(\C^\times)^3)=H^2(C_2,\C^\times)=0$, and the
diagonal sign cocycle maps to the sign generator in degree one.
The cases $S_4,S_5$ have trivial coefficient group.
\end{proof}

These squares determine the coefficient groups used in
\cref{sec:exceptional-mixed-probes}. For the comparison of
component sections across all isogeny forms see
\cref{thm:all-sections}.
\section{Characters from the degree-two equations}
\label{sec:graded-flags}

Write $\chi_e$ for the permutation character of $\C[Y]$.  Fixed-point counts give all the values of this character. To distinguish
finite sets with the same permutation character, we also keep track of
the open and closed parts of the fixed locus separately.

\subsection{Which component does a torsion element represent?}

For $s\in F$ of finite order, $H=C_G(s)$ is connected and
\cref{prop:pairs} gives
\begin{equation}\label{eq:single-fixed}
 \chi_e(s)=[W_G:W_H]\,\eul(\cB_e^H).
\end{equation}
At the identity use $S$ instead and replace $H$ by $L=C_G(S)$.
This reduces the identity values to distinguished triples in simple
factors. For $s$ centralizing $S$, first take $S$-fixed points
on $\cB_e^s$. Each flag component is preserved by $s\in L$,
so the trace is $[W_G:W_L]$ times its value in the Levi. When $A$ is the kernel in \eqref{eq:levi-actions},
choose representatives in $L$. The vertex and
subsystem labels in \cref{prop:finite-equation} specify $H$ and
the triple for each nonidentity class of a distinguished factor.

For the other rows a rank test suffices.
\begin{lemma}\label{lem:loss}
If $A\to\Xi$ is injective, then
\[
       s\notin KZ
     \quad\Longleftrightarrow\quad
       \rk C_H(e,h,f)<\rk K .
\]
\end{lemma}
\begin{proof}
Equality of the ranks means that $s$ centralizes a maximal
torus of $K$. By \cref{prop:levi-components} this implies
$s\in KZ$. Conversely a semisimple element of $KZ$ belongs
to the product of such a torus with $Z$.
\end{proof}

Here the nontrivial faithful images are $C_2$ and $S_3$.
By \cref{thm:pinned-recovery} the involution has a lift of order
two or four and a three-cycle has a lift of order three. For
$m=2,3,4$ take the points $x$ of exact order $m$ modulo $\Lambda$
satisfying
\[
  \alpha_i(x)\ge0,\qquad \theta(x)\le1,\qquad mx\in\Lambda .
\]
The roots of $H$ have integral value on $x$. Generate the
characteristics in its semisimple factors by
\cref{lem:graded-source}, embed them in the ambient coroot space
and retain those with the specified dominant translate. The rank
of the triple centralizer in $H$ is $\rk G$ minus the sum of
the ranks of its distinguished sources. Retain only the cases in which the rank drops strictly. Elements of order
two or four represent transpositions, and those of order three represent
three-cycles. The ranks alone suffice here because
of the faithful action and the list of orders. The resulting
$0,8,5,30,56$ choices respectively cover all the diagrams in the
penultimate column of \eqref{eq:exceptional-orders}.

\subsection{Computing the contributions of the fixed flag components}

Take $h$ dominant in $G$, $M=C_G(h)$ and $W_M$ its Weyl group.
Write $\Phi_j$ for the roots of degree $j$, and $B_M$ for the
positive Borel subgroup of $M$. For a shortest representative
$w\in W_M\backslash W_G$, put
\[
 C_w=\{\alpha\in\Phi_2:w^{-1}\alpha<0\},\qquad
 U_C=\bigoplus_{\alpha\in\Phi_2\setminus C}\lieg_\alpha .
\]
In the copy of $M/B_M$ through $wB_G$ the fixed Springer flags
are the zero scheme
\begin{equation}\label{eq:chart}
 X_C=\{mB_M:\operatorname{Ad}(m^{-1})e\in U_C\},
       \qquad C=C_w.
\end{equation}
Indeed, $U_C=\lieg(2)\cap\operatorname{Ad}(w)\mathfrak b_G$ is
a $B_M$-submodule. The quotient bundle $E_C$ on $M/B_M$ has
weights $C$ at the base point. Its section defined by $e$ is
transverse to zero by $[\lieg(0),e]=\lieg(2)$. Each $w$ gives
an open and closed $F$-invariant part of $X_e=\cB_e^{T_h}$.
Equal sets $C$ give isomorphic parts, counted with repetition.

Conjugate the pair $(s,h)$ to a common torus keeping $h$
dominant. The triple is transported at the same time. For
$v\in W_M$ define
\[
  B_v=\{-v\beta:\beta\in\Phi_0^+,\ (v\beta)(s)=1\},\qquad
  D_v=\{v\alpha:\alpha\in C,\ (v\alpha)(s)=1\}.
\]
In the next formula evaluate weights on any one regular vector,
for example the vector with all simple-root values one.

\begin{proposition}\label{prop:chart-euler}
The character of the summand $G_0(X_C)_\C$ at $s$ is
\begin{equation}\label{eq:chart-integral}
 \chi_C(s)=\sum_{v\in W_M}
 \frac{\prod_{\gamma\in D_v}\gamma}{\prod_{\beta\in B_v}\beta}
 [t^{|B_v|-|D_v|}]
 \frac{\prod_{\beta\in B_v}(1+t\beta)}
      {\prod_{\gamma\in D_v}(1+t\gamma)} .
\end{equation}
A coefficient of negative degree is zero. In particular
$\chi_e(s)=\sum_w\chi_{C_w}(s)$.
\end{proposition}
\begin{proof}
The trace is $\eul(X_C^s)$ by \cref{prop:diagonal-Lefschetz}.
On a connected component $Q$ of $(M/B_M)^s$, use the fixed
subbundle $E=(E_C|_Q)^s$. The section is still transverse,
since taking invariants of the differential is exact.
The Euler number of its zero scheme is
\[
 \int_Q c_{\rk E}(E)
       \big[c(TQ)/c(E)\big]_{\dim Q-\rk E}
\]
by the normal bundle sequence and Gauss--Bonnet. The ambient
flag component $Q$ and both bundles are torus-equivariant.
The fixed points over all $Q$ are indexed by $W_M$, with
tangent and bundle weights $B_v,D_v$. The residue formula
\cite[Theorem~3]{EG} gives \eqref{eq:chart-integral}.
This applies localization to the Chern classes on $Q$. The
section itself need only be invariant under $s$.
The last assertion follows by concentration for $T_h$.
\end{proof}

\subsection{Bounding the number of flag conditions}

We need to retain only subsets of $\Phi_2$. When $w$
is replaced by $ws_i$ along a right ascent, the inversion set
of $w^{-1}$ gains $w\alpha_i$. Discard the move if this root
has degree zero. Otherwise, add the root to $C$ if and only if it has degree two.
Every prefix obtained by reversing these steps is again a shortest
representative. Choosing the least right descent at each return step
gives a tree in which no representative occurs twice.

Let $J$ be the simple reflections of $M$ preserving $C$. The
module $U_C$ is stable under the corresponding parabolic.
Indeed, it is $B_M$-stable and the simple reflections in $J$
preserve its root spaces as a set. Thus the section descends
to the partial flag variety. If
\begin{equation}\label{eq:cut}
                |C|>|\Phi_0^+|-|\Phi_J^+|,
\end{equation}
transversality implies that the section has no zeros. The same holds for
all descendants, since adding equations can only shrink the zero locus
in \eqref{eq:chart}. Among the 26 distinguished exceptional cases, the largest tree remaining
after this step has $12812$ vertices. The maximum number of distinct
surviving conditions is $593$. The two maxima need not occur in the same case.
In this way \eqref{eq:single-fixed} and \eqref{eq:chart-integral}
give all $231$ ordinary values. In particular they verify
$0<\chi_e(s)<\chi_e(1)$ on every nonidentity effective class,
the exceptional test used in \cref{part:general}.
\section{The ten orbits with effective component group \texorpdfstring{$S_3$}{S3}}\label{sec:S3}

\subsection{The integer left undetermined by the character}

Let $A=S_3$, $P_3=\langle(123)\rangle$ and
$\C[Y]=t\one+s\sgn+v\,\mathrm{std}$. For a permutation
$\Z_{(3)}A$-lattice $L$ define
\[
           \kappa(L)=\dim_{\F_3}\bigl(L^{P_3}/N_{P_3}L\bigr)^-,
           \qquad N_{P_3}=\sum_{g\in P_3}g ,
\]
where minus denotes the negative eigenspace of a transposition.
The quotient retains the $P_3$-fixed points, and a two-point
$A$-orbit contributes one negative eigenvector. Therefore
$\kappa=n_{C_3}$, the number of orbits with stabilizer $C_3$.
Comparing the four transitive permutation characters gives
\begin{equation}\label{eq:eg-s3-recovery}
 (n_{S_3},n_{C_3},n_{C_2},n_1)=
       (t+s-v-2\kappa,\ \kappa,\ v-2s+2\kappa,\ s-\kappa).
\end{equation}

\subsection{A criterion using open and closed strata}

Suppose that $A$ acts by a section in $F$ and
$X_e=\coprod_i X_i$ is a decomposition into $A$-stable open
and closed parts. Write
$\chi_i=t_i\one+s_i\sgn+v_i\,\mathrm{std}$ for the character of
$G_0(X_i)_\C$. Put $r_i=\chi_i((123))=t_i+s_i-v_i$.

\begin{proposition}\label{prop:parts-s3}
If $s_iv_ir_i=0$ for every $i$, then
\begin{equation}\label{eq:sum-kappa}
                       \kappa(Y)=\sum_{i:v_i=0}s_i .
\end{equation}
\end{proposition}
\begin{proof}
Use the concentration argument of \cref{sec:concentration} for
the Dynkin torus at the prime three. Complete the discrete
valuation ring $\Z[q^{\pm1}]_{(3)}$ and denote it by $R$.
We obtain an $RA$-isomorphism
\[
             R[Y]\simeq\bigoplus_i L_i,\qquad
                  L_i=R\otimes_\Z G_0(X_i).
\]
Indeed, the stabilizers commute with the torus lifts on the
matrix blocks, and the torus acts trivially on the fixed flags.
Base change to the fraction field gives the stated character
$\chi_i$. The negative norm quotient commutes with this flat
extension from $\Z_{(3)}$ and is additive on direct sums.
Its dimension is taken over the residue field of $R$.

On restriction to $P_3$, each $L_i$ is a sum of trivial and
regular lattices. This follows by Krull--Schmidt over the
complete local ring, since both types of summands of a permutation
lattice have local endomorphism rings. Their multiplicities
are $r_i$ and $v_i$, respectively, by taking the trace at a
three-cycle and the rank. Thus the whole norm quotient has
dimension $r_i$. Its negative part has dimension at most $s_i$,
since the negative part of $L_i^{P_3}$ has rank $s_i$ and two
is a unit. If $v_i=0$, the subgroup $P_3$ acts trivially and
the norm is multiplication by three, giving dimension $s_i$.
These alternatives prove the formula.
\end{proof}

The proof uses the permutation property only after restriction to $P_3$.
It does not assign an $S_3$-set to an arbitrary direct summand. We work
stratum by stratum because different factors in the test may vanish on
different strata.

\begin{theorem}\label{thm:actual-s3-support}
The six sets in \cref{tab:eg-s3} and their multiples in
\eqref{eq:et-three-groups} are all the exceptional sets with
effective component group $S_3$. In particular
\begin{equation}\label{eq:et-e6-core}
       Y_6=Y_{E_6:D_4(a_1)}
           =240[S_3/S_3]\sqcup300[S_3/C_2]\sqcup35[S_3/1].
\end{equation}
Only $E_8(b_6)$ has points with stabilizer $C_3$.
\end{theorem}

\begin{table}[ht]
\centering\small
\caption{The six initial sets. The column $c$ counts the distinct conditions that survive \eqref{eq:cut},
without multiplicities. The four
rightmost columns count orbits by stabilizer.}
\label{tab:eg-s3}
\begin{tabular}{@{}llr|rrr|rrrr@{}}
\toprule
$G$&Orbit&$c$&$t$&$s$&$v$&$S_3$&$C_3$&$C_2$&$1$\\
\midrule
$G_2$ &$G_2(a_1)$ &2&3&0&1&2&0&1&0\\
$E_6$ &$D_4(a_1)$ &44&575&35&370&240&0&300&35\\
$E_7$ &$E_7(a_5)$ &100&1442&56&826&672&0&714&56\\
$E_8$ &$E_8(b_5)$ &130&4284&84&2128&2240&0&1960&84\\
$E_8$ &$E_8(a_6)$ &180&5589&594&4263&1920&0&3075&594\\
$E_8$ &$E_8(b_6)$ &272&14205&1650&175&12380&1650&175&0\\
\bottomrule
\end{tabular}
\end{table}

\begin{proof}[Proof for the six initial sets]
A section exists by \cref{thm:pinned-recovery}. For each
condition $C$ in \eqref{eq:chart}, let $(i,j,k)$ be the three
values of \eqref{eq:chart-integral} in the order identity,
transposition, three-cycle. We use
\[
              v_C=(i-k)/3,\qquad s_C=(i-j)/2-v_C,\qquad r_C=k.
\]
The check can be made on the 728 conditions in
the table, or on all lower ideals passing \eqref{eq:cut} as in
\cref{app:data}. In the first five rows every condition with $s_C>0$
has $r_C=0$. In the last row every condition with $s_C>0$
has $v_C=0$. The inputs and a recurrence for checking these
zeros are given in \cref{app:data}. Thus \cref{prop:parts-s3}
gives zero in the first five rows and the full sign multiplicity
$1650$ in the last. Use \eqref{eq:eg-s3-recovery}.
\end{proof}

\subsection{Fixed flags for the torus of pinned invariants}
\label{sec:exceptional-pencil-torus}

\begin{proposition}\label{prop:et-actual-torus-recovery}
Let a torus $T_0$ in $K$ commute with the section of $S_3$.
Suppose that its fixed flags are $a$ copies of a smaller
Springer fiber, each preserved by the section with the specified
$S_3$-action. Then the ordinary $S_3$-set is $a$ copies of the
smaller set.
\end{proposition}
\begin{proof}
Concentrate at the prime three for $T_0$, as in
\cref{prop:parts-s3}. Its character ring separates on the finite
side by the same argument. Both the ordinary character and
$\kappa$ are multiplied by $a$. They determine the four orbit
counts by \eqref{eq:eg-s3-recovery}.
\end{proof}

\begin{proof}[Completion of the proof of \cref{thm:actual-s3-support}]
Take $T_0=(S^{S_3})^\circ$ for the pinned section.
Its real cocharacter space contains a regular vector of $K$
by averaging inside the positive chamber. Therefore
$C_K(T_0)^\circ=S$. In $H=C_G(T_0)$ the effective component
map of the section is injective whenever the action on $S$
is faithful. Indeed, both $S$ and $Z(H)$ centralize $S$.
If the action is trivial then $T_0=S$ and we have precisely the
Levi kernel in \eqref{eq:levi-actions}.

Intersect the ambient roots with the annihilator of $T_0$.
The following are the four nontrivial reductions. Put
$Y_7=Y_{E_7:E_7(a_5)}$. The penultimate column gives the derived
type in $H$, with the restricted triple of $Y_6$ or $Y_7$
and a regular $A_1$ whenever present.
\begin{equation}\label{eq:et-three-groups}
\begin{array}{ll|lcc|r}
 G&e&F&\rk T_0&H_{\rm der}\ \text{type}&Y\\\hline
 E_7&D_4(a_1)&\SL_2^3\rtimes S_3&1&E_6&56Y_6\\
 E_8&D_4(a_1)&\Spin_8\rtimes S_3&2&E_6&13440Y_6\\
 E_8&D_4(a_1)+A_1&\SL_2^3\rtimes S_3&1&E_6+A_1&6720Y_6\\
 E_8&E_7(a_5)&\SL_2\times S_3&1&E_7&240Y_7
\end{array}
\end{equation}
Here $S_3$ permutes factors or acts by pinned triality.
In the last row the whole action comes from the Levi kernel.
The target effective component group is $S_3$ in each case,
so the injection is an isomorphism. The section lies in $H$
and hence preserves each copy, and the multiplicity is
$[W_G:W_H]$. Now apply \cref{prop:et-actual-torus-recovery}.
\end{proof}

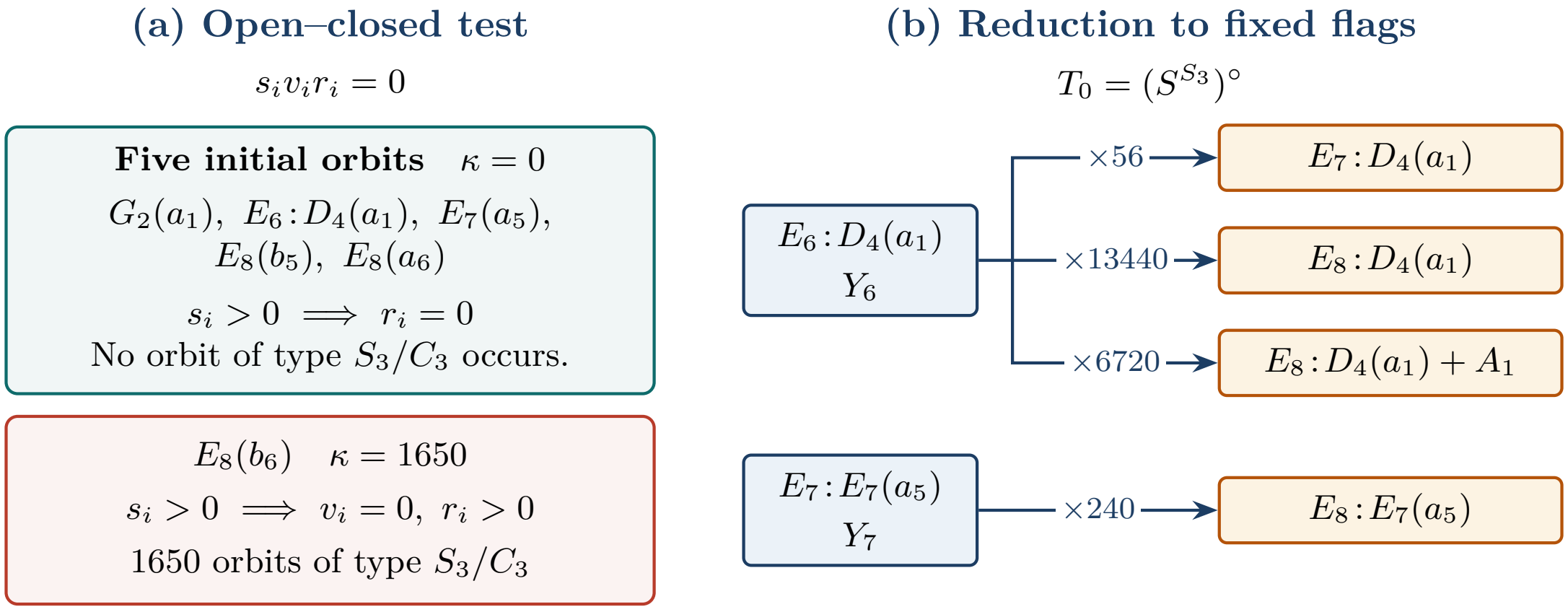
\begin{figure}[!htbp]
\centering
\begin{tikzpicture}[font=\footnotesize,>=Stealth,
  test/.style={rounded corners=3pt,draw=#1,fill=#1!6,thick,align=center,
               minimum width=5.94cm,inner sep=5pt},
  source/.style={rounded corners=2pt,draw=figNavy,fill=figIce,thick,
                 align=center,minimum width=2.14cm,inner sep=4pt},
  target/.style={rounded corners=2pt,draw=figAmber,fill=figSand,thick,
                 minimum width=3.14cm,inner sep=4pt},
  factor/.style={font=\scriptsize,fill=white,inner sep=1.4pt}]
  \node[figNavy,font=\small\bfseries] at (0,0) {(a) Open--closed test};
  \node[figNavy,font=\small\bfseries] at (7.52,0) {(b) Reduction to fixed flags};
  \node at (0,-.52) {$s_i v_i r_i=0$};
  \node at (7.52,-.52) {$T_0=(S^{S_3})^\circ$};
  \node[test=figTeal,minimum height=2.26cm] at (0,-2.14)
    {\textbf{Five initial orbits}\quad $\kappa=0$\\[3pt]
     $G_2(a_1),\ E_6\!:\!D_4(a_1),\ E_7(a_5),$\\
     $E_8(b_5),\ E_8(a_6)$\\[4pt]
     $s_i>0\ \Longrightarrow\ r_i=0$\\
     No orbit of type $S_3/C_3$ occurs.};
  \node[test=figCoral,minimum height=1.72cm] at (0,-4.43)
    {\textbf{$E_8(b_6)$}\quad $\kappa=1650$\\[3pt]
     $s_i>0\ \Longrightarrow\ v_i=0,\ r_i>0$\\[3pt]
     $1650$ orbits of type $S_3/C_3$};
  \node[source] (e6) at (4.86,-2.14) {$E_6\!:\!D_4(a_1)$\\[2pt]$Y_6$};
  \node[source] (e7) at (4.86,-4.43) {$E_7\!:\!E_7(a_5)$\\[2pt]$Y_7$};
  \node[target] (a) at (9.72,-1.2) {$E_7\!:\!D_4(a_1)$};
  \node[target] (b) at (9.72,-2.14) {$E_8\!:\!D_4(a_1)$};
  \node[target] (c) at (9.72,-3.08) {$E_8\!:\!D_4(a_1)+A_1$};
  \node[target] (d) at (9.72,-4.43) {$E_8\!:\!E_7(a_5)$};
  \draw[thick,figNavy] (e6.east) -- ++(.31,0) coordinate (split);
  \foreach \dest/\factor in {a/56,b/13440,c/6720}{
    \draw[->,thick,figNavy] (split) |- node[pos=.75,factor] {$\times\factor$} (\dest.west);}
  \draw[->,thick,figNavy] (e7.east) -- node[midway,factor] {$\times240$} (d.west);
\end{tikzpicture}
\caption{The ten exceptional orbits with effective component group $S_3$
(\cref{sec:S3}). (a) The identity $s_i v_i r_i=0$ on each stratum separates
$E_8(b_6)$ ($\kappa=1650$) from the five initial orbits with $\kappa=0$.
(b) Passing to $T_0=(S^{S_3})^\circ$-fixed flags expresses the four
remaining sets as multiples of $Y_6$ and $Y_7$.}
\label{fig:s3-tree}
\end{figure}

In these four groups the identity component is semisimple
simply connected. Its characters vanish, and the component
stabilizers have cyclic Sylow subgroups. Thus every stabilizer
action lifts in the original group by
\cref{prop:disconnected-lifting}. For the finite initial groups first lift on
the effective stabilizer in $S_3$ and then pull back, using
central neutrality of the point algebra. The torus in $E_6$ and the ambient
central gradings are treated in \cref{sec:e6,sec:e7}.
\Cref{fig:s3-tree} summarizes the resolution of all ten $S_3$ orbits.

\FloatBarrier
\section{The cases of \texorpdfstring{$S_4$ and $S_5$}{S4 and S5}}\label{sec:large-symmetric}

The orbits $F_4(a_3)$ and $E_8(a_7)$ have finite triple
centralizers $A=S_4$ and $S_5$, respectively. Both ambient
groups have trivial center. In both calculations we use the centralizer of a double transposition.
These centralizers are isomorphic. Using \cref{prop:finite-equation} and \eqref{eq:single-fixed}, we obtain
the following table. The column labels list the lengths of the nontrivial cycles.
\begin{equation}\label{eq:large-input}
\begin{array}{c|rrrrrrr}
      &1&2&22&3&4&5&32\\\hline
 F_4(a_3)&122&60&42&32&24&-&-\\
 E_8(a_7)&907284&378000&170100&174720&90720&48384&80640 .
\end{array}
\end{equation}

\subsection{A missing character rules out extensions}

Put $d=(12)(34)$ and write
$B=C_A(d)=\langle r,t:r^4=t^2=1,\ trt=r^{-1}\rangle$
with $r^2=d$ and $t=(12)$. Write
$V_t=\langle d,t\rangle$, $V_n=\langle d,rt\rangle$.
The first is generated by two disjoint transpositions. In the
second all nonidentity elements are double transpositions.
Let $\epsilon$ be the character of $B/\langle d\rangle$ with
$\epsilon(r)=1,\epsilon(t)=-1$.

\begin{lemma}\label{lem:missing}
Put $M_d=G_0(\cB_e^d)_\C$.  Let $b_j$ count the points fixed by
$V_j$ with nontrivial restricted multiplier, $j=t,n$. Then
\[
        4[M_d:\epsilon]
        =4[\C[Y^d]:\epsilon]+2b_t+2b_n .
\]
If the left side vanishes, all finite point multipliers for
$A=S_4,S_5$ vanish. Moreover the stabilizer in $B$ of any
point of $Y^d$ contains a reflection.
\end{lemma}
\begin{proof}
In \eqref{eq:residual} the trace at $r$ is unaffected since
$r,d$ generate a cyclic group. Each of the two reflection
traces decreases by twice the number of negative commutators
there. Take the inner product with $\epsilon$.  All three terms
on the right are nonnegative. If the first term vanishes,
Frobenius reciprocity excludes any point whose stabilizer in
$B/\langle d\rangle$ is contained in $\ker\epsilon$.

To verify the vanishing of all multipliers, it suffices by restriction
and transfer to check every Sylow subgroup of a point stabilizer.  The
odd Sylow subgroups are cyclic, while every Sylow $2$-subgroup is conjugate to a subgroup of $B$, whose only proper noncyclic subgroups are the two Klein groups
already tested.  On $B$ itself, choose projective lifts with
$R^4=T^2=1$ and $TRT^{-1}=aR^{-1}$. Triviality on $\langle d,t\rangle$
forces $a^2=1$, so rescaling $R$ by a fourth root of unity eliminates $a$.  Hence the extension splits on every Sylow subgroup.
\end{proof}

\begin{proposition}\label{prop:missing}
In both cases $[M_d:\epsilon]=0$. The numbers of $V_n$-fixed
points are $30$ and $94500$, respectively.
\end{proposition}
\begin{proof}
The involution of class size three in $S_4$ and that of class
size fifteen in $S_5$ are the double transpositions. The two
terms of \eqref{eq:class-recursion} with these sizes give
\[
\begin{array}{c|c|c|c|c}
G&i&H=C_G(d)\ \text{type}&[W_G:W_H]&\text{partition}\\\hline
F_4&4&B_4&3&(5,3,1)\\
E_8&1&D_8&135&(7,5,3,1)
\end{array}
\]
by restriction of the characteristic. In both cases $Z(H)$ has
order two and is generated by $d$. Thus the groups are $\Spin_9$
and a half-spin quotient of $\Spin_{16}$. For the latter, the
index-two enlargement of the $D_8$ coroot lattice inside the
even $E_8$ lattice cannot contain the vector weight of norm one.
Consequently $-1$ in the spin cover maps to $d$ in either case.
The triple centralizer in $H$ is $B$ with effective row group
$B/\langle d\rangle$.

The fixed flags are copies of the smaller Springer fiber and
$B\subset H$ preserves each copy. The character with row
support $\{1,3\}$ is missing in the ordinary permutation
representation of this smaller fiber. Indeed, at $s=0$ in
\eqref{eq:phi}, the two words are both $q$ on the real positions.
Two ones in positions of the same parity cannot be a union of
arcs. The complementary word in dimension sixteen has the same
obstruction. This uses only the classical support theorem.

To identify the missing character, the square of a lift flipping
a space of even dimension $h_-$ is $(-1)^{h_-/2}$.
Among the three nonzero row flips modulo the scalar, only
$\{1,3\}$ has square $-1$, since $5+1=6$ and $7+3=10$.
Thus this flip is the image of $r$. Its dot character is positive
on itself and negative on the other two nonzero elements. This
is precisely $\epsilon$.

By \cref{lem:missing} the $V_n$ mark is its geometric Euler
characteristic.  All three of its nonidentity elements are
conjugate in $G$. Averaging their adjoint traces gives
\[
       \dim\lieg^{V_n}
          =\tfrac14\big(\dim G+3(2\dim H-\dim G)\big)
          =28,\ 56,
\]
respectively. The dimension is also
$\binom{h_-}{2}+\binom{N-h_-}{2}$ in the orthogonal group of
dimension $N=9,16$. Thus $h_-=8$. The common root systems are
$D_4$ and $D_4+D_4$. The eight-dimensional blocks have partitions
$(5,3)$ and, in the second case, $(7,1)$ in addition. Their
Euler numbers are $5,1$ by the classical formula. Thus the marks
are $6\cdot5=30$ and $18900\cdot5=94500$.
\end{proof}

In particular no stabilizer can be the cyclic group of order
four. Nor can the affine linear group $N_{S_5}(C_5)$ of order
twenty occur. The involution acting by $x\mapsto-x$ on $\F_5$
is a double transposition and its centralizer inside this group
is cyclic of order four, contradicting \cref{lem:missing}.

\subsection{A transposition and a residual three-cycle}

There is one more restriction in $S_5$. Take $g=(45)$,
so $C_A(g)=\langle g\rangle\times S_{\{1,2,3\}}$. Use
\cref{prop:residual} with $p=3$. All multipliers have already
been shown to vanish, so
\[
             \Z_{(3)}[Y^g]\simeq
                  \Z_{(3)}\otimes G_0(\cB_e^g)
\]
as lattices for the remaining $S_3$. The other vertex of mark two, $i=8$ in
$E_8$, has class size ten by \cref{prop:finite-equation}.
The subsystem is $E_7+A_1$ with characteristics $0002002$ and
$2$. These are precisely $E_7(a_5)$ and a regular triple.
The central kernel of the map to
the adjoint product is generated by $g$. The residual group
therefore acts through the specified $S_3$. An inner automorphism
does not affect its marks. The connected centralizer preserves
each of the $120$ copies of the smaller flag variety. Thus
\[
                   \kappa(Y^g)=120\,\kappa(Y_7)=0.
\]
A stabilizer $\langle(123),(45)\rangle=C_6$ would contribute
an $S_3/C_3$ to $Y^g$, since $g$ is its unique involution.
This excludes $C_6$. This argument requires us to retain the action of the involution that
inverts the three-cycle when we pass to the cyclic character space.

\subsection{Recovering orbit multiplicities from marks}

The sign multiplicity in \eqref{eq:large-input} is zero, so each
stabilizer contains an odd permutation. On four letters the
intransitive groups preserve a $3+1$ or $2+2$ decomposition.
A transitive group on four letters has order divisible by four. Together
with the exclusion of $C_4$ these give the list
\[
          S_4,\ S_3,\ B,\ V_t,\ C_2^t ,
\]
where $C_2^t$ is generated by a transposition. In $S_5$, a stabilizer fixing a letter is on the same list. An intransitive
subgroup with no fixed letter is a subdirect product of a transitive
group on three letters and $S_2$. The possibilities
are $S_3\times S_2$, the excluded $C_6$, and the even sign
graph. A transitive subgroup has either one or six Sylow $5$-subgroups. If there
is just one, the only possibility containing an odd permutation is the
normalizer of order twenty, which we have already excluded. If there are
six, the subgroup contains all five-cycles and hence $A_5$. We order
the remaining possibilities as follows.
\[
             S_5,\ S_4,\ S_3\times S_2,\ B,\ S_3,\ V_t,\ C_2^t .
\]

The mark at $J$ of $A/H$ is
$|N_A(J)|\,\#\{J'\le H:J'\sim_A J\}/|H|$.  Taking rows
$1,2,22,3,4,V_n$ and $1,2,22,3,32,4,5,V_n$, respectively,
gives the matrices
\[
 \begin{pmatrix}
 1&4&3&6&12\\1&2&1&2&2\\1&0&3&2&0\\1&1&0&0&0\\
 1&0&1&0&0\\1&0&3&0&0
 \end{pmatrix},\qquad
 \begin{pmatrix}
 1&5&10&15&20&30&60\\1&3&4&3&6&6&6\\1&1&2&3&0&2&0\\
 1&2&1&0&2&0&0\\1&0&1&0&0&0&0\\1&1&0&1&0&0&0\\
 1&0&0&0&0&0&0\\1&1&0&3&0&0&0
 \end{pmatrix}.
\]
Subtract the four-cycle row from the last row to get twice the
$B$ multiplicity. Back substitution gives the unique solutions
in the displayed orders
\begin{align}
 F_4(a_3)&\qquad (21,11,3,6,1),\label{eq:eg-f4-actual}\\
 E_8(a_7)&\qquad (48384,40446,32256,1890,6594,5544,126).
                                                   \label{eq:eg-e8a7-actual}
\end{align}
All these stabilizer extensions are trivial. This calculation
uses only the two ordinary characters, the common missing
character argument, one Klein mark in each group and the integral
comparison with $E_7(a_5)$.
\section{Computing traces of commuting pairs in two steps}
\label{sec:exceptional-klein-probes}

There are $145$ orbits with cyclic effective component group.
We first show that only fifteen additional traces are needed. Each
calculation requires the ambient torus coordinates of just \emph{one} element.

\subsection{The periods that require an extra trace}
\label{subsec:exceptional-periods}

When $Z$ is external, \cref{thm:pinned-recovery} exhibits it as a direct
factor acting trivially on the algebra. We may temporarily omit this
factor because restriction to the complement detects every pullback
from $F/Z$. We retain the factor for the grading.  In
the remaining cases we keep $F$ intact, so that in all cases the
resulting group has component group $A\in\{1,C_2\}$ and internal center
$Z_0=Z\cap K$.

\begin{proposition}\label{prop:cyclic-screen}
For $130$ of these orbits the groups $D_C^0$ of
\eqref{eq:neutral-cyclic} are trivial for all $C\le A$.
The remaining fifteen have exactly one nontrivial $D_C^0$.
It has order two for ten connected tests and four tests
on both components, and order three for one connected test.
\end{proposition}
\begin{proof}
We give the details of the computation. In a basis of $\Lambda_S$
start with the columns of the simple coroots of $K$ and of
$\theta-1$. For a torus point $z$ fixed by $\theta$ put
$v_z=(\theta-1)H_z$ with $z=\exp(2\pi iH_z)$. Adjoin the
column $v_{c^m}$, then the columns $v_z$ for generators of
$Z_0$. The products of the nonzero Smith entries at the
three steps are respectively
\[
              t=|T_C|,\qquad d=|D_C|,\qquad d_0=|D_C^0|.
\]
The columns are integral, and changing the logarithms does not
change the lattices. Use the pinned squares of
\cref{thm:pinned-recovery}, taking $c^2=1$ in the split cases.
The following are the counts for $C=A$, with $m=|A|$ and
$\ell,\ell_0$ the least orders before and after quotient by
$Z_0$. For $\ell_0$ also take the center columns alone
after the initial step and use \eqref{eq:order-count}.
\begin{equation}\label{eq:period-histogram}
\begin{array}{c|rrr|rr|r}
 m&t&d&d_0&\ell&\ell_0&\text{orbits}\\\hline
 1&1&1&1&1&1&91\\
 1&2&2&2&1&1&10\\\hline
 2&1&1&1&2&2&31\\
 2&2&1&1&4&2&2\\
 2&2&1&1&4&4&3\\
 2&2&2&1&2&2&3\\
 2&2&2&2&2&2&4\\
 2&4&2&1&4&4&1
\end{array}
\end{equation}
For $m=2$ repeat with $C=1$, using just the coroots.
The only further nontrivial group has order three, for
$D_4(a_1)+A_2$ in $E_8$, among the $31$ in the third
line. Inversion by the other component kills this group in
the coinvariants. Its two generators give the same trace
by \cref{thm:cyclic-recovery} and the observation following it.
\end{proof}

The possible nontrivial groups have prime order. By
\cref{thm:cyclic-detection}, their nontrivial characters already
occur on the indicated restrictions. The traces are needed to
determine multiplicities. Central degrees after descent require
the additional information of \cref{sec:central}. We now evaluate the fifteen traces without
a simultaneous diagonalization of the two elements.

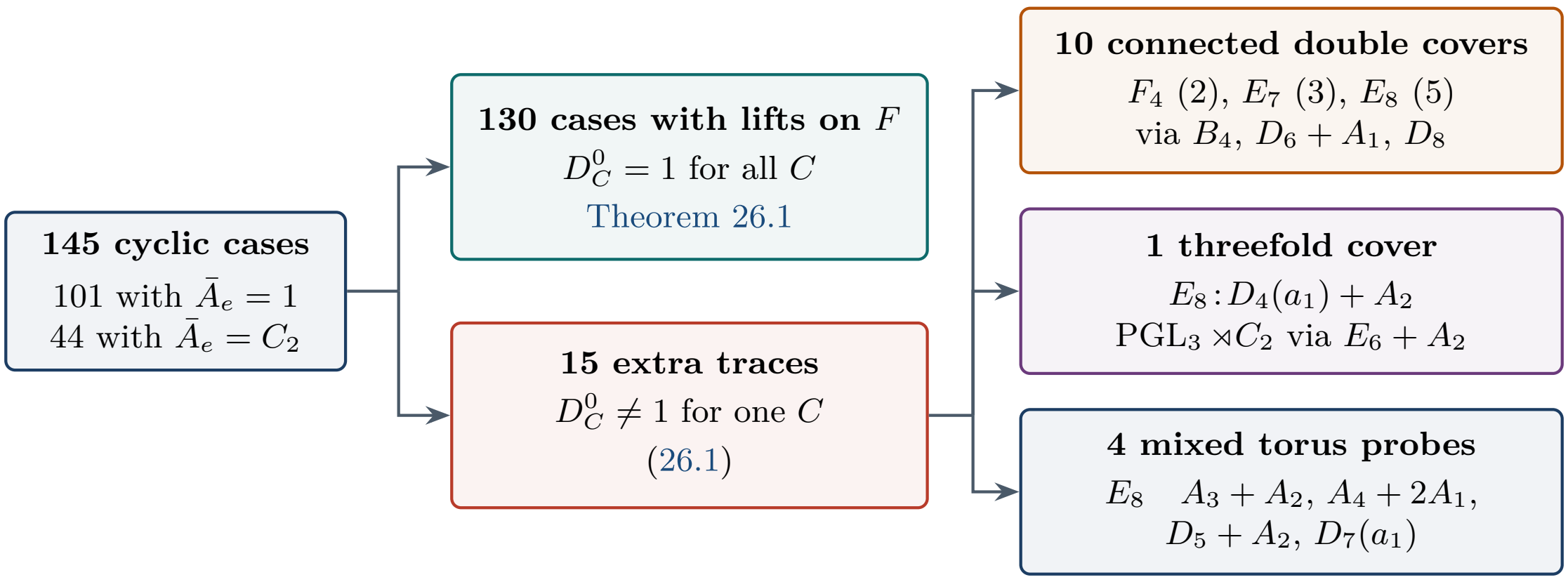
\begin{figure}[!htbp]
\centering
\begin{tikzpicture}[font=\footnotesize,>=Stealth,
  cell/.style={rounded corners=2.5pt,draw=#1,fill=#1!6,thick,align=center,inner sep=5pt},
  arrow/.style={->,thick,figSlate}]
  \node[cell=figNavy,minimum width=3.2cm] (all) at (0,0)
    {\textbf{145 cyclic cases}\\[3pt]$101$ with $\bar A_e=1$\\$44$ with $\bar A_e=C_2$};
  \node[cell=figTeal,minimum width=4.48cm,minimum height=1.74cm] (triv) at (4.84,1.17)
    {\textbf{130 cases with lifts on $F$}\\[2pt]$D_C^0=1$ for all $C$\\[2pt]\cref{prop:cyclic-screen}};
  \node[cell=figCoral,minimum width=4.48cm,minimum height=1.74cm] (other) at (4.84,-1.17)
    {\textbf{15 extra traces}\\[2pt]$D_C^0\ne1$ for one $C$\\[2pt]\eqref{eq:period-histogram}};
  \node[cell=figAmber,minimum width=5.1cm,minimum height=1.55cm] (double) at (10.51,1.89)
    {\textbf{10 connected double covers}\\[2pt]$F_4$ (2), $E_7$ (3), $E_8$ (5)\\via $B_4$, $D_6+A_1$, $D_8$};
  \node[cell=figPlum,minimum width=5.1cm,minimum height=1.55cm] (triple) at (10.51,0)
    {\textbf{1 threefold cover}\\[2pt]$E_8\!:\!D_4(a_1)+A_2$\\$\PGL_3\rtimes C_2$ via $E_6+A_2$};
  \node[cell=figNavy,minimum width=5.1cm,minimum height=1.55cm] (mixed) at (10.51,-1.89)
    {\textbf{4 mixed torus probes}\\[2pt]$E_8$\quad $A_3+A_2$, $A_4+2A_1$,\\$D_5+A_2$, $D_7(a_1)$};
  \draw[thick,figSlate] (all.east) -- (2.1,0) coordinate (leftfork);
  \foreach \i in {triv,other}{\draw[arrow] (leftfork) |- (\i.west);}
  \draw[thick,figSlate] (other.east) -- (7.51,-1.17) coordinate (rightfork);
  \foreach \i in {double,triple,mixed}{\draw[arrow] (rightfork) |- (\i.west);}
\end{tikzpicture}
\caption{The $145$ exceptional orbits with cyclic effective component group. The period groups in \cref{prop:cyclic-screen} determine which orbits require an additional trace. The right column groups the $15$ remaining traces by the geometry used to compute them.}
\label{fig:cyclic-funnel}
\end{figure}

\Cref{fig:cyclic-funnel} summarizes this reduction of the $145$ cyclic orbits.

\subsection{Identifying the component of the second element}

Take $a\in S$ of finite order, $H=C_G(a)$ and $b\in C_F(a)$
of finite order. Then $H$ is connected, $F_H=C_F(a)$ and
\begin{equation}\label{eq:successive-fixed}
    M=\eul(\cB_e^{a,b})=[W_G:W_H]\chi_{H,e}(b).
\end{equation}
Here $\chi_{H,e}$ is the ordinary character in $H$. Indeed, every
component of the $a$-fixed flag variety is an $H$-orbit.
The group $H$ preserves the copies, and $b$ acts on their
Springer fibers. The effective component group of the triple
in $H$ is the product of those in its adjoint simple factors.

The following two tests detect nontriviality of the component of $b$
in the cases we need, without simultaneous diagonalization.
\begin{lemma}\label{lem:second-component}
The image of $b$ in $F_H/(F_H^\circ Z(H))$ is nontrivial
in either of the following situations.
\begin{enumerate}[label=(\roman*)]
\item $K$ is semisimple, $b\in K$, and the commutator of
lifts of $a,b$ to $K_{\rm sc}$ is nontrivial.
\item $b$ acts nontrivially on $Z(K)^\circ$.
\end{enumerate}
\end{lemma}
\begin{proof}
We have $F_H^\circ=C_K(a)^\circ$. In (i) the commutator with
a lift of $a$ is constant on this connected group, hence trivial.
Also $Z(H)\cap K\subseteq C_K(S)=S$ because $S\subset H$.
Commutators of lifts in this torus are trivial as well.
In (ii) both $F_H^\circ$ and $Z(H)$ centralize $Z(K)^\circ$.
\end{proof}

For (i) choose $\lambda\in\Lambda_S$ representing a generator
of the derived kernel modulo the coroot lattice. Use
\eqref{eq:elliptic} with $w$ the longest element in the ten
double-cover rows, or a Coxeter element of $A_2$ in the
threefold-cover row. In these rows $w-1$ is invertible. Put
\[
         x=(w-1)^{-1}\lambda,\qquad a=\exp(2\pi i x)
\]
and take $b$ lifting $w$ in $K$. The lifted commutator is the
specified period, up to its orientation. Compare the general
theory of almost commuting pairs in \cite{BFM}. In type $A_2$ one may
use the permutation matrix of a three-cycle.

In case (ii), the four surviving rows satisfy $X^*(K)=\Z\xi$ and
$w_0(K)u=-1$ on $S$.  Because the kernel of the coroot equations is
saturated, some cocharacter pairs to an odd integer with $\xi$. Let $a$
be its value at $-1$.  Then $b=\dot w_0(K)c$ inverts $S$ and commutes with
$a$, and although $b$ may have order four in $F$, its image in the
component group still has order two.

\subsection{The fifteen remaining traces}

For both tests retain the roots $\alpha$ with $\alpha(x)\in\Z$,
where $a=\exp(2\pi i x)$. Take the dominant representative of the restricted source characteristic
in this root system. The resulting values are listed below. Superscripts
in partitions denote repetition. Whenever there is a second simple factor,
its triple is regular. Orbit labels for exceptional factors refer to the
smaller group.
\begin{equation}\label{eq:residual-all}
\begin{array}{cl|l|l|r}
G&e&H_{\rm der}\ \text{type}&
 \text{first factor}&M\\\hline
 F_4&A_1+\widetilde A_1&B_4&(3,2^2,1^2)&144\\
    &B_3&B_4&(7,1^2)&6\\
 E_7&A_2+2A_1&D_6+A_1&(3^2,2^2,1^2)&45360\\
    &A_3+A_2+A_1&D_6+A_1&(5,3^2,1)&9450\\
    &D_5(a_1)+A_1&D_6+A_1&(7,3,1^2)&1890\\
 E_8&A_2+2A_1&D_8&(3^2,2^4,1^2)&10886400\\
    &A_3+A_2+A_1&D_8&(5,3^2,2^2,1)&2268000\\
    &A_4+A_2&D_8&(5^2,3^2)&472500\\
    &D_5(a_1)+A_1&D_8&(7,3,2^2,1^2)&453600\\
    &A_6&D_8&(7^2,1^2)&18900\\
    &D_4(a_1)+A_2&E_6+A_2&D_4(a_1)&537600\\\hline
 E_8&A_3+A_2&D_8&(4^2,3^2,1^2)&1814400\\
    &A_4+2A_1&E_7+A_1&A_4+A_1&302400\\
    &D_5+A_2&D_8&(9,3^2,1)&52920\\
    &D_7(a_1)&D_8&(11,3,1^2)&7560
\end{array}
\end{equation}

The intermediate root subsystem can depend on the choice of
period representative. To specify the choices in the table,
transport $h$ to the dominant chamber and apply the same
reflections to $x$. In table order the residues of
$m(\alpha_i(x))_i$ modulo $m$ in Bourbaki order are
\[
\begin{array}{c|l}
 F_4 & 0011,\ 0011\\
 E_7 & 1011101,\ 1111011,\ 1110011\\
 E_8 & 11011011,\ 10111111,\ 11011111,\ 10101011,\ 01101111,\\
     & 12010101,\ 11101011,\ 10101010,\ 11110111,\ 11100111 .
\end{array}
\]
Here $m=3$ in the threefold case and $m=2$ otherwise.
The simple-root values suffice for the centralizer calculation.
They can be obtained in (i) by applying the product-cover matrix
to the coordinates in $[0,1)$ of a generating kernel element
to obtain $\lambda$. In (ii) use a basis vector pairing oddly
with $\xi$. The trace is independent of these choices,
by \cref{thm:cyclic-recovery}. For instance the first row can
also be computed with residues $0111$, giving $C_3+A_1$ and
$12\cdot12$ in place of $B_4$ and $3\cdot48$.

The effective group of the smaller triple is $C_2$ except for
the row through $E_6$, where it is $S_3$. Thus
\cref{lem:second-component} specifies the class, a transposition
or a three-cycle respectively. For the orthogonal factors the
partition comes from the successive differences of eigenvalue
multiplicities on the natural module. Use the nontrivial row sign
modulo the scalar, as in \cref{part:classical}. The Weyl indices for
$B_4,D_6+A_1,D_8$ are $3,63,135$. For the other two entries
\eqref{eq:single-fixed} gives $2240\cdot240$ and $120\cdot2520$.
This last calculation uses only the ordinary $E_7$ character.
It is independent of the later choice of central characters.

\subsection{Connected double covers}

For the first ten rows every point is fixed by $K$.
If $N=\chi_e(1)$, the multiplicities of the two internal characters
are $(N+M)/2$ and $(N-M)/2$ by \eqref{eq:cyc-fourier}.
For $F_4$ this gives
\begin{equation}\label{eq:ep-f4-colors}
         B_3:\ (15,9),\qquad A_1+\widetilde A_1:\ (216,72).
\end{equation}
For $E_7$ the numbers of nontrivial characters are $37800,315,1323$
in table order. We keep their ambient characters in \cref{sec:e7}.
For $E_8$ the product cover in \eqref{eq:cover-kernel-grid}
is the simply connected cover. Its kernel is generated by the
element in the third column below.
\begin{equation}\label{eq:ep-e8-colors}
\begin{array}{l|l|c|rr}
 e&\widehat F&d&n_0&n_1\\\hline
 A_2+2A_1&\Spin_7\times\SL_2&(-1,-1)&19958400&9072000\\
 A_3+A_2+A_1&\SL_2^2&(1,-1)&2343600&75600\\
 A_4+A_2&\SL_2^2&(-1,-1)&720090&247590\\
 D_5(a_1)+A_1&\SL_2^2&(1,-1)&771120&317520\\
 A_6&\SL_2^2&(-1,-1)&78570&59670
\end{array}
\end{equation}

\subsection{A threefold cover with inversion}
\label{sec:exceptional-odd-color}

The remaining derived kernel occurs at $D_4(a_1)+A_2$ in $E_8$.
Here $F=\PGL_3\rtimes C_2$ with the diagram action and
$\widehat F=\SL_3\rtimes C_2$ with the pinned action.
Its kernel $D=\mu_3$ is inverted by the component. Point actions
lift on the cover by \cref{cor:cyclic-lifting}. Both nonzero frequencies give $M=537600$, as we see by taking the
inverse generator in \eqref{eq:cyc-fourier}. Since $N=3024000$,
\[
    (n_0,n_1,n_2)=\tfrac13(N+2M,N-M,N-M)
                   =(1366400,828800,828800).
\]
A component-fixed point has character zero. There are $1209600$ of
them by \eqref{eq:single-fixed}. The remaining orbits consist
of $78400$ pairs of characters $(0,0)$ and $828800$ pairs of characters
$(1,2)$.

For clarity, the kernel in this calculation is normal in the
full cover. If the lifted point at $y$ has character $\eta_y$,
then $\eta_{gy}=g\eta_y$. The coefficient at $(x,y)$ must have
character $\eta_y-\eta_x$ on $D$. Indeed, it is tensored with the
lifted point at $x$ and the dual point at $y$. This rule
is invariant under the component and the intermediate characters
cancel in convolution. On $\SL_3$ a highest weight $(a,b)$
therefore requires $a+2b\equiv\eta_y-\eta_x\bmod 3$. For a pair
fixed by the component the required character is zero. Unequal
weights $(a,b),(b,a)$ induce one irreducible, while $a=b$
allows the two extensions.

\subsection{The residual mixed character}
\label{sec:exceptional-mixed-probes}

In seven rows of the $E_8$ table, the connected center has dimension one
and $A=C_2$ acts on it by inversion. Their derived groups are simply
connected. Let $\xi$ generate $X^*(K)$, and take a component
lift $c$. The proof of \cref{lem:neutral-center-square} gives the following rule.
At a fixed point, lift the action on $K$ to $\rho$ and represent the
component by $U$. Then
\begin{equation}\label{eq:em-beta}
 U\rho(c^{-1}kc)U^{-1}=\xi(k)^j\rho(k),
                \qquad \xi(c^2)^j=1.
\end{equation}
The obstruction is $j$ modulo two. Twisting by $\xi^a$
changes $j$ by $-2a$, and when $j=0$ rescaling $U$ suffices.
Thus $\xi(c^2)=-1$ forces a lift. In the remaining four rows
evaluate at the involution $a$ chosen in (ii). The signed trace
in \cref{prop:pairs} is $M=f_0-f_1$, where $f_i$ counts fixed
points of obstruction $i$. Indeed, the commutator is $(-1)^j$
and replacing $c$ by $\dot w_0c$ leaves the mixed class unchanged.
With $f=\chi_e(c)$ we obtain $f_1=(f-M)/2$ and $(N-f)/2$
free orbits.

Put $O_2=\Gm\rtimes C_2$ for inversion and $P=N_{\SL_2}(T)$
for the analogous group with square $-1$. Write
\[
 F_3^-=\langle\GL_3,c\mid cgc^{-1}=g^{-t},\
                                    c^2=-I_3\rangle .
\]
For example the latter relations hold on
$\operatorname{diag}(g,g^{-t})$ with
$c=\left(\begin{smallmatrix}0&I_3\\-I_3&0\end{smallmatrix}\right)$.
A symmetric antidiagonal change gives the pinned action with
the same square. In the two diagonal quotients the kernel
contains the nonidentity central element of the semisimple
factor paired with $-1$ in the torus. These are the groups
from \eqref{eq:cover-kernel-grid} and \cref{thm:pinned-recovery}.
The three nonsplit component extensions have $\xi(c^2)=-1$.
Together with the last four traces of \eqref{eq:residual-all}
this gives the following table, with $q$ denoting free orbits.
\begin{equation}\label{eq:em-final-table}
\begin{array}{c|c|r|r|r|r}
e&F&f_0&f_1&q&N=f_0+f_1+2q\\\hline
A_3+A_2&(\Sp_4\times O_2)/\mu_2^{\rm diag}
 &3175200&1360800&151200&4838400\\
A_4+A_1&F_3^-&604800&0&1149120&2903040\\
A_4+2A_1&(\SL_2\times O_2)/\mu_2^{\rm diag}
 &529200&226800&347760&1451520\\
D_5+A_2&O_2&54720&1800&1980&60480\\
D_7(a_2)&P&15120&0&23760&62640\\
E_6(a_1)+A_1&P&8640&0&19200&47040\\
D_7(a_1)&O_2&10920&3360&1500&17280.
\end{array}
\end{equation}

For an $O_2$ row take the central cover $\widehat F=O_2\to F=O_2$ given by
$t\mapsto t^2$ on its torus and by the identity on the displayed
component.  For a diagonal-quotient row use
$\widehat F=D'\times O_2\to F$ with $D'=\Sp_4$ or $\SL_2$
and the indicated diagonal kernel.
In either case the pullback of $\xi$ is $t^2$.  Pulling back
\eqref{eq:em-beta} and twisting a connected lift by $t^j$ removes the
mixed character.  Its character on the central kernel is $j\bmod2$.
Thus each fixed point has the kernel character $0$ or $1$ counted in
\eqref{eq:em-final-table}. On every free orbit the connected stabilizer
lift can be chosen with character $0$.  All pulled-back point extensions
are honest, and \eqref{eq:internal-descent} applies.  In the other three rows every point extension is already
honest on the actual group $F$.
\section{The three central degrees in type \texorpdfstring{$E_6$}{E6}}
\label{sec:e6}

Let $G$ be simply connected of type $E_6$, and use Bourbaki numbering
with edges $1$--$3$--$4$--$5$--$6$ and $2$--$4$.  Let
$F=C_G(e,h,f)$, $Z=Z(G)$, and $\bF=F/Z$.  Fix
$\omega=\exp(2\pi i/3)$ and let $z$ generate $Z$ as in the formula
\begin{equation}\label{eq:e6-center-vector}
 3\omega_1^\vee=(4,3,5,6,4,2)=v,
 \qquad z=\exp(2\pi i\omega_1^\vee).
\end{equation}

\subsection{The lattice and the action}

Apply \eqref{eq:root-restriction} and \eqref{eq:cover-kernel-grid}.
Every derived kernel is trivial. In positive rank the product
cover has degree two precisely for
\[
        2A_1,\quad A_2+2A_1,\quad A_3,\quad A_4 .
\]
The nonidentity kernel element has both projections nontrivial,
so these four quotients are diagonal. Since all product indices
are prime to three, one can solve for $z$ modulo three on the
cover. Among the positive-rank cases the only failures of
$z\in S$ are $2A_2$, $2A_2+A_1$ and $A_5$. These have an external
factor $\mu_3$. In rank zero this factor is always external.
The results are displayed in \cref{tab:e6-original-groups}.
Isomorphisms with the standard factors are chosen so that the
specified generator $z$ has the displayed coordinates. Dualizing
a type $A$ factor or inverting a torus coordinate changes the
corresponding convention.

There are two nontrivial actions on a positive-rank group.
For $A_2$, the Levi has simple roots $1,3$. The two $A_2$
factors of $K$ are exchanged by the relative action. Choose
the identification of the second factor by transport from
the first. Then
\[
 F_{A_2}=(\SL_3\times\SL_3)\rtimes_{\rm swap}C_2,\qquad
            z=(\omega^2I_3,\omega^2I_3).
\]
The square class vanishes since the norm surjects onto the
diagonal center. For the finite group at $E_6(a_3)$ the
corresponding norm on $\mu_3$ is squaring. Thus
$F=C_2\times\mu_3$.

For $D_4(a_1)$, use the source on $I=\{2,3,4,5\}$. The
annihilator of $I$ has basis
\[
 u=(2,1,2,2,1,0),\qquad w=(0,1,1,2,2,2).
\]
Here the weight difference in degree zero gives no roots.
The moves adding node $1$ or $6$ in \cref{prop:levi-components}
give the two simple reflections of type $A_2$ on this lattice.
In the basis $(u,w)$ their group contains the generators
\begin{equation}\label{eq:e6-d4a1-actions}
 \begin{pmatrix}-1&1\\0&1\end{pmatrix},
             \qquad \begin{pmatrix}0&-1\\-1&0\end{pmatrix}.
\end{equation}
Under $u\mapsto(1,-1,0)$ and $w\mapsto(0,1,-1)$ this is
the permutation action on the determinant-one diagonal torus
$T$ of $\SL_3$. Moreover $v=2u+w$, so $z$ becomes $\omega^2I_3$.
By \cref{thm:pinned-recovery} we obtain
\begin{equation}\label{eq:e6-d4a1-group}
 F_{D_4(a_1)}=N_{\SL_3}(T),\qquad
 \bF_{D_4(a_1)}=N_{\PGL_3}(T/Z).
\end{equation}
A section in the first normalizer is
$\sigma\mapsto\sgn(\sigma)P_\sigma$.

\begin{proposition}\label{prop:e6-actual-lifting}
For every nilpotent orbit in simply connected $E_6$, the projective
action on every actual point lifts to its original stabilizer
in $F$.  This statement concerns the stabilizer with the center included. It makes
no assertion about vanishing of the multiplier on the effective stabilizer
in $\bF$.
\end{proposition}

\begin{proof}
The lattice computation proves that every connected derived group
is simply connected, so \cref{prop:connected-lifting}
handles the connected stabilizers.  External $\mu_3$ factors and
finite cyclic groups introduce no obstruction.  For $A_2$ the
connected group is semisimple and the component group is $C_2$, so
\cref{prop:disconnected-lifting} applies.

For $D_4(a_1)$ \cref{thm:actual-s3-support} gives only the component stabilizers
$S_3,C_2,1$.  Write
$\Lambda=X^*(T)=\Z^3/\Z(1,1,1)$.
The exact sequence of permutation lattices shows
\[
 H^1(S_3,\Lambda)
  =\ker\bigl(H^2(S_3,\Z)\to H^2(C_2,\Z)\bigr)=0,
\]
since restriction takes the sign character to the nontrivial
character.  On a transposition subgroup the lattice has a permuted
integral basis, so its $H^1$ also vanishes.  Finally
$H^2(S_3,\C^\times)=H^2(C_2,\C^\times)=0$.
\cref{prop:disconnected-lifting} proves the assertion.
The exclusion of $C_3$ matters because $H^1(C_3,\Lambda)=\Z/3$.
\end{proof}

\subsection{The complete orbit and character table}

Because all original actions lift, a lift at a point with
stabilizer $H$ has a central character $\zeta\in X^*(Z)$, determined
modulo $\operatorname{res}_Z X^*(H)$.  The effective extension is
the corresponding central boundary class.  By \cref{thm:length-zero-decorated-transport} translations act transitively on this quotient and preserve the actual
stabilizer. The characters therefore occur with equal multiplicity.

The quotient is $\Z/3$ for $0,A_1,3A_1,D_4$, for both
stabilizers in $A_2$, and for the full $S_3$ stabilizer in $D_4(a_1)$.
In the remaining cases, the restriction map from characters of $H$ to
characters of $Z$ is surjective, so we may choose the zero character.  This includes the $C_2$ and
trivial component stabilizers in $D_4(a_1)$, since a transposition-invariant
coordinate character of its torus is nontrivial on scalar $\mu_3$.
For a diagonal $\mu_2$ quotient, the allowable torus characters have
even exponent. Their restrictions still give every character of $\mu_3$.

In the table, ``equal'' means $N/3$ fixed points of each character.
The symbol $\mathcal A$ denotes, for each character $\zeta=0,1,2$,
$1080$ fixed points and $900$ free $C_2$-orbits, all of character
$\zeta$.  The symbol $\mathcal D$ denotes
\[
 80[S_3/S_3]_0\sqcup80[S_3/S_3]_1\sqcup80[S_3/S_3]_2
 \sqcup300[S_3/C_2]_0\sqcup35[S_3/1]_0.
\]
The symbol $\mathcal E$ denotes
$36[C_2/C_2]_0\sqcup21[C_2/1]_0$.
Every row marked $0$ has $N$ fixed points for the effective
component action, all normalized to character zero.

\begingroup\small
\begin{longtable}{@{}llllr@{}}
\caption{All original $E_6$ centralizers and normalized point characters.
The element in the third column is the fixed generator
\eqref{eq:e6-center-vector}.}\label{tab:e6-original-groups}\\
\toprule
$e$ & $F$ & $z$ & characters & $N$\\\midrule
\endfirsthead
\toprule $e$ & $F$ & $z$ & characters & $N$\\\midrule
\endhead
$0$ & $E_{6,\mathrm{sc}}$ & $\exp(2\pi i\omega_1^\vee)$ & equal & $51840$\\
$A_1$ & $\SL_6$ & $\omega^2I_6$ & equal & $25920$\\
$2A_1$ & $(\Spin_7\times\Gm)/\mu_2$ & $[1,\omega]$ & $0$ & $12960$\\
$3A_1$ & $\SL_3\times \SL_2$ & $(\omega I_3,1)$ & equal & $6480$\\
$A_2$ & $(\SL_3\times \SL_3)\rtimes C_2$ & $(\omega^2I_3,\omega^2I_3)$ & $\mathcal A$ & $8640$\\
$A_2+A_1$ & $\SL_3\times\Gm$ & $(\omega^2I_3,\omega^2)$ & $0$ & $4320$\\
$2A_2$ & $G_2\times\mu_3$ & external generator & $0$ & $1440$\\
$A_2+2A_1$ & $(\SL_2\times\Gm)/\mu_2$ & $[1,\omega]$ & $0$ & $2160$\\
$A_3$ & $(\Sp_4\times\Gm)/\mu_2$ & $[1,\omega]$ & $0$ & $2160$\\
$2A_2+A_1$ & $\SL_2\times\mu_3$ & external generator & $0$ & $720$\\
$A_3+A_1$ & $\SL_2\times\Gm$ & $(1,\omega)$ & $0$ & $1080$\\
$D_4(a_1)$ & $N_{\SL_3}(T)$ & $\omega^2I_3$ & $\mathcal D$ & $1350$\\
$A_4$ & $(\SL_2\times\Gm)/\mu_2$ & $[1,\omega]$ & $0$ & $432$\\
$D_4$ & $\SL_3$ & $\omega^2I_3$ & equal & $270$\\
$A_4+A_1$ & $\Gm$ & $\omega$ & $0$ & $216$\\
$A_5$ & $\SL_2\times\mu_3$ & external generator & $0$ & $72$\\
$D_5(a_1)$ & $\Gm$ & $\omega^2$ & $0$ & $162$\\
$E_6(a_3)$ & $C_2\times\mu_3$ & external generator & $\mathcal E$ & $78$\\
$D_5$ & $\Gm$ & $\omega^2$ & $0$ & $27$\\
$E_6(a_1)$ & $\mu_3$ & generator & $0$ & $7$\\
$E_6$ & $\mu_3$ & generator & $0$ & $1$\\
\bottomrule
\end{longtable}
\endgroup

The ordinary action is immediate for the eighteen rows whose effective
component group is trivial.  For $A_2$ and $E_6(a_3)$ the total
Springer characters have $(\one,\sgn)$
multiplicities $(5940,2700)$ and $(57,21)$ respectively by
\eqref{eq:single-fixed}. Thus \cref{cor:cyclic-lifting}
gives their fixed and free counts. The $D_4(a_1)$ count
uses the separate summands in \cref{thm:actual-s3-support}.
All characters then follow from the preceding translation
argument.  The total counts also satisfy
\eqref{eq:levi-euler-structure}. The regular Levi cores have Euler number
$1$, the $D_4(a_1)$ and $D_5(a_1)$ cores have Euler numbers $5$ and
$6$, and the distinguished $E_6(a_3),E_6(a_1),E_6$ cores have
numbers $78,7,1$.

\begin{theorem}\label{thm:e6-complete}
For every $E_6$ nilpotent cell, let $(F,Y,\zeta)$ be the row of
\cref{tab:e6-original-groups}.  Its complete extended based
ring is
\[
 K_0\operatorname{Coh}_F(Y\times Y),
\]
where an irreducible coefficient representation at $(x,y)$ of
central character $\kappa$ has degree
\begin{equation}\label{eq:e6-degree}
 \deg=\kappa+\zeta_x-\zeta_y\quad\text{in }\Z/3.
\end{equation}
The pure affine based ring is its degree-zero part.  For each intermediate root datum, retain the corresponding subgroup
of degrees.  For mixed corners, we use the actual pair stabilizers and the usual
operations of tensor product, restriction, and induction.
\end{theorem}

\begin{proof}
\cref{prop:e6-actual-lifting} and
\cref{prop:honest-morita} give one equivariant Morita
bimodule whose point central characters are the displayed
$\zeta$.  In the $(x,y)$ corner the original bimodule is
$V_x\otimes V_y^\vee\otimes W_{xy}$, giving
\eqref{eq:e6-degree}.  Under convolution the middle characters cancel,
the unit has degree zero, and duality negates the degree.  By
\cref{hyp:model} this identifies the graded based ring with
the extended cell ring.
The center-neutral part descends to $F/Z$, which is the pure affine
model.  This proof preserves all corners simultaneously.
\end{proof}

In general, the central grading does not arise from a tensor factor
$\Z[C_3]$.  For example the stabilizer of an $S_3$-fixed
point in $D_4(a_1)$ is $N_{\SL_3}(T)$, whose characters are trivial
on scalar $\mu_3$.  Its unit corner has no invertible simple object
of degree $1$ or $2$, whereas such objects would occur in each unit
corner of a graded group-ring tensor factor.
\section{Internal classes and the two central degrees in type \texorpdfstring{$E_7$}{E7}}
\label{sec:e7}

Let $G$ be simply connected of type $E_7$ and let $z$ generate its
center. We use Bourbaki numbering, with edges
$1$--$3$--$4$--$5$--$6$--$7$ and $2$--$4$.
In the coroot basis,
\begin{equation}\label{eq:e7-center-vector}
 2\omega_7^\vee=(2,3,4,6,5,4,3)=v,
 \qquad z=\exp(\pi i v).
\end{equation}

\subsection{The marked central element}

Use the product matrix $P$ in \eqref{eq:cover-kernel-grid}
and a matrix $U$ with columns a basis of $\Lambda_S$. The
central equation is
\[
                      UPy-\tfrac12v\in\Z^7 .
\]
We must solve this equation over $\Q$ before reducing modulo the kernel
of the cover. Even a lift of an ambient involution can require
quarter-integral coordinates. An example is given in
\cref{app:lattice-examples}.

In the 26 cases in \cref{tab:e7-internal-center,tab:e7-external-center}
the effective component group and the product kernel are trivial.
In the first table there is a unique solution modulo integral
coordinates. Twice that solution gives the coefficients of the
parity in the last column. The $\lambda_i$ denote the highest
weight coefficients in fundamental weights, with the factors
concatenated in the displayed order. For isomorphic factors and
the two spin nodes the order is chosen to give the indicated
parity. In the second table the equation has no solution, and the center is external. Apply \cref{prop:central-product-normal-form}
with $N$ computed in \cref{sec:graded-flags}.

\begingroup\small
\begin{longtable}{@{}llrrl@{}}
\caption{The 14 central-product cases with internal ambient center.
The pure model is $C(K,z;N/2)$.}\label{tab:e7-internal-center}\\
\toprule $e$&$K$&$N$&$N/2$&$\kappa_z\pmod2$\\\midrule\endfirsthead
\toprule $e$&$K$&$N$&$N/2$&$\kappa_z\pmod2$\\\midrule\endhead
$0$ & $E_{7,\mathrm{sc}}$ & 2903040 & 1451520 & $\lambda_{2}+\lambda_{5}+\lambda_{7}$\\
$A_{1}$ & $\Spin_{12}$ & 1451520 & 725760 & $\lambda_{1}+\lambda_{3}+\lambda_{5}$\\
$2A_{1}$ & $\Spin_{9}\times \SL_{2}$ & 725760 & 362880 & $\lambda_{4}+\lambda_{5}$\\
$(3A_{1})'$ & $\Sp_{6}\times \SL_{2}$ & 362880 & 181440 & $\lambda_{1}+\lambda_{3}$\\
$A_{3}$ & $\Spin_{7}\times \SL_{2}$ & 120960 & 60480 & $\lambda_{3}+\lambda_{4}$\\
$2A_{2}$ & $G_{2}\times \SL_{2}$ & 80640 & 40320 & $\lambda_{3}$\\
$2A_{2}+A_{1}$ & $\SL_{2}^2$ & 40320 & 20160 & $\lambda_{2}$\\
$(A_{3}+A_{1})'$ & $\SL_{2}^3$ & 60480 & 30240 & $\lambda_{2}+\lambda_{3}$\\
$D_{4}$ & $\Sp_{6}$ & 15120 & 7560 & $\lambda_{1}+\lambda_{3}$\\
$A_{4}+A_{2}$ & $\SL_{2}$ & 4032 & 2016 & $\lambda_{1}$\\
$(A_{5})'$ & $\SL_{2}^2$ & 4032 & 2016 & $\lambda_{2}$\\
$D_{5}$ & $\SL_{2}^2$ & 1512 & 756 & $\lambda_{1}+\lambda_{2}$\\
$A_{6}$ & $\SL_{2}$ & 576 & 288 & $\lambda_{1}$\\
$E_{6}$ & $\SL_{2}$ & $56$ & $28$ & $\lambda_{1}$\\
\bottomrule
\end{longtable}
\endgroup
\begingroup\small
\begin{longtable}{@{}llr@{}}
\caption{The 12 central-product cases with external ambient center.
Here $F=K\times\langle z\rangle$ and the pure model is
$\Mat_N R(K)$.}\label{tab:e7-external-center}\\
\toprule $e$&$K$&$N$\\\midrule\endfirsthead
\toprule $e$&$K$&$N$\\\midrule\endhead
$(3A_{1})''$ & $F_{4}$ & 362880\\
$4A_{1}$ & $\Sp_{6}$ & 181440\\
$A_{2}+3A_{1}$ & $G_{2}$ & 60480\\
$(A_{3}+A_{1})''$ & $\Spin_{7}$ & 60480\\
$A_{3}+2A_{1}$ & $\SL_{2}^2$ & 30240\\
$(A_{5})''$ & $G_{2}$ & 4032\\
$D_{4}+A_{1}$ & $\Spin_{5}$ & 7560\\
$A_{5}+A_{1}$ & $\SL_{2}$ & 2016\\
$D_{6}(a_{2})$ & $\SL_{2}$ & 2772\\
$D_{5}+A_{1}$ & $\SL_{2}$ & 756\\
$D_{6}(a_{1})$ & $\SL_{2}$ & 882\\
$D_{6}$ & $\SL_{2}$ & $126$\\
\bottomrule
\end{longtable}
\endgroup

\subsection{Three internal double covers}\label{subsec:e7-internal-covers}

In three cases the effective centralizer is connected but the preceding
normal form does not apply. Each has a nontrivial internal double-cover
character. Equation~\eqref{eq:cover-kernel-grid}
gives
\begin{align*}
 F_{A_2+2A_1}&=\SL_2^3/\langle(1,-1,-1)\rangle,\qquad
       \widehat z=(-1,1,-1),\\
 F_{A_3+A_2+A_1}&=\PGL_2\times\langle z\rangle,\\
 F_{D_5(a_1)+A_1}&=\PGL_2\times\langle z\rangle.
\end{align*}
In the first line $\widehat z$ is a lift of the original ambient
center, and $d=(1,-1,-1)$ is the internal kernel. In the last two
lines the $\PGL_2$ factor is covered by $\SL_2$, while the displayed
factor $\langle z\rangle$ is the original external center.

The three rows through $D_6+A_1$ in \eqref{eq:residual-all}
give the internal multiplicities directly in $E_7$. Write
$r=(N-M)/2$ for the nontrivial character count.
\[
\begin{array}{l|rrr}
 e&N&M&r\\\hline
 A_2+2A_1&120960&45360&37800\\
 A_3+A_2+A_1&10080&9450&315\\
 D_5(a_1)+A_1&4536&1890&1323
\end{array}
\]

For $A_2+2A_1$, label a point by its characters $(\eta,\zeta)$
on $d$ and $\widehat z$. Length-zero transport preserves $\eta$
and exchanges $\zeta$. The four multiplicities are
\[
 (n_{00},n_{01},n_{10},n_{11})=(41580,41580,18900,18900).
\]
Let $V_a,V_b,V_c$ be the $\SL_2$ representations of highest weights
$a,b,c\geq0$. The coefficient at $(x,y)$ is
$V_a\boxtimes V_b\boxtimes V_c$, subject to
\[
 b+c\equiv\eta_y-\eta_x\pmod2,
 \qquad
 \deg\equiv a+c+\zeta_x-\zeta_y\pmod2.
\]
These formulas specify both the full ring and its degree-zero part.
Products use the Clebsch--Gordan rule in each factor.

For each of the other two orbits, all ambient characters can be
normalized to zero because the ambient center is external. As in \cref{sec:centerless-catalogues}, write $\mathcal M(n_0,n_1)$ for the $(n_0+n_1)$-point coefficient ring with $n_0$ points of internal character zero, $n_1$ points of internal character one, and corner $R(\SL_2)_{\eta_y-\eta_x}$. Their pure rings are respectively $\mathcal M(9765,315)$ ($N=10080$) and $\mathcal M(3213,1323)$ ($N=4536$). Their full rings are obtained by
tensoring with $\Z[C_2]$ in its original central grading.

\subsection{Four disconnected semisimple cases}

The remaining groups with semisimple identity component are
\begin{equation}\label{eq:e7-semisimple-disconnected-groups}
\begin{array}{c|c|c}
 e&F&z\\\hline
 A_2&\SL_6\rtimes_{\sigma} C_2&-I_6\\
 D_4(a_1)&\SL_2^3\rtimes S_3&(-I_2,-I_2,-I_2)\\
 D_4(a_1)+A_1&(\SL_2^2\rtimes C_2)\times\langle z\rangle
     &\text{external}\\
 E_6(a_3)&\SL_2\times C_2&-I_2
\end{array}
\end{equation}
The automorphism $\sigma$ is the pinned diagram involution. The other
semidirect products permute the displayed simple factors. In all four rows
\cref{thm:pinned-recovery} gives a split extension. In the
third row the external factor commutes with the chosen section.

The identity components in \eqref{eq:e7-semisimple-disconnected-groups}
are simply connected semisimple. Their character lattices vanish,
and every subgroup of $C_2$ or $S_3$ has trivial Schur multiplier.
Thus all point projective actions lift. For the external-center
case, apply this statement first to $\SL_2^2\rtimes C_2$ and then let
the external center act trivially. It would be incorrect to infer
lifting from a vanishing Schur multiplier of the full component
group $C_2^2$.

The $C_2$ point sets are determined by their total characters.
If that character is $t\one+s\sgn$, there are
$t-s$ fixed points and $s$ free orbits. The resulting data are
\[
\begin{array}{c|r|r}
 e&\text{fixed points}&\text{free orbits}\\\hline
 A_2&181440&151200\\
 D_4(a_1)+A_1&15120&11340\\
 E_6(a_3)&2016&1176
\end{array}
\]
All three rows use \eqref{eq:single-fixed}. By
\eqref{eq:et-three-groups}, the $D_4(a_1)$ set is $56Y_6$, namely
\[
       13440[S_3/S_3]\sqcup16800[S_3/C_2]\sqcup1960[S_3/1].
\]
The coefficient group remains $\SL_2^3\rtimes S_3$.

In the three cases with internal ambient center, every stabilizer
character is trivial on $z$. Each orbit type therefore occurs equally
in its two characters. Their orbit multiplicities per character are
\[
\begin{array}{c|c|c}
 e&\text{component stabilizers}&\text{multiplicities in each character}\\\hline
 A_2&(C_2,1)&(90720,75600)\\
 D_4(a_1)&(S_3,C_2,1)&(6720,8400,980)\\
 E_6(a_3)&(C_2,1)&(1008,588).
\end{array}
\]
For $D_4(a_1)+A_1$ all point characters are zero. Formula
\eqref{eq:exceptional-central-degree} completes all four graded rings.

\subsection{The six torus cases}

The final six groups have effective component group $C_2$ and an
inversion action on the connected character lattice. Their actual
presentations and specified central elements are
\begin{equation}\label{eq:e7-torus-groups}
\begin{array}{c|l|l}
 e&F&z\\\hline
 A_2+A_1&((\SL_4\times\Gm)/\langle(-I_4,-1)\rangle)
                   \rtimes C_2&[iI_4,i]\\
 A_3+A_2&\SL_2\times O_2&(-I_2,-1)\\
 A_4&\langle \GL_3,c:cgc^{-1}=g^{-t},\ c^2=-I_3\rangle&-I_3\\
 A_4+A_1&\langle\Gm^2,c:ctc^{-1}=t^{-1},\ c^2=(-1,1)\rangle
                    &(-1,-1)\\
 D_5(a_1)&\SL_2\times O_2&(-I_2,-1)\\
 E_6(a_1)&N_{\SL_2}(T)&-1.
\end{array}
\end{equation}
In the first line the involution is the pinned diagram automorphism
on $\SL_4$ and inversion on the torus. The symbol $i$ denotes a fixed
square root of $-1$. The square of $(iI_4,i)$ is the covering kernel,
so its image is the required element of order two.

We verify these presentations by the following lattice calculations.
The derived groups have saturated coroot lattices. After the torus
columns are added, the saturation indices in the displayed order
are $2,1,3,1,1,1$. The first product kernel is generated by
$(-I_4,-1)$. The third gives the usual $\GL_3$ presentation from
$(\SL_3\times\Gm)/\mu_3$.
The restricted action of the nonidentity component inverts the
torus coordinates. In the $\GL_3$ row it also induces diagram
duality. By \eqref{eq:single-square} the pinned squares, in order,
are
\[
                         1,\quad1,\quad z,\quad(-1,1),\quad1,\quad z .
\]
For $A_4+A_1$ the two nonzero elements $z$ and $c^2$ are
independent in the two-torsion of the torus. We take a basis
giving the indicated coordinates. For $\GL_3$ the symmetric
antidiagonal pinning gives the displayed presentation after
an inner adjustment.

The torus characters give the six vanishing tests of \cref{prop:cyclic-screen}.
In each row the image of $z$ in $K/K_{\rm der}$ is nontrivial. To see
this, use the primitive torus character $t^2$ in the first row, the
determinant on $\GL_3$, and a torus coordinate in the remaining rows.  Thus the map in \eqref{eq:neutral-square-map} is injective in
rank one, while in rank two the square and $z$ are independent, so the
actual point actions lift in all six groups.

For a fixed point the characters of $F$ restrict to invariant
characters of $K$, which are trivial by inversion. Its two
characters therefore occur equally. For a free orbit the primitive
character just exhibited permits normalization to character zero.
The complete data are
\begin{center}
\begin{tabular}{lrrrr}
\toprule
$e$ & $t$ & $s$ & fixed points in each character & free orbits of character zero\\
\midrule
$A_2+A_1$ &166320&75600&45360&75600\\
$A_3+A_2$ &19530&630&9450&630\\
$A_4$ &14616&9576&2520&9576\\
$A_4+A_1$ &7308&4788&1260&4788\\
$D_5(a_1)$ &6426&2646&1890&2646\\
$E_6(a_1)$ &232&160&36&160\\
\bottomrule
\end{tabular}
\end{center}
Again the degree of a coefficient is
$\kappa_z(U)+\zeta_x-\zeta_y$. The nontrivial component squares
remain part of the coefficient representation problem after the
point projective obstructions have vanished.

\subsection{The six distinguished orbits}

For the six distinguished orbits, the finite triple centralizers are
$A\times\langle z\rangle$, with
$A=1,1,1,C_2,C_2,S_3$ in the order
$E_7,E_7(a_1),\ldots,E_7(a_5)$. This follows from
\cref{prop:finite-equation,thm:pinned-recovery}. The ordinary
values of \cref{sec:graded-flags} and
\cref{thm:actual-s3-support} give, respectively,
\[
 1,\quad 8,\quad35,\quad
 63[C_2/C_2]\sqcup28[C_2/1],\quad
 441[C_2/C_2]\sqcup15[C_2/1],
\]
and
\[
 672[S_3/S_3]\sqcup714[S_3/C_2]\sqcup56[S_3/1].
\]
All their effective multipliers are zero. The external central
factor gives the full $C_2$ grading.

These six cases, the 26 central-product cases, the three internal
covers, the four disconnected semisimple cases and the six torus
cases are disjoint and account for all 45 $E_7$ orbits. For each model we have now specified the original group, the component
orbits, any internal characters, and the original central grading. \Cref{thm:universal-semisimple-cover}
therefore gives every positive basis element and every product.
\section{The complete catalogues for \texorpdfstring{$G_2$}{G2}, \texorpdfstring{$F_4$}{F4}, and \texorpdfstring{$E_8$}{E8}}
\label{sec:centerless-catalogues}

The ambient centers of these three geometric groups are trivial.
Thus there is no additional ambient grading in this section.
Internal covering characters remain part of the model, as in
\cref{sec:exceptional-klein-probes}. We use uniform notation throughout these tables, so that each row
specifies a based ring and all its coefficient corners.

If the component action is $C_2$, put
\[
 \mathcal Y_2(f,q)=f[C_2/C_2]\sqcup q[C_2/1].
\]
We inflate this set along the given map $F\to C_2$. The
connected group and the outer action in $F$ are retained. An integer
$N$ in an uncolored point column means $N$ fixed points. For
$S_3$ put
\[
 \mathcal Y_3(a,b,c,d)=a[S_3/S_3]\sqcup b[S_3/C_3]
                \sqcup c[S_3/C_2]\sqcup d[S_3/1].
\]
The set $\mathcal Y_4$ is the actual $S_4$-set in
\eqref{eq:eg-f4-actual}. In each case the ring is the untwisted convolution ring $K_0\operatorname{Coh}_F(Y\times Y)$ for the displayed
actual group $F$. In particular an integer $N$ gives
$\Mat_N R(F)$.

For a presentation using a cover, we adopt the following convention. Suppose that
$\widehat F\to F$ has finite abelian kernel $D$, which need not be
central in the full disconnected group. Suppose the point
characters $\eta_y\in X^*(D)$ satisfy
$\eta_{gy}=g\eta_y$. Then the coefficient at a pair $(x,y)$ is an
irreducible representation $U$ of $\widehat F_{xy}$ satisfying
\begin{equation}\label{eq:catalogue-cover-condition}
 U|_D\text{ has scalar character }\eta_y-\eta_x.
\end{equation}
This is exactly descent of
$V_x\otimes U\otimes V_y^*$, where $V_x,V_y$ are the lifted point
modules. The conditions are compatible with conjugation and with
convolution, because the two middle characters cancel. They also
specify the tensor unit and the duality. The internal kernel is
therefore retained even when there is no ambient center.

For a connected double cover, write $\mathcal M(n_0,n_1)$ for
$n_0$ fixed points of kernel character zero and $n_1$ of kernel
character one, with condition \eqref{eq:catalogue-cover-condition}.
In the $F_4$ row $B_3$ the cover is
$\SL_2\to\PGL_2$. In the row
$A_1+\widetilde A_1$ it is
$\SL_2\times\SL_2\to
 \SL_2\times\PGL_2$ with kernel
$\langle(1,-1)\rangle$. Thus the former has multiplicities $(15,9)$
and the latter $(216,72)$. The second ring also factors by the
untwisted coefficient ring $R(\SL_2)$ of the first
factor. Erasing the second-factor character would change the mixed
corners.

\begingroup\small
\begin{longtable}{@{}lll@{}}
\caption{All five geometric $G_2$ models. An integer denotes that many fixed points.}\label{tab:g2-all}\\
\toprule
$e$ & $F$ & $Y$\\\midrule
\endfirsthead
\toprule
$e$ & $F$ & $Y$\\\midrule
\endhead
$0$ & $G_2$ & $12$\\
$A_1$ & $\SL_{2}$ & $6$\\
$\widetilde{A}_1$ & $\SL_{2}$ & $6$\\
$G_2(a_1)$ & $S_3$ & $\mathcal Y_3(2,0,1,0)$\\
$G_2$ & $1$ & $1$\\
\bottomrule
\end{longtable}
\endgroup
\begingroup\small
\begin{longtable}{@{}lll@{}}
\caption{All sixteen geometric $F_4$ models. The two symbols $\mathcal M$ retain the double-cover character specified in the text.}\label{tab:f4-all}\\
\toprule
$e$ & $F$ & $Y$ or colored model\\\midrule
\endfirsthead
\toprule
$e$ & $F$ & $Y$ or colored model\\\midrule
\endhead
$0$ & $F_4$ & $1152$\\
$A_1$ & $\Sp_{6}$ & $576$\\
$\widetilde{A}_1$ & $\SL_4\rtimes C_2$ & $\mathcal Y_2(288,144)$\\
$A_1+\widetilde{A}_1$ & $\SL_{2}\times \PGL_{2}$ & $\mathcal M(216,72)$\\
$A_2$ & $\SL_3\rtimes C_2$ & $\mathcal Y_2(144,24)$\\
$\widetilde{A}_2$ & $G_2$ & $192$\\
$A_2+\widetilde{A}_1$ & $\SL_{2}$ & $96$\\
$\widetilde{A}_2+A_1$ & $\SL_{2}$ & $96$\\
$B_2$ & $(\SL_2^2)\rtimes C_2$ & $\mathcal Y_2(48,48)$\\
$C_3(a_1)$ & $\SL_2\times C_2$ & $\mathcal Y_2(72,24)$\\
$B_3$ & $\PGL_{2}$ & $\mathcal M(15,9)$\\
$C_3$ & $\SL_{2}$ & $24$\\
$F_4(a_3)$ & $S_4$ & $\mathcal Y_4$\\
$F_4(a_2)$ & $C_2$ & $\mathcal Y_2(12,2)$\\
$F_4(a_1)$ & $C_2$ & $\mathcal Y_2(3,2)$\\
$F_4$ & $1$ & $1$\\
\bottomrule
\end{longtable}
\endgroup
\begingroup\small
\begin{longtable}{@{}llr@{}}
\caption{The thirty-three $E_8$ models with connected, simply connected centralizer, including the three trivial centralizers. Each ring is $\Mat_N R(F)$.}\label{tab:e8-matrix}\\
\toprule
$e$ & $F$ & $N$\\\midrule
\endfirsthead
\toprule
$e$ & $F$ & $N$\\\midrule
\endhead
$0$ & $E_8$ & $696729600$\\
$A_1$ & $E_{7,\mathrm{sc}}$ & $348364800$\\
$2A_1$ & $\Spin_{13}$ & $174182400$\\
$3A_1$ & $F_4\times \SL_{2}$ & $87091200$\\
$4A_1$ & $\Sp_{8}$ & $43545600$\\
$A_3$ & $\Spin_{11}$ & $29030400$\\
$A_2+3A_1$ & $G_2\times \SL_{2}$ & $14515200$\\
$A_3+A_1$ & $\Spin_{7}\times \SL_{2}$ & $14515200$\\
$2A_2+A_1$ & $G_2\times \SL_{2}$ & $9676800$\\
$A_3+2A_1$ & $\Spin_{5}\times \SL_{2}$ & $7257600$\\
$2A_2+2A_1$ & $\Spin_{5}$ & $4838400$\\
$D_4$ & $F_4$ & $3628800$\\
$D_4+A_1$ & $\Sp_{6}$ & $1814400$\\
$2A_3$ & $\Spin_{5}$ & $1209600$\\
$A_5$ & $G_2\times \SL_{2}$ & $967680$\\
$A_4+A_2+A_1$ & $\SL_{2}$ & $483840$\\
$A_5+A_1$ & $\SL_{2}^2$ & $483840$\\
$D_5$ & $\Spin_{7}$ & $362880$\\
$D_5(a_1)+A_2$ & $\SL_{2}$ & $362880$\\
$A_4+A_3$ & $\SL_{2}$ & $241920$\\
$D_5+A_1$ & $\SL_{2}^2$ & $181440$\\
$A_6+A_1$ & $\SL_{2}$ & $69120$\\
$D_6$ & $\Spin_{5}$ & $30240$\\
$A_7$ & $\SL_{2}$ & $17280$\\
$E_6$ & $G_2$ & $13440$\\
$E_7(a_2)$ & $\SL_{2}$ & $8400$\\
$E_6+A_1$ & $\SL_{2}$ & $6720$\\
$D_7$ & $\SL_{2}$ & $2160$\\
$E_7(a_1)$ & $\SL_{2}$ & $1920$\\
$E_7$ & $\SL_{2}$ & $240$\\
$E_8(a_2)$ & $1$ & $44$\\
$E_8(a_1)$ & $1$ & $9$\\
$E_8$ & $1$ & $1$\\
\bottomrule
\end{longtable}
\endgroup
\begingroup\small
\begin{longtable}{@{}llrr@{}}
\caption{The seventeen untwisted $E_8$ models with component group $C_2$. The point set is $\mathcal Y_2(f,q)$ for the displayed actual group.}\label{tab:e8-cyclic}\\
\toprule
$e$ & $F$ & $f$ & $q$\\\midrule
\endfirsthead
\toprule
$e$ & $F$ & $f$ & $q$\\\midrule
\endhead
$A_2$ & $E_{6,\mathrm{sc}}\rtimes C_2$ & $43545600$ & $36288000$\\
$A_2+A_1$ & $\SL_6\rtimes C_2$ & $21772800$ & $18144000$\\
$2A_2$ & $(G_2^2)\rtimes C_2$ & $7257600$ & $6048000$\\
$A_4$ & $\SL_5\rtimes C_2$ & $1209600$ & $2298240$\\
$D_5(a_1)$ & $\SL_4\rtimes C_2$ & $907200$ & $635040$\\
$D_4+A_2$ & $\SL_3\rtimes C_2$ & $544320$ & $30240$\\
$E_6(a_3)$ & $G_2\times C_2$ & $483840$ & $282240$\\
$D_6(a_2)$ & $(\SL_2^2)\rtimes C_2$ & $151200$ & $257040$\\
$E_6(a_3)+A_1$ & $\SL_2\times C_2$ & $241920$ & $141120$\\
$D_6(a_1)$ & $(\SL_2^2)\rtimes C_2$ & $90720$ & $60480$\\
$E_7(a_4)$ & $\SL_2\times C_2$ & $105840$ & $3600$\\
$E_6(a_1)$ & $\SL_3\rtimes C_2$ & $17280$ & $38400$\\
$E_7(a_3)$ & $\SL_2\times C_2$ & $15120$ & $6720$\\
$E_8(a_5)$ & $C_2$ & $1215$ & $495$\\
$E_8(b_4)$ & $C_2$ & $960$ & $50$\\
$E_8(a_4)$ & $C_2$ & $135$ & $231$\\
$E_8(a_3)$ & $C_2$ & $120$ & $36$\\
\bottomrule
\end{longtable}
\endgroup

\subsection{Proof of the \texorpdfstring{$G_2$}{G2} and \texorpdfstring{$F_4$}{F4} tables}

The actual group is obtained by the lattice construction and
the pinned action in \cref{sec:source,sec:pinned-squares,sec:exceptional}.
In a semidirect product with $C_2$ in these tables use the
pinned diagram involution for a simple group, or exchange the
two isomorphic factors for a product.
The connected simply connected rows are covered by
\cref{prop:connected-lifting}. Their total point counts
follow from \eqref{eq:levi-euler-structure}. The minimal row also has
$N=|W_G|/2$. In the four positive-dimensional disconnected $F_4$
rows, the derived group is simply connected, its character lattice
is zero, and the component group is $C_2$. Their point actions
lift by \cref{prop:disconnected-lifting}. The total
Springer characters then determine the displayed fixed and free
orbits by \cref{cor:cyclic-lifting}.

For the finite centralizers $1$ and $C_2$, every stabilizer
multiplier vanishes. The actual
$S_3$ set for $G_2(a_1)$ is \cref{tab:eg-s3}. The $S_4$ set
and every one of its multipliers were established by \cref{sec:large-symmetric}. Finally the two double-cover
characters are \eqref{eq:ep-f4-colors}. These arguments determine every
entry of \cref{tab:g2-all,tab:f4-all}. The universal
reconstruction gives its stated ring.

\subsection{The twenty remaining \texorpdfstring{$E_8$}{E8} rows}

\label{subsec:remaining-e8}
\Cref{tab:e8-matrix,tab:e8-cyclic} give fifty of
the seventy models. The remaining twenty models, indexed in \cref{tab:e8-remaining}, fall
into five disjoint families.

\begingroup\small
\begin{longtable}{@{}llll@{}}
\caption{Summary index of the twenty remaining $E_8$ models outside \cref{tab:e8-matrix,tab:e8-cyclic}, grouped by the five families below.}\label{tab:e8-remaining}\\
\toprule
$e$ & Actual group $F$ & Model & Source\\\midrule
\endfirsthead
\toprule
$e$ & Actual group $F$ & Model & Source\\\midrule
\endhead
$A_2+2A_1$ & $(\Spin_7\times\SL_2)/\langle(-1,-1)\rangle$ & internal double cover & \eqref{eq:ep-e8-colors}\\
$A_3+A_2+A_1$ & $\SL_2^2/\langle(1,-1)\rangle$ & internal double cover & \eqref{eq:ep-e8-colors}\\
$A_4+A_2$ & $\SL_2^2/\langle(-1,-1)\rangle$ & internal double cover & \eqref{eq:ep-e8-colors}\\
$D_5(a_1)+A_1$ & $\SL_2^2/\langle(1,-1)\rangle$ & internal double cover & \eqref{eq:ep-e8-colors}\\
$A_6$ & $\SL_2^2/\langle(-1,-1)\rangle$ & internal double cover & \eqref{eq:ep-e8-colors}\\
\midrule
$D_4(a_1)+A_2$ & $\PGL_3\rtimes C_2$ & order-$3$ cover characters & \cref{sec:exceptional-odd-color}\\
\midrule
$D_4(a_1)$ & $\Spin_8\rtimes S_3$ & $13440\,Y_6$, untwisted & \cref{sec:exceptional-pencil-torus}\\
$D_4(a_1)+A_1$ & $\SL_2^3\rtimes S_3$ & $6720\,Y_6$, untwisted & \cref{sec:exceptional-pencil-torus}\\
$E_7(a_5)$ & $\SL_2\times S_3$ & $240\,Y_7$, untwisted & \cref{sec:exceptional-pencil-torus}\\
$E_8(b_5)$ & $S_3$ & $\mathcal Y_3(2240,0,1960,84)$ & \cref{tab:eg-s3}\\
$E_8(a_6)$ & $S_3$ & $\mathcal Y_3(1920,0,3075,594)$ & \cref{tab:eg-s3}\\
$E_8(b_6)$ & $S_3$ & $\mathcal Y_3(12380,1650,175,0)$ & \cref{tab:eg-s3}\\
\midrule
$E_8(a_7)$ & $S_5$ & $7$ orbit types, untwisted & \eqref{eq:eg-e8a7-actual}\\
\midrule
$A_3+A_2$ & $(\Sp_4\times O_2)/\mu_2^{\rm diag}$ & split, $f_1>0$ & \eqref{eq:em-final-table}\\
$A_4+A_1$ & $F_3^-$ & nonsplit, $f_1=0$ & \eqref{eq:em-final-table}\\
$A_4+2A_1$ & $(\SL_2\times O_2)/\mu_2^{\rm diag}$ & split, $f_1>0$ & \eqref{eq:em-final-table}\\
$D_5+A_2$ & $O_2$ & split, $f_1>0$ & \eqref{eq:em-final-table}\\
$D_7(a_2)$ & $P$ & nonsplit, $f_1=0$ & \eqref{eq:em-final-table}\\
$E_6(a_1)+A_1$ & $P$ & nonsplit, $f_1=0$ & \eqref{eq:em-final-table}\\
$D_7(a_1)$ & $O_2$ & split, $f_1>0$ & \eqref{eq:em-final-table}\\
\bottomrule
\end{longtable}
\endgroup

\begin{enumerate}
\item The five connected groups with internal double-cover character
are $A_2+2A_1$, $A_3+A_2+A_1$, $A_4+A_2$, $D_5(a_1)+A_1$,
and $A_6$. Their actual covers and full multiplicities are given
in \eqref{eq:ep-e8-colors}. All coefficients obey
\eqref{eq:catalogue-cover-condition}.
\item The row $D_4(a_1)+A_2$ has group
$\PGL_3\rtimes C_2$. Its cover is
$\SL_3\rtimes C_2$, with the diagram involution
inverting $\mu_3$. There are $1209600$ fixed points of character
zero, $78400$ free orbits whose two characters are zero, and $828800$
free orbits with characters $1,-1$. Equivalently the total counts of
the three characters are $(1366400,828800,828800)$. The order-three
calculation in \cref{sec:exceptional-odd-color} proves these
values and the complete cover descent.
\item The three distinguished $S_3$ rows are $E_8(b_5)$,
$E_8(a_6)$, and $E_8(b_6)$, with the actual sets in
\cref{tab:eg-s3}. The three positive-dimensional $S_3$ rows
are $D_4(a_1)$, $D_4(a_1)+A_1$, and $E_7(a_5)$.
We determine their groups and point sets in
\cref{sec:exceptional-pencil-torus}. All six have trivial
original stabilizer multipliers. The full outer action is retained
in the first two positive-dimensional rows.
\item The distinguished $S_5$ row is $E_8(a_7)$. Its seven
actual orbit multiplicities are \eqref{eq:eg-e8a7-actual}, and all point multipliers vanish by \cref{lem:missing}.
\item The seven remaining rows are
$A_3+A_2$, $A_4+A_1$, $A_4+2A_1$, $D_5+A_2$, $D_7(a_2)$,
$E_6(a_1)+A_1$, and $D_7(a_1)$.
Their actual component squares and mixed characters are
specified in \cref{sec:exceptional-mixed-probes}.
In particular a nonsplit torus normalizer must not be replaced by
an orthogonal semidirect product.
\end{enumerate}

The thirty-three connected rows in \cref{tab:e8-matrix} and
the seventeen rows in \cref{tab:e8-cyclic} follow from the
lattice calculation and lifting criteria. The matrix $P$
determines the kernel and \cref{thm:pinned-recovery} fixes the
component multiplication.
The finite cyclic permutation character then gives the displayed
fixed and free counts. The four finite $C_2$ rows use the same
cyclic argument. Together with the twenty rows just listed, this
proves the complete $E_8$ catalogue and retains every internal
covering condition in its coefficient representations.

\begin{proof}[Completion of \cref{main:exceptional}]
For the cyclic rows the group and character data, together with
\cref{thm:cyclic-recovery}, determine the orbits and the internal
characters. The twelve other rows use \cref{sec:S3,sec:large-symmetric}
and the indicated algebraic groups. In $E_6$ and $E_7$ the
specified ambient center and \cref{thm:length-zero-decorated-transport}
give the remaining degrees. The numbers of disjoint rows are
$5,16,21,45,70$ in the order in \cref{main:exceptional}.

We have now determined the decorated orbits and their multiplicities
in every type. Apply \cref{hyp:model,thm:universal-semisimple-cover,prop:realization}
and the induction formula of \cref{cor:mackey-convolution}.
Equations \eqref{eq:internal-descent} and
\eqref{eq:exceptional-central-degree} impose the covering character
and compute the grading. \Cref{prop:lattice} then gives the based ring for each translation lattice. This proves the claimed based isomorphisms.
\end{proof}
\section{Ordinary presentations in exceptional types}
\label{sec:ordinary-exceptional}

\begin{theorem}\label{thm:ordinary-exceptional}
In exceptional types the following statements are equivalent for
each lattice.
\begin{enumerate}[label=(\roman*)]
 \item There is an ordinary presentation \eqref{eq:honest} on some finite set.
 \item The geometric stabilizer actions all lift on $F'_y$.
 \item There is an ordinary presentation satisfying the fixed-point
       condition \eqref{eq:condition-c}.
\end{enumerate}
The numbers of orbits of nilpotent elements satisfying these
conditions are
\[
\begin{array}{c|rrrrr|r}
 &G_2&F_4&E_6&E_7&E_8&\text{total}\\\hline
 \text{pure affine}&5&14&15&19&60&113\\
 \text{full extended}&5&14&21&42&60&142 .
\end{array}
\]
\end{theorem}
\begin{proof}
For $1,C_2,S_3$ the Sylow subgroups are cyclic, so use
\cref{thm:cyclic-ordinary}. For $S_4,S_5$ combine
\cref{sec:large-symmetric} with \cref{prop:honest-morita,lem:c-criterion}.

For a direct count we need only the component action, the
cocharacter lattice and the power of a representative.
Use \eqref{eq:cyclic-size}, in increasing order of $|C|$,
stopping at the first nontrivial image. The numbers of failures
at each step are
\begin{equation}\label{eq:ordinary-failure-count}
\begin{array}{l|r|rrrrr|r}
   &|C|&G_2&F_4&E_6&E_7&E_8&\text{total}\\\hline
 \text{pure}&1&0&2&5&20&6&33\\
             &2&0&0&0&6&4&10\\
             &3&0&0&1&0&0&1\\\hline
 \text{full}&1&0&2&0&3&6&11\\
             &2&0&0&0&0&4&4
\end{array}
\end{equation}
We explain how to reproduce these counts. To pass
to the adjoint group, add to $\Lambda_S$ the logarithms of
$Z\cap K$. For a generator of prime order $p$, choose a power whose logarithm has
one coordinate equal to $1/p$ modulo one. Replace the
corresponding basis vector by this logarithm with that coordinate
equal to $1/p$. The index shows that this basis spans the enlarged lattice. Express the
simple coroots, the pinned action, and the power of the representative
in this basis. Use the first two Smith calculations of
\cref{prop:cyclic-screen} for $|D_C|$. In the full test divide
by the index of \eqref{eq:cyclic-size}. The invariant characters
are the integral solutions vanishing on the coroots and on the
columns of $\theta-1$. Test them on the internal center. The
index is $p$ if all vanish there and one otherwise.

For $S_3$ one tests a transposition and a three-cycle, using
the pinned section. For $S_4,S_5$ the connected group is
trivial, so every cyclic inverse image in the adjoint group
is itself cyclic. These steps exhaust the possible tests.
The only obstruction first detected at order three occurs for
$D_4(a_1)$ in $E_6$. On the determinant-one torus a transposition
permutes a cocharacter basis, whereas a three-cycle has
coinvariants of order three. The scalar subgroup generates
its fixed torus, so the central relation removes this obstruction
on pullback to the original group. In the adjoint quotient the
three-cycle still has determinant three for $\theta-1$ and
the section still has order three. The obstruction remains.
Thus a test restricted to involutions would miss one obstruction in the
pure affine case.
\end{proof}

\begin{corollary}\label{cor:exceptional-cyclic-support}
In exceptional type, for every lattice and every cyclic
$C\le\bar A_e$, one has
\[
     \{\alpha_y|_{F'_C}:y\in Y^C\}=\mathcal I_{G'}(C).
\]
Here we restrict the classes of all points fixed by $C$, including
points with larger stabilizers.
\end{corollary}
\begin{proof}
It suffices to check the full lattice by \cref{cor:fixed-balance}.
For cyclic $\bar A_e$ each image has order one, two or three
by \cref{prop:cyclic-screen}. The prime-order consequence of
\cref{thm:cyclic-detection} applies. For noncyclic $\bar A_e$
the full test always passes, as seen in the same calculation.
Indeed, the connected centralizer is semisimple simply connected
or trivial except for the determinant-one torus just treated.
Thus in these cases the image is zero and $Y^C$ is nonempty.
\end{proof}

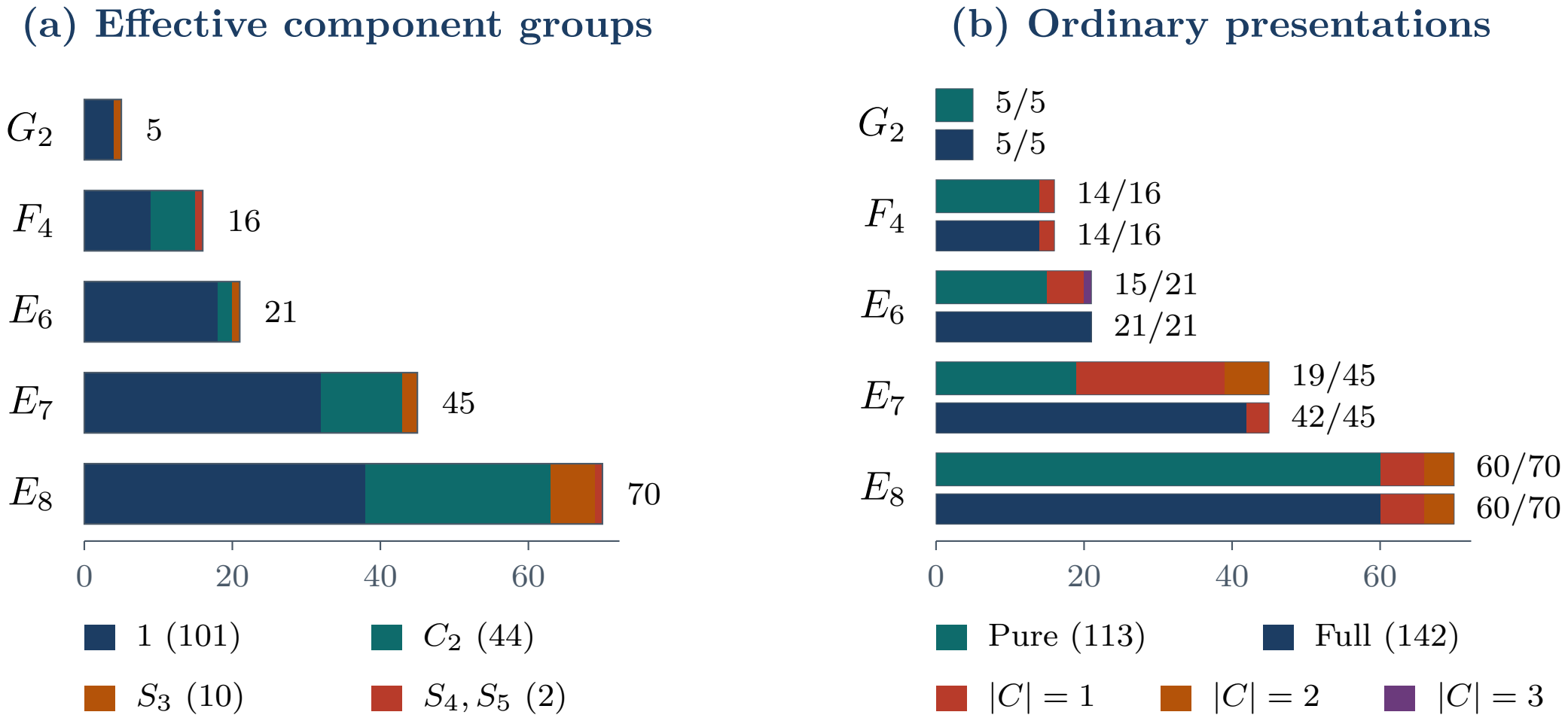
\begin{figure}[!htbp]
\centering
\begin{tikzpicture}[font=\footnotesize]
  \begin{scope}[xshift=0cm]
    \node[figNavy,font=\small\bfseries] at (2.22,4.47) {(a) Effective component groups};
    \def\s{0.065}
    \foreach \y/\grp/\cOne/\cTwo/\cThree/\cLarge/\tot in {
      3.3/$G_2$/4/0/1/0/5,
      2.5/$F_4$/9/6/0/1/16,
      1.7/$E_6$/18/2/1/0/21,
      0.9/$E_7$/32/11/2/0/45,
      0.1/$E_8$/38/25/6/1/70
    }{
      \node[anchor=east,font=\small] at (-0.12,\y+0.265) {\grp};
      \pgfmathsetmacro{\xA}{\cOne*\s}
      \pgfmathsetmacro{\xB}{(\cOne+\cTwo)*\s}
      \pgfmathsetmacro{\xC}{(\cOne+\cTwo+\cThree)*\s}
      \pgfmathsetmacro{\xD}{\tot*\s}
      \fill[figNavy] (0,\y) rectangle (\xA,\y+0.53);
      \ifnum\cTwo>0 \fill[figTeal] (\xA,\y) rectangle (\xB,\y+0.53);\fi
      \ifnum\cThree>0 \fill[figAmber] (\xB,\y) rectangle (\xC,\y+0.53);\fi
      \ifnum\cLarge>0 \fill[figCoral] (\xC,\y) rectangle (\xD,\y+0.53);\fi
      \draw[figSlate,thin] (0,\y) rectangle (\xD,\y+0.53);
      \node[anchor=west,font=\scriptsize] at (\xD+0.08,\y+0.265) {\tot};
    }
    \draw[figSlate] (0,-0.05)--(4.7,-0.05);
    \foreach \v in {0,20,40,60}{
      \draw[figSlate] (\v*\s,-0.05)--(\v*\s,-0.13) node[below,font=\scriptsize] {\v};
    }
    \foreach \x/\y/\col/\txt in {
      0/-.9/figNavy/{$1$ ($101$)},2.52/-.9/figTeal/{$C_2$ ($44$)},
      0/-1.43/figAmber/{$S_3$ ($10$)},2.52/-1.43/figCoral/{$S_4,S_5$ ($2$)}}{
      \fill[\col] (\x,\y-.11) rectangle (\x+.27,\y+.11);
      \node[anchor=west,font=\scriptsize] at (\x+.32,\y) {\txt};
    }
  \end{scope}

  \begin{scope}[xshift=7.48cm]
    \node[figNavy,font=\small\bfseries] at (2.5,4.47) {(b) Ordinary presentations};
    \def\s{0.065}
    \foreach \y/\grp/\pO/\pA/\pB/\pC/\fO/\fA/\fB/\tot in {
      3.3/$G_2$/5/0/0/0/5/0/0/5,
      2.5/$F_4$/14/2/0/0/14/2/0/16,
      1.7/$E_6$/15/5/0/1/21/0/0/21,
      0.9/$E_7$/19/20/6/0/42/3/0/45,
      0.1/$E_8$/60/6/4/0/60/6/4/70
    }{
      \node[anchor=east,font=\small] at (-0.12,\y+0.31) {\grp};
      \pgfmathsetmacro{\xpO}{\pO*\s}
      \pgfmathsetmacro{\xpA}{(\pO+\pA)*\s}
      \pgfmathsetmacro{\xpB}{(\pO+\pA+\pB)*\s}
      \pgfmathsetmacro{\xpC}{\tot*\s}
      \fill[figTeal] (0,\y+0.335) rectangle (\xpO,\y+0.625);
      \ifnum\pA>0 \fill[figCoral] (\xpO,\y+0.335) rectangle (\xpA,\y+0.625);\fi
      \ifnum\pB>0 \fill[figAmber] (\xpA,\y+0.335) rectangle (\xpB,\y+0.625);\fi
      \ifnum\pC>0 \fill[figPlum] (\xpB,\y+0.335) rectangle (\xpC,\y+0.625);\fi
      \draw[figSlate,very thin] (0,\y+0.335) rectangle (\xpC,\y+0.625);
      \node[anchor=west,font=\scriptsize] at (\xpC+0.06,\y+0.49) {\pO/\tot};

      \pgfmathsetmacro{\xfO}{\fO*\s}
      \pgfmathsetmacro{\xfA}{(\fO+\fA)*\s}
      \pgfmathsetmacro{\xfB}{\tot*\s}
      \fill[figNavy] (0,\y) rectangle (\xfO,\y+0.265);
      \ifnum\fA>0 \fill[figCoral] (\xfO,\y) rectangle (\xfA,\y+0.265);\fi
      \ifnum\fB>0 \fill[figAmber] (\xfA,\y) rectangle (\xfB,\y+0.265);\fi
      \draw[figSlate,very thin] (0,\y) rectangle (\xfB,\y+0.265);
      \node[anchor=west,font=\scriptsize] at (\xfB+0.06,\y+0.125) {\fO/\tot};
    }
    \draw[figSlate] (0,-0.05)--(4.7,-0.05);
    \foreach \v in {0,20,40,60}{
      \draw[figSlate] (\v*\s,-0.05)--(\v*\s,-0.13) node[below,font=\scriptsize] {\v};
    }
    \foreach \x/\y/\col/\txt in {
      0/-.9/figTeal/{Pure ($113$)},2.87/-.9/figNavy/{Full ($142$)},
      0/-1.43/figCoral/{$|C|=1$},1.97/-1.43/figAmber/{$|C|=2$},
      3.94/-1.43/figPlum/{$|C|=3$}}{
      \fill[\col] (\x,\y-.11) rectangle (\x+.27,\y+.11);
      \node[anchor=west,font=\scriptsize] at (\x+.32,\y) {\txt};
    }
  \end{scope}
\end{tikzpicture}
\caption{Overview of all $157$ exceptional nilpotent orbits (\cref{main:exceptional,thm:ordinary-exceptional}). (a) Effective component-group counts from \eqref{eq:exceptional-orders}. (b) For each type, the upper bar shows pure affine ordinary presentations ($113/157$) and the lower bar shows full extended ordinary presentations ($142/157$), with obstructions colored by minimal detecting cyclic order $|C|\in\{1,2,3\}$. The unique order-three obstruction occurs for $D_4(a_1)$ in $E_6$.}
\label{fig:exceptional-summary}
\end{figure}

\Needspace{38\baselineskip}
\Cref{fig:exceptional-summary} summarizes both the component-group distribution and the pure versus full ordinary-presentation counts across all five exceptional types.

\Needspace{17\baselineskip}
\subsection{Splitting the component map and lifting point actions}

For simply connected $E_7$, the two conditions fail on disjoint sets of orbits.
\[
\begin{array}{l|lll}
\text{property}&\multicolumn{3}{c}{\text{orbits where it fails}}\\ \hline
 F\to F/F^\circ\ \text{has a section}
         &A_4&A_4+A_1&E_6(a_1)\\
 \text{all point actions lift on } F_y
         &A_2+2A_1&A_3+A_2+A_1&D_5(a_1)+A_1
\end{array}
\]
In the second row, the obstruction is already visible on the identity
component. In the first row, the smallest possible order of a lift of
the component generator is four. For $A_4$ and $E_6(a_1)$ the torsion period group before
the power relation has order two. Hence \eqref{eq:order-count}
with $Z_0=1$ forces $\Malg(F)=0$. In $A_4+A_1$ there are two
independent periods modulo two. The square removes one and
the ambient center removes the other by \eqref{eq:neutral-cyclic}.
Thus the actual actions lift in all three cases. The same
order calculation explains the zero entries of the $f_1$
column in \eqref{eq:em-final-table}.

The second line is intrinsic to the based ring by
\cref{prop:finite-obstruction}.

\paperappendices
\noindent The first two appendices justify the trace and integral splitting arguments
(\cref{app:trace}) and give an explicit multiplication formula in the
presence of a common cocycle (\cref{app:columns}). The next two develop
Green and counting formulas for the two-word model (\cref{app:green})
and study simultaneous sections of component maps for all isogeny types
(\cref{app:sections}). The last two give algorithms using the Cartan matrix,
worked examples for the $E_7$ lattices (\cref{app:root-algorithm}), and
tables for checking the character calculations (\cref{app:data}).

\section{A diagonal calculation and integral summands}\label{app:trace}

We prove two results used in the main text.  The first
relates traces on the Grothendieck group of a fixed flag variety
to ordinary Euler characteristics.  The second lifts a splitting at the prime two while preserving the cyclic
actions. Both arguments apply when the Dynkin fixed locus is smooth,
even if the Springer fiber itself is singular.

\subsection{The exterior product on Grothendieck groups}

\begin{lemma}\label{lem:exterior}
Let $g$ have finite order and commute with the triple. For
$Z_1=(\cB_e)^{T_h,g}$ the external product
\[
 G_0(Z_1)_\C\otimes_\C G_0(Z_1)_\C
                 \longrightarrow G_0(Z_1\times Z_1)_\C
\]
is surjective. It remains surjective on every open and closed
union of components.
\end{lemma}
\begin{proof}
Take $D=T_h\times\langle g\rangle$ with the combined action
on the resolution. Consider the external product of $G_0^D(\cB_e)$ with itself, with the
two copies of $D$ acting independently on $\cB_e^2$. We prove surjectivity
of this product using the tilting comparison with supports.

On the product resolution use the external product of the two
tilting generators. Higher self-extensions vanish by K\"unneth.
To check generation, observe that on each factor the thick subcategory
generated by the tilting bundle contains all powers of an ample line bundle.
The thick subcategory generated by the exterior product therefore contains
all exterior products of these powers.
These generate the bounded category on the smooth quasi-projective
product. Indeed, a coherent sheaf has arbitrarily long finite
partial resolutions by sums of negative powers. Truncating beyond
the Ext bound splits off the sheaf as a summand in the derived
category. The equivariant unit and counit are checked after
forgetting equivariance.  Derived Hom on external products is
the external product of the two derived Homs. The finite-length
filtrations on the fibers are compatible with this operation.
The radical quotient of the tensor product of the finite algebras
is the tensor product of their semisimple quotients. On this side
equivariant simple objects for the product action are exterior
products. The point orbits and stabilizers are products, with
external multiplier and irreducible coefficients given by tensor
products. This proves the required equivariant surjectivity.

Specializing one torus variable to a transcendental element and the
cyclic factor to evaluation at $g$, the concentration isomorphism is
induced by closed pushforward from $Z_1$.  Similarly, on the product we
use two algebraically independent torus variables and evaluate at
$(g,g)$, so that the support subgroup is $T_h^2\times\langle(g,g)\rangle$
with fixed locus $Z_1^2$, on which all of $D^2$ acts trivially.  The external product commutes with both closed pushforwards. We therefore
obtain surjectivity after extending scalars to the rational function
field in two variables, hence also over $\C$. Restriction to an open
and closed part completes the proof.
\end{proof}

\begin{proposition}\label{prop:diagonal-Lefschetz}
If $Z_0$ is such a union of components and $t$ a finite-order
automorphism of it, then
\[
              \Tr(t_*|G_0(Z_0)_\C)=\eul(Z_0^t).
\]
\end{proposition}
\begin{proof}
The space $Z_0$ is smooth and projective by \cref{lem:smooth}.
By \cref{lem:exterior} the diagonal is a finite sum of external
product classes. Hence the identity is a finite-rank operator.
Writing the class of the graph of $t$ as $\sum_i a_i\boxtimes b_i$
gives the operator $x\mapsto\sum_i\chi(Z_0,x\otimes^{\mathbf L}a_i)b_i$.
Its trace is
\[
   \sum_i\chi(Z_0,b_i\otimes^{\mathbf L}a_i)
     =\chi(Z_0^2,\mathcal O_\Delta\otimes^{\mathbf L}
                                         \mathcal O_{\Gamma_t}).
\]
At a fixed point use finite-order linearized coordinates. In
the Koszul complex for the diagonal restricted to the graph, the
moving directions give a regular sequence. The fixed directions
give the exterior powers of the cotangent bundle of $Z_0^t$.
Thus the trace is $\sum_j(-1)^j\chi(Z_0^t,\Omega^j)$, equal to
the claimed Euler characteristic by algebraic de Rham theory.
\end{proof}

This proves the trace assertion in \cref{prop:pairs}. In the
classical case one can alternatively use the affine pavings
of Dynkin fixed flag varieties in \cite{Fresse}. The argument
above needs no choice of a paving preserved by the finite action.

\subsection{A simultaneous splitting for the cyclic diagrams}
\label{app:fixed-splitting}

Put $\mathscr O=\Z[v,v^{-1}]_{(2)}$ and $k=\F_2(v)$.
A cyclic diagram here consists of the ordinary module $M$ and
the modules $M_s$ with the maps $f_s$ of
\cref{subsec:cyclic-test}, using $\mathscr O$-coefficients and
$S=1$. Morphisms preserve all transports and character twists.
For a transitive decorated $P$-set $D=(P/H,\alpha)$ the
diagram of its matrix algebra is finite free at every vertex.

\begin{lemma}
The reduction of this diagram modulo two is indecomposable.
Two such reductions are isomorphic exactly when their
decorations agree.
\end{lemma}
\begin{proof}
At the ordinary vertex the permutation action is transitive.
At a cyclic vertex it is transitive after adjoining tensoring
by the sign of $\langle s\rangle$. For $s\notin H$ there is a
single simple class over each two-point orbit, and for $s\in H$
there are two lifts interchanged by the sign. The endomorphism
ring at each vertex is the group algebra of a quotient of an
abelian two-group, local in characteristic two. All the forgetful
maps are nonzero modulo two. An idempotent acts by zero or one at each vertex, so it must act by
the same scalar at all vertices.
The kernel of the action on the ordinary basis gives $H$. For
$s,h\in H$ the operator $R_h$ at vertex $s$ is the sign twist
to the power $\alpha(s,h)$. The matrix of the interchange remains nontrivial in characteristic two,
so this action recovers the form. The
converse follows by choosing equivalent implementing extensions.
\end{proof}

\begin{proposition}\label{prop:clopen}
For a $P$-invariant open and closed part $W\subset X_e$ the
ordinary and cyclic diagrams over $\mathscr O$ are isomorphic
to those of a submultiset of the actual decorated orbits.
Its multiplicities are unique. In particular
\[
 \eul(W^{s,t})=\sum_D b_{H_D,\alpha_D}(W;1)\Theta_D(s,t).
\]
\end{proposition}
\begin{proof}
By \eqref{eq:concentrate} and \eqref{eq:all-subgroups} the
whole diagram is a direct sum of the orbit diagrams. Let $A$
be its endomorphism algebra over $\mathscr O$. It is free of finite rank over this discrete valuation ring. Since the conditions
on its matrices are linear, a family divisible by two at all
vertices can be divided by two in $A$. Hence
$A/2A$ injects into the endomorphism algebra of the reduced
diagram. We do not need surjectivity.

The individual orbit idempotents are primitive even in the larger
algebra by the lemma. Two are equivalent in $A/2A$ exactly when
their types agree, because copies of the same type are already
isomorphic before reduction. Apply Krull--Schmidt to the regular
module of $A/2A$, with the decomposition given by the projection
onto $W$ and its complement. This projection is conjugate to a sum of coordinate projections. The
number of summands of each type is uniquely determined.
Lift the conjugating unit to $A$. Any lift is a unit by Nakayama's
lemma applied to both multiplication maps. After this conjugation
the given idempotent $e$ and a coordinate idempotent $f$ agree
modulo two. The unit $u=fe+(1-f)(1-e)$ satisfies $ue=fu$.
This gives the asserted splitting over $\mathscr O$.

Reduction identifies the multiplicities of the summands with the ranks in
\eqref{eq:exact-rank}. We evaluate at $s$ over $\C(v)$ and take the trace
of $t$ on these same summands. Applying \cref{prop:diagonal-Lefschetz} to
$W^s$ now gives the formula. This determines the multiplicities without
canonically distinguishing individual copies of the same orbit type.
\end{proof}

\section{Recovering a common form and computing structure constants}
\label{app:columns}

\subsection{The information in mixed corners}

Use the elementary abelian group $A$ of \cref{thm:common-cocycle}
and write $X=A^\vee$, $d=\dim A$. For a column $(H_i,\alpha_i)$
put $K_i=\pr_X L_i$, with $L_i$ as in \cref{sec:honesty}.
We first explain how to recognize the common form from ranks.

\begin{lemma}\label{lem:column-rank}
If $p_i$ and $p_j$ denote the units of the two orbits, then
\[
       \rk_\Z p_i J p_j=|L_i\cap L_j|.
\]
\end{lemma}
\begin{proof}
The number of pair orbits is $[A:H_i+H_j]$.
On $D=H_i\cap H_j$ let $R$ be the radical of the difference
of the two restricted forms. Conjugating the standard basis elements of the twisted group algebra
shows that its center has a basis indexed by $R$. Thus each pair orbit gives $|R|$ coefficients.
On the other hand, a sign $s\in D$ has a lift $(s,q)$ in both
spaces precisely when the two characters on $H_i,H_j$ agree on
$D$, that is, when $s\in R$. Such a character on $H_i+H_j$
has $[A:H_i+H_j]$ extensions to $A$. This gives the same count.
\end{proof}
\begin{proposition}[Maximal-intersection rigidity]
\label{prop:maximal}
Let $L_i\subset A\oplus X$ be the enhanced supports of a finite
set of columns and put $K_i=\pr_X L_i$. Suppose $K_*=X$ for
one column and $|L_i\cap L_*|=|K_i|$ for every $i$.
Then there is one alternating form $b$ on $X$ such that
\begin{equation}\label{eq:L-common}
L_i=\{(a+b^\sharp q,q):a\in K_i^\perp,\ q\in K_i\}.
\end{equation}
\end{proposition}
\begin{proof}
Since $\dim L_*=\dim X$ and its projection is surjective,
$L_*$ is the graph of a linear map $b^\sharp:X\to A$.
Define $b(q,r)=r(b^\sharp q)$. The equation $q(b^\sharp q)=0$
says exactly that $b$ is alternating.

The projection $\pr_X$ is injective on $L_i\cap L_*$, and its image lies
in $K_i$. Equality of cardinalities shows that the image is all of $K_i$.
Thus the graph of $b^\sharp|_{K_i}$ lies in $L_i$.  By polarization and a dimension count we also have
$L_i\cap A=K_i^\perp$.  Since the dimensions of these two subspaces sum to
$d$, together they span $L_i$.
\end{proof}

The alternating form $b$ is unique because its graph is $L_*$.  To recover the individual forms, set $R_i=\rad(b|_{K_i})$. Projecting
in \eqref{eq:L-common} gives $H_i=R_i^\perp$. For each $s\in H_i$, choose
$q_s\in K_i$ such that $r(s)=b(q_s,r)$ for all $r\in K_i$. Then
$\alpha_i(s,t)=q_s(t)$. This is well defined because changing the choice
of $q_s$ adds an element of $R_i$, which vanishes on $H_i$.  In
particular, once the character stabilizers are known, mixed-corner ranks
test the intersection hypothesis, although ranks alone do not determine
how those subspaces are embedded.

\subsection{Computing products without decomposing representations}

Under \eqref{eq:L-common} use \cref{thm:common-cocycle} to pass
to the ordinary $X$-set $\cZ=\coprod_i X/K_i$. This includes
the neutral ring of a distinguished classical orbit in affine
$B,C,D$ by \cref{thm:ordinary-classical}. We keep this particular
presentation throughout the calculation.
Index every orbit copy separately by $i$, and write its character
stabilizer as $K_i$. Put $Z_i=X/K_i$. An orbit of
$X$ on $Z_i\times Z_j$ is determined by the difference
$d\in X/(K_i+K_j)$. Its stabilizer is $K_i\cap K_j$.
Thus the distinguished basis of
$K_0\Sh^X(\cZ\times\cZ)$ is
\begin{equation}\label{eq:matrix-basis}
B_{ij}(d,\theta),\qquad
 d\in X/(K_i+K_j),\quad
 \theta\in(K_i\cap K_j)^*.
\end{equation}
Here $\theta$ denotes a one-dimensional complex character,
with values $\{\pm1\}$. The character and the coset $d$ are separate labels.

\begin{theorem}[Structure constants]\label{thm:multiplication}
Products with different middle indices are zero. For matching
indices $i,j,k$, set
\[
L=K_i\cap K_j\cap K_k,\qquad H=K_i\cap K_k,
\]
and
\begin{equation}\label{eq:nu}
\nu=\dim\bigl((K_i+K_j)\cap(K_j+K_k)\bigr)
       -\dim K_j-\dim H+\dim L.
\end{equation}
Then the coefficient of $B_{ik}(f,\chi)$ in
$B_{ij}(d,\theta)B_{jk}(e,\psi)$ is $2^\nu$ if
\begin{equation}\label{eq:product-conditions}
f-d-e\in K_i+K_j+K_k,
\qquad \chi|_L=(\theta|_L)(\psi|_L),
\end{equation}
and is zero otherwise. The first condition is independent
of the representatives. In particular, every nonzero
structure constant is a power of two.
\end{theorem}
\begin{proof}
Fix representatives of a point pair in $Z_i\times Z_k$
with difference $f$. A middle point in $Z_j$ exists exactly
under the first condition in \eqref{eq:product-conditions}.
When it exists, its possible values form an affine space
under
\[
\bigl((K_i+K_j)\cap(K_j+K_k)\bigr)/K_j.
\]
The point stabilizer $H$ acts by translation. Its kernel
on these points is $H\cap K_j=L$. It therefore has
$2^\nu$ orbits. This also proves $\nu\ge0$.
At each orbit, convolution induces the character
$\theta|_L\,\psi|_L$ from $L$ to $H$. Since $H$ is abelian,
each extending character occurs once. A character $\chi$ of $H$ occurs in this induced representation
exactly when
$\chi|_L=\theta|_L\,\psi|_L$, which is the second condition
in \eqref{eq:product-conditions}. This proves the formula.
\end{proof}
The unit and based involution are
\begin{equation}\label{eq:unit-dual}
1=\sum_i B_{ii}(0,1),\qquad
B_{ij}(d,\theta)^*=B_{ji}(-d,\theta^{-1}).
\end{equation}
Thus two identical subspaces coming from different orbit copies
still give different matrix indices. The power-of-two conclusion
concerns the elementary abelian convolution above. For a spin
cover or a positive-dimensional coefficient group the general
product is given by \cref{cor:mackey-convolution}.

\section{Three further consequences of the two-word model}\label{app:green}

\subsection{The Gram matrix and an independent Green formula}

Let $P_{\rm eff}$ be the effective row group on the core. Thus in types $B,D$ we quotient by the scalar subgroup.  View the columns $\Theta_D$
as functions of its elements. Viewing $H_D$ in the same quotient, put
\begin{align*}
 G_{DE}&=\frac{1}{|P_{\rm eff}|}
          \sum_{s,t\in P_{\rm eff}}\Theta_D(s,t)\Theta_E(s,t),\\
 v_D&=\frac{1}{|H_D|}\sum_{s,t\in H_D}
                (-1)^{\alpha_D(s,t)}F_\lambda(s,t).
\end{align*}
Then $\mathcal N_\lambda$ has coefficient vector $G^{-1}v$.
Indeed, \eqref{eq:classical-F} gives $Gn=v$, and
\cref{lem:pivots} proves invertibility.  One can include every
planar diagram, even for a partition with repeated rows.
The entries which vanish are specified by \eqref{eq:intro-rule}.
If the unquotiented group is used throughout, $G$ and $v$ acquire
the same factor, the order of the omitted scalar subgroup.

For a matching on $2a$ positions let
\[
 L_a(T,U)=2^{\#\{\text{circles in the overlay of }T,U\}} .
\]
With $R_a=L_a/2$ for $a>0$ and $R_0=(1)$, the matrix on
\emph{all} diagrams is $R_a\otimes R_b$ for the two word
lengths $2a,2b$. Indeed, the Fourier transform in
\eqref{eq:phi} gives the ordinary intersection cardinality of the
two incidence supports. An overlay circle has one independent bit.
In type $C$ each word has a fixed position. In type $D$ each
word is taken modulo complement. In type $B$ the first word has
a fixed position and the scalar complements the other word.
This accounts for both factors of two.

We give an explicit formula for the entries of $F_\lambda$.
For a legal partition $\nu$ of a natural classical space define
$R(\varnothing)=R((1))=1$, and set
\[
 R(\nu)=
 \sum_{\substack{d\ge2\\m_d\ {\rm odd}}}R(\nu^{h,d})
       +\sum_{d\ge1,\ m_d\ge2}
               2\lfloor m_d/2\rfloor R(\nu^{v,d}).
\]
Here $\nu^{h,d}$ replaces a row $d$ by $d-2$ and
$\nu^{v,d}$ replaces two rows $d$ by two rows $d-1$, discarding
zeros. This is the Euler recurrence of
\cite[Theorem~3.1]{KimEuler}. For positive even orthogonal
dimension it counts both components of the maximal-isotropic
choice. For each character $c\in\F_2^2$, let $\nu_c$ be the partition
on its joint sign space and $n_c=\lfloor|\nu_c|/2\rfloor$.
Put $n=\lfloor N/2\rfloor$. A fixed complete flag is a shuffle
of flags in the joint spaces. Thus $F_\lambda=0$ if
$\sum_c n_c\ne n$. Otherwise
\[
             F_\lambda(s,t)=\frac{n!}{\prod_c n_c!}
                            \prod_c R(\nu_c)
\]
in symplectic and odd orthogonal geometry. In positive even
orthogonal dimension divide this answer by two to select the
specified component. This division has a different origin from
the factors in the overlay matrices.

\subsection{Counting types without listing diagrams}

We count each orbit \emph{type} once, regardless of its size or multiplicity. Write $\Cat_j=\binom{2j}{j}/(j+1)$ for $j\ge0$
and $\Cat_j=0$ otherwise. Define
\[
 p_1=1,\qquad p_2=x+y-xy,\qquad
 p_{2k+1}=2(xy)^k\ (k\ge1),\qquad
 p_{2k}=(x+y)(xy)^{k-1}\ (k\ge2).
\]

\begin{proposition}\label{prop:type-count}
If the word lengths are $2a,2b$, the number of occurring types
on the natural linear centralizer is
\[
       \sum_{i,j}\left([x^i y^j]\prod_d p_{m_d}\right)
                                      \Cat_{a-i}\Cat_{b-j}.
\]
For a fixed affine series, this number depends only on the multiset of
multiplicities.
\end{proposition}
\begin{proof}
At each required position let $A_i,B_i$ now denote the two
short-arc indicators. Expand the product of
$A_i+B_i-A_iB_i$. Two short arcs on the same side cannot share an endpoint. Hence, within
a block of size at least three, the choices must alternate between the two
sides, and no position can be selected on both sides. This gives the displayed polynomials,
where $x,y$ count forced short arcs.  Different blocks have
disjoint positions. After removing the forced arcs, we may choose any noncrossing matching
on each set of remaining positions. Reinserting the forced arcs gives a
unique extension. A fixed position prescribes a value but leaves its
partner free. The result follows from \cref{thm:occurrence}.
\end{proof}

For an even block of size $2k$, requiring that its determinant
be trivial on the stabilizer replaces $p_{2k}$ by $xy$ if
$k=1$ and by $2(xy)^k$ otherwise. Requiring a nontrivial
determinant replaces it by $(xy)^{k-1}(x+y-2xy)$. Indeed, one matching covers the block by short arcs. The determinant
is trivial exactly when the other matching joins the two outermost
positions of the block. If both extend outside, at most one
is on a frozen arc. These restrictions can be imposed on
several blocks at once.

After pullback to the spin group in types $C,D$, the number of types
is $(N_0+f)/2$, where $N_0$ is the preceding count.  Here $f$ is zero when a
multiplicity is at least three, and otherwise equals
$\Cat_{a-b_2}$ for $b_2$ double blocks. Indeed, the fixed
diagrams for exchange of the two words use the same matching,
and every double block then forces its short arc.

\subsection{A geometric test for crossings}

We can express part of the support theorem using just three forgetful maps
at a time. We work on the original Springer fiber with coefficients in
characteristic two. For a
nonzero $s\in P$ and $q(s)=0$ set
\[
 W(s,q)=f_s\{a\in M_s:J_s^{q(u)}R_u a=a\text{ for all }u\in P\}
        \subset M^P.
\]
For a Klein subgroup $E$ let $I_E$ denote the ordinary image
of $G_0^E(\cB_e)$ after tensoring with $\F_2$.
Each potential odd-even arc $a$ not meeting a fixed position
defines a pair $(s_a,q_a)$ by turning on its two ends in its
word and setting the other positions to zero.

\begin{corollary}\label{cor:cross}
For crossing arcs $a,b$ in the same word,
\[
           W(s_a,q_a)\cap W(s_b,q_b)
                       \ \subseteq\ I_{\langle s_a,s_b\rangle}.
\]
\end{corollary}
\begin{proof}
Both cyclic images are coordinate spaces in the same basis of
ordinary orbit sums. The sum of $P/H$ is in $W(s,q)$ if
$s\notin H$ or $(s,q)\in L(H,\alpha)$. This follows by looking
at the cyclic lifts as in \cref{lem:exact-rank}. The sum lies
in $I_E$ if $E\not\subset H$ or $\alpha|_E=0$. In fact proper
subgroups of $E$ are cyclic, whereas a fixed point with the
nonzero Klein multiplier admits only even-dimensional projective
coefficients. At a crossing, $s_a,s_b$ are independent and
$q_a(s_b)=q_b(s_a)=1$ by \eqref{eq:words}. A coordinate in
the intersection and outside $I_E$ would exhibit both arcs in
one actual matching. This contradicts \cref{thm:planarity}.
\end{proof}

The assertion concerns the images of classes. It does not require a
simultaneous linearization of any particular coherent sheaf representing
a class.

\section{Simultaneous lifts and sections of component maps}
\label{app:sections}

Whether representatives lift can depend on their choice. We therefore
allow all representatives to vary and ask whether the component map
admits a homomorphic section.

\subsection{The projection of a singular subspace}
\label{subsec:singular-section}

\begin{theorem}[Singular subspaces and quotients]\label{thm:singular-projection}
Let $q$ be a quadratic form on a finite-dimensional vector space
$H$ over a field, with polar form $b$, and let $\rho:H\to B$
be a linear surjection. Put
\[
       R=\{s\in\rad b:q(s)=0\},\qquad
       w=i(H/R,\bar q),
\]
where $i$ denotes the largest dimension of a totally singular
subspace. Then
\begin{equation}\label{eq:singular-rank}
       \max_{S\le H,\ q|_S=0}\dim\rho(S)
           =\min\{\dim B,\ \dim\rho(R)+w\}.
\end{equation}
In particular $\rho$ has a linear section with totally singular
image if and only if $\dim(B/\rho(R))\le w$.
\end{theorem}
\begin{proof}
Adding $R$ to $S$ preserves total singularity. Divide out by $R$
and $\rho(R)$, so that the quadratic radical is zero. Set
$U=\ker\rho$. Among the totally singular spaces $S$ of
dimension $w$ minimize $\dim(S\cap U)$. Suppose
$S+U\ne H$ and $0\ne s\in S\cap U$. Since $q(s)=0$,
the functional $b(-,s)$ is nonzero. Take $x$ outside the
union of $S+U$ and $s^\perp$. Replacing $x$ by
\[
                  x-\frac{q(x)}{b(x,s)}s
\]
makes it singular without changing either exclusion. Now
$(S\cap x^\perp)+\langle x\rangle$ is totally singular of the
same dimension. Since $x\notin S+U$, its intersection with $U$
is $S\cap U\cap x^\perp$, of dimension one less. Thus $S$
either maps onto $B$ or injects into it. This proves the
formula. In the surjective case take a complement of the
kernel inside $S$.
\end{proof}

For a central double cover of an elementary abelian two-group
$H$, a subgroup of $B$ lifts precisely when it is the image of
a totally singular subspace for the square form. Indeed, take
a complement to the kernel there and apply \cref{prop:squares-polar}.
The exchanges above construct a lift of maximal rank. Over
$\F_2$ the quadratic radical $R$ may have codimension one
in $\rad b$.

\subsection{Determinant quotients in the spin group}
\label{subsec:spin-section}

For the full spin centralizer $F$ of \cref{sec:rows},
$q_{\rm det}$ tests the specified section $\sigma$.
To allow the section to vary, use the square form $Q_V$ on all even
row signs in \eqref{eq:spin-polar}.

\begin{theorem}\label{thm:spin-section}
Let $B_0\le A_{\rm det}$ and let $B$ be any quotient of $B_0$.
Write $F(B_0)$ for the inverse image of $B_0$ in $F$ and
$H=\partial^{-1}B_0\subseteq P$. Use the composite
$\rho:H\to B_0\to B$ and $q=Q_V|_H$ in
\cref{thm:singular-projection}. The largest rank of a subgroup
of $B$ lifting homomorphically into $F(B_0)$ is
$\min(\dim B,\dim\rho(R)+w)$. In particular
\begin{equation}\label{eq:spin-section}
   F(B_0)\longrightarrow B\quad\text{splits}
          \quad\Longleftrightarrow\quad
                  \dim(B/\rho(R))\le w .
\end{equation}
\end{theorem}
\begin{proof}
A totally singular section lifts by \eqref{eq:spin-polar}.
Conversely project commuting involutions to $F_{\rm lin}$.
In each orthogonal multiplicity space the simultaneous
eigenspaces are mutually orthogonal and nondegenerate.
Choosing orthonormal bases therefore gives row signs defining
a linear lift to $H$. On each symplectic multiplicity space
the negative eigenspace of any involution is even-dimensional.
Its row length is even, so the corresponding negative
dimension in $V$ is divisible by four. Omitting all these
spaces preserves every square. Since the original lifts
have square one, the row lifts are totally singular.
Now apply \cref{thm:singular-projection}.
\end{proof}

In the language of binary codes the lifted signs, repeated
along their chains, have all weights divisible by four.
For the correspondence with elementary abelian subgroups of
spin groups see \cite[\S8, before Lemma~8.15]{RY}. Here the
row repetitions and the projection to the specified quotient
are part of the problem.

\begin{corollary}\label{cor:spin-rank}
Suppose the core is nonempty, with $r$ rows and $k$ distinct
lengths. Count each row with its multiplicity and put
\[
 \Delta=\#\{i:\lambda_i\equiv1\bmod4\}
         -\#\{i:\lambda_i\equiv3\bmod4\},\qquad
 w=\left\lfloor\frac{r-1}{2}\right\rfloor
          -\one_{\Delta\equiv 3,4,5\ (\mathrm{mod}\ 8)}.
\]
Then $F\to\bar A_e$ splits precisely when
$k-1-\dim\langle p_*\rangle\le w$.
For $F\to A_{\rm det}$ the test is
$k-1-\dim\partial R\le w$, with $R=\langle\one\rangle$
if $4\mid N$ and $R=0$ otherwise. Both maps split for empty core.
\end{corollary}
\begin{proof}
On $P$ the polar form is the dot product. Its radical is zero
for odd $r$ and spanned by $\one$ for even $r$. In the latter
case $Q_V(\one)=N/2\bmod2$ since the background has dimension
divisible by four. The image of $R$ in $\bar A_e$ is zero.

For clarity, split the polar form into symplectic planes and
its radical. If the quadratic form is nonzero on the radical,
a singular vector from each plane can be obtained by adding
a common radical vector of value one as needed. Modulo $R$
this gives the maximum, half the polar rank. Otherwise compute
\[
       \sum_{s\in P}(-1)^{Q_V(s)}
       =\operatorname{Re}\prod_{i=1}^r(1+\mathrm i^{\lambda_i})
       =2^{r/2}\cos(\pi\Delta/4).
\]
A hyperbolic plane contributes $2$ and an anisotropic plane
$-2$. Two anisotropic planes together have a singular plane,
by adding corresponding basis vectors. Hence the index after
division by $R$ is half the polar rank, less one for negative
sign. Indeed, a singular space of half dimension forces positive
sign by summing on its cosets. This proves the displayed value
of $w$, including the zero sum case above. Apply
\cref{thm:spin-section} and \cref{prop:visible-blocks}.
\end{proof}

\Cref{fig:gauss-wheel} depicts the $\Delta\bmod 8$ dependence of the Witt index $w$ in \cref{cor:spin-rank}.

\begin{figure}[!htbp]
\centering
\begin{tikzpicture}[font=\footnotesize]
  \def\R{1.45}
  \fill[figRose] (0,0) -- (112.5:\R) arc (112.5:247.5:\R) -- cycle;
  \fill[figMint] (0,0) -- (-67.5:\R) arc (-67.5:67.5:\R) -- cycle;
  \fill[figIce] (0,0) -- (67.5:\R) arc (67.5:112.5:\R) -- cycle;
  \fill[figIce] (0,0) -- (247.5:\R) arc (247.5:292.5:\R) -- cycle;

  \draw[figRule,dashed] (-\R-0.25,0)--(\R+0.25,0);
  \draw[figRule,dashed] (0,-\R-0.25)--(0,\R+0.25);
  \draw[figNavy,thick] (0,0) circle (\R);

  \foreach \k/\col in {0/figTeal, 1/figTeal, 2/figNavy, 3/figCoral, 4/figCoral, 5/figCoral, 6/figNavy, 7/figTeal}{
    \pgfmathsetmacro{\ang}{45*\k}
    \fill[\col] (\ang:\R) circle (2.6pt);
    \node[\col,font=\footnotesize\bfseries] at (\ang:\R+0.34) {$\k$};
  }

  \node[rounded corners=3pt,draw=figSlate,fill=white,thick,align=center,
        inner sep=8pt,anchor=west] at (2.78,0)
    {$\displaystyle\sum_{s\in P}(-1)^{Q_V(s)}=2^{r/2}\cos(\pi\Delta/4)$
      \qquad $w_0=\lfloor(r-1)/2\rfloor$\\[7pt]
     \renewcommand{\arraystretch}{1.24}%
     \begin{tabular}{@{}ccc@{}}
       $\Delta\bmod 8$ & Sign of the sum & Witt index $w$\\
       \midrule
       \textcolor{figTeal}{$0,1,7$} & positive & $w_0$\\
       \textcolor{figNavy}{$2,6$} & zero & $w_0$\\
       \textcolor{figCoral}{$3,4,5$} & negative & $w_0-1$
     \end{tabular}};
\end{tikzpicture}
\caption{The $\Delta\bmod 8$ Gauss-sum wheel of \cref{cor:spin-rank} for $e^{\mathrm i\pi\Delta/4}$. The negative-cosine sector $\Delta\equiv 3,4,5\pmod 8$ (shaded coral) reduces the Witt index $w$ by one.}
\label{fig:gauss-wheel}
\end{figure}

\subsection{Component sections for all simple groups}
\label{subsec:all-sections}

For $G'=G/Z_L$ of simple type write $F'=F/Z_L$,
$K'=(F')^\circ$. Each $B\le\bar A_e=F/(KZ)$ gives an inverse
image $F'(B)$ with two quotient maps
\begin{equation}\label{eq:two-component-maps}
 p_B:F'(B)\longrightarrow F'(B)/K',\qquad
 h_B:F'(B)\longrightarrow B .
\end{equation}
It is a section of $p_B$ that permits use of
\cref{thm:split-period} for $F'(B)$.

\begin{theorem}\label{thm:all-sections}
For each $B$ the maps in \eqref{eq:two-component-maps} have
the following splitting criteria.
\begin{enumerate}
\item Both split for $\SL$, $\Sp$, $\SO$ and their central quotients.
\item In the full spin group, let $B_0$ be the inverse image of
$B$ in $A_{\rm det}$. Use \cref{thm:spin-section} on
$H=\partial^{-1}B_0$. The test for $h_B$ is
\eqref{eq:spin-section} with target $B$. The test for $p_B$
uses target $B_0$ if a core length is repeated. With no
repetition $p_B$ splits.
\item Both half-spin quotients have the full spin test for $h_B$. The map $p_B$ splits
if no core length is repeated. Otherwise $p_B=h_B$ under
the natural identification of the targets.
\item In the exceptional groups both maps split unless
$B=\bar A_e$ in one of the following cases, where both fail.
In the simply connected form the list is \eqref{eq:six-squares}.
In the adjoint form it consists of $A_4+A_1$ in $E_7$
and the three entries in $E_8$.
\end{enumerate}
The same criteria hold with the nilpotent centralizer in place
of the triple centralizer.
\end{theorem}
\begin{proof}
In type $A$ the effective group is trivial and a scalar
generates the cyclic component group by \cref{sec:A}.
Use \cref{prop:equal-order} with trivial action and auxiliary
central subgroup. In $\Sp$ and $\SO$ row reflections split
the determinant map. Restrict to a complement of the scalar
determinant vector for a section over the effective group,
also after passing to the adjoint form. For $\Spin$ apply
\cref{thm:spin-section,cor:spin-components}.

In the half-spin case, let $a=z^j\omega$ generate the kernel.  Any full
spin section of $h_B$ descends to the quotient.  Conversely, consider the
inverse image of a half-spin section, whose elements square to either
$1$ or $a$.  If some block multiplicity $m_I$ is odd, the determinant on
$M_{d_I}$ prevents $a$ from being a square. If all $m_I=2$, every
nonidentity component reflects some plane, which again excludes $a$ as a
square (and the kernel has exponent two).  In both cases the inverse
image is elementary abelian, so a complement to the kernel yields the
desired section.  In the remaining nonempty cores every multiplicity is
even and at least one exceeds two, giving $k-1\le r/2-2\le w$ in
\cref{cor:spin-rank}, so a full spin section already exists; an empty
core gives $B=1$.

In the presence of a repeated length the spin kernel lies in
$K$. The half-spin quotient therefore identifies the actual
group of components with the effective one. Otherwise the full
group is a product of the connected background and a finite
group $D$ over $P$. For nonempty core the projection of
$z^j\omega$ in $D$ maps to $\one\ne0$ in $P$. The inverse
image in $D$ of a complement to $\langle\one\rangle$ maps
isomorphically to the component group of the half-spin
quotient. For empty core, $D=\langle z\rangle$. Quotienting
by $z^j\omega$ either preserves this direct factor or gives a
connected group. This proves the assertion for $p_B$ by restriction.

In \cref{thm:pinned-recovery} an effective section gives an
actual one by adjoining the ambient center if external.
All six failures have $Z\subset K$ and $\bar A_e=C_2$.
In $E_8$ the center is trivial. In \eqref{eq:e7-torus-groups}
the adjoint quotient kills the squares for $A_4,E_6(a_1)$
but leaves a nontrivial square for $A_4+A_1$, where the torus
norm is trivial by inversion. Finally the Levi projection of
the nilpotent centralizer has connected unipotent kernel.
Projection and inclusion therefore transport sections both ways.
\end{proof}

Thus the two half-spin kernels give identical splitting tests
for the group maps, although \cref{prop:point-spin} can
distinguish them on an individual point.

\section{Computing marked centralizers and distinguishing the \texorpdfstring{$E_7$}{E7} lattices}
\label{app:root-algorithm}

This appendix records the finite procedures used in
\cref{sec:source,sec:pinned-squares,sec:exceptional}.  For a given orbit, its weighted Dynkin diagram suffices. We can also
generate the full list of diagrams from the Cartan matrix alone, without
computing structure constants for the Lie bracket.

\subsection{Root and group operations}

Use $C_{ij}=\alpha_j(\alpha_i^\vee)$. We write the coefficients of roots and coroots as column vectors. Starting with the basis columns,
close under $x\mapsto x-(Cx)_i e_i$ on roots, carrying
the paired coroot along by the transposed Cartan rule.
We retain the integral lattices when computing kernels. The following
procedure also checks that the catalogues are complete.
\begin{enumerate}
\item For every subset $I$ solve \eqref{eq:dist-grade-test}
on each connected subdiagram. Form
$t_I=(C_I^t)^{-1}d$, extend it by zeros and make $C^tt$
dominant by simple reflections. Keep one source for each distinct output. This step also tests evenness
on the source and integrality of $t_I$. The numbers of distinct outputs are
$5,16,21,45,70$.
\item Let $U$ have as columns an integral basis of the kernel
of the rows of $C^t$ indexed by $I$. A root $x$ contributes to
the weight $U^t Cx$ in degree $t^t Cx$. Use
\eqref{eq:root-restriction} to get $\Phi_K$. Choose as positive
the weights whose first nonzero coordinate is positive and
take the indecomposable positive roots as simple. With $R$
the restricted Gram matrix on cocharacters, a simple root
$\beta$ has coroot
$2R^{-1}\beta/(\beta^tR^{-1}\beta)$.
Compute $P$ in \eqref{eq:cover-kernel-grid}. Modulo one, the
columns of $P^{-1}$ generate the whole product kernel.
For a central point $z$ of $G$ choose its logarithm $z_0$
in $(C^t)^{-1}\Z^{\rk G}$. Extend $U$ to a unimodular matrix.
In that basis $z$ lies in $S$ precisely when its coordinates
outside $U$ are integral. Apply $P^{-1}$ to the inside
coordinates to record a lift.
\item Starting at $(I,d)$ attach the matrix $1$ to this vertex.
On traversing an edge for the move $r=w_{J+i}w_J$, transport
the labels and left multiply the current matrix by $r$.
For a point previously reached with matrix $b$, use the
loop $b^{-1}r a$, where $a$ is the matrix at the start of the
edge. Restrict to $U$ and reflect the image of an interior
point back to the positive chamber for $K$. Close the corrected
matrices under product. This is $\Xi$. Independently compute
the kernel by \eqref{eq:class-recursion}. The order counts for
the adjoint quotient in that formula are obtained by adding
the sizes of the classes of a given order modulo the center
and dividing by $|Z|$, including the central classes.
\end{enumerate}

\subsection{An integral test for spanning}

Let $D$ now have as columns the simple roots of $K$ in $X^*(S)$,
and write $u$ for the action on cocharacters of $S$. In computing
the right side of \eqref{eq:tate-square} for the internal center,
take the integral kernel of
\[
                \bigl[\,1+u^t\ \ -D\,\bigr]
\]
and project to the first $\rk S$ coordinates to obtain a lattice
$L_0$. The projection is injective since $D$ has independent
columns. In $L_0$ quotient by the columns of $D$ and of $1-u^t$.
This subgroup already contains $2L_0$. Thus one can do the
final reduction over $\F_2$ \emph{after} forming $L_0$. An external
$\mu_2$ gives one extra coordinate. In the exceptional list
the corresponding nontrivial ambient character is available in
the $56$ of $E_7$. An external $\mu_3$ gives no extra coordinate.

Enumerate the weights in \cref{thm:pinned-recovery}. Restrict the
fundamental weight coordinates $p$ of the minuscule representation
by $U^tp$ and take degree $t^tp$. For each retained odd
multiplicity reduce its weight in the quotient above and use
the central character on any external factor. Ordinary row
reduction gives the ranks in that theorem. For the nonsplitting
test take the integral kernel of the coroot equations instead.
In each of the six cases some vector in a basis of that kernel
is inverted by $u$ and pairs to $1/2$ modulo one with a
logarithm of $z_*$. This last calculation uses characters of
$K$ itself.

\subsection{Ambient generators from one open vector}
\label{app:embedded}

We now carry out the construction in \cref{prop:transporter}, using a
single triple for all generators of each centralizer.
In a Chevalley basis choose $e\in V$ satisfying
\[
         \det\psi_e\ne0,\qquad
         \psi_e:\mathfrak l'(0)\longrightarrow V,\quad
                          x\longmapsto[x,e].
\]
The determinant is a nonzero polynomial of degree $\dim V$.
A grid with $\dim V+1$ values per coordinate would suffice.
In the kernel construction below we choose the coordinates
in a smaller simultaneous eigenspace. Solve $[e,f]=h$ in degree
$-2$ of $\mathfrak l'$. For each simple root $\beta$ of $K$,
take the line
\[
       \ker\big(\operatorname{ad}e:
             \lieg(0)_\beta\to\lieg(2)_\beta\big).
\]
Its dimension is one by \eqref{eq:root-restriction}. Normalize
the opposite line by the bracket $\beta^\vee$. Their root
subgroups and $S$ generate the embedded connected group.

In both constructions let $J$ be the zero nodes in $I$.
The source labels are even, so $V$ is a sum of spaces $V_j$,
one for each node $j\in I\setminus J$ labeled two. Each root of $V_j$
has coefficient one at $j$ and zero at the other nodes labeled two.
Thus one can scale these spaces independently, without changing
the projected action on the simple factors at $J$. 

\paragraph{Transport by projective frames.}
When $\Xi\ne1$ the nodes of $J$ are mutually orthogonal.
One finds $18$ diagrams with $J$ empty, $13$ with one node and
$2$ with two nodes. Aside from scalars the spaces $V_j$ consist
of three two-dimensional vectors and $|J|-1$ tensors between
adjacent factors when $J\ne\varnothing$. The dimensions and
incidences follow by grouping the degree-two roots by $j$.
For each nontrivial factor use root strings to take the basis
in the order low, high.

More generally, suppose tensors between two-dimensional spaces
form a tree and there are three marked vectors in its spaces.
An invertible tensor identifies the two projective lines by
taking annihilators. In coordinates the projective matrix is
$T\left(\begin{smallmatrix}0&-1\\1&0\end{smallmatrix}\right)$
for the tensor matrix $T$. Transport the three points to a
common vertex. On the open set where the points are distinct
the unique projectivity between the two ordered triples determines
the transformations at every vertex. The remaining scales are
independent. This proves transitivity on that nonempty open
set and solves \eqref{eq:transport-in-Levi}. The same argument
works for a forest with three points per tree. The supplementary
calculation constructs $29+4\cdot5=49$ representatives of
nonidentity outer actions in this way, including the cases
requiring scalars alone.

\paragraph{Constructing the stabilizer from a common fixed vector.}
Suppose elements of $M_0$ fix one vector $e$ with
$\det\psi_e\ne0$. If their images in any quotient generate
a group of order at least $d$, the elements generate the whole
stabilizer. This follows from \cref{prop:transporter}. The order comparison suffices here because we have already checked
that the generators fix the same vector.

In all 23 cases with $d>1$, the simple factors at $J$ are of type $A$,
and their natural representations have dimension at most five. Write $d=n!$.
In these dimensions take direct sums of the trivial and sign
representations of $S_n$, its standard representation, and
the kernel of the incidence map from unordered pairs to points,
$\{i,j\}\mapsto e_i+e_j$, allowing also sign twists. Use
the matrices of adjacent transpositions in each factor. They
give elements of the projective linear factors. A lift to $M_0$
can be obtained by elementary row operations and diagonal
matrices. For a chain $i_1,\ldots,i_{r-1}$ keep the original
$\GL_r$ matrices, including their determinants. Lift
$\operatorname{diag}(a_1,\ldots,a_r)$ by simple-root values
$a_s/a_{s+1}$ on the chain and
\[
        \prod_{s=1}^{r-1}a_s^{\sum_{q=s}^{r-1} C_{i_q j}}
\]
at each $j\in I\setminus J$. On the other zero nodes take value one.
On simple coroots the successive differences of the exponents give
the Cartan entries. Thus this torus map agrees on the determinant-one
torus with the standard homomorphism from $\SL_r$. Scalar matrices
map to elements centralizing that image. The two maps agree on their
intersection $\mu_r$ and give a homomorphism from $\GL_r$.
Different chains commute, so the chosen transpositions still square
to one on each $V_j$.

On each $V_j$, we test the common $+1$ and $-1$ eigenspaces of these
generators by choosing one sign per space (canceling it via the
independent scalings) and checking the determinant on the resulting
direct sum.  For the finite verification, one valid choice in each case suffices.
The numbers of cases for $n=2,3,4,5$ are $15,6,1,1$, respectively.
In every case the matrices on the simple factors generate a projective
group of order $d$.  Together, these $34$
generators complete the effective kernels.

\paragraph{Root vector convention.}
The check can be repeated without choosing structure constants
from a table. For a simply laced diagram choose a bipartition with
node $1$ in the first part. Orient each edge from the first part to
the second. Use $[X_a,X_{-a}]=-a^\vee$ and, when $a+b$ is a root,
\[
 [X_a,X_b]=(-1)^{\sum_i a_ib_i+\sum_{i\to j}a_i b_j}X_{a+b}.
\]
This is the bimultiplicative root lattice sign. Its value on
$(a,a)$ for a root is $-1$, and the exchange ratio on $(a,b)$
is $(-1)^{(a,b)}$. These two identities give Jacobi. For three
roots with no opposite pair and sum a root the two nonzero
terms cancel, while for sum zero the three coroots add to zero.
The opposite-pair identity follows from the Cartan action.
The simple generators $X_{\alpha_i},-X_{-\alpha_i}$ satisfy the
Serre relations and generate all root spaces by induction on
height. For $F_4$ and $G_2$ take sums on the diagram orbits of
$E_6$ and $D_4$ respectively. In order these node orbits are
$(2),(4),(3,5),(1,6)$ and $(1,3,4),(2)$. The sign is invariant
under the folding.

\paragraph{Verification.}
One may lift the prescribed simple-root values to the ambient
torus, using value one off $I$. The lifts differ by $Z(G)$.
After the Weyl correction in $K$, multiply by a point of $S$
to remove the scalars on simple root vectors. Its ambiguity
is $Z(K)$. The resulting words, $K$ and $Z(G)$ generate $F$.
The supplementary check applies the words to $e,h,f$, the
cocharacters of $S$ and both sets of root lines. For the
kernel it also checks conjugation on the simple positive and
negative generators of each chain and counts the generated
projective group. Any choice of torus lifts gives representatives. Whether representatives
can be chosen to give a simultaneous splitting is a separate question,
settled in \cref{sec:exceptional}.

As a further check, we compute the squares directly from the words.
Write $c=qn$ with the final pinning correction $q\in S$.
For any weight used in \cref{lem:pinned-square-form} we have
$(1+u^*)\lambda=\sum b_i\beta_i$ in the root lattice of $K$.
Thus the scalar of $c^2$ on this space is that of $n^2$ times
$\prod_i\beta_i(q)^{b_i}$. The latter is specified without
extracting roots. In the minuscule representation of $E_7$ the
simple generators have coefficient one along every allowed
weight step, and brackets give the remaining root operators.
For each ambient torus factor $t$ in the word, use the entries
$(\mu-\omega_7)(t)$ and restore the common factor
$(2\omega_7)(t)$ after applying the word twice. Both characters
are in the root lattice. All 20 adjoint and 13 minuscule tests
then agree with the determinant calculation. The common factor
is essential even though a choice between two central lifts
of $t$ disappears on squaring.

\subsubsection*{Two distinctions in the central lattice}\label{app:lattice-examples}

The next two calculations illustrate different steps in the construction
and specify the coordinates used in the tables of \cref{sec:e7}. The vectors displayed in the ambient
space are in the basis of simple coroots.

\subsubsection*{An order-two element with an order-four lift}

For $A_2+A_1$ in $E_7$ take the regular source on $I=\{1,2,3\}$.
A basis of $\Lambda_S$ is
\[
              (2,3,4,6,0,0,0)^t,\quad e_5,\quad e_6,\quad e_7 .
\]
The degree-zero difference gives three simple roots
$(0,0,1,-2)$, $(0,1,-2,1)$ and $(6,-2,1,0)$.
Use the three coroots in that order and the negative of a
primitive central generator to form
\[
      P=\begin{pmatrix}
       0&0&0&2\\0&0&-1&9\\0&-1&0&6\\-1&0&0&3
         \end{pmatrix}.
\]
It has determinant of absolute value two. The kernel is generated
by $(1/2,0,1/2,1/2)$, which is $(-I_4,-1)$. The ambient
center has coordinates $(1/2,1/2,0,1/2)$ in $\Lambda_S$
modulo one. An inverse image under $P$ is
$(1/4,1/2,3/4,1/4)$, giving $[iI_4,i]$. Doubling this vector
gives the product kernel generator. A search among involutions
of the cover would miss the center of the ambient group.

The involution interchanges the end nodes of $A_3$ and inverts
the central torus. For the two-dimensional character test space
in \eqref{eq:tate-square}, take the classes of $(1,0,0,0)$
and $(0,0,-1,1)$. The weights $(-5,1,0,0)$ in degree one of the
adjoint multiplicity calculation and $(-6,1,0,0)$ in degree zero
of the minuscule calculation have multiplicity one. They reduce
to $(1,1)$ and $(0,1)$ in that basis. Both give value $+1$ on
the square. Thus the component extension splits even though
the central lift just computed has order four.

\subsubsection*{Two independent signs}

For $A_4+A_1$ in $E_7$ take the regular source on
$I=\{1,2,3,4,6\}$. Use the basis
\[
 (-4,-6,-8,-12,-10,-5,0)^t,\qquad
 (2,3,4,6,5,3,1)^t
\]
of $\Lambda_S$. There are no roots of $K$, and the component
acts by $-1$. In degree one the adjoint multiplicity space has
the weight $(-5,1)$ once. In degree zero the minuscule
multiplicity space has $(0,-1)$ once. Both tests give $-1$ on
the square. Thus $c^2=(1,-1)$ in multiplicative coordinates,
whereas $z=(-1,-1)$. Exchanging coordinates gives the convention
in \eqref{eq:e7-torus-groups}. Either generator alone would
leave a one-dimensional kernel in \eqref{eq:neutral-square-map}.
Their independence forces the point multipliers to vanish even
though the group extension is nonsplit.

\section{Checking the character calculations}\label{app:data}

\subsection{The six norm calculations}

The following data provide a starting point for an independent implementation of \cref{prop:parts-s3}. Write $x_j$ for the simple-root values
on the logarithm of a representative, multiplied by $j$ and
reduced modulo $j$. A root $a$ is retained for that element
exactly when $a^t x_j=0\bmod j$. These representatives are
obtained by transporting the characteristic of
\cref{prop:finite-equation} to the dominant chamber and applying
the same reflections to the vertex. In $E_6$ use
\cref{lem:loss}. Only the images in the adjoint torus are needed.
The rows are in the order of \cref{tab:eg-s3}.
\[
\begin{array}{c|ccc|rrr}
 G&h&x_2&x_3&\#w&\#C&\#\{C:\chi_C(1)>0\}\\\hline
 G_2&02&10&10&2&2&2\\
 E_6&000200&011010&111011&82&44&43\\
 E_7&0002002&0110100&1110110&457&100&87\\
 E_8&00020022&01101000&11101100&10625&130&87\\
 E_8&00020020&01101011&11101121&2630&180&134\\
 E_8&00020002&01100100&11101100&4728&272&184
\end{array}
\]
The table gives the counts after applying \eqref{eq:cut}. Each distinct
condition is counted once per row. The positive-Euler column suffices
as a check on the integral, with no assumption on connectedness.

For each shortest representative keep the images of the simple
roots. On a right ascent at $i$ update them by
$w\alpha_j\mapsto w\alpha_j-C_{ij}w\alpha_i$. Accept the
new representative only when no earlier simple root has negative
image, and use the degree and dimension cuts of
\cref{sec:graded-flags}. Accumulate the multiplicities of the
surviving conditions. To evaluate \eqref{eq:chart-integral}
for one $v$, start with $p(t)=\prod_{\beta\in B_v}(1+t\beta)$.
When a condition adds a weight $\gamma$ fixed by the element,
replace $p$ by $q$ with
\[
        q_{-1}=0,\qquad q_i=\gamma(p_i-q_{i-1})
                   \quad(0\le i\le |B_v|-|D_v|).
\]
Here $D_v$ includes the new weight. This multiplies the
current polynomial by $\gamma/(1+t\gamma)$ to the required
precision. For a moving weight leave $p$ unchanged. Divide
the last retained coefficient by $\prod B_v$ and sum over
$v$. The order of adjoining the conditions is immaterial.
For the resulting three integers $(i,j,k)$ the zero tests
are
\[
 \left(\frac{i-j}{2}-\frac{i-k}{3}\right)
 \begin{cases}
 k&\text{on the first five lines},\\
 (i-k)/3&\text{on the last line}
 \end{cases}
              =0 .
\]
Test these identities before multiplying by the number of
occurrences of $C$.

There is an independent way of checking the zeros without
generating any representatives in $W_M\backslash W_G$. The
set $C_w$ is a lower ideal on $\Phi_2$ for the order generated
by addition of positive roots of $M$, since $U_C$ is
$B_M$-stable. In increasing order of height leave out the next
root or include it when all its predecessors have been included.
Stop above $|\Phi_0^+|$ and use \eqref{eq:cut} at the leaves.
This gives $2,44,100,152,188,350$ ideals, respectively. For each ideal, use the elementary symmetric functions of $B_v$ and
the complete symmetric functions of $-D_v$ to take the coefficient
in \eqref{eq:chart-integral}. The same vanishing conditions hold for all 836 ideals. This larger test
suffices because \eqref{eq:sum-kappa} requires only the contribution
that survives from the total sign multiplicity.

\subsection{Comparison with published tables}

We use \cite{Atlas} for the names of the diagrams. The
catalogues are unchanged if the diagrams themselves are used
as labels. For comparison with \cite[Appendix~A]{KimThesis},
the effective group is the one in the adjoint group. Its
irreducible characters for $S_m$ are indexed by the partitions
of $m$ in decreasing lexicographic order in the comparison data.
In particular the three multiplicities there are $(t,v,s)$
for $S_3$. The changes of names, suppressing $0=A_0$ and
typographical variants, are given below.
\begin{center}\small
\begin{tabular}{@{}lll@{\hspace{9mm}}lll@{}}
\toprule
$G$ & Here & In \cite{KimThesis} & $G$ & Here & In \cite{KimThesis}\\
\midrule
$E_6$ & $E_6(a_3)$ & $A_5+A_1$ &
$E_8$ & $E_8(b_5)$ & $E_7(a_2)+A_1$\\
$E_7$ & $E_7(a_3)$ & $D_6+A_1$ &
$E_8$ & $E_8(a_6)$ & $A_8$\\
$E_7$ & $E_7(a_4)$ & $D_6(a_1)+A_1$ &
$E_8$ & $E_8(b_6)$ & $D_8(a_3)$\\
$E_7$ & $E_7(a_5)$ & $D_6(a_2)+A_1$ &
$E_8$ & $E_8(a_7)$ & $2A_4$\\
$E_7$ & $E_6(a_3)$ & $(A_5+A_1)'$ &
$E_8$ & $E_7(a_3)$ & $D_6+A_1$\\
$E_7$ & $A_5+A_1$ & $(A_5+A_1)''$ &
$E_8$ & $E_7(a_4)$ & $D_6(a_1)+A_1$\\
$E_8$ & $E_8(a_3)$ & $E_7+A_1$ &
$E_8$ & $E_7(a_5)$ & $A_5+A_2$\\
$E_8$ & $E_8(a_4)$ & $D_8$ &
$E_8$ & $E_6(a_3)+A_1$ & $A_5+2A_1$\\
$E_8$ & $E_8(b_4)$ & $E_7(a_1)+A_1$ &
$E_8$ & $A_5+A_1$ & $(A_5+A_1)'$\\
$E_8$ & $E_8(a_5)$ & $D_8(a_1)$ &
$E_8$ & $E_6(a_3)$ & $(A_5+A_1)''$\\
\bottomrule
\end{tabular}
\end{center}

There is a direct check on this conversion. If $h$ has the given
weighted Dynkin diagram, let $m_i$ count roots $\alpha$ with
$\alpha(h)=i$. Counting highest weight vectors in the triple
decomposition gives $\dim\lieg^e=\rk G+m_0+m_1$. Consequently
\[
                    a(e)=(m_0+m_1)/2 .
\]
Using the diagrams in \cite{Atlas}, we find that this value agrees for
each orbit with the maximum degree of the ordinary identity-row
polynomials in \cite{Luebeck}.  We also compared their values at one, as a
multiset for each orbit, with the total character computed from
\cite{KimThesis}. The comparison covers $7,26,25,60,113$ rational columns in $G_2,F_4,E_6,E_7,E_8$, respectively. Since Kim's tables also use Green functions, the comparison checks the
conversion and arithmetic but gives no independent geometric input.

It is important to take the maximum degree over each orbit. For $A_4+A_1$ in $E_7$, and for $A_4+A_1$ and $E_6(a_1)+A_1$ in
$E_8$, the nonidentity column has degree one less than $a(e)$. The component involution
fixes no top component, in agreement with
\cite[Remark~5.2]{HoangComponents}, although it fixes $2520,604800,8640$ points of $Y$, respectively.

\Needspace{12\baselineskip}
\renewcommand{\runningpart}{References}
\begingroup\small
\section*{A note on the use of AI}

Generative AI was used to develop the proofs and write
this paper. The division of labor was 1\% prompting and
99\% tokens. Responsibility for the mathematics, however,
is 100\% the author's.

\phantomsection
\endgroup

\end{document}